\documentclass[11pt,a4paper]{article}
\usepackage[margin=24mm,headheight=14pt]{geometry}
\usepackage[T1]{fontenc}
\usepackage[utf8]{inputenc}
\usepackage{tgtermes}
\usepackage[scale=1]{tgheros}
\usepackage[scale=.79]{tgcursor}
\usepackage{amsmath,amssymb,amsthm,mathtools}
\usepackage{booktabs,longtable,array,enumitem}
\usepackage{xcolor,url,fancyhdr}
\usepackage[unicode,hidelinks]{hyperref}
\newtheorem{theorem}{Theorem}[section]
\newtheorem{lemma}[theorem]{Lemma}
\newtheorem{proposition}[theorem]{Proposition}
\newtheorem{corollary}[theorem]{Corollary}
\theoremstyle{definition}

\theoremstyle{remark}
\newtheorem{remark}[theorem]{Remark}
\newcommand{\Pp}{\mathbb P}
\newcommand{\E}{\mathbb E}
\newcommand{\Var}{\operatorname{Var}}
\newcommand{\Cov}{\operatorname{Cov}}

\newcommand{\Sref}[1]{\ref{S-#1}}
\newcommand{\Seqref}[1]{\eqref{S-#1}}
\newcommand{\Mref}[1]{\ref{M-#1}}
\newcommand{\Meqref}[1]{\eqref{M-#1}}
\allowdisplaybreaks[2]
\setlist{itemsep=2pt,topsep=4pt}
\makeatletter
\g@addto@macro\UrlBreaks{\do\_\do\-\do\/\do\.}
\makeatother
\usepackage{placeins}

\hypersetup{pdftitle={A sharp bound for weighted Bernoulli sums at their means},
 pdfauthor={Shiao Liu}, pdfsubject={A computer-assisted proof with continuous analytic reductions}}
\title{\vspace{-7mm}A sharp bound for weighted Bernoulli sums\\at their means}
\author{Shiao Liu\\[1pt]
 {\small Independent Researcher}\\[-1pt]
 {\small\href{mailto:liushiao1@gmail.com}{\texttt{liushiao1@gmail.com}}}}

\date{}
\begin{document}
\addtocontents{toc}{\protect\setcounter{tocdepth}{-1}}
\maketitle
\vspace{-8mm}
\begin{abstract}
Let $S$ be a finite sum of independent Bernoulli$(p)$ variables with
positive real weights. We prove the conjecture of Milojevi\'c and
Sudakov that $\Pp(S\ge\E S)\ge p$ for $0\le p\le1/3$, together with
the strict-exceedance bound for $0<p<1/3$. We characterize equality in both inequalities.
The proof combines deletion and exclusion couplings, a joint moment
comparison for the actual remainder, and a four-color Fourier argument
near $1/3$ using the three largest coordinates. Analytic estimates remove complete parameter regions;
exact rational certificates establish the remaining continuous-domain
inequalities. For zero-sum populations with equal negative entries and a bounded number
of nonnegative entries, we obtain at least $\binom{n-1}{k-1}$ nonnegative
$k$-sums whenever $n\ge3k$ and $n$ is sufficiently large.
\end{abstract}

\section{Introduction}
\label{M-sec:introduction}

How small can the probability be that a positively weighted Bernoulli
sum is at least its mean? A single weight gives probability $p$.
Milojevi\'c and Sudakov~\cite[Conjecture~1]{MS2026} conjectured that
this lower bound holds for every finite positive weight vector when
$0\le p\le1/3$.

\begin{theorem}\label{M-thm:main}
Let $N\ge1$, let $w_1,\ldots,w_N>0$, and let $B_1,\ldots,B_N$ be
independent Bernoulli$(p)$ variables. For $0\le p\le1/3$,
\begin{equation}\label{M-eq:main}
 \Pp\!\left(\sum_{i=1}^Nw_iB_i\ge p\sum_{i=1}^Nw_i\right)\ge p.
\end{equation}
For $0<p<1/3$ one also has
\begin{equation}\label{M-eq:main-strict}
 \Pp\!\left(\sum_{i=1}^Nw_iB_i>p\sum_{i=1}^Nw_i\right)\ge p.
\end{equation}
\end{theorem}

\begin{corollary}[Admissible parameters]\label{M-cor:admissible-biases}
The biases for which $\Pp(S\ge\E S)\ge p$ holds for every nonempty
finite positive weight vector are exactly $[0,1/3]\cup\{1/2,1\}$.
For $\Pp(S>\E S)\ge p$ the set is $[0,1/3)$.
\end{corollary}
\begin{proof}
The theorem covers the stated interval. Symmetry gives the weak
bound at $1/2$, and the sum is deterministic at $0,1$.
For $1/3<p<1/2$, three equal weights give
$3p^2-2p^3=p-p(1-p)(1-2p)<p$; for $1/2<p<1$, two equal weights
give $p^2<p$~\cite[Proposition~7]{MS2026}.
Strict exceedance has probabilities $7/27$, $1/4$ and $0$
at $p=1/3,1/2,1$, respectively, for these examples.
\end{proof}

\begin{corollary}[Equality cases]\label{M-cor:equality}
Write $W=\sum_i w_i$ and $a=\max_i w_i$. Then
\[
 \begin{aligned}
 \Pp(S\ge pW)=p &\quad\Longleftrightarrow\quad a>(1-p)W
       &&(0<p\le1/3),\\
 \Pp(S>pW)=p &\quad\Longleftrightarrow\quad a\ge(1-p)W
       &&(0<p<1/3).
 \end{aligned}
\]
\end{corollary}
At $a=(1-p)W$, selecting every coordinate except one of weight $a$
gives exactly $pW$. This accounts for the different boundary conditions.
We prove the characterization after Theorem~\ref{M-thm:main}, in
Section~\ref{M-sec:equality}. Its argument will also give the sharp
restricted subset-sum count for a bounded number of nonnegative entries.

\subsection{Related work}

Alon, Emek, Feldman and Tennenholtz~\cite[Lemma~4.3]{AEFT2013}
proved $p(1-p)/10$ and the sharp weak bound at reciprocal biases,
using random colorings. Fokkink, Meester and Pelekis~\cite{FMP2023}
studied $\pi(q,t)=\sup_w\Pp(\sum_iw_iB_i\ge t)$ for weights of
sum one. Complementation gives $\inf_wJ_w^>(p)=1-\pi(1-p,1-p)$;
their diagonal results give strict minima $1/n$ at $p=1/n$, $n\ge4$,
and $7/27$ at $1/3$. Theorem~\ref{M-thm:main} determines the intervening
diagonal: $\pi(q,q)=q$ for $2/3<q<1$.

Milojevi\'c and Sudakov~\cite[Theorem~4]{MS2026} derive the conjecture
from a restricted Manickam--Mikl\'os--Singhi statement. Pokrovskiy's
linear MMS bound~\cite{Pokrovskiy2015} gives the weak inequality for
$p\le10^{-46}$, and Fan and Chen~\cite[Corollary~5.2]{FanChen2026}
obtain it for $0<p\le1/4$ from their MMS theorem. We retain an independent
proof of this initial interval and reuse the underlying deletion and tail estimates above $1/4$. The problem appeared in
First Proof~\cite[Problem~3]{FirstProof2026}; the partial results in
\cite{IcoNLE2026} include neighborhoods of reciprocal biases and special
weight configurations. At $p=1/3$ the weak inequality follows from the
classical three-color argument. We prove the bound throughout the
intervening interval $1/4<p<1/3$ for arbitrary finite positive weights.

Our deletion argument uses Ling's conditional-covariance selection and
probability recovery~\cite[Claim~3.2, (36)--(43)]{Ling2026}; related
cap moves appear in Han and Nie~\cite[Lemmas~2.2 and~2.4]{HanNie2026}.
The Bernoulli zero-branch floor is retained explicitly below.
Samuels' problem and Cs\'oka's limit formulation concern related extremal
questions~\cite{MS2026,Csoka2015}, but the distribution-free Samuels bound
can vanish as the positive gap above the mean tends to zero.
Sharp Rademacher bounds also combine analytic and finite
methods~\cite{BD2015,DK2022,KK2022,HP2025}. Here the moving mean requires
separate control of equality atoms. Normal comparisons use Shevtsova's
general independent-summand bounds~\cite{Shevtsova2013}.

\subsection{Proof architecture}

At a fixed bias, choose a counterexample with the fewest positive
coordinates. Its proper nonempty subvectors satisfy the same target at
that bias. Three mechanisms exclude its possible structures.

\paragraph{Deletion and exclusion.}
Safe deletion bounds conditional excesses and shifted tails. If $a$ is
an actual maximum and $Z$ the complete centered remainder, put
$L=\Pp(Z\le-(1-p)a)$, $U=\Pp(Z>pa)$ and $b=p/(1-p)$.
Conditioning gives $J_w^>(p)=p(1-L)+(1-p)U$. Exclusion coupling then yields
\begin{equation}\label{M-eq:intro-source-chain}
 J_w^>(p)<p\ \Longrightarrow\ U<bL\ \Longrightarrow\ c(b)/b<G_b(L),
\end{equation}
whenever an independent source theorem proves $J_v^>(b)\ge c(b)$ for
all positive finite vectors. The function $G_b$ is explicit in
\eqref{M-eq:G-definition}. In the middle range the source
$c(b)=b-51/500$ forces $L>37/100$. Its induction is completed at fixed
$b$ before this substitution.

\paragraph{Joint moments and conditional payments.}
Retaining actual large weights expresses failure as a staircase of the
same complete remainder. Convex head comparisons, normal approximation
and one-sided moments exclude broad domains. On the remaining domains,
Theorem~\ref{M-thm:joint-moment} compares all polynomial moments under
one law that samples remainder weights proportionally to their squares.
It preserves cancellations, notably in $y^8-28vy^6$, which separate
moment bounds lose. The certificate principle then reduces exclusion
to whole-axis majorization and a positive scalar moment residual.
Appendix~\Sref{sec:finite-verification} gives one set of exact proof rules
for these continuous-domain inequalities and their covers.

\paragraph{Four colors and spectral closure.}
Assign each weight a color with probabilities $1-3p,p,p,p$. Let $P_k$
be the probability that exactly $k$ of the three $p$-colors reach their
mean, and put $\delta=p-J_w^\ge(p)$. Then
\begin{equation}\label{M-eq:intro-color-chain}
 \Gamma:=P_0-(1-3p)=3\delta+P_2+2P_3.
\end{equation}
The first weight assigned the fourth color determines a prefix and a
conditional failure probability. Integral, Poisson and state estimates
bound their total contribution to $\Gamma$, hence the Fourier energy
above degree one. Meanwhile, one merger in a minimal counterexample
forces the largest weight to be smaller than the next two combined.
Fixing the rest then leaves nine possible threshold functions of the
first three bits. A two-frequency estimate and their conditional
variance contradict the energy bound (Theorem~\ref{M-right:spectral-rows}).

The joins used below are
\[
 p_-=\frac{1289}{5000},\qquad p_L=\frac{13}{40},\qquad
 p_H=\frac{329459}{10^6},\qquad
 b_L=\frac{13}{27},\qquad b_H=\frac{329459}{670541}.
\]
They are convenient rational joins in overlapping domains of validity.
\begin{center}\small
\begin{tabular}{@{}l p{10.8cm}@{}}
\toprule
Bias range & Exclusion of a minimal counterexample\\\midrule
$(0,p_-]$ & Deletion, exclusion and the analytic cubic bridge.\\
$[p_-,p_L]$ & Closed lower-domain cover and local certificates.\\
$[p_L,p_H]$ & Independent source, low-event entrance and joint moments.\\
$[p_H,1/3]$ & Four-color energy budget and the three-coordinate threshold bound.\\
\bottomrule
\end{tabular}
\end{center}
The right range proves the weak event directly; its strict interior
version follows by the right-hand bias limit. Section~\ref{M-sec:completion}
assembles the ranges. The appendix is part of the proof: it states the
local domains, complete probability reductions and finite acceptance
conditions. The companion data give the rational coefficients and rows
instantiating those printed conditions.

\section{Minimal counterexamples and structural reductions}
\label{M-sec:reductions}
\subsection{Events and minimal counterexamples}
\label{M-sec:preliminaries}

For a nonempty finite positive vector $w$ write
\[
 W_0=\sum_iw_i,\qquad S_{w,p}=\sum_iw_i(B_i-p),\qquad
 J_w^>(p)=\Pp(S_{w,p}>0),\quad J_w^\ge(p)=\Pp(S_{w,p}\ge0).
\]
Every probability at bias $p$ uses the same Bernoulli product measure.
Positive rescaling preserves both events; we specify whether the total
weight or an actual largest weight is normalized to one. A zero denoting
an absent head is never an actual positive coordinate. A remainder always
contains every unretained coordinate, with no restriction on its length.

\begin{lemma}[Event limits and endpoints]\label{M-lem:event-limits}\label{M-lem:endpoints}
For a fixed finite positive vector and $0<p<1$,
\[
 \lim_{q\uparrow p}J_w^>(q)=J_w^\ge(p),\qquad
 \lim_{q\downarrow p}J_w^\ge(q)=J_w^>(p).
\]
Moreover $J_w^\ge(0)=1$ and $J_w^\ge(1/3)\ge1/3$.
A single coordinate has both success probabilities equal to $p$ for
$0<p<1$, whereas three equal weights have $J_w^>(1/3)=7/27$.
\end{lemma}
\begin{proof}
For $A\subseteq[N]$ put $a_A=W_0^{-1}\sum_{i\in A}w_i$.
The probabilities are finite sums of the continuous factors
$q^{|A|}(1-q)^{N-|A|}$ times $\mathbf1_{\{a_A>q\}}$ or
$\mathbf1_{\{a_A\ge q\}}$. Their one-sided limits give the two formulas,
including all equality atoms. At $p=1/3$, assign each coordinate
independently to one of three equiprobable colors. Some color has weight
at least $W_0/3$, so the union bound gives $3J_w^\ge(1/3)\ge1$.
The other claims follow by evaluating the indicated finite sums.
\end{proof}

\begin{lemma}[Fixed-bias induction]\label{M-lem:minimal-counterexample}\label{M-prop:certificate-induction}
Fix $0<p<1$, $0<C\le p$, and either event convention
$\diamond\in\{>,\ge\}$. If $J_w^\diamond(p)\ge C$ fails, a
counterexample with the least number of positive coordinates exists.
It has at least two coordinates, and every nonempty proper subvector
satisfies the target at this same bias. If $C<p$ and the target is
$J_w^\diamond(p)>C$, the same assertion holds with counterexamples
$J_w^\diamond(p)\le C$ and proper-subvector bounds $>C$.
Consequently, a cover that excludes every such counterexample proves
the target, provided its induction premises use only these proper
subvectors and all other premises are established independently.
\end{lemma}
\begin{proof}
Take the minimum of the nonempty set of counterexample coordinate counts.
A proper nonempty subvector has fewer coordinates; one coordinate has
success probability $p$. The asserted local exclusions then contradict
the chosen counterexample. This induction uses only well-ordering of the
positive integers, not compactness of a space of weights.
\end{proof}

The auxiliary source is proved at each fixed $b$ before it is used at
$b=p/(1-p)$. Its induction and the main induction at $p$ are separate.

\subsection{Deletion at a fixed threshold}
The following lemma controls the original probability while coordinates
are removed. The threshold remains fixed, so the intermediate event
need not be a mean event. Section~\ref{M-sec:left-regime} uses it first
at the mean to constrain the lower tail, and then at a shifted threshold
to obtain a lower bound for the upper tail.
The covariance selection and one-step recovery are the Bernoulli
deletion argument of Ling~\cite[Claim~3.2, (36)--(43)]{Ling2026};
see also Han and Nie~\cite[Lemmas~2.2 and~2.4]{HanNie2026}.
The zero-branch floor $b$ already follows from Ling's branching
identity (39). The form used here retains its maximum with the
recovery factor at every step and allows any fixed positive threshold.

\begin{lemma}[Safe deletion with recovery of the original probability]
\label{M-left:safe-deletion}
Let $0<b<1$, $q=1-b$, and $T=\sum_{i=1}^n v_i C_i$, where the $v_i$ are
positive and the $C_i$ are independent Bernoulli$(q)$ variables.  Fix
$\lambda>0$, and put
\[
 \zeta=\Pp(T<\lambda),\quad e=\E(T\mid T<\lambda),\quad
 G=\E T-e,\quad R=\lambda-e.
\]
The coordinates can be deleted successively at the fixed threshold
$\lambda$ so that each step satisfies
\[
 e'\le e,\quad R'\ge R,\quad
 0\le\Delta:=G-G'\le qv_i,\quad
 \frac{\zeta}{\zeta'}\ge\max\{b,1-\Delta/R\}.
\]
If $G_0,R_0,\zeta_0$ denote the initial quantities and $\Delta_j$ the
successive decrements, then
\begin{equation}\label{M-left:deletion-product}
 \sum_j\Delta_j=G_0,\qquad
 \zeta_0\ge\prod_j\max\{b,1-\Delta_j/R_0\}.
\end{equation}
\end{lemma}

\begin{proof}
The all-zero configuration has positive probability, so $\zeta>0$;
the strict threshold gives $R>0$.  A lower truncation cannot increase the
mean, hence $G\ge0$.  For a candidate deletion $T'=T-v_iC_i$, independence
on the branch $C_i=0$ gives
\[
 \Cov(T,C_i\mid T<\lambda)
 =\Pp(C_i=0\mid T<\lambda)(e-e_i').
\]
The sum of the left sides after multiplication by $v_i$ equals
$\Var(T\mid T<\lambda)$.  If that variance is positive, some $e_i'<e$.
If it is zero, the all-zero configuration forces $e=0$; every current
weight is then at least $\lambda$, so any deletion has $e_i'=0$.
Thus a safe coordinate always exists.  Its choice depends on the distribution,
not on an observed outcome, and the undeleted labels remain independent.

Write $\tau=\zeta/\zeta'$.  Event inclusion gives $\tau\le1$, whereas
the independent zero branch gives $\tau\ge b$.  Moreover,
\[
 R'\zeta'-R\zeta
 =\E(\lambda-T')_+-\E(\lambda-T)_+
 \le qv_i\Pp(T'<\lambda)=qv_i\zeta'.
\]
Since $R'-qv_i=R-\Delta$, this implies
$\tau\ge1-\Delta/R$.  Combining it with $\tau\le1$ gives $\Delta\ge0$;
the safe-deletion inequality gives $\Delta\le qv_i$.
There are exactly $n$ deletions.  The terminal empty sum has probability one
of lying below the unchanged positive threshold, and terminal $G=0$.
Multiplying the probability ratios and telescoping the decrements,
with $R_j\ge R_0$, proves \eqref{M-left:deletion-product}.
\end{proof}

\subsection{Exclusion coupling and source transference}
\label{M-sec:transference}

Choose a coordinate of maximum weight and denote its weight by $a$.
Write the remaining positive weights as $u_1,\ldots,u_m$ with $0<u_i\le a$. Put
\[
 A=\sum_iu_i,\quad Z=\sum_iu_i(B_i-p),\quad
 q=1-p,\quad b=p/q,\quad L=\Pp(Z\le-qa),\quad U=\Pp(Z>pa).
\]
Conditioning on the maximal coordinate gives the exact identity
\begin{equation}\label{M-eq:unit-decomposition}
 J_w^>(p)=p(1-L)+qU.
\end{equation}
The weak threshold in $L$ and the strict threshold in $U$ are forced by
the strict success event. In the coupling below, conditional on all labels
in the first copy, the coordinates unselected in that copy receive
independent Bernoulli$(b)$ labels in the second copy. This is why the
auxiliary estimate must hold at $b=p/(1-p)$ for every nonempty
subvector that may remain.

\begin{lemma}[A product exclusion bound]\label{M-lem:exclusion-spectrum}
Suppose $0<p\le1/3$. Give each tail coordinate an independent label pair
$(S_i,T_i)$ equal to $(1,0),(0,1),(0,0)$ with probabilities $p,p,1-2p$.
Let $f$ and $g$ be indicators of disjoint events on the one-copy product
space, with means $L$ and $U$. Then
\[
 \E f(S)g(T)
 \le \left(1+\frac{b(1-b)}2\right)LU
 +\frac{b(1+b)}2\sqrt{L(1-L)U(1-U)}.
\]
\end{lemma}
\begin{proof}
Both marginal laws are the original Bernoulli$(p)$ product measure.
The conditional operator $K\varphi(s)=\E[\varphi(T)\mid S=s]$ is
self-adjoint, since the pair law is symmetric. At one coordinate the
centered function $s-p$ is an eigenfunction of eigenvalue $-b$:
if $S_i=1$, then $T_i=0$, while conditional on $S_i=0$ the label $T_i$
has success probability $b$. Tensor products give an orthogonal basis
with eigenvalues $(-b)^{|D|}$ indexed by coordinate subsets $D$.
The nonconstant eigenvalues lie in $[-b,b^2]$, since $0<b\le1/2$.

Write $\widetilde f=f-L$, $\widetilde g=g-U$, and let
$c=(b^2-b)/2$, $d=(b^2+b)/2$. The spectral interval gives
$\|(K-cI)h\|_2\le d\|h\|_2$ for mean-zero $h$. Disjointness gives
$\langle\widetilde f,\widetilde g\rangle=-LU$. Hence
\begin{align*}
 \E f(S)g(T)
 &=LU+\langle\widetilde f,K\widetilde g\rangle\\
 &\le(1-c)LU+d\|\widetilde f\|_2\|\widetilde g\|_2,
\end{align*}
which is the claimed bound. Repeated weights and repeated subset sums cause no change to the argument.
\end{proof}

Define
\begin{equation}\label{M-eq:G-definition}
 G_b(x)=\left(1+\frac{b(1-b)}2\right)x
 +\frac{1+b}{2}\sqrt{b(1-x)(1-bx)}.
\end{equation}

\begin{lemma}[Source-to-low-event transference]\label{M-lem:transference}
Fix $0<p\le1/3$ and $b=p/(1-p)$. Suppose a separately proved source
theorem gives $J_v^>(b)\ge c(b)$ for every nonempty finite positive vector
$v$. If $J_w^>(p)<p$, then $L>0$ and
\begin{equation}\label{M-eq:source-to-low}
 \frac{c(b)}{b}<G_b(L).
\end{equation}
In particular, if $G_b(x)\le c(b)/b$ on $0\le x\le\ell$, every such
counterexample satisfies $L>\ell$.
\end{lemma}
\begin{proof}
Identity~\eqref{M-eq:unit-decomposition} gives $U<bL$ and $L>0$.
For the exclusion labels of Lemma~\ref{M-lem:exclusion-spectrum}, put
$Y_S=\sum_iu_iS_i$, $Y_T=\sum_iu_iT_i$, $H=p(A+a)$ and $\delta=H-a$.
The low and high events are $Y_S\le\delta$ and $Y_T>H$.
Conditional on a complete low configuration $S=s$ of selected weight
$y\le\delta$, the unselected actual coordinates carry independent
Bernoulli$(b)$ labels in $T$, and
\[
 b(A-y)=H+b(\delta-y)\ge H>0.
\]
Thus the conditional source vector is nonempty. Its strict mean event
implies $Y_T>H$, so averaging the source estimate over low configurations
gives $M:=\Pp(Y_S\le\delta,Y_T>H)\ge c(b)L$.

The one-copy low and high events are disjoint. Lemma~\ref{M-lem:exclusion-spectrum}
therefore bounds $M$ by
\[
 C_bLU+d_b\sqrt{L(1-L)U(1-U)},\qquad
 C_b=1+b(1-b)/2,\quad d_b=b(1+b)/2.
\]
For fixed $L>0$ this is strictly increasing in $U\in[0,bL]$, because
$bL\le1/2$, the square-root term is nondecreasing there, and the linear
coefficient is positive. Substituting $U<bL$ gives
$M<bLG_b(L)$. The lower bound on $M$ proves \eqref{M-eq:source-to-low}.
If the source conclusion is strict, its averaged lower bound is strict
as well, but that extra strictness is not required here.
\end{proof}

The source premise is a theorem at the conditional bias $b$, not an
induction assumption at a different main bias. Section~\ref{M-sec:source-middle}
proves the source required by the middle interval before invoking this
transference lemma. The same lemma also accepts other independently proved
source functions $c(b)$ used in the lower interval.

\begin{lemma}[Analytic separation for the affine source]
\label{M-lem:affine-source-separation}
For $12/25\le b\le99/200$ and $0\le x\le37/100$,
\begin{equation}\label{M-eq:affine-source-separation}
 1-\frac{51}{500b}-G_b(x)>\frac1{2500}.
\end{equation}
Consequently the source $c(b)=b-51/500$ forces $L>37/100$
whenever its actual bias belongs to this interval.
\end{lemma}
\begin{proof}
On the stated rectangle, $G_b(x)$ increases with $x$, and
$1-51/(500b)-G_b(37/100)$ decreases with $b$.
It is therefore enough to check the upper corner
$(b,x)=(99/200,37/100)$. Squaring its positive radical comparison gives
a positive rational difference. The derivatives and the exact corner
calculation are given in Appendix~\Sref{affine-separation-proof}.
\end{proof}

The comparison applies on a slightly larger bias interval than the
auxiliary theorem below; its use will be restricted to the proved source domain.

\section{Joint moments and a common certificate principle}
\label{M-sec:joint-moments}

The finite verification uses polynomials of a complete Bernoulli
remainder, rather than independent bounds for its individual moments.
To pass from an arbitrary weight vector to a scalar parameter, we
sample an actual coordinate with probability proportional to its
squared weight. The same resulting law must be used in every degree.
For example, an upper bound for $\E(Y^8-28vY^6)$ cannot be obtained
by subtracting separate upper bounds for the sixth and eighth moments.
The comparison below controls this combination directly.

Let
\[
 0<p\le\frac12,\qquad r=p(1-p)\ge\frac16,\qquad s=1-2p,
\]
and let $Y=-\sum_it_i(B_i-p)$ for a nonempty finite positive vector $t$.
Set
\begin{equation}\label{M-eq:indexed-law}
 v=r\sum_it_i^2,\qquad
 \Pp(I=i)=\frac{t_i^2}{\sum_jt_j^2},\qquad W=t_I,
 \qquad m_j=\E W^j\quad(m_0=1).
\end{equation}
This is square-weight sampling over actual indices. Equal weight values
contribute their full combined mass. There is no a priori bound on the
number of coordinates or distinct weight values.

Write
\begin{align*}
 D&=-91+1316r-3948r^2,& D^+&=\max(D,0),&D^-&=\max(-D,0),\\
 k_6&=1-30r+120r^2,&k_7&=s(1-60r+360r^2),\\
 k_8&=1-126r+1680r^2-5040r^3.
\end{align*}
The scalar kernels, with arguments $(p,v,u)$, are
\begin{align}
 M_0&=1,& M_1&=0,&M_2&=v,\nonumber\\
 M_3&=-svu,\nonumber\\
 M_4&=3v^2-(6r-1)vu^2,\nonumber\\
 M_5&=-10sv^2u+s(12r-1)vu^3,\nonumber\\
 M_6&=15v^3+(25-130r)v^2u^2+k_6vu^4,\nonumber\\
 M_7&=-105sv^3u+s(462r-56)v^2u^3-k_7vu^5,\nonumber\\
 M_8&=105v^4+(490-2380r)v^3u^2
          +(28k_6+D^-)v^2u^4+k_8vu^6.\label{M-eq:joint-kernels}
\end{align}
\begin{theorem}[Joint eighth-order comparison]\label{M-thm:joint-moment}\label{M-cor:main-D-sign}
Let $P(y)=\sum_{j=0}^8c_jy^j$ have real coefficients, deterministic at
the current parameters, with
\begin{equation}\label{M-eq:joint-signs}
 c_7\ge0,\qquad c_8\ge0,\qquad c_6+28vc_8\ge0.
\end{equation}
Then
\begin{equation}\label{M-eq:joint-comparison}
 \E P(Y)\le\E_W\sum_{j=0}^8c_jM_j(p,v,W).
\end{equation}
If $c\ge0$ is finite and each actual $t_i\le c$, the right side is at most
$\sup_{0\le u\le c}\sum_{j=0}^8c_jM_j(p,v,u)$.
For an empty remainder the same conclusion is read directly at $Y=v=0$.
On $p\in[1/4,1/3]$ one has $D\ge175/27$, $6r-1\ge1/8$ and
$12r-1\ge5/4$.
\end{theorem}

Consider $P(y)=y^8-28vy^6$. Under the single squared-weight law
in \eqref{M-eq:indexed-law}, the eighth-moment error contains exactly
$28v$ times the sixth-moment error, as \eqref{M-eq:d8} below shows.
Their difference therefore cancels this term. This explains why the
hypothesis controls $c_6+28vc_8$ and permits $c_6<0$.

\begin{proof}
We give the algebra behind the comparison. For a centered scalar random
variable with moment generating function $H(z)$, define cumulants by
$K(z)=\log H(z)$. Differentiating $H'=K'H$ and equating coefficients
gives the recurrence
\begin{equation}\label{M-eq:moment-cumulant-recursion}
 \mu_n=\sum_{j=1}^n\binom{n-1}{j-1}\kappa_j\mu_{n-j},\qquad\mu_0=1.
\end{equation}
Here all variables are bounded, so the formal calculation is also justified
in a neighborhood of zero. Cumulants add for independent variables and
scale by $t^n$ under multiplication by $t$.

The unit variable $-(B-p)$ has raw moments
$p(p-1)^n+(1-p)p^n$. Substitution into
\eqref{M-eq:moment-cumulant-recursion} gives the cumulants of orders two through eight,
\begin{align*}
 \kappa_2&=r,&\kappa_3&=-rs,&\kappa_4&=r(1-6r),\\
 \kappa_5&=rs(12r-1),&\kappa_6&=rk_6,&
 \kappa_7&=-rk_7,&\kappa_8&=rk_8.
\end{align*}
The first cumulant is zero. Because
$r\sum_it_i^{j+2}=vm_j$, the cumulants of $Y$ are
\[
 K_2=v,\quad K_3=-svm_1,\quad K_4=(1-6r)vm_2,
 \quad K_5=s(12r-1)vm_3,
\]
\[
 K_6=k_6vm_4,\qquad K_7=-k_7vm_5,\qquad K_8=k_8vm_6.
\]
To make the highest-order calculations explicit, recurrence
\eqref{M-eq:moment-cumulant-recursion} yields
\begin{align*}
 \E Y^6&=K_6+15K_4K_2+10K_3^2+15K_2^3,\\
 \E Y^7&=K_7+21K_5K_2+35K_4K_3+105K_3K_2^2,\\
 \E Y^8&=K_8+28K_6K_2+56K_5K_3+35K_4^2\\
 &\hspace{12mm}+210K_4K_2^2+280K_3^2K_2+105K_2^4.
\end{align*}
Comparing with \eqref{M-eq:joint-kernels} gives equality through degree
five. With $d_j=\E_WM_j(p,v,W)-\E Y^j$, the remaining differences are
\begin{align}
 d_6&=10s^2v^2(m_2-m_1^2),\label{M-eq:d6}\\
 d_7&=35s(6r-1)v^2(m_3-m_1m_2),\label{M-eq:d7}\\
 d_8&=28vd_6+v^2\bigl[D^+m_2^2+D^-(m_4-m_2^2)\nonumber\\
 &\hspace{38mm}+56s^2(12r-1)(m_1m_3-m_2^2)\bigr].\label{M-eq:d8}
\end{align}
For the last identity, the uncorrected eighth kernel gives
$28vd_6+v^2[D m_2^2+56s^2(12r-1)(m_1m_3-m_2^2)]$.
Adding $D^-v^2m_4$ and using $D+D^-=D^+$ proves \eqref{M-eq:d8}.
Equivalently, the coefficient identity is
$D=56s^2(12r-1)-35(1-6r)^2$.

All bracketed quantities in \eqref{M-eq:d6}--\eqref{M-eq:d8} are nonnegative.
The first and third are variances. If $W'$ is an independent copy of $W$,
\[
 m_3-m_1m_2=\tfrac12\E[(W-W')(W^2-W'^2)]\ge0.
\]
Also $m_1m_3\ge m_2^2$ by Cauchy--Schwarz applied to $W^{1/2}$ and
$W^{3/2}$. The remaining scalar factors are nonnegative since $s\ge0$
and $r\ge1/6$. Consequently the gap in \eqref{M-eq:joint-comparison} is
\begin{align*}
 &(c_6+28vc_8)d_6+c_7d_7\\
 &\quad+c_8v^2\bigl[D^+m_2^2+D^-(m_4-m_2^2)
       +56s^2(12r-1)(m_1m_3-m_2^2)\bigr]\ge0.
\end{align*}
The cap bound follows by averaging a scalar function over $W\in(0,c]$.
When the remainder is empty, all positive-order moments and kernel terms
vanish; no index distribution with zero denominator is introduced.
Finally, on $p\in[1/4,1/3]$, $r\in[3/16,2/9]$ and
$D'(r)=-7896(r-1/6)<0$, giving $D\ge D(2/9)=175/27$;
the other two scalar bounds follow at $r=3/16$.
\end{proof}

We use $M_8$ for the unified kernel throughout this paper. On $D\ge0$
it equals the main kernel; on $D\le0$ it equals the auxiliary-source
kernel. The positive-part correction is piecewise polynomial. Concrete
rational boxes either lie in a fixed sign regime or must be divided or
bounded by a separately justified envelope.
A particular polynomial is used only on the parameter box where its
pointwise majorization, coefficient signs, and strict residual are verified.

\subsection{Tail and normal-approximation bounds}
\label{M-sec:tail-tools}

We use the following standard form of Berry--Esseen. If a finite family of independent centered
variables $X_i$ has total variance $0<v<\infty$ and finite third absolute moments,
then
\begin{equation}\label{M-eq:BE-general}
 \sup_x\left|\Pp\!\left(\sum_iX_i\le x\right)-\Phi(x/\sqrt v)\right|
 \le\frac{14}{25}\,\frac{\sum_i\E|X_i|^3}{v^{3/2}}.
\end{equation}
The constant $14/25$ exceeds the general independent-summand bound $0.5583$
of Shevtsova~\cite[p.~124]{Shevtsova2013}. We use the general theorem, since weighted
Bernoulli summands need not be identically distributed. Taking one-sided
limits in $x$ gives the corresponding strict-CDF bounds because $\Phi$ is
continuous.

Several tighter entrances use the structural form on the same page of
\cite{Shevtsova2013}, in the line for general independent summands.
With $\sigma_i^2=\E X_i^2$, it states
\begin{equation}\label{M-eq:BE-structural}
 \sup_x\left|\Pp\!\left(\sum_iX_i\le x\right)-\Phi(x/\sqrt v)\right|
 \le\frac{3723}{10000}
 \frac{\sum_i\E|X_i|^3+\tfrac12\sum_i\sigma_i^3}{v^{3/2}}.
\end{equation}
This is also a general independent-summand inequality. For the Bernoulli
remainders below, define
\begin{equation}\label{M-eq:K-definition}
 K(p)=\frac{3723}{10000}\left(1-2p(1-p)+\frac{\sqrt{p(1-p)}}2\right).
\end{equation}
The distinct constants in \eqref{M-eq:BE-general} and
\eqref{M-eq:BE-structural} are retained explicitly; a quantitative certificate
using the second is not justified merely by substituting the first.

\begin{lemma}[Bernoulli remainder bounds]\label{M-lem:remainder-tails}
Let $Y=-\sum_it_i(B_i-p)$, $t_i>0$, $r=p(1-p)$, and
$v=r\sum_it_i^2>0$. If $t_i\le c$ for every $i$, then
\begin{equation}\label{M-eq:BE-capped}
 \sup_x|\Pp(Y\le x)-\Phi(x/\sqrt v)|
 \le \frac{14}{25}\frac{(1-2r)c}{\sqrt v}.
\end{equation}
There is also the structural bound
\begin{equation}\label{M-eq:BE-structural-capped}
 \sup_x|\Pp(Y\le x)-\Phi(x/\sqrt v)|
 \le K(p)\frac{r\sum_it_i^3}{v^{3/2}}
 \le K(p)\frac c{\sqrt v}.
\end{equation}
If $t_i\le1$ and $\Delta=\sum_it_i^2(1-t_i)$, its first right-hand side
equals $K(p)(v-r\Delta)/v^{3/2}$.
For every $u>0$,
\begin{equation}\label{M-eq:cantelli}
 \Pp(Y\ge u)\le\frac{v}{v+u^2}.
\end{equation}
If also $p\le1/2$ and $r\ge1/6$, then for every $a\ge0$,
\begin{equation}\label{M-eq:shifted-fourth-basic}
 \Pp(Y\ge u)\le\frac{3v^2+6a^2v+a^4}{(u+a)^4}.
\end{equation}
All these upper bounds include an atom at $Y=u$.
\end{lemma}
\begin{proof}
A single centered Bernoulli summand has third absolute moment
$r(1-2r)t_i^3$. Thus $\sum_i\E|t_i(B_i-p)|^3\le(1-2r)cv$, and
\eqref{M-eq:BE-capped} follows from \eqref{M-eq:BE-general}. Its standard
deviation cubed is $r^{3/2}t_i^3$, so \eqref{M-eq:BE-structural} gives
\eqref{M-eq:BE-structural-capped}. The defect identity follows from
$r\sum_it_i^3=v-r\Delta$. For any $a\ge0$,
Markov's inequality gives $\Pp(Y\ge u)\le(v+a^2)/(u+a)^2$; choosing
$a=v/u$ proves \eqref{M-eq:cantelli}. Finally,
\[
 \E Y^3=-r(1-2p)\sum_it_i^3\le0,\qquad
 \E Y^4=3v^2+r(1-6r)\sum_it_i^4\le3v^2.
\]
Expanding $(Y+a)^4$ and applying Markov on $Y\ge u$ proves
\eqref{M-eq:shifted-fourth-basic}.
\end{proof}

An upper bound for a conditional failure probability may take the minimum
of one, a normal approximation, and the applicable bounds in
Lemma~\ref{M-lem:remainder-tails}. A positive-threshold moment bound is used
only when the corresponding threshold is positive. A negative threshold
is not changed to a positive one without changing the event. For an empty
remainder, $Y=v=0$ and its conditional events are evaluated directly.

\subsection{A common certificate principle}
\label{M-sec:certificates}

Normalize an actual maximum to one, retain actual heads
$h_0=1,h_1,\ldots,h_m>0$, and write $Y$ for the negative centered sum
of the complete remainder. The failure staircase is
\begin{align}
 \beta_{p,h}(y)&=\Pp\left(\sum_{j=0}^m h_j(B_j-p)\le y\right),
 \label{M-eq:bad-staircase}\\
 \E\beta_{p,h}(Y)&=1-J_w^>(p).
 \label{M-eq:bad-expectation}
\end{align}
Its weak cuts include every threshold atom. A certificate majorizes this
staircase together with bonuses whose expectations have already been
bounded, and then integrates once under the actual remainder law.

\begin{lemma}[Conditional certificate principle]\label{M-thm:certificate}\label{M-lem:bonuses}\label{M-cor:polynomial-certificate}
For an actual positive retained head $h_j$, set
\[
 g_{p,h_j}(y)=(1-p)\mathbf1_{\{y<-ph_j\}}
              +p\mathbf1_{\{y<(1-p)h_j\}}.
\]
Its expectation is the strict success probability of that head together
with the complete remainder. This vector is nonempty and is proper
exactly when another actual retained coordinate is omitted. The bonus
$\mathbf1_{\{Y\le0\}}$ dominates strict success of a nonempty remainder
and equals one for an empty remainder. An independent low-event entrance
also supplies the bonus
\begin{equation}\label{M-eq:low-bonus}
 g_L(y)=\Pp\left(\sum_{j=1}^m h_j(B_j-p)\le y-(1-p)\right),
 \qquad \E g_L(Y)=L,
\end{equation}
where $L$ is the low event of the complete original tail.

More generally, let integrable bonuses of this same $Y$ satisfy
$\E g_j(Y)\ge\ell_j$, and let $\mu_j\ge0$ be deterministic. For
$0<C<1$, the two inequalities
\begin{align}
 Q(y)&\ge\beta_{p,h}(y)+\sum_j\mu_jg_j(y)
       &&(y\in\mathbb R),\label{M-eq:pointwise-certificate}\\
 \E Q(Y)&\le1-C+\sum_j\mu_j\ell_j-\eta
       &&(\eta>0)\label{M-eq:expectation-certificate}
\end{align}
imply $J_w^>(p)\ge C+\eta>C$.
If $Q(y)=\sum_{k=0}^8c_ky^k$, $0<p\le1/2$, $p(1-p)\ge1/6$,
and a finite $c\ge0$ bounds every actual remainder weight, it suffices
to check
\eqref{M-eq:pointwise-certificate}, the joint signs
\eqref{M-eq:joint-signs}, and
\begin{equation}\label{M-eq:scalar-residual}
 1-C+\sum_j\mu_j\ell_j-\sum_{k=0}^8c_kM_k(p,v,u)>0
 \qquad(0\le u\le c).
\end{equation}
For an empty remainder all expressions are evaluated at $Y=v=0$.
\end{lemma}
\begin{proof}
Conditioning on the label of $h_j$ gives the two strict cuts in its
bonus. The low-event formula follows by conditioning on the retained
tail heads. For an empty remainder $Y=0$, so its weak bonus is one;
the strict indicator $\mathbf1_{\{Y<0\}}$ would instead be zero.
Taking expectations of the pointwise majorant gives
\[
 1-J_w^>(p)+\sum_j\mu_j\ell_j
 \le\E Q(Y)\le1-C+\sum_j\mu_j\ell_j-\eta.
\]
Cancel the bonus terms. For a polynomial, the continuous residual on
the compact interval $[0,c]$ has a positive minimum; the joint moment
theorem gives the required expectation bound. No independence or
disjointness of the bonuses is needed.
\end{proof}

Coefficients may depend on the current deterministic bias, variance
and head parameters, but not on a realization of $Y$. Main induction
uses $C=p$; auxiliary induction uses $C=b-51/500$ at fixed $b$.
The middle low-event bonus $L\ge37/100$ comes from the completed source
theorem and exclusion coupling, not from induction. A missing head
never justifies properness.

Appendix~\Sref{sec:finite-verification} gives the common soundness rules:
whole-axis majorization, positive moment residuals on closed domains,
proved entrances for the actual state, and complete child coverage.
Lemma~\Sref{finite:tree-soundness} composes these local exclusions;
Lemma~\ref{M-lem:minimal-counterexample} supplies the outer induction.

\section{Probability estimates away from the endpoint}
\label{M-sec:analytic-sources}\label{M-sec:lower-middle}
\subsection{Direct source estimates}
\label{M-src:analytic-overview}

An auxiliary source is a lower bound at a fixed bias $b$, proved
independently of the main target at $p$. The middle source uses
$b\in[b_L,b_H]$ and $C(b)=b-51/500$. Several complete domains are
excluded before its induction begins. In the following table every
row gives strict success greater than $C(b)+\mu$ for the displayed
actual heads, their complete suffix, and any shift $\eta\ge0$.
Put $A=h+\eta/(1-b)$; $v$ is the suffix variance.

\begin{center}\small
\renewcommand{\arraystretch}{1.12}
\begin{tabular}{@{}>{\raggedright\arraybackslash}p{6.0cm}
>{\raggedright\arraybackslash}p{2.1cm}
>{\raggedright\arraybackslash}p{2.5cm}
>{\raggedright\arraybackslash}p{2.4cm}@{}}
\toprule
Retained heads & Suffix cap & Variance & $\mu$\\\midrule
$h>0$ & unrestricted & $v\le A^2/10$ & $1/2000$\\
$h>0$ & $A/7$ & all $v\ge0$ & $1/2000$\\
$1$ & $1/4$ & $v\ge41/100$ & $67/696000$\\
$1$ and one or two heads in $[1/8,1/4]$ & $1/8$ & all $v\ge0$ & $1/2000$\\
$1,a,d,e$, $a,d,e\in[1/8,1/4]$,
 $a+d+e\ge1/2$ & $1/8$ & all $v\ge0$ & $1/1000$\\
\bottomrule
\end{tabular}
\end{center}

At large variance, pair each retained mask with its complement.
For a unit head and up to three other heads of total weight $S$, only
the pair containing the singleton unit mask can contribute a loss
below $b$. For Gaussian noise the loss is at most
$b(1-b)(1-2b)\Phi((bS-(1-b))/\sqrt v)$. The complete actual suffix
of cap $c$ costs an additional $K(b)c/\sqrt v$
(Lemma~\Mref{src:symmetric}). With a separate bound on the all-zero
mask this also covers five entire source domains with large heads
(Proposition~\Sref{src:complementary-domains}).
For small variance, $Y$ is the negative centered suffix and
\begin{equation}\label{M-src:compact-fourth}
 \Pp(Y\ge t)\le\frac{2v^2}{t^4+3v^2}\qquad(t>0,\ 0<v<t^2).
\end{equation}
This follows from a quadratic-square majorant and
$\E Y^3\le0$, $\E Y^4\le3v^2$; its full proof and strict Bernoulli
specialization are in Appendix~\Sref{src:direct-estimates}.
Between these ranges, the convex head and variance endpoint rules
of Appendix~\Sref{prob:common-tools} reduce a normal mixture to finitely
many scalar comparisons. Empty suffixes are evaluated directly.
The domain inclusions in Appendix~\Sref{src:replacement-map} and
Proposition~\Sref{g57:replacement-map} specify exactly which source
components of S01 these bounds exclude.

\subsection{Deletion bounds and the initial interval}
\label{M-sec:left-regime}\label{M-left:section}

At the mean, safe deletion bounds the conditional positive excess;
at a fixed shifted threshold, it gives a product bound on the entire
upper half-line. Appendix~\Sref{left:analytic-quarter-details} proves these two
consequences of Lemma~\ref{M-left:safe-deletion} and combines them
with exclusion.

\begin{theorem}[Analytic initial interval]\label{M-left:quarter}\label{M-left:analytic-extended}
For every nonempty finite positive vector and $0<p\le1289/5000$,
$J_w^>(p)\ge p$. In particular this holds throughout $0<p\le1/4$.
\end{theorem}
\begin{proof}
For a hypothetical counterexample, deletion gives the independent
source $J_v^>(b)\ge b(1-b)$ and, when $p\le1/4$,
\[
 0<L<\frac{1-\sqrt{1-4p}}2\le\frac12,\qquad U<bL.
\]
For $p\le23/100$ these inequalities contradict exclusion directly.
On $[23/100,1/4]$, the stronger source $J_v^>(b)>15/64$ excludes
$L\le3/8$. On the remaining range the shifted deletion product gives
an increasing staircase lower bound for $U$, again contradicting
$U<bL$. Appendix Theorem~\Sref{left:quarter-proof} proves all
staircase pieces and their joins.

The same argument extends successively through $51/200$,
$2573/10000$, and $1031/4000$ using the source estimates in
Appendix~\Sref{left:early-analytic}. The uniform source in
Theorem~\Sref{left:C2614} and the cubic bridge in
Theorem~\Sref{left:L05-analytic} complete the closed interval through
$1289/5000$. These are analytic comparisons on their whole domains;
no finite core input is needed for this initial interval.
\end{proof}

\subsection{The lower-domain cover}
\label{M-sec:left-compact}

Normalize an actual maximum to one. Variance, defect
$\Delta=\sum_i u_i^2(1-u_i)$ and retained actual heads describe the
complete tail of a least-coordinate counterexample. Moment and
exponential bounds tighten these summaries; conditional probabilities
or polynomial certificates exclude the final domains.

\begin{proposition}[Finite extension certificates]
\label{M-left:finite-extension}
For $j\in\mathcal J:=\{6,\ldots,12\}\cup\{14,\ldots,34\}$,
let $I_j$ be the main bias interval, $S_j$ the source
bias domain, and $c_j$ the source target in
Tables~\Sref{left:table-early} and \Sref{left:table-late}.
The specified rational certificates have the following properties.
\begin{enumerate}
\item The $I_j$ are closed intervals with union $[1289/5000,13/40]$, and
$\{p/(1-p):p\in I_j\}\subseteq S_j$.
\item At each fixed $b\in S_j$, the source certificate excludes a
least-coordinate counterexample to $J_v^>(b)>c_j(b)$.  Every induction
bonus refers to a nonempty proper subvector at that same $b$.
\item At each fixed $p\in I_j$, the main certificate excludes a
least-coordinate counterexample to $J_w^>(p)\ge p$, using the source
bound from item~2 and, when needed, proper-subvector bounds at $p$.
\end{enumerate}
In items 2 and 3, the finite domains cover every state admitted by the
counterexample hypothesis.  Their rational inequalities certify all
entrance conditions, sequential updates and terminal contradictions,
including equality faces, zero remainder variance and all real values
of a remainder in a polynomial majorant.  The complete checks are stated
in Proposition~\Sref{left:finite-extension-details}.
\end{proposition}
\begin{proof}[Finite verification]
Apply the common rules of Appendix~\Sref{sec:finite-verification} to
each of the 28 closed rows. The source induction is completed first,
then exclusion gives $c_j(b)/b<G_b(L)$ for the main counterexample.
Every subsequent update concerns its same actual tail. The complete
acceptance conditions and covers are in
Proposition~\Sref{left:finite-extension-details};
Appendix~\Sref{left:chain-semantics} specifies the order of updates.
L14 supplies the source needed by L13; the first two source intervals
of L25 supply L23 and L24 with the stronger target
$141/500>137/500$. Their main arguments remain distinct.
\end{proof}

\begin{theorem}[The left interval]\label{M-left:theorem}\label{M-left:coverage}
For $0<p\le13/40$ and every nonempty finite positive vector,
$J_w^>(p)\ge p$.
\end{theorem}
\begin{proof}
Theorem~\ref{M-left:analytic-extended} reaches $p_-$.
For $p\in[p_-,p_L]$, choose a closed row containing $p$.
Its independent fixed-$b$ source and main exclusion contradict a
least-coordinate counterexample by Lemma~\ref{M-lem:minimal-counterexample}.
In the final row the source is the actual affine function
$c_{34}(b)=b-213/2000$.
\end{proof}

\subsection{The auxiliary bound and the middle interval}
\label{M-sec:source-middle}

We first prove a uniform bound at the auxiliary bias, and only then
substitute $b=p/(1-p)$.

\begin{theorem}[The auxiliary bound]\label{M-src:theorem}
Every nonempty finite positive vector $w$ satisfies
$J_w^>(b)>C(b)=b-51/500$ for $b_L\le b\le b_H$.
\end{theorem}

\paragraph{Fixed-bias induction and interpolation.}\label{M-src:setup}
Fix $b$ and normalize a largest weight of a least-coordinate source
counterexample to one. Retained actual heads $h=(1,h_1,\ldots,h_m)$
give a failure staircase $F_{b,h}$ of the negative centered suffix $Y$,
with variance $v$. Lemma~\ref{M-thm:certificate} excludes the state if
nonnegative multipliers and a polynomial $Q_{b,v}(y)=\sum_kc_ky^k$
satisfy
\begin{align}
 Q_{b,v}(y)&\ge F_{b,h}(y)+\sum_j\mu_jg_j(y)
       &&(y\in\mathbb R),\label{M-src:pointwise}\\
 1-C(b)+C(b)\sum_j\mu_j-\sum_{k=0}^8c_kM_k(b,v,u)&>0
       &&(0\le u\le c),\label{M-src:residual}
\end{align}
where $c$ caps the complete suffix and the joint signs hold.
Each induction bonus represents a nonempty proper actual subvector;
the weak-left bonus of an empty suffix equals one. On this bias interval
$b(1-b)\ge182/729>1/6$ and $D<0$.

\label{M-src:interpolation}
The anchor certificates are interpolated pointwise, before averaging.
For bias anchors $b_0,b_1$, variance anchors $v_0,v_1$, head mass
$[H_-,H_+]$, and nonnegative affine weights $\theta_i,\eta_k$, put
$d_0=H_+(b-b_0)$ and $d_1=H_-(b-b_1)$. Then
\begin{equation}\label{M-src:four-anchor}
 Q_{b,v}(y)=\sum_{i,k=0}^1\theta_i\eta_kP_{ik}(y+d_i)+R_n(b).
\end{equation}
Lemma~\Sref{src:four-anchor-lemma} proves whole-axis majorization,
using the binomial rank-CDF chord error $R_n$ and the common controls
and bonus-containment conditions stated there. Threshold atoms belong
to the downset staircase. Only the resulting polynomial is integrated
under the actual $Y$; no anchor-variance remainder law is substituted.

\paragraph{The source cover.}\label{M-src:components}
Lemma~\Sref{src:cover} partitions the ordered actual heads and suffix
variance into thirteen exhaustive domains S01--S13. The direct estimates
above remove their stated portions. One additional low-variance region,
heads $1,a$ with $11/16\le a\le3/4$ and suffix variance at most $1/100$,
is excluded by conditioning on the unit head and applying Cantelli:
\begin{equation}\label{M-src:s03-p4-direct}
 J_w^>(b)>\frac{182}{729}\frac{21}{32}
             +\frac{169}{729}\frac{49}{50}
          =\frac{114023}{291600}>\frac{39}{100}>C(b).
\end{equation}
The two excess thresholds exceed $5/36$ and $17/20$; weak failure
retains their atoms. An empty suffix is direct.

\begin{proposition}[Finite auxiliary implication]
\label{M-src:finite-components}
After the direct exclusions, the thirteen-domain cover and the
fixed-$b$ proper-subvector hypotheses imply $J_w^>(b)>C(b)$ on
every remaining domain. Specifically, the retained head polytopes
and variance subdivisions cover the actual parameters; every
polynomial satisfies \eqref{M-src:pointwise}--\eqref{M-src:residual};
every residual normal-approximation entrance excludes its whole
stated variance ray; and every remaining Gaussian cell on $[b_0,b_1]$ has a rational
weak-failure bound $U_{\rm cell}<551/500-b_1$.
All conclusions hold on closed domains, with the same actual suffix.
\end{proposition}

Appendices~\Sref{src:components} and~\Sref{src:replacement-map}
give the acceptance statements. The residual data comprise 1,142
polynomial objects and 3,373 Gaussian cells. The geometric cover is
retained even where its probability inequality is analytic.

\begin{proof}[Proof of Theorem~\ref{M-src:theorem}]
A single coordinate gives probability $b>C(b)$. In a least-coordinate
counterexample, each induction bonus is justified at the same fixed
$b$. The direct bounds exclude their complete domains; Proposition
~\ref{M-src:finite-components} excludes the remainder. This covers
all positive finite vectors, including empty suffixes and shared faces.
\end{proof}

\paragraph{Main-bias entrances.}\label{M-mid:entrance}
\begin{theorem}[The middle interval]\label{M-mid:theorem}
Every nonempty finite positive vector $w$ satisfies
$J_w^>(p)\ge p$ for $p_L\le p\le p_H$.
\end{theorem}

Choose a least-coordinate counterexample at fixed $p$, normalize its
maximum to one, and let $Z$ be its complete centered tail. Put
$L=\Pp(Z\le-(1-p))$, $U=\Pp(Z>p)$, $V=\Var(Z)$ and
$\Delta=\sum_{\rm tails}t_i^2(1-t_i)$.
Failure is equivalent to $(1-p)U<pL$.
The auxiliary theorem, transference and
\eqref{M-eq:affine-source-separation} therefore give
\begin{equation}\label{M-mid:L-floor}
 L>\ell:=37/100.
\end{equation}
Independently of this source bound, structural normal approximation
gives
\begin{equation}\label{M-mid:global-entrance}
 V<V_*:=1389/500,\qquad \Delta<D_*:=2011/1000.
\end{equation}
Indeed, with $r=p(1-p)$ and $\delta=1/2-p$, its two envelopes are
$(K(p)/\delta)^2-r$ and $4(K(p)/\delta)^2/(27r)$.
Both increase with $p$ on the middle interval; Appendix
\Sref{mid:entrance} gives the endpoint comparisons.
For the lower variance bound, Cauchy--Schwarz applied to
$(Z-p)_+$, together with $(Z-p)_-\ge1$ on the low event, yields
\begin{equation}\label{M-mid:variance-floor}
 V>F(L,p):=L-p^2+\frac{(1-p)(L-p)^2}{pL}
 \ge V_F:=F(\ell,p_H).
\end{equation}
The last step uses $F_L>0$ and $F_p<0$ for $L\ge p$.

\paragraph{Analytic exclusions and the remaining cover.}\label{M-mid:cover}
Write the ordered tails as $a\ge d\ge e\ge f\ge\cdots$ and put $T=a+d+e$.
Convex head bounds, a one-sided fourth-moment bound at small
variance, and a normal endpoint comparison at larger variance give
$L<\ell$ under any of
\[
 T\le9/10;\qquad T\le6/5,\ e\le1/5;
\]
\[
 3/2\le T\le9/5,\ f\le7/40;\qquad
 a+d\ge8/5,\ e\le1/5.
\]
The latter two use main minimality only on an actual nonempty proper
suffix; empty suffixes are direct. Together with the additional
case $T\le3/2,\ e\le1/10$, they exclude all $e\le1/10$.
The same normal comparison shows that $e\le1/5$ forces the
variance after $a,d$ below $1/4$. The complete proofs are in
Appendix~\Sref{mid:multihead-analytic}.

Six full blocks of the nine-band partition are excluded, leaving
16 geometric leaves. If the retained tails
have square mass in $[Q_-,Q_+]$, defect at least $d_-$, and suffix
cap $c$, the complete actual suffix variance obeys
\begin{equation}\label{M-mid:variance-interface}
 \max(0,V_F-r_HQ_+)\le v\le
 \min\left(V_*-r_LQ_-,\,B,\,
       \frac{r_H(D_*-d_-)}{1-c}\right),
\end{equation}
where $r_L=351/1600$, $r_H=p_H(1-p_H)$ and $B$ is the proved
normal entrance for that head domain. Omit the last term if $c=1$.
Each head is removed at the current bias before taking endpoint
bounds. Appendix~\Sref{mid:cover} gives the closed cover and
justifies the bias endpoints used in these entrances.

The next implication excludes every actual head-and-suffix state
compatible with the low-tail floor and the two entrance caps.

\begin{proposition}[Finite middle implication]
\label{M-mid:finite-proposition}
No least-coordinate counterexample with $p\in[p_L,p_H]$ satisfies
$L\ge37/100$, $V\le1389/500$ and $\Delta\le2011/1000$.
\end{proposition}
\begin{proof}[Finite verification and composition]
After the six analytic exclusions, 23 polynomial templates on the
16 leaves satisfy whole-axis majorization, the joint coefficient
signs and a strictly positive moment residual. They use the original
low event $L\ge\ell$ and no positive original-unit induction bonus.
The remaining Gaussian completion has weak-failure probability
at most $669785376/10^9<1-p_H$.
Appendix~\Sref{mid:finite-terminal} gives every subdivision and
variance join, including the shared faces at $1/4$ and $1/2$.
Each local bound concerns the complete actual suffix of its own
head decomposition, so every counterexample is excluded.
\end{proof}
\begin{proof}[Proof of Theorem~\ref{M-mid:theorem}]
The independent source theorem supplies \eqref{M-mid:L-floor};
the variance bounds give \eqref{M-mid:global-entrance} and
\eqref{M-mid:variance-floor}. Proposition~\ref{M-mid:finite-proposition}
now excludes a least-coordinate main counterexample. The source
induction used $b$ throughout; every main suffix induction uses $p$.
\end{proof}

\section{Four colors and spectral closure}
\label{M-sec:four-colors}\label{M-sec:state-comparison}
\label{M-sec:right-regime}\label{M-right:section}\label{M-sec:right-analytic}

Write $q=1-p$, $s=1-2p$, $W=\sum_iw_i$ and
$f=\mathbf1_{\{\sum_iw_iB_i\ge pW\}}$. Throughout this section
$\mu=\E f$ and $\Delta=p-\mu$ denote success probability and its
deficit; this $\Delta$ differs from the preceding weight defect.
We first prove weak success. The strict conclusion for $p<1/3$
then follows from Lemma~\ref{M-lem:event-limits}.

Four colors turn a counterexample into an excess failure probability
$\Gamma$. Recoloring bounds the higher-order Fourier mass of its
threshold indicator. Contracting the two largest weights places the
three largest weights in a fixed order of subset sums; the spectral
lower bound for thresholds with this order contradicts the color bound.

\subsection{Contraction and the four-color experiment}
\label{M-right:contraction}

The next identity restricts the relative sizes of the largest weights in
a minimal counterexample. Its proof uses an exclusion coupling and a
strict half-mass estimate (Appendix~\Sref{right:contraction}).

\begin{lemma}[Two-head contraction]\label{M-right:two-head}
Let $0<p\le1/3$, let $(u_i)$ be a nonempty finite positive tail,
and suppose $a\ge b\ge u_i>0$. Put $t=p(a+b+\sum_i u_i)$ and
$c=\max_i u_i$. If $a\le t$ and $pb+sc\le sa$, merging the two
heads into a single weight $a+b$ carrying a Bernoulli$(p)$ label
independent of the tail gives
\begin{equation}\label{M-right:merge-identity}
 J_{(a,b,u)}^\ge(p)-p
 =p\bigl(J_{(a+b,u)}^\ge(p)-p\bigr)+q(1-3p)H+pqR,
 \qquad H,R\ge0.
\end{equation}
\end{lemma}

\subsection{The first unused coordinate}
\label{M-right:first-unused}

Fix $p<1/3$, put $\epsilon=1-3p$ and $\rho=1-\epsilon=3p$, and independently
give each actual coordinate a color $K_i\in\{0,1,2,3\}$ with probabilities
$\epsilon,p,p,p$. We call a coordinate \emph{unused} when it receives
the fourth color, labeled $0$, whose probability is $1-3p$.
Each main-color indicator vector has exactly the original
Bernoulli product law. Let $P_k$ be the probability that exactly $k$ main
colors have total weight at least $pW$. If the original weak probability is
$\mu=p-\Delta<p$, then counting successful colors yields
\begin{equation}\label{M-right:excess-identity}
 \Gamma:=P_0-\epsilon=3\Delta+P_2+2P_3.
\end{equation}
Failure always means a strict inequality below $pW$.

Sort $w_1\ge\cdots\ge w_n>0$ and let $J$ be the first index of color zero.
If there is no unused coordinate, the three main-color totals sum to
$W>3pW$, so full failure is impossible. Therefore, with
$F_j=\Pp(\text{all three main colors fail}\mid J=j)$,
\begin{equation}\label{M-right:partition}
 P_0=\sum_{j=1}^n\epsilon\rho^{j-1}F_j.
\end{equation}
This is an identity for the finite original vector. Later absent terms may
be defined as zero when using an infinite upper sum.

Given $J=j$, the first $j-1$ colors are independent uniform main colors,
the $j$th coordinate is unused, and all later coordinates retain their
original four-color law. Set
\[
 v=w_j,\quad x_j=\frac{\sum_{i>j}w_i^2}{v^2},\quad
 y_j=\frac{\sum_{i\le j}w_i}{v},\quad
 Z_j=\sum_{i>j}\frac{w_i}{v}(C_i-\epsilon),\quad
 U_j=\sum_{i>j}\frac{w_i^2}{v^2}C_i,
\]
where $C_i=\mathbf1_{\{K_i=0\}}$ is the unused indicator. The total slack available
to the three strict prefix inequalities, divided by $v$, is
\begin{equation}\label{M-right:slack}
 \frac{D}{v}=1-\epsilon y_j+Z_j,
 \qquad \E Z_j=0,\quad \Var Z_j=\epsilon\rho x_j.
\end{equation}
If $D\le0$, full strict failure is empty. Both $Z_j$ and $U_j$ refer to the
same actual suffix and are generally dependent.

\begin{lemma}[The two largest coordinates in a minimal counterexample]
\label{M-right:refund}
Let $w$ be a weak counterexample of smallest dimension at a fixed
$0<p<1/3$. Its three largest weights $a=w_1\ge b=w_2\ge c=w_3$ satisfy
$a<b+c$ and $qb>pa$. The first coordinate has probability influence
$I_1=\E[f(B^{1=1})-f(B^{1=0})]\le q-\Delta/p$, and
\begin{equation}\label{M-right:refund-bound}
 F_1\le1-3p^2,\qquad
 \Gamma\le\sum_{j\ge2}\epsilon\rho^{j-1}F_j-3\epsilon p^2.
\end{equation}
\end{lemma}
\begin{proof}
Every $w_i<pW$, since selecting a weight at least $pW$ gives weak
success with probability at least $p$. Hence $np>1$ and $n\ge4$.
If $pb+sc\le sa$, Lemma~\ref{M-right:two-head} and minimality for
the merged vector at the same bias would give $\mu\ge p$. Thus
$sa<pb+sc\le qb$ and $a<(p/s)b+c\le b+c$.

Let $V$ be the Bernoulli sum over the remaining $n-2$ weights and
$m=p(W-a-b)$. Minimality gives $\Pp(V\ge m)\ge p$, and
\begin{equation}\label{M-right:strict-threshold-gap}
 m-(pW-b)=qb-pa>(1-3p)a>0.
\end{equation}
In the original experiment, conditioning on $B_1=0$ and selecting
$b$ now gives
$\mu-pI_1=\Pp(f=1\mid B_1=0)\ge p\Pp(V\ge m)\ge p^2$.
This proves the influence bound. In the color experiment conditional
on $J=1$, the three possible main colors of $b$ are disjoint.
Each has conditional probability $p$, and its remaining marginal
sum has the law of $V$. Thus $1-F_1\ge3p\Pp(V\ge m)\ge3p^2$.
Substitution into \eqref{M-right:partition} gives the bound on $\Gamma$.
\end{proof}

\subsection{Recoloring, visibility, and the spectral budget}
\label{M-right:recoloring}

Choose a fixed maximum-weight coordinate $A=\max_iw_i$ before colors are
observed, and put $D_0=\sum_iw_i(C_i-\epsilon)$,
$\eta=\Pp(D_0\le-A)$. Here $D_0$ is the centered unused total over the
whole vector. Write $\mathcal A_3$ for the three-success event,
so $\Pp(\mathcal A_3)=P_3$. In a three-success configuration with this coordinate
used and $D_0>-A$, its own color has surplus less than $A$. Recolor it to
either other main color. Each result has exactly two successful colors,
and its unique failed color identifies the original color, so all directed
images are injective. Main-color probabilities are equal, preserving
configuration mass. Moreover
$\Pp(\mathcal A_3,K_i=0)\le\epsilon P_3$: after conditioning on all other labels,
success of all colors in the unused state implies their success in every
used state. It follows that
\[
 P_2\ge2\rho P_3-2\eta,
 \qquad
 \beta_{12}:=\Pp(\text{colors 1 and 2 succeed})
 \le c_p(\Gamma-3\Delta)+d_p\eta,
\]
where $c_p=(1+2p)/(2(1+3p))$ and $d_p=1/(3(1+3p))$.

The independent Berry--Esseen bound \eqref{M-eq:BE-general},
followed by an exponential estimate for the unused total, gives
\begin{equation}\label{M-right:eta}
 \eta<\eta_3(p):=
 \exp\left\{-\frac{27[C(p)-\epsilon]^2}{8\epsilon C(p)}\right\},
 \qquad
 C(p)=\frac{625pq(q-p)^2}{784(p^2+q^2)^2},
 \quad 0<\epsilon<C(p).
\end{equation}
The rate increases with $p$; in particular $\eta<1/50000$ for
$329/1000\le p<1/3$. Appendix~\Sref{right:visibility}
proves this bound directly, including its one-sided convention at the mean.

Let $\widehat f(S)$ denote the orthonormal biased Fourier coefficients of
the original threshold and put
$\mathcal E=\sum_{|S|\ge2}\widehat f(S)^2$. The correlation between two
distinct main-color indicators at one coordinate is $-r_p$, where
$r_p=p/q$. Orthogonality gives the exact identity
\[
 \beta_{12}+\frac{\mu\Delta}{q}
 =\sum_{|S|\ge2}\bigl(r_p+(-r_p)^{|S|}\bigr)\widehat f(S)^2.
\]
Every displayed coefficient is at least
$\kappa_p=r_p-r_p^3=p(1-2p)/q^3$. Since
$3c_p-\mu/q>3/4$ and $\kappa_p\le3/8$, the recoloring bound implies
\begin{equation}\label{M-right:energy-budget}
 \mathcal E+2\Delta
 <\frac{c_p\Gamma+d_p\eta_3(p)}{\kappa_p}.
\end{equation}
Both sides concern the same counterexample at the same bias.

\subsection{Spectral closure for the weighted threshold}
\label{M-right:spectral}

In the orthonormal basis $(B_i-p)/\sqrt{pq}$ let
$I_i=\mathbb E[f(B^{i=1})-f(B^{i=0})]$. Thus
$\widehat f(\{i\})=\sqrt{pq}I_i$.
\begin{theorem}[Three-coordinate spectral closure]\label{M-right:spectral-rows}
Let $329/1000\le p\le1/3$, $q=1-p$, and let $f$ be the indicator of a
positive weighted threshold with $\mu=\E f=p-\Delta<p$.
Assume the three largest weights satisfy $a\ge b\ge c$, $a\le b+c$.
If $I_1\le q$ for the coordinate of weight $a$, then
$\mathcal E+2\Delta\ge1247/20000$.
\end{theorem}
\begin{proof}
Suppose $\mathcal E+2\Delta<1247/20000$. The affine projection
$g=\mu+\sum_i I_i(B_i-p)$ then has small squared distance from the
integer-valued $f$. If every $I_i\le51/100$, a binomial block estimate
controls the distances of the $I_i$ to the half-integers. Using the
first two characteristic frequencies of $g$ gives
$\E d(g,\mathbb Z)^2>1247/20000$ (Lemma~\Sref{right:force-small-influence}).
Since $\mathcal E=\E(f-g)^2$, some $I_i>51/100$.
For $w_i\ge w_j$, conditioning on the other coordinates gives
$I_i-I_j=\mathbb E_{-ij}(f_{10}-f_{01})\ge0$, where the subscripts
give the values of bits $i,j$. Thus $51/100<I_1\le q$.

Condition on the tail after the three largest weights. As $a\le b+c$,
the eight sums appear in nondecreasing order on
$000,001,010,100,011,101,110,111$. Each conditional success event is
therefore a final segment. Write $m_k$ for the probability and $u_{ik}$
for the influence of coordinate $i$ in the final segment of size $k$.
If its conditional type occurs with probability $\lambda_k$, then
$\mu=m\cdot\lambda$ and $I_i=u_i\cdot\lambda$ for $1\le i\le3$.
Conditionally computing the variance over the head bits counts exactly
the squared Fourier coefficients whose index sets meet those bits.
Subtracting their first-level energy gives
\begin{equation}\label{M-right:conditional-energy}
 \mathcal E+2\Delta\ge
 \sum_{k=0}^8\lambda_km_k(1-m_k)+2(p-m\cdot\lambda)
 -pq\sum_{i=1}^3 (u_i\cdot\lambda)^2 .
\end{equation}
For each fixed $p$ the right side is concave in $\lambda$ on
\begin{equation}\label{M-right:type-polytope}
 \lambda\ge0,\quad \sum_k\lambda_k=1,\quad
 m\cdot\lambda\le p,\quad 51/100\le u_1\cdot\lambda\le q.
\end{equation}
The two bounds on the same
influence cannot both be active. Thus every vertex uses at most three
types. The exact vertex inequalities of Lemma~\Sref{right:three-head-vertices}
give a value strictly greater than $1247/20000$ throughout the closed
bias interval, a contradiction.
\end{proof}

\label{M-sec:right-compact}

\subsection{Probability bounds as complete future payments}
Put $p_H=329459/10^6$. The remaining task is to bound $\Gamma$ for
$p_H\le p<1/3$, or $0<\epsilon\le11623/10^6$. Write
\begin{equation}\label{M-right:second-index-sum}
 \mathcal T_2=\sum_{j\ge2}\epsilon\rho^{j-1}F_j,
 \qquad \Gamma=\mathcal T_2+\epsilon(F_1-1).
\end{equation}
Absent indices contribute zero. Table~\Sref{right:bands} uses integral
envelopes on intervals 1--9, direct or anchored Poisson sums on 10--12,
and state comparison on 13--24. The first two bound $\mathcal T_2$;
the last already joins the first-coordinate term.

For sorted weights put $S_j=\sum_{i\ge j}w_i^2$,
$P_{j-1}=\sum_{i<j}w_i$ and $a_j=P_{j-1}/\sqrt{S_j}$.
The actual control is $x_j=\sum_{i>j}w_i^2/w_j^2$, and
\begin{equation}\label{M-right:transition}
 y_j=1+a_j\sqrt{1+x_j},\qquad
 a_{j+1}=T_j(a_j,x_j),\qquad
 T_j(a,x)=\frac{\max\{j,1+a\sqrt{1+x}\}}{\sqrt x}\quad(x>0).
\end{equation}
Sortedness gives $y_j\ge j$. The map increases in $a$, decreases in
$x$, and is at least $a$. At $x_j=0$ the vector ends; a table threshold
$a_i$ represents the whole state ray $a\ge a_i$.

\subsection{Conditional probability inputs}
\label{M-right:rewards}\label{M-right:caps}

Prefix caps and three-color concentration bound the actual $F_j$.
The common finite Fourier profile is
\begin{equation}\label{M-right:quadratic-profile}
 \Pp(X_c<t_c\text{ for all }c)
 \le\frac{C}{V}\{q_*D_+^2+c_*\mathbf1_{\{D>0\}}\},
 \qquad C=137/50,\quad q_*=217/250,\quad c_*=1/2.
\end{equation}
Here the actual used weights have cap one, squared mass $V>0$, and
$D=\sum_ct_c-\sum_iv_i$. Strict failure is empty for $D\le0$.
Appendix~\Sref{right:rewards} gives the Fourier reduction and its
whole-domain finite comparisons, including low variance and the last
slack ray. For the same actual $Z,U,x$ in \eqref{M-right:slack}, set
$\Lambda=\epsilon x/\rho$ and
$\mathcal F(\lambda,u)=\E(\operatorname{Pois}(\lambda)-\lambda+u)_+^2$.
Successive replacement of actual Bernoulli jumps gives
\begin{equation}\label{M-right:poisson-comparison}
 \E(Z+u)_+^2\le\rho^2\mathcal F(\Lambda,u/\rho),\qquad
 \E[U(Z+u)_+^2]\le\epsilon x\rho^2\mathcal F(\Lambda,u/\rho+1).
\end{equation}
The mixed bound conditions on each removed coordinate; it preserves
its dependence with $Z$. Only translated positive squares are compared.
Together with prefix supports and one-sided moment bounds, these give
complete-control rewards. Appendix~\Sref{right:integral-interface}
provides the integral normalization, while the Poisson-ratio lemma and
flat terminal in Appendix~\Sref{right:rewards} cover the unbounded rays.

\subsection{Comparison on the actual finite path}
\label{M-right:bellman}

\begin{theorem}[Finite-path comparison]\label{M-right:finite-path-comparison}
Fix $0<\epsilon<1$. Let nonnegative $R_j(a,x)$ bound the actual $F_j$
and suppose nonnegative functions $\mathcal U_j$ satisfy
\begin{equation}\label{M-right:comparison}
 \mathcal U_j(a)\ge\epsilon R_j(a,x)+\rho\mathcal U_{j+1}(T_j(a,x))
 \quad(x>0).
\end{equation}
At $x=0$ require $\mathcal U_j(a)\ge\epsilon R_j(a,0)$.
At a certified stop, instead require $\mathcal U_j(a_j)$ to bound the
entire future $\sum_{k\ge j}\epsilon\rho^{k-j}F_k$ on that inherited domain.
For every finite actual vector of at least two coordinates,
$\sum_{j\ge2}\epsilon\rho^{j-2}F_j\le\mathcal U_2(a_2)$.
For a minimum-dimension weak counterexample at this bias, write
$R_{\rm first}(x)=R_1(0,x)$ and use the same $x=x_1>0$ in
\begin{equation}\label{M-right:continuous-initial-join}
 \Gamma\le\rho\mathcal U_2(x^{-1/2})
 +\epsilon\min\{-3p^2,R_{\rm first}(x)-1\}.
\end{equation}
\end{theorem}
\begin{proof}
Multiply each path inequality by $\rho^{j-2}$ and telescope. A stop
pays the complete future; an actual end has no later contribution.
Then $a_2=x_1^{-1/2}$, \eqref{M-right:second-index-sum} and
Lemma~\ref{M-right:refund} give the joined inequality. Its refund is
used only under the stated minimal-counterexample hypothesis.
\end{proof}

With a common reward, transition, continuation/stop domain and boundary
condition, pointwise infima of such potentials remain valid: take the
infimum after bounding every successor by its infimum. At common stops
all potentials bound the same future payment. Different stopping rules
still permit infima of valid future bounds, but need not preserve the
same recurrence. An integral envelope is the state-free potential
$\mathcal U_j=\sum_{k\ge j}\epsilon\rho^{k-j}R_k$; direct or anchored
Poisson bounds are finite sums with complete geometric tails. Anchors
keep the actual conditioning and handle shorter vectors separately.

For a band $[e_0,e_1]$, the unnormalized table $V_j$ bounds
$\rho^{j-1}\mathcal U_j$. Its exact geometric mass maximum and row tests are
\begin{equation}\label{M-right:weight-maximum}
 w_j^*=e_j(1-e_j)^{j-1},\qquad e_j=\min\{e_1,\max\{e_0,1/j\}\},
\end{equation}
\begin{equation}\label{M-right:bellman-inequality}
 V_j(a_i)\ge w_j^*R_j(a_i,L,U)+V_{j+1}(g),\qquad
 g\le T_j(a_i,U).
\end{equation}
Rows are nonnegative and nonincreasing in $a_i$. The last control ray
uses $g=a_i$. On an initial cell $L\le x_1\le U$, take $a_i^2U\le1$
(or $a_i=0$ for $U=\infty$). If $R_L$ bounds $F_1$ for $x_1\ge L>0$,
\begin{equation}\label{M-right:initial-join}
 \Gamma\le V_2(a_i)+\min\{-e_0(1-e_0)^2/3,
                    e_0(\min\{1,R_L\}-1)\}.
\end{equation}
At $L=0$ use the first alternative. Since $e_1<1/3$, both signs are
in the required direction. Appendix~\Sref{right:state-details}
proves the rational transition tests, second-index reward and complete
initial cover, including all kinks, endpoints and final rays.

\subsection{Complete terminal sums}
\label{M-right:terminal}

Let $N_0<\cdots<N_m$ and let $B_0(a)\ge\cdots\ge B_m(a)\ge0$
bound $F_j$ for all $j\ge N_l$ on the same inherited domain $a_{N_0}\ge a$.
Summing every nonnegative geometric block, including the last, gives
\begin{equation}\label{M-right:telescoping}
 \sum_{j\ge N_0}\epsilon\rho^{j-1}F_j
 \le B_0(a)\rho^{N_0-1}
 -\sum_{l=1}^m[B_{l-1}(a)-B_l(a)]\rho^{N_l-1}.
\end{equation}
Using $\rho_0=1-e_0$ in the positive term and $\rho_1=1-e_1$ in the
negative terms gives a whole-band bound.

\begin{lemma}[A common worst bias]\label{M-right:common-worst-bias}
If $N_0e_0\ge1$ and the layer bounds are independent of $\epsilon$,
the complete tail is bounded by
\begin{equation}\label{M-right:improved-terminal}
 B_0(a)\rho_0^{N_0-1}
 -\sum_{l=1}^m[B_{l-1}(a)-B_l(a)]\rho_0^{N_l-1}.
\end{equation}
This is nonnegative, no greater than the mixed-endpoint payment,
and nonincreasing in $a$ whenever every $B_l$ is.
\end{lemma}
\begin{proof}
For $j\ge N_0$, the derivative of $\epsilon\rho^{j-1}$ has sign
$1-j\epsilon\le0$. Compare all nonnegative summands at $e_0$ and
sum each geometric block. Its coefficients are nonnegative, proving
the other assertions as well.
\end{proof}

\subsection{A common interface for analytic terminal bounds}

Appendix~\Sref{right:terminal-details} combines the actual-prefix
bound, the joint exponential moment and the Poisson moment envelope
into one four-payment theorem. Its three exact specializations retain
the same complete-control bounds and rational layer budgets.

\begin{proposition}[Monotone terminal replacement]
\label{M-right:monotone-replacement}
Fix a band and $N_0<\cdots<N_m$. Suppose nonnegative layer bounds
$B_l(a)$ decrease with $a$ and $l$, and bound every actual $F_j$ for
$j\ge N_l$ on the same inherited domain. If nonnegative decreasing
$A_r(a)$ also bounds every $F_j$ for $j\ge N_r$, then
\[
 \widetilde B_l(a)=\min\{B_l(a),A_r(a):r\le l\}
\]
is valid, decreases with $a,l$, and does not increase either the
mixed-endpoint terminal or, when $N_0e_0\ge1$, the common-bias terminal.
Every predecessor inequality and same-parameter initial join remains valid.
\end{proposition}
\begin{proof}
Every candidate is valid for $j\ge N_l$. Increasing $l$ decreases the
base candidate and enlarges the candidate set. The common-bias sum has
nonnegative block coefficients; the mixed-endpoint coefficients are
$\rho_0^{N_0-1}-\rho_1^{N_1-1}$,
$\rho_1^{N_l-1}-\rho_1^{N_{l+1}-1}$ and $\rho_1^{N_m-1}$, all
nonnegative. Thus both payments decrease; upward rounding preserves
the comparison with the old budgets.
\end{proof}

\subsection{The finite probability inequalities and completion}
\label{M-right:finite-cover}\label{M-right:zero-band}

Table~\Sref{right:bands} covers the entire positive domain
$0<\epsilon\le11623/10^6$. Its first interval is $(0,61/10000]$;
all other intervals are closed. The bound $G_r$ controls
$\mathcal T_2$ on intervals 1--12 and the joined excess $\Gamma$
on intervals 13--24.

\begin{proposition}[Finite right-hand inequalities]\label{M-right:finite-proposition}
The exact inequalities in Appendix Sections~\Sref{right:rewards}--\Sref{right:terminal-details}
have the following consequences on the domains of Table~\Sref{right:bands}.
\begin{enumerate}
\item Each conditional reward bounds the same actual $F_j$ on its
whole state ray and control interval, including every prefix slack level,
zero variance and the final unbounded rays. The state and control covers
are complete, successor thresholds do not exceed $T_j(a_i,U)$, and
all continuation rows are nonnegative and nonincreasing in the state.
\item Every terminal row pays the entire future
$\sum_{j\ge N}\epsilon\rho^{j-1}F_j$ on its inherited domain.
The analytic families and their rational budget comparisons in
Appendix~\Sref{right:terminal-map} preserve these payments.
\item On intervals 13--24, every inequality
\eqref{M-right:bellman-inequality} and the complete initial cover
\eqref{M-right:initial-join} hold, with the same $x_1$ in both terms.
They give $\Gamma\le G_r$.
\item On intervals 1--12, the integral or Poisson sum gives
$\mathcal T_2\le G_r$, including all later indices. Anchored sums
start at $j=2$ and include a separate bound for vectors ending before
the anchor.
\end{enumerate}
\end{proposition}
\begin{proof}
The scalar premises are rational coefficient, endpoint, cover and
transition inequalities, checked by the common whole-domain rules of
Section~\Sref{sec:finite-verification}. Place the actual vector in its
certified cells and apply Theorem~\ref{M-right:finite-path-comparison}.
A stop uses the complete future payment; an earlier actual end contributes
zero thereafter. Integral and Poisson potentials use the same comparison
without state recursion. Strict failure has the same convention at every
atom. The appendix prints the reductions, formulas and domains; its exact
parameter tables specify the finite premises.
\end{proof}

For the first interval the full positive-domain integral envelope gives
$\mathcal T_2<5469/100000$, so $F_1\le1$ already suffices.
For intervals 2--11, $\mathcal T_2\le2803/50000$ and the same-bias
refund in Lemma~\ref{M-right:refund} exceeds $1/500$.
Thus $\Gamma\le5469/100000$ throughout intervals 1--11.
For interval 12 the separate refund gives
\begin{equation}\label{M-right:band12-refund}
 \Gamma\le H_{12}:=
 \frac{2789712632927}{5\cdot10^{13}}
 -\frac{22282971}{8\cdot10^9}
 =\frac{2650444064177}{5\cdot10^{13}}.
\end{equation}
Appendix~\Sref{right:unrefunded-tails} proves these comparisons.
No first-coordinate saving is included twice.

The functions $c_p,d_p$ decrease and $\kappa_p$ increases with $p$.
At the smallest bias of intervals 1--11, $p=661/2000$,
$c_p/\kappa_p<28/25$ and $d_p/\kappa_p<1/2$. Hence
\begin{equation}\label{M-right:band-budget}
 \mathcal E+2\Delta<
 \begin{cases}
 153157/2500000,&1\le r\le11,\\
 (c_{p_r}H_{12}+d_{p_r}/50000)/\kappa_{p_r},&r=12,\\
 (c_{p_r}G_r+d_{p_r}/50000)/\kappa_{p_r},&13\le r\le24,
 \end{cases}
 \qquad p_r=(1-e_1)/3.
\end{equation}
Here $e_1$ is the upper epsilon endpoint of the interval. The first
value is below $1247/20000$ by $1359/1250000$; the second has margin
$>31/10000$. The remaining exact endpoint gaps are positive
(Appendix~\Sref{right:final-bands}). In particular band 20 keeps its
same-$x_1$ join, and band 22 keeps its child join after the parent has
paid $j\ge3$ and the complete terminal. These comparisons cover whole
bias intervals, including the first interval as $\epsilon\downarrow0$.

\begin{theorem}[Right-hand probability bound]\label{M-right:theorem}
\label{M-ana:endpoint}
For every nonempty finite positive real vector $w$,
$J_w^\ge(p)\ge p$ for $p_H=329459/10^6\le p\le1/3$.
For $p_H\le p<1/3$, one also has $J_w^>(p)\ge p$.
\end{theorem}
\begin{proof}
Fix $p_H\le p<1/3$. A weak counterexample of smallest dimension at
this same bias lies in the cover above. Proposition~\ref{M-right:finite-proposition}
and \eqref{M-right:band-budget} give
$\mathcal E+2\Delta<1247/20000$. Lemma~\ref{M-right:refund} gives
$a<b+c$ for the three largest weights and $I_1\le 1-p-\Delta/p<1-p$.
Theorem~\ref{M-right:spectral-rows} now gives the opposite energy bound.

At $p=1/3$, uniform three-coloring always has a color of weight at least
$W/3$; symmetry gives the weak bound. For fixed finite $w$ and
$p<1/3$, apply the weak bound at $p'\downarrow p$ from above.
The finite-subset-sum argument of Lemma~\ref{M-lem:event-limits} yields
the strict assertion, including $p=p_H$.
\end{proof}

\section{Completion, application and verification}
\label{M-sec:finite-verification}

\subsection{Completion of the proof}
\label{M-sec:completion}
\begin{proof}[Proof of Theorem~\ref{M-thm:main}]
Theorem~\ref{M-left:theorem} proves strict success at least $p$ on
$(0,p_L]$, and Theorem~\ref{M-mid:theorem} on $[p_L,p_H]$.
Theorem~\ref{M-right:theorem} proves weak success at least $p$ on
$[p_H,1/3]$. For fixed weights and $p_H\le p<1/3$, apply that weak
bound at $q>p$ and let $q\downarrow p$;
Lemma~\ref{M-lem:event-limits} gives strict success at least $p$.
The weak event contains the strict event, and the same lemma gives
the weak endpoints $0$ and $1/3$. All adjoining intervals are closed
at their shared endpoints.
\end{proof}

\subsection{What the finite verification proves}
\label{M-finite:obligations}\label{M-finite:release-scope}

The analytic arguments reduce an arbitrary positive finite weight
vector to the following finite families of inequalities. The data
instantiate formulas and domains printed in the appendix; each instance
is proved on its entire continuous domain.
\begin{center}\small
\begin{tabular}{@{}p{3.1cm}p{11.2cm}@{}}
\toprule
Mathematical interface & Remaining verification\\\midrule
Lower, Proposition~\ref{M-left:finite-extension} &
Closed bias cover, source bounds, valid sequential updates and terminal
contradictions for 28 rows.\\[2pt]
Source, Proposition~\ref{M-src:finite-components} &
Head-polytope coverage, whole-axis polynomial majorization and positive
moment residuals; normal-CDF cells and unbounded variance entrances.\\[2pt]
Middle, Proposition~\ref{M-mid:finite-proposition} &
The retained 16-leaf cover, 23 polynomial templates and Gaussian
completion under the proved low-event and variance entrances.\\[2pt]
Right, Proposition~\ref{M-right:finite-proposition} &
24 probability bands, complete future payments and initial joins,
including the same-parameter comparison in band 20 and final band 22.\\[2pt]
Spectral, Theorem~\ref{M-right:spectral-rows} &
Six block bounds and two characteristic frequencies; nine ordered head cuts,
285 candidate vertex bases, and both bias endpoints. The four-color
budget also uses visibility and normalization.\\
\bottomrule
\end{tabular}
\end{center}
Polynomial nonnegativity is certified by rational Bernstein
coefficients on closed boxes; elementary functions use directed series
with explicit remainders. Staircase jumps and both unbounded rays are
checked separately. Geometric checks establish coverage, including
shared faces and zero variance. Appendix~\Sref{sec:finite-verification}
proves the common soundness theorem; Appendix~\Sref{release:map}
connects each interface to its data and verifier.

This computation checks a finite list of quantified inequalities,
not a finite list of weight vectors. Dimension remains arbitrary because
all conditioning, moments and future payments concern complete actual
remainders. The reproducibility package separates the unchanged original
core, the current dependency map, and the new checks of replacement
interfaces. Execution records establish exactly their stated scopes;
the analytic reductions are not machine-formalized.

\subsection{Equality in the Bernoulli bound}\label{M-sec:equality}

Normalize the weights to sum to one, write $w(A)=\sum_{i\in A}w_i$,
and let $\mu_s$ denote product measure at bias $s$. The following
observation gives both equality cases and the finite-population application.

\begin{lemma}[A strict gap for a fixed failure family]\label{M-lem:family-gap}
Let $\mathcal D$ be a downwards closed family on $[m]$ containing every
singleton, and put $\mathcal F=2^{[m]}\setminus\mathcal D$. Define
\[
 r=\min_{u_i\ge0,\ \sum_i u_i=1}\ \max_{A\in\mathcal D}\sum_{i\in A}u_i .
\]
If $r<1/3$, then $\mu_s(\mathcal F)>s$ throughout $[r,1/3]$.
\end{lemma}
\begin{proof}
The linear program has rational coefficients and an optimal vertex, so
$r$ is rational. Since every singleton belongs to $\mathcal D$, $r\ge1/m$.
For a minimizing $u$ and $r<t\le1/3$, success at threshold $t$ implies
membership in $\mathcal F$. Omitting zero weights, Theorem~\ref{M-thm:main}
gives $h(t):=\mu_t(\mathcal F)\ge t$. Continuity gives $h(r)\ge r$.

Here equality at $r$ is excluded by the rational fixed-point argument of
Brodsky and Pippenger~\cite{BP2005}. Indeed, if $\mathcal F$ misses
$[m]\setminus\{i\}$, it is a proper subset of the star at $i$ because
$\{i\}\notin\mathcal F$. This would give $h(r)<r$. Thus $\mathcal F$
contains every set of size $m-1$. It contains no singleton, so the
integer polynomial $g(t)=h(t)-t$ has $g(0)=g(1)=0$ and
$g'(0)=g'(1)=-1$. If a reduced fraction $a/b$ were an interior root,
the constant terms of $g(t)/t$ and $g(1-t)/t$ would force
$a=1$ and $b-a=1$ by the rational root theorem. This excludes $r<1/3$.

Finally let $f=\mathbf1_{\mathcal F}$. For the coordinate difference
$D_i f=f(1,B_{-i})-f(0,B_{-i})\in\{0,1\}$, product differentiation
and variance tensorization give
\[
 h(1-h)\le s(1-s)\sum_i\E_s(D_i f)^2=s(1-s)h'(s).
\]
Thus $h(s)/(1-h(s))$ divided by $s/(1-s)$ is nondecreasing.
Its value exceeds one at $r$, proving the claim.
\end{proof}

\begin{proof}[Proof of Corollary~\ref{M-cor:equality}]
In the weak case take $\mathcal D=\{A:w(A)<p\}$, so $r<p$ whenever
the lemma applies. In the strict case take $\mathcal D=\{A:w(A)\le p\}$,
so $r\le p<1/3$. If all singletons fail, the lemma gives success
probability strictly above $p$. Otherwise the success family contains
a star. At an interior bias it has probability $p$ exactly when
it equals that star. For weak success this requires
$w_i\ge p$ and $1-w_i<p$; for strict success it requires $w_i>p$
and $1-w_i\le p$. Since $p<1/2$, these are the stated conditions.
\end{proof}

\subsection{A consequence for nonnegative subset sums}
\label{M-sec:consequences}

Theorem~\ref{M-thm:main} also gives bounds for the restricted subset-sum problem of Milojevi\'c and
Sudakov~\cite[Conjecture~3]{MS2026}, allowing a growing number of
nonnegative entries and $n=3k$.

\begin{corollary}[A restricted subset-sum bound]\label{M-cor:restricted-mms}
Let $n\ge3k\ge3$ be integers. Suppose $x_1,\ldots,x_n$ sum to zero,
exactly $m<n$ entries are nonnegative, and all other entries equal a
common negative value. Then
\begin{equation}\label{M-eq:restricted-mms}
 \#\left\{S\subseteq[n]:\ |S|=k,\ \sum_{i\in S}x_i\ge0\right\}
 \ge \left(1-\frac{n}{2k}
   \sqrt{\frac{m(m-1)}{(n-1)(n-m+1)}}\right)\binom{n-1}{k-1}.
\end{equation}
In particular the count is at least
$(1-o(1))\binom{n-1}{k-1}$ whenever $k\to\infty$ and $m=o(k)$,
uniformly in $n\ge3k$. For every fixed $C$ there exists $n_0(C)$ such
that $m\le C$, $n\ge n_0(C)$ and $n\ge3k$ imply the exact lower bound
$\binom{n-1}{k-1}$.
\end{corollary}
\begin{proof}
Put $p=k/n$ and write the common negative value as $-a$. After
reordering, the first $m$ entries give positive weights
$u_i=(x_i+a)/(na)$ with sum one. For a uniform $k$-subset $S$, put
$I_i=\mathbf1_{\{i\in S\}}$. Then
$\sum_{i\in S}x_i=na(\sum_{i=1}^m u_iI_i-p)$.
Write $P$ for the law of the ordered marks $(I_1,\ldots,I_m)$,
and $Q$ for the law of $m$ independent Bernoulli$(p)$ marks.
Under $Q$ the event $A=\{\sum_i u_iI_i\ge p\}$ has probability at
least $p$ by Theorem~\ref{M-thm:main}.

We give the two-color case of Stam's entropy bound for sampling without
replacement~\cite{Stam1978}, stated in~\cite[(6)]{JGK2025} for an urn
with any number of colors.
Under $P$, the first $j$ marks contain $H_j$ ones, and the conditional
probability of a one on the next draw is $q_j=(k-H_j)/(n-j)$.
Distinct marks have covariance $-p(1-p)/(n-1)$, since their joint
success probability is $k(k-1)/(n(n-1))$. Hence
$\E_P H_j=jp$ and $\Var_P H_j=jp(1-p)(n-j)/(n-1)$.
Use natural logarithms in relative entropy,
$D(P\|Q)=\sum_z P(z)\log(P(z)/Q(z))$, with zero terms omitted.
For Bernoulli laws this becomes
$d(u\|v)=u\log(u/v)+(1-u)\log((1-u)/(1-v))$.
Applying $\log t\le t-1$ to its two terms gives $d(u\|v)\le (u-v)^2/[v(1-v)]$. Factoring the ordered
sample probabilities into one-step conditionals therefore gives
\[
 \begin{aligned}
 D(P\|Q)
 &=\sum_{j=0}^{m-1}\E_P d(q_j\|p)
 \le \sum_{j=0}^{m-1}\frac{\E_P(q_j-p)^2}{p(1-p)} \\
 &=\sum_{j=0}^{m-1}\frac{j}{(n-1)(n-j)}
 \le\frac{m(m-1)}{2(n-1)(n-m+1)}.
 \end{aligned}
\]
Pinsker's inequality~\cite{Pinsker1964} gives
$P(A)\ge Q(A)-\sqrt{D(P\|Q)/2}\ge p-\sqrt{D(P\|Q)/2}$.
Multiplying by $\binom nk$ and using
$p\binom nk=\binom{n-1}{k-1}$ proves \eqref{M-eq:restricted-mms}.
When $m=o(k)$ and $n\ge3k$, the relative error is at most
$(1+o(1))m/(2k)$ uniformly.

For the exact assertion, if $A$ contains a singleton it contains its
whole star, also of probability $p$ on the uniform $k$-slice. Otherwise
$A^c$ contains every singleton and its critical value satisfies $r<p$.
By Lemma~\ref{M-lem:family-gap} and compactness,
$\min_{s\in[r,1/3]}(\mu_s(A)-s)>0$. For $m\le C$ there are only
finitely many such families, so their gaps have a common positive
lower bound whenever this case occurs. The total variation bound
$\sqrt{m(m-1)/(4(n-1)(n-m+1))}$ just proved tends uniformly to zero
as $n\to\infty$. It is eventually smaller than this gap.
\end{proof}

The leading constant one is sharp. For $1\le m\le k$, take one entry
$n-m$, another $m-1$ entries equal to zero, and the remaining entries
equal to $-1$. A $k$-subset has nonnegative sum exactly when it contains
$n-m$, giving precisely $\binom{n-1}{k-1}$ such subsets.

\section*{Data and code availability}
The companion archive \path{T0_Verification.zip}
contains the exact inputs, verification programs and replay records.
Appendix~\Sref{release:map} identifies the finite assertions these files
verify and locates the archive checksum and the replay guide.

\section*{Use of AI-assisted tools}
During 2026, the author used ChatGPT (OpenAI), including GPT-6 Astra Pro,
for proof exploration, drafting, code development, and symbolic and
numerical checks. Exact-arithmetic code and execution records specify the
finite checks; the analytic arguments are not machine-formalized.

\clearpage
\setcounter{section}{0}
\setcounter{equation}{0}
\setcounter{table}{0}
\setcounter{figure}{0}
\setcounter{page}{1}
\renewcommand{\thepage}{S\arabic{page}}
\renewcommand{\thesection}{\Alph{section}}
\renewcommand{\theequation}{S\arabic{equation}}
\renewcommand{\thetable}{S\arabic{table}}
\renewcommand{\theHsection}{S.\arabic{section}}
\renewcommand{\theHequation}{S.\arabic{equation}}
\renewcommand{\theHtable}{S.\arabic{table}}
\renewcommand{\theHfigure}{S.\arabic{figure}}
\renewcommand{\theHtheorem}{S.\arabic{section}.\arabic{theorem}}
\setcounter{tocdepth}{2}
\addtocontents{toc}{\protect\setcounter{tocdepth}{2}}
\makeatletter
\renewcommand{\@pnumwidth}{2.8em}
\renewcommand{\@tocrmarg}{3.5em}
\renewcommand*\l@section[2]{\ifnum\c@tocdepth>\z@
  \addpenalty{-\@highpenalty}\vskip .35em
  \@dottedtocline{1}{0em}{2.7em}{#1}{#2}\fi}
\makeatother
\fancyhead[R]{\small Technical appendix}

\newcommand{\AppendixInput}[1]{\begingroup
  \let\section\subsection
  \let\subsection\subsubsection
  \let\subsubsection\paragraph
  \input{#1}\endgroup}

\pdfbookmark[0]{Technical appendix}{technical-appendix}
\begin{center}
{\LARGE Technical appendix\par}
\vspace{2mm}
{\normalsize A sharp bound for weighted Bernoulli sums at their means\par}
\vspace{3mm}
\end{center}

This appendix is part of the proof. It supplies the full analytic
reductions, closed domains and finite acceptance conditions.
Every remainder is the complete actual unretained vector; terminating
decimals are exact rationals. The companion data instantiate the printed
inequalities, with the proof-to-data index in Appendix~\ref{S-release:map}.
Main-text references retain their ordinary numbers; appendix pages
carry an S prefix.

\tableofcontents
\clearpage

\section{Common analytic and verification tools}
\label{S-app:common}
\section{Exact verification rules}
\label{S-sec:finite-verification}

The finite propositions in this paper are statements about explicitly
specified rational data and inequalities.  They are not assertions that
a sufficiently fine grid suggests the desired conclusion.  The analytic
lemmas first reduce every actual finite vector to one of those statements;
the exact arithmetic then checks the entire continuous domains.  This
section describes the common proof rules and the scope of the accompanying
verification records.

\subsection{Polynomial inequalities on closed domains}

\begin{lemma}[The rational Bernstein rule]\label{S-lem:bernstein}
Let $P(x)=\sum_{j=0}^d a_jx^j$ have rational coefficients and let
$L<U$ be rational.  Define
\[
 c_k=(U-L)^k\sum_{j=k}^d a_j\binom jk L^{j-k},\qquad
 b_i=\sum_{k=0}^{\min(i,d)}c_k\frac{\binom ik}{\binom nk}
 \quad(0\le i\le n),
\]
where $n\ge d$.  Then
\[
 P(L+(U-L)t)=\sum_{i=0}^n b_i\binom ni t^i(1-t)^{n-i}.
\]
Hence $b_i\ge0$ for all $i$ proves $P\ge0$ on $[L,U]$;
$\min_i b_i>0$ proves a uniform strict lower bound there.  The tensor
product version proves the same assertions on a closed rational box.
\end{lemma}
\begin{proof}
The first formula is the binomial expansion of $P(L+(U-L)t)$.
The identity
\[
 t^k=\sum_{i=k}^n\frac{\binom ik}{\binom nk}\binom ni
 t^i(1-t)^{n-i}
\]
gives the second formula.
The basis functions are nonnegative and sum to one, including at the
endpoints.  Multiplying these identities coordinate by coordinate proves
the box statement.  All conversions use exact rational arithmetic.
\end{proof}

Degree elevation or subdivision changes a certificate, not its target
inequality.  A subdivision must cover the original closed interval or box,
with every shared face included.  When a rational payment is used, all
denominators are proved positive before multiplication.  Expressions
containing square roots are either evaluated with directed rational
brackets or squared only after the relevant signs have been proved.
The actual-block calculations in Section~\ref{S-sec:actual-block-shapes}
also reconstruct the power coefficients from the Bernstein coefficients
as an arithmetic consistency check.

For a staircase majorant the real line is partitioned at every actual
envelope threshold.  On each finite interval the required difference is
a polynomial minus a constant.  Threshold atoms are checked with their
specified weak or strict conventions.  In particular the two unbounded
rays remain proof obligations.  One sufficient ray rule is to substitute
$y=a+t$ or $y=a-t$, $t\ge0$, and verify nonnegative coefficients.
Another is $t=z/(1-z)$, $0\le z<1$, multiplying by the positive
denominator $(1-z)^d$ and using a Bernstein bound.  The certificate records
which rule and degree are used.  A finite interval check alone never
establishes the all-axis premise of Lemma~\ref{M-thm:certificate}.

\subsection{Exact enclosures for elementary functions}

For $x\ge0$ let $E_n(x)=\sum_{j=0}^n x^j/j!$.  Whenever $x<n+2$,
\begin{equation}\label{S-finite:exp}
 E_n(x)\le e^x\le E_n(x)+
 \frac{x^{n+1}}{(n+1)!}\frac1{1-x/(n+2)}.
\end{equation}
The upper bound follows by bounding the successive positive tail-term
ratios by $x/(n+2)$.  Negative exponentials are enclosed by reciprocation;
interval reduction or a larger $n$ handles larger positive arguments.
For $x>0$ put $z=(x-1)/(x+1)$.  The identity
\[
 \log x=2\sum_{j=0}^n\frac{z^{2j+1}}{2j+1}+R_n,
 \qquad
 |R_n|\le\frac{2|z|^{2n+3}}{(2n+3)(1-z^2)}
\]
gives a rational enclosure.  Rational $a,b\ge0$ with
$a^2\le x\le b^2$ enclose $\sqrt x$; the direction of each use is retained.

For the standard normal distribution,
\[
 \Phi(x)=\frac12+\frac1{\sqrt{2\pi}}
          \int_0^x e^{-u^2/2}\,du.
\]
Taylor's theorem for $e^{-v}$ gives alternating upper and lower
polynomials for all $v\ge0$, with the signed remainder bounded by
$v^{n+1}/(n+1)!$.  Integrating these polynomials gives
\[
 \int_0^x e^{-u^2/2}\,du
 =\sum_{j=0}^n\frac{(-1)^jx^{2j+1}}{2^jj!(2j+1)}+R_n(x),
 \quad
 |R_n(x)|\le\frac{x^{2n+3}}{2^{n+1}(n+1)!(2n+3)}
 \quad(x\ge0).
\]
Use symmetry for $x<0$.  Directed rational bounds for $\pi$ may be
obtained from the alternating arctangent series and
$\pi/4=4\arctan(1/5)-\arctan(1/239)$; the identity follows from the
tangent addition formula and the angle range.  The resulting square-root
and integral brackets enclose $\Phi$ using rationals throughout.
The source reconstruction supplies these brackets explicitly.
Other certified cells use equivalent directed series with their degrees
and error bounds stored in the corresponding input.

These enclosures also justify the Poisson and trigonometric scalar
comparisons in the right interval.  Real Poisson thresholds are assigned
to integer cells with their endpoint conventions, and positive series
tails bound the remaining infinite sums.  Lemma~\ref{S-right:poisson-ratio}
proves the all-larger-parameter monotonicity and the curved-shift correction
before those scalar computations are used.  Printed decimal values in
this manuscript are explanatory; they are never the stored proof bounds.

\subsection{Coverage and the connection to actual inputs}

For a bounded rational head polytope, a linear objective is minimized at
a vertex.  All vertices can be recovered by solving every independent
set of active facet equations and retaining the feasible solutions.
The retained order, sum and next-head constraints belong to the polytope;
omitting them can change an extremum.  A convex square-mass lower bound,
in contrast, is a minimization problem and cannot be certified merely by
testing vertices.  The entrance reductions in Section~\ref{S-src:gaussian}
identify their own complete stationary and boundary families.

\begin{lemma}[Finite verification and replacement soundness]\label{S-finite:tree-soundness}\label{S-finite:monotone-acceptance}
Fix the bias and a counterexample inequality for the original vector.
Let a finite rooted acyclic directed graph assign to each node a domain for summaries of
that same vector, including its retained heads and complete remainder.
Suppose that the root contains every state allowed by the stated
analytic entrance, and that the following conditions hold.
\begin{enumerate}
\item The root domain follows from a proved entrance at the actual bias.
All changes of variance are the identities obtained by removing the
specific retained coordinates from the complete actual remainder.
\item Every child domain is stated exactly, and their union contains its
parent.  Absent heads go into the cap branch; a positive retained-head
branch must have a positive actual coordinate.  Equality faces are covered.
\item Every terminal domain has an analytic exclusion, a polynomial
certificate with the all-axis and joint-moment premises, or a conditional
normal/tail bound on a complete closed cover. In each case its conclusion
contradicts the current counterexample inequality.
\item Every bonus has its independently proved lower expectation and,
if supplied by induction, the appropriate nonempty proper-subvector
premise.  Different bonuses may share the same remainder.
\end{enumerate}
Every numerical update at a node must follow from a stated analytic
inequality on the node's entire domain; it may tighten only a previously
established bound for that same actual state. Then no counterexample
state belongs to the root.
A terminal exclusion may be replaced by any proved inequality on the
same actual variables and entire domain, with the same atoms and
endpoints, that implies every downstream conclusion. In a Bellman
recursion, a replacement must also preserve state monotonicity and
layer order and must not increase the old complete layer payment.
\end{lemma}
\begin{proof}
An actual counterexample in the root remains in every valid tightened
domain along its path. At an internal node, complete child coverage
provides a child containing it, including when it lies on a shared
boundary. Finiteness and acyclicity lead to a terminal node. The terminal
rule contradicts badness: in the polynomial case this is precisely
Lemma~\ref{M-thm:certificate} and
the polynomial clause of Lemma~\ref{M-cor:polynomial-certificate}. The independently supplied
bonus bounds are premises of that terminal rule.
A replacement with the stated implication excludes the same state.
For Bellman bounds, the nonnegative reward coefficients and monotone
predecessor operations preserve each inequality by backward induction.
For example, decreases $\Delta_4,\Delta_5\ge0$ of two complete layer
bounds change their payment by
$\Delta_4(\rho_1^{373}-\rho_1^{560})+\Delta_5\rho_1^{560}\ge0$.
This compares whole-layer bounds; it need not dominate every individual
old control-cell reward.
\end{proof}
The outer minimal-coordinate induction of
Lemma~\ref{M-prop:certificate-induction} supplies the proper-subvector
premises at the fixed bias. It is separate from the finite-cover argument.
Neither induction puts a bound on the original positive-coordinate count.

The right Bellman data have additional obligations.  The scalar state
must bound the same actual prefix statistic; each reward must bound the
original probability on a complete state/control cell; the successor
state and rounding must move in the safe direction; and every row must
dominate the full real control range, including the final control
half-line.  Backward induction then bounds the finite prefixes.  Its
terminal value bounds the entire sum over all later indices, and its
initial value is evaluated at the actual initial state.  These analytic
implications and the precise formulas are proved in
Sections~\ref{M-right:bellman}--\ref{M-right:terminal}. A terminal number or an array maximum
without these premises would not be a probability proof.

\subsection{Conditional payments and convex envelopes}
\label{S-prob:common-tools}

The following rules keep the unexposed sum intact.  They do not restrict
its length or replace it by artificial coordinates.  In each application
the variance, cap and event thresholds belong to this same actual sum.

\begin{lemma}[Conditional mask payment]\label{S-prob:mask-payment}
Let $0<b<1$, let $B_1,\ldots,B_n$ be independent Bernoulli$(b)$ labels,
and let $R$ be independent of them.  For deterministic $h_i>0$ and $\eta$ put
\[
 \pi_m=b^{|m|}(1-b)^{n-|m|},\qquad
 t_m=\eta+\sum_i h_i(m_i-b)\quad(m\in\{0,1\}^n).
\]
Suppose $U(t)\ge\Pp(R\le-t)$ at every threshold used below.
For disjoint collections $A,D$ of masks,
\begin{equation}\label{S-prob:mask-formula}
\begin{split}
\Pp\!\left(R+\eta+\sum_i h_i(B_i-b)>0\right)
\ge{}&\sum_{m\in A}\pi_m\{1-\min(1,U(t_m))\}\\
&+\sum_{m\in D}\pi_m[1-U(t_m)]_+.
\end{split}
\end{equation}
Several valid bounds for the same weak tail may be replaced by their
pointwise minimum.  For an empty remainder the exact bound is
$U(t)=\mathbf1_{\{t\le0\}}$.
\end{lemma}
\begin{proof}
Condition on the original mask.  Its strict success event has complement
$R\le-t_m$, including equality.  Subtract the failure bound from the
full mass on $A$, add the nonnegative success bound on $D$, and discard
the nonnegative contributions of all other masks.  Disjointness prevents
double payment; no independence between the several tail bounds is used.
\end{proof}

If $R$ is the complete centered Bernoulli remainder, the Cantelli, fourth-moment and normal bounds in
Lemma~\Mref{lem:remainder-tails}, and the negative-mgf bounds proved
in the local applications, provide admissible $U$ under their respective
hypotheses.  Each additional successful mask pays its own
CDF error.  In particular, for an actual unit head and $m$ other heads,
the baseline event $B_0=1$ and recovery event
$B_0=0,B_1=\cdots=B_m=1$ have total error mass
$\{b+(1-b)b^m\}E$, if a common CDF error is $E$.

\begin{lemma}[Convex head comparison]\label{S-prob:convex-heads}
Let $0<b<1$, let $B_1,\ldots,B_m$ be independent Bernoulli$(b)$
labels, and let $t_0$ be deterministic. Let $g$ be convex on the full
threshold interval traced by the following comparisons. For $h_i\ge0$ set
\[
 L(h)=\E g\!\left(t_0+\sum_{i=1}^m h_i(B_i-b)\right).
\]
Then $L$ is symmetric, jointly convex and nondecreasing in each $h_i$.
If $c>0$, $0\le h_i\le c$ and
$\sum_i h_i\le A\le mc$, its maximum is attained by packing the mass
into $\lfloor A/c\rfloor$ entries equal to $c$, one residual entry
$A-c\lfloor A/c\rfloor$ if nonzero, and zeros.  More generally a convex
comparison on a compact head polytope is bounded by its vertex values.
The whole path to these comparison vectors must remain in the convex
domain of $g$; for $c=0$ evaluate $L=g(t_0)$ directly.
\end{lemma}
\begin{proof}
Every mask contributes a convex function of $h$ with a nonnegative fixed
coefficient.  Conditional on all but one label, the derivative in its
amplitude $z\ge0$ is
\[
b(1-b)\{g'(T+(1-b)z)-g'(T-bz)\}\ge0.
\]
One-sided derivatives, or convex approximation, give the same conclusion
without smoothness.  At fixed sum of two amplitudes the equal-label terms
are constant and the two unequal-label terms form a symmetric convex
function.  Moving mass to an endpoint therefore does not decrease $L$.
Increase the total to $A$ and repeat this finite operation to obtain the
packed vector.  On a polytope use the convex decomposition into vertices.
Zeros here are comparison parameters, not new actual positive heads.
\end{proof}

\begin{lemma}[Variance endpoints]\label{S-prob:variance-endpoints}
For $a_j,t_j,c\ge0$ and constant $a_0$, let
\[
 F(\sigma)=a_0+\sum_j a_j\Phi(-t_j/\sigma)+c/\sigma.
\]
On every compact positive interval, $F$ is at most the larger endpoint
value.  This assertion is used only for nonnegative $t_j$ and
nonnegative mixture coefficients.
\end{lemma}
\begin{proof}
Writing $\phi=\Phi'$, one has
\[
\sigma^2F'(\sigma)=\sum_j a_jt_j\phi(t_j/\sigma)-c,
\qquad
\frac d{d\sigma}(\sigma^2F')
=\sum_j\frac{a_jt_j^3}{\sigma^3}\phi(t_j/\sigma)\ge0.
\]
The derivative can change sign only from negative to positive.
\end{proof}

For normal losses $g(t)=\Phi(-t/\sigma)$ the convex domain is $t\ge0$.
It must be checked along the whole head comparison, not just at its
endpoints.  A minimum of convex tail bounds need not be convex, and a
recovery term subtracted from a loss need not satisfy the variance rule.
The applications below keep these checks explicit.

\section{Source transference calculations}
\label{S-elementary-details}

\subsection{Conditional source margins}
\label{S-src:averaged-transference}
Under the notation of Main Lemma~\Mref{lem:transference}, suppose
$\Pp(Y_T>H\mid S=s)\ge c(b)+\mu(s)$ on each complete low
configuration, with $\mu(s)\ge0$. Then
\begin{equation}\label{S-src:average-source-payment}
 G_b(L)>\frac{c(b)+\overline\mu}{b},\qquad
 \overline\mu=\E[\mu(S)\mid Y_S\le\delta].
\end{equation}
Indeed $L>0$, and averaging gives
$M\ge L(c(b)+\overline\mu)$, whereas exclusion gives $M<bLG_b(L)$.
A criterion with margin $\mu_0$ on conditional low-event mass $\alpha$
therefore contributes $\overline\mu\ge\alpha\mu_0$. The mass $\alpha$
must itself be bounded before claiming a stronger numerical floor.

\subsection{Affine source separation}
\label{S-affine-separation-proof}
The following calculation proves Main Lemma~\Mref{lem:affine-source-separation}.
\begin{proof}
Put $S=\sqrt{b(1-x)(1-bx)}$.  On the slightly larger domain
$12/25\le b\le1/2$, $0\le x\le2/5$, one has $S\ge12/25$.
Direct differentiation gives
\[
 \partial_xG_b(x)=1+\frac{b(1-b)}2-
       \frac{b(1+b)(1+b-2bx)}{4S}
 \ge1-\frac{(1/2)(3/2)^2}{4(12/25)}=\frac{53}{128}>0.
\]
It suffices to set $x=\alpha=37/100$.  There $S\le3/5$, since
$S^2\le(1/2)(1-\alpha)=63/200<9/25$, and
\[
 \partial_bG_b(\alpha)=\frac{(1-2b)\alpha}{2}+
   \frac S2+\frac{(1+b)(1-\alpha)(1-2b\alpha)}{4S}
 \ge\frac6{25}+\frac{(7/10)(3/5)^2}{2(3/5)}=\frac9{20}.
\]
Thus $H(b)=1-51/(500b)-G_b(\alpha)$ satisfies
\[
 H'(b)\le\frac{51/500}{(12/25)^2}-\frac9{20}
       =-\frac7{960}<0.
\]
The hardest point is $\beta=99/200$.  Put $\delta=1/2500$ and
$E=1-51/(500\beta)-(1+\beta(1-\beta)/2)\alpha$.
The exact rational identities
\[
 E-\delta=\frac{99605621}{264000000}>0,
\]
\[
 (E-\delta)^2-
 \frac{(1+\beta)^2}{4}\beta(1-\alpha)(1-\beta\alpha)
 =\frac{11281256869}{696960000000000}>0
\]
give $H(\beta)>\delta$.  The two monotonicities prove the full
closed-rectangle assertion.  The last claim follows from
Lemma~\ref{M-lem:transference}.
\end{proof}

\section{Deletion estimates and the lower bias cover}
\label{S-app:lower}
\section{Deletion consequences and the initial interval}
\label{S-left:analytic-quarter-details}
We supply the product estimates and complete initial-interval proof
used in the main text. Safe deletion is Main Lemma~\Mref{left:safe-deletion}.
All remainders below are the actual unexposed coordinates.

\begin{lemma}[Finite product concentration]\label{S-left:product}
If $0<h<1$, $0\le y_i\le h$, $\sum_i y_i=S$, $k=\lfloor S/h\rfloor$, and
$\eta=S-kh$, then
\[
 \prod_i(1-y_i)\ge(1-h)^k(1-\eta).
\]
In particular, for $S=1$ this lower bound is $h(1-h)$ when
$1/2\le h<1$, and $2h(1-h)^2$ when $1/3\le h\le1/2$.
\end{lemma}
\begin{proof}
Move mass from the smaller of two coordinates in $(0,h)$ to the larger
until one becomes zero or reaches $h$.  If the old coordinates are
$x\ge y>0$, the change in their product is
$\varepsilon(y-x)-\varepsilon^2<0$.  Each step removes at least one
interior coordinate, so finitely many steps leave $k$ entries equal to $h$
and one residual entry $\eta$.  The asserted bound follows.
\end{proof}

For the original probability problem choose an actual maximal weight $a$,
write the other weights as $u_i\le a$, and set
\begin{equation}\label{S-left:actual-events}
\begin{aligned}
 q&=1-p,\quad b=p/q,\quad Z=\sum_i u_i(B_i-p),\\
 L&=\Pp(Z\le-qa),\quad U=\Pp(Z>pa),\\
 J&=\Pp(a(B_0-p)+Z>0).
\end{aligned}
\end{equation}
Conditioning on the actual head yields the exact identity
\begin{equation}\label{S-left:head-identity}
 J=p(1-L)+qU.
\end{equation}
In particular, failure $J<p$ implies $L>0$ and $U<bL$.  An empty tail gives
$J=p$.  The weak inequality in $L$ and strict inequality in $U$ are essential:
both threshold atoms belong to the failure side of the original strict event.

\begin{lemma}[Central consequences of deletion]\label{S-left:central}
Let $J_p=\Pp(X>0)$ for a nonempty positive
vector with maximum $a$, and let $R=\E X_+/J_p$, where
$X=\sum_i w_i(B_i-p)$.  Then
\begin{enumerate}
\item $J_p\ge p(1-p)$ for $0<p\le1/2$.
\item More generally, for $0<p<1$,
\[
 J_p\ge H(p):=k(1-p)p^k,
 \qquad k=\lfloor(1-p)^{-1}\rfloor.
\]
\item If $0<c\le1/4$, $\gamma=(1+\sqrt{1-4c})/2$, and $J_p\le c$,
then $R\le qa/\gamma$ and $L\le J_p/\gamma$.
\item Normalize $a=1$.  If $1/3\le h\le1/2$,
$2h(1-h)^2>c$, $J_p\le c$, and $pq\ge1/6$, then
\begin{equation}\label{S-left:entry}
 R<q/h,\quad L<c/h,\quad
 v:=\Var Z<12c^2q^2/h^2-pq.
\end{equation}
\end{enumerate}
\end{lemma}
\begin{proof}
Apply Lemma~\ref{M-left:safe-deletion} to the complement sum with fixed
threshold $q\sum_iw_i$.  Here $G_0=R_0=R$, so the normalized decrements
have total one and each is at most $qa/R$.
Truncate each decrement at $q$ and, if necessary, complete the resulting
numerical total to one with entries in $[0,q]$.  Both operations preserve
or decrease the lower bound for the product in
\eqref{M-left:deletion-product}.  Lemma~\ref{S-left:product} gives $kqp^k$,
which equals $pq$ when $p\le1/2$.  This proves the first two assertions.

If $R>qa/\gamma$, all decrements are strictly below $\gamma$, and the
mass-transfer argument gives $J_p>\gamma(1-\gamma)=c$, a contradiction.
Finally convexity and independence of the mean-zero head imply
\[
 qaL\le\E Z_-=\E Z_+\le\E X_+=J_pR.
\]
This proves the third assertion.  The three-entry product bound similarly
gives $R<q/h$ in the fourth.  Put $V=\E X^2=v+pq$.  Independence gives
\[
 \E X^4=3V^2+pq(1-6pq)\sum_iw_i^4\le3V^2.
\]
H\"older's inequality in the form
$V^{3/2}\le\E|X|\sqrt{\E X^4}$, together with
$\E|X|=2J_pR<2cq/h$, gives $V<12c^2q^2/h^2$.
\end{proof}

\subsubsection{The complete shifted staircase}

\begin{lemma}[A bound on the whole half-line]\label{S-left:staircase}
In \eqref{S-left:actual-events}, suppose $0<p<1/2$, $L>p$, and $J<p$.
Define
\[
 x=a^{-1}\E(Z-pa\mid Z>pa),\qquad x_0=(L-p)/(bL).
\]
Then $x>x_0$.  For every $x>q$,
\begin{equation}\label{S-left:B}
 U\ge B_p(x):=\frac{(kq-p)(x-q)^k}{x^{k+1}},
 \qquad k=\left\lfloor\frac{x+p}{q}\right\rfloor.
\end{equation}
The function $B_p$ is continuous and strictly increasing on $x>q$.
Thus $x_0>q$ and $B_p(x_0)\ge bL$ are sufficient to exclude failure.
\end{lemma}
\begin{proof}
Since $\E Z=0$ and $pa-Z\ge a$ on the low event,
\[
 Uax=\E(Z-pa)_+=\E(pa-Z)_+-pa\ge a(L-p).
\]
Together with $U<bL$ this proves $x>x_0$ and also $U>0$.
Writing $A=\sum_i u_i$, the condition $L>0$ implies $pA\ge qa$.
Consequently $\lambda=qA-pa\ge a(1-2p)/p>0$.
The complement sum $T=\sum_i u_i(1-B_i)$ satisfies
$\{T<\lambda\}=\{Z>pa\}$, and its initial deletion parameters are
$R_0=ax$ and $G_0=a(x+p)$.  Lemma~\ref{M-left:safe-deletion} therefore gives
\[
 U\ge\prod_j(1-y_j),\quad 0\le y_j\le q/x<1,
 \quad\sum_jy_j=1+p/x.
\]
Lemma~\ref{S-left:product} proves \eqref{S-left:B}.
On a segment with fixed $k$,
\[
 (\log B_p)'(x)=\frac{(k+1)q-x}{x(x-q)}>0.
\]
At $x=kq-p$, the two neighboring formulas both equal $((x-q)/x)^k$.
This proves continuity and strict increase on the whole half-line.
For later use, $B_p(x)$ also dominates each expression with a fixed
integer $k\ge1$: the ratio of consecutive such expressions is at least
one exactly when $x\ge(k+1)q-p$, so their maximum is the natural
staircase value in \eqref{S-left:B}.
\end{proof}

\subsubsection{An analytic initial interval}

For clarity, we record the spectral formula used below.  For $0<r\le1/2$ put
\begin{equation}\label{S-left:G}
 G_r(t)=\left(1+\frac{r(1-r)}2\right)t+
 \frac{1+r}{2}\sqrt{r(1-t)(1-rt)}.
\end{equation}
In the exclusion coupling of Lemma~\ref{M-lem:transference}, the conditional
bias is $r=p/q$.  The joint low--high probability $M$ satisfies
\begin{equation}\label{S-left:spectral}
 M\le C_rLU+d_r\sqrt{L(1-L)U(1-U)},\quad
 C_r=1+r(1-r)/2,\quad d_r=r(1+r)/2.
\end{equation}
A source bound $J_v^>(r)\ge c(r)$ for every nonempty positive vector gives
$M\ge c(r)L$.  Here one conditions on each complete Boolean low
configuration, whose remaining coordinates have independent bias $r$
and positive conditional mean.  Under $J<p$, the upper bound is
$M<rLG_r(L)$.

\begin{lemma}\label{S-left:C15}
For $23/77\le p\le1/3$, every nonempty positive vector has
$J_p>15/64$.
\end{lemma}
\begin{proof}
Assume $J_p\le c=15/64$.  Lemma~\ref{S-left:central} gives
$0<L\le3/8$, with $\gamma=5/8$.  Set $r=p/(1-p)\in[23/54,1/2]$.
The head identity gives
\[
 U\le rL-r+c(1+r),\quad
 U\le235/3456,\quad U/L\le235/1296<16/81.
\]
Indeed, both the first right side and its quotient by $L$ increase with
$L$ on the feasible region; evaluating at $L=3/8$ gives the last two
bounds.  Since $C_r\le9/8$ and $d_r\le3/8$,
\[
 M/L<\frac98\frac{235}{3456}+\frac38\frac49
 =\frac{249}{1024}.
\]
The conditional source bound from Lemma~\ref{S-left:central}(1), however,
gives
\[
 M/L\ge r(1-r)\ge\frac{713}{2916}
 =\frac{249}{1024}+\frac{1007}{746496}.
\]
This is a contradiction.  A one-coordinate source directly has $J_p=p>c$.
\end{proof}

\begin{theorem}[Analytic quarter interval]\label{S-left:quarter-proof}
For every $0<p\le1/4$ and every nonempty finite positive vector,
$J_p\ge p$.
\end{theorem}
\begin{proof}
Suppose $J_p<p$.  The central bound gives
\[
 0<L<\theta:=\frac{1-\sqrt{1-4p}}2\le\frac12,
 \qquad U<rL,\quad r=p/q.
\]
On $0<r\le1/3$, $0\le t\le1/2$, $G_r(t)$ increases in both variables.
For the $t$ derivative use $C_r\ge1$,
$\sqrt r(1+r)/2<2/5$, $1+r-2rt\le4/3$, and
$2\sqrt{(1-t)(1-rt)}>1$.  For the $r$ derivative the logarithmic
derivative of the squared radical term is
$1/r+2/(1+r)-t/(1-rt)>0$; the other coefficient also increases.

First let $0<p\le23/100$.  Then $r<3/10$, $L<9/25$, and the elementary
source lower bound is $r(1-r)$.  Yet
\[
 G_r(L)<G_{3/10}(9/25)
 <\frac{221}{200}\frac9{25}+\frac9{25}\frac45
 =\frac{3429}{5000}<\frac7{10}<1-r,
\]
contradicting $r(1-r)L\le M<rLG_r(L)$.

Now let $23/100\le p\le1/4$.  If $L\le3/8$,
Lemma~\ref{S-left:C15} applies at the conditional bias $r$, so $M>(15/64)L$.
On the other hand,
\[
 M/L<rG_r(L)\le\frac13G_{1/3}(3/8)
 =\frac{15+\sqrt{105}}{108}
 <\frac{101}{432}=\frac{15}{64}-\frac1{1728}.
\]
It remains to handle $3/8\le L<1/2$.  The shifted conditional mean obeys
$x>x_0=q(L-p)/(pL)\ge1$, since
\[
 (1-2p)L-pq\ge(1/4-p)(3/2-p)\ge0.
\]
For $1\le x\le2q$, the product argument in Lemma~\ref{S-left:staircase}
also gives
\[
 U\ge f_p(x):=(1-2p)(x-q)/x^2,\quad
 f'_p(x)=(1-2p)(2q-x)/x^3\ge0.
\]
If $x<3/2$, this function strictly increases between $x_0$ and $x$, and
\begin{align*}
 &(1-2p)(qL-p)-(L-p)^2\\
 &\qquad=-(L-3/8)(L-1/2)
       +2(p-1/4)^2L+(1/4-p)(3/4-p)\ge0.
\end{align*}
Thus $U\ge f_p(x)>f_p(x_0)\ge rL$, a contradiction.
If $3/2\le x\le2q$, then
$U\ge f_p(3/2)=(2-8p^2)/9\ge1/6>rL$.
Finally, if $x\ge2q$, the deletion losses satisfy
$y_i\le1/2$ and $\sum_i y_i=1+p/x\le7/6$.
Concentrating them gives $U\ge(1/2)^2(1-1/6)=5/24>rL$.
These three cases exhaust all actual $x$ and complete the proof.
\end{proof}

\section{Parameters and proofs for the left extension}
\label{S-left:details}

Use the actual decomposition in \ref{S-left:actual-events} and
\ref{S-left:head-identity}, with $q=1-p$, $r=p/q$ and the exclusion
coefficients $C_r,d_r$ from \ref{S-left:spectral}.
The analytic bootstrap reaches $1289/5000$
(Section~\ref{S-left:early-analytic}); the 28 closed bands
L06--L12 and L14--L34 below complete the lower interval.
The finite reductions act on one actual remainder throughout.

\subsection{Linear projection, moments and tail estimates}

The variables in the following inequalities are functions of the original
finite Bernoulli sum.  Retaining leading coordinates leaves their complete
independent remainder; moment constraints always concern that remainder.

\begin{lemma}[One linear direction retained in the exclusion bound]
\label{S-left:angle}
Let $0<p<1/2$, normalize $a=1$, put $v=\E Z^2>0$, and define
$P=-\E[Z\mathbf1_{Z\le-q}]$ and $Q=\E[Z\mathbf1_{Z>p}]$.
Then
\begin{equation}\label{S-left:angle-bound}
 M\le C_rLU+\frac{d_r}{v}
 \left(PQ+\sqrt{(vL(1-L)-P^2)(vU(1-U)-Q^2)}\right).
\end{equation}
Both factors under the radical are nonnegative.  In particular
$P=qL+\E(-Z-q)_+$. When $U>0$, put $x=\E[Z-p\mid Z>p]$; then
$Q=U(p+x)$. When $U=0$, the defining expectation gives $Q=0$.
\end{lemma}
\begin{proof}
The normalized linear statistic $Z/\sqrt v$ is a unit eigenvector of the
exclusion operator with eigenvalue $-r$.  Remove its projections from the
centered low and high indicators; their coefficients are respectively
$-P/\sqrt v$ and $Q/\sqrt v$.  The residual squared norms are
$L(1-L)-P^2/v$ and $U(1-U)-Q^2/v$, and their inner product is
$-LU+PQ/v$.  On the nonconstant space the operator lies between
$-rI$ and $r^2I$.  Subtract its midpoint $-r(1-r)I/2$ and apply
Cauchy--Schwarz to the residuals.  The coefficient of $PQ/v$ becomes
$r-r(1-r)/2=d_r$, giving \eqref{S-left:angle-bound}.
\end{proof}

\begin{lemma}[Actual third moments and finite updates]\label{S-left:moment-updates}
Suppose $1/4\le p\le2/5$, $a=1$, $L>p$, and the exact head identity
has supplied $0<U\le u$.  Put
\[
 A=L-p,\quad x_0=A/u,\quad t=(-Z-q)_+,\quad d=\E t,
 \quad \Delta=\sum_i u_i^2(1-u_i),
\]
\[
 F_p(z)=z(z+1)(z+5p-2),\qquad
 N=\E[t(t+1)(t+3-5p)],\qquad s=1-2p.
\]
If $T$ denotes $Z-p$ conditional on $Z>p$, then
\begin{align}
 \E Z^3&=sv-pqs\Delta,\label{S-left:third-exact}\\
 U\E F_p(T)&\le(2-\Delta)pqs+N,\label{S-left:third-upper}\\
 d&\le Ux-A,\quad x=\E T\ge x_0,\qquad
 v\ge V_0:=L-p^2+A^2/u,\label{S-left:third-lower}\\
 \E F_p(T)-F_p(x)&\ge(2x+5p-1)\Var T.\label{S-left:conditional-third}
\end{align}
For the following two updates assume $x\le X$, $\Delta\ge\delta$,
$F_p'(x_0)\ge0$ and $2x_0+5p-1>0$. Suppose bounds already proved
for this tail give $N\le Kd+e_N$ and $\E t^2\le T_2d+e_2$, where
$K,T_2\ge0$. Writing $D_*=uX-A$, one obtains
\begin{align}
 v&\le L-p^2+uX^2+
 \frac{(2-\delta)pqs+KD_*+e_N-uF_p(x_0)}{2x_0+5p-1}
 +(2+T_2)D_*+e_2,\label{S-left:variance-update}\\
 \Delta&\le2+\frac{KD_*+e_N-uF_p(x_0)}{pqs}.
 \label{S-left:defect-update}
\end{align}
If an intermediate upper bound for a nonnegative quantity is negative,
that branch is already impossible.
\end{lemma}
\begin{proof}
The Bernoulli third-moment identity gives \eqref{S-left:third-exact}.
For $H(z)=(z-p)(z+q)(z+4p-2)$, its expectation is
$(2-\Delta)pqs$.  On the high event $H(Z)=F_p(T)$, on the low event it
is $-t(t+1)(t+3-5p)$, and in the middle interval it is nonnegative
because $p\le2/5$.  This proves \eqref{S-left:third-upper}.
Let $y=p-Z$ in the middle interval $-q<Z\le p$, and let
$m=\E[y\mathbf1_{-q<Z\le p}]$.  The mean identity reads
$Ux-A=d+m$, while exact expansion gives
\[
 v=L-p^2+Ux^2+U\Var T+2d+\E t^2
        +\E[y^2\mathbf1_{-q<Z\le p}].
\]
This proves the lower bounds.  Since $0\le y<1$,
$2d+\E[y^2\mathbf1_{\rm mid}]\le2(Ux-A)$.
Also $\E[T(T-x)^2]\ge0$ implies
$\E T^3-x^3\ge2x\Var T$, proving \eqref{S-left:conditional-third}.
It remains to compare the cubic terms when both the high mass and its
conditional mean vary. Put $H=Ux\ge A=ux_0$. For $z\ge x_0$ we have
$F_p''(z)=6z+2(5p-1)>0$, hence $F_p'(z)\ge0$, and
\[
 zF_p'(z)-F_p(z)=z^2(2z+5p-1)>0 .
\]
First decrease $H$ to $A$ at fixed $U$ in $UF_p(H/U)$; its derivative in
$H$ is $F_p'(H/U)\ge0$. Next increase $U$ to $u$ at fixed $A$. Here
$A/U\ge x_0$ and the derivative in $U$ is
$F_p(A/U)-(A/U)F_p'(A/U)\le0$. These two comparisons give
$UF_p(x)\ge uF_p(x_0)$ even when $F_p(x_0)<0$.

Since $d\le Ux-A\le D_*$, the signs of $K$ and $T_2$ allow
$Kd\le KD_*$ and $T_2d\le T_2D_*$. Use
\eqref{S-left:third-upper} and \eqref{S-left:conditional-third} to bound
$U\Var T$, dividing by $2x_0+5p-1>0$. Substitution in the variance
expansion proves \eqref{S-left:variance-update}. Dropping the
nonnegative conditional-variance term in \eqref{S-left:third-upper}
and dividing by $pqs>0$ proves \eqref{S-left:defect-update}.
\end{proof}

At a finite-chain call the high-mass cap is
$u=sL/(1-s)$ for the main problem, or
$u=(sL+c(s)-s)/(1-s)$ for a source at its own fixed bias $s$.
The required checks $u>0$ and $L-s>(23/40)u$ reduce, after clearing
$1-s>0$, to the two $L$ endpoints and the minima of quadratics in $s$.
They imply the derivative guards because
$F_s'(1/2)\ge1/4$ and $F_s''(z)>0$ for $s\ge1/4,z\ge1/2$.
These full-domain checks are part of each current finite call;
no bound $x_0\ge1$ is assumed.

\begin{lemma}[Tail estimates and actual rounding]\label{S-left:tails-rounding}\label{S-left:bennett}
For $0<p\le1/2$ and $v=\Var Z$,
\[
 \log\E e^{-\theta Z}\le v\theta^2/2\quad(\theta\ge0).
\]
If a stronger proved bound is $\log\E e^{-\theta Z}\le M$ at some
$\theta>0$, then, for $z\ge0$,
$\Pp(t>z)\le e^{M-\theta(q+z)}$.
Consequently, with $c=3-5p$, $T_0,T_2\ge0$, and
$K=(T_0+1)(T_0+c)$,
\begin{align*}
 N&\le Kd+e^{M-\theta(q+T_0)}
 \left(\frac{2T_0^2+(1+c)T_0}{\theta}
       +\frac{6T_0+2(1+c)}{\theta^2}+\frac6{\theta^3}\right),\\
 \E t^2&\le T_2d+e^{M-\theta(q+T_2)}
                    (T_2/\theta+2/\theta^2).
\end{align*}
Moreover, rounding an actual $u_i\in(0,1]$ to
$\epsilon_i=\mathbf1_{u_i\ge1/2}$ yields the exact decomposition
\[
 X=(B_0-p)+\sum_i\epsilon_i(B_i-p)+R,
 \quad R=\sum_i(u_i-\epsilon_i)(B_i-p),\quad
 \Var R\le2pq\Delta.
\]
If $m=\sum_i\epsilon_i$, then $m\le4\sum_i u_i^2$.
For any integer $k$ and $t_0>0$ such that $k-p(m+1)\ge t_0$,
\[
 J\ge\Pp(\operatorname{Bin}(m+1,p)\ge k)-\Pp(R\le-t_0).
\]
The two events in the last line need not be independent.

For independent mean-zero variables $Y_i\le c$, $c>0$,
with $\sum_i\E Y_i^2\le V$, one also has, for $\theta,t>0$,
\begin{equation}\label{S-left:bennett-payment}
 \Pp\!\left(\sum_iY_i\ge t\right)
 \le\exp\{-\theta t+(V/c^2)(e^{\theta c}-1-\theta c)\}.
\end{equation}
\end{lemma}
\begin{proof}
Under negative exponential tilting each success parameter decreases from
$p\le1/2$; its variance therefore cannot exceed $pq$.  Integrating the
second derivative of each log moment generating function twice proves the
first bound.  Markov's inequality proves the fixed-tilt bound.  Integrating
the positive parts of $t(t+1)(t+c)-Kt$ and $t^2-T_2t$ against their tail
probabilities gives the two displayed integrals exactly.
For rounding, $(u-\mathbf1_{u\ge1/2})^2\le2u^2(1-u)$ on $[0,1]$.
Sum this inequality and use independence for the variance bound.  Each
rounded-one coordinate contributes at least $1/4$ to $\sum u_i^2$.
Finally the block event and $R>-t_0$ together imply $X>0$;
the union bound proves the rounding payment.
For \eqref{S-left:bennett-payment}, the function
$(e^{\theta y}-1-\theta y)/y^2
=\theta^2\int_0^1(1-t)e^{\theta ty}\,dt$ increases with $y$.
Bound it by its value at $c$, take expectations, use $1+z\le e^z$,
and apply Markov to the product of the independent mgfs.
\end{proof}

\begin{lemma}[A general finite-mass moment generating function envelope]
\label{S-left:mgf-packing}
Let $f_p(z)=pz+\log(1-p+pe^{-z})$, $Q=pq\theta^2/2$, and
$g(x)=Qx^{2/3}-f_p(\theta x^{1/3})$.  Suppose a concave function
$\psi:[0,1]\to\mathbb R$ satisfies $\psi(0)=0$, $\psi\le g$, and
$\psi(1)=g(1)$.  For actual masses
$A_2=\sum_i u_i^2$, $\Delta=A_2-\sum_i u_i^3$, and
$r=\{A_2-\Delta\}$,
\begin{equation}\label{S-left:mgf-packed}
 \log\E e^{-\theta Z}\le
 f_p(\theta)A_2+(Q-f_p(\theta))\Delta
 -\bigl(\psi(r)-rg(1)\bigr).
\end{equation}
One such choice is
\[
 \psi(x)=\min\{c_0x,g(x)\},\qquad
 c_0=pq(1-2p)\theta^3/6,
\]
provided $0<p<1/2$, $\theta\ge0$, and $c_0\ge g(1)$.
\end{lemma}
\begin{proof}
Finite pairwise mass transfer for a concave function concentrates the
numbers $u_i^3\in[0,1]$ into $\lfloor A_2-\Delta\rfloor$ ones and
one residual $r$, without increasing their total $\psi$ value.
Subtracting this lower bound from $QA_2$ gives \eqref{S-left:mgf-packed}.
For the explicit choice, $\theta=0$ gives $g=\psi=0$. For $\theta>0$
put $\rho_z=pe^{-z}/(q+pe^{-z})$, with $z\ge0$.
Then $f_p''''(z)=\rho_z(1-\rho_z)[1-6\rho_z(1-\rho_z)]$ changes sign
at most once, from negative to positive.  If $x=u^3$, $z=\theta u$,
\[
 g''(x)=\frac{\theta}{9u^5}N(z),\quad
 N(z)=2f_p'(z)-z[pq+f_p''(z)],\quad N''(z)=-zf_p''''(z).
\]
Here $N(0)=N'(0)=0$, $N'(z)\to-pq$, and $N(z)\to-\infty$.
Thus $g$ is concave throughout or first convex and then concave.
Its initial slope is $c_0$. If $g$ is concave throughout, it lies below
its initial tangent $c_0x$, so $\psi=g$. Otherwise $g-c_0x$ is
nonnegative on the initial convex interval. If $g(1)<c_0$, it crosses
zero on the concave terminal interval, where the switch from the line
to $g$ has a nonpositive slope jump. If $g(1)=c_0$, the concave
terminal interval has nonnegative endpoint values of $g-c_0x$, so the
difference stays nonnegative there and $\psi(x)=c_0x$. Each case gives
the required concave function.
\end{proof}

An envelope is used only on its certified parameter domain.  Rational
polynomial alternatives to $\psi$ and its integer correction are checked
as one-variable inequalities before summing over the actual weights.
In the finite chains, a bound on $v$, $\Delta$, or a half-plane
$A_2+\beta\Delta\le B$ is proved before it is used in the next moment
generating function estimate.  Raising $A_2$ and $\Delta$ independently
inside a fractional-part correction is not valid without its accompanying
convex endpoint comparison.

\subsection{Normal approximation interfaces}\label{S-left:BE-calls}

There are two distinct Berry--Esseen calls in the left certificates.
For an actual Bernoulli remainder of variance $v>0$ and maximum weight
at most $h$, their respective errors are
\begin{align}
 E_{\rm general}&=\frac{14}{25}(p^2+q^2)\frac h{\sqrt v},
       &&\text{from (\Mref{eq:BE-general})},\label{S-left:BE-general-call}\\
 E_{\rm structural}&=\frac{3723}{10000}
       \left(p^2+q^2+\frac{\sqrt{pq}}2\right)\frac h{\sqrt v},
       &&\text{from (\Mref{eq:BE-structural})}.
       \label{S-left:BE-structural-call}
\end{align}
The first uses
$\sum_i\E|u_i(B_i-p)|^3=pq(p^2+q^2)\sum_i u_i^3$;
the second also retains the sum of individual variances to the power
$3/2$.  Conditioning on actual heads gives a finite Gaussian mixture
with the error for that same complete remainder.  The case $v=0$ is
deterministic and is checked directly.

The L26--L34 full-sum entrances use the structural estimate with
their actual mass and defect constraints.  Conditional calls keep
their stated version: in particular the L29 small-third complement
uses the general coefficient $14/25$.
Neither estimate is a statement about a newly resampled remainder.

\subsection{The active closed cover}

Each source entry means the independently proved assertion
$J_v^>(b)>c(b)$ for every nonempty finite positive vector on that
domain.  Every source domain contains the image of its main band
under $b=p/(1-p)$.  The letters B, C, D record respectively a moment
step, a finite chain of such steps, and retained-head polynomial or
normal payments; the source and main proofs need not use the same type.
The analytic L02--L05 domains are stated in
Section~\ref{S-left:early-analytic}, without duplicating them here.

{\small
\renewcommand{\arraystretch}{1.2}
\begin{longtable}{r c c c c}
\caption{First part of the active lower cover.}\label{S-left:table-early}\\
\hline
Input & Main bias band & Source bias domain & $c(b)$ & Type \\
\hline
\noalign{\vskip4pt}
\endfirsthead
\hline
Input & Main bias band & Source bias domain & $c(b)$ & Type \\
\hline
\noalign{\vskip4pt}
\endhead
L06 & $[\dfrac{1289}{5000},\dfrac{2581}{10000}]$ & $[\dfrac{1289}{3711},\dfrac{87}{250}]$ & $\dfrac{263}{1000}$ & B \\[5pt]
L07 & $[\dfrac{2581}{10000},\dfrac{2583}{10000}]$ & $[\dfrac{2581}{7419},\dfrac{697}{2000}]$ & $\dfrac{527}{2000}$ & B \\[5pt]
L08 & $[\dfrac{2583}{10000},\dfrac{323}{1250}]$ & $[\dfrac{2581}{7419},\dfrac{697}{2000}]$ & $\dfrac{527}{2000}$ & B \\[5pt]
L09 & $[\dfrac{323}{1250},\dfrac{2589}{10000}]$ & $[\dfrac{323}{927},\dfrac{7}{20}]$ & $\dfrac{529}{2000}$ & B \\[5pt]
L10 & $[\dfrac{2589}{10000},\dfrac{162}{625}]$ & $[\dfrac{2589}{7411},\dfrac{7}{20}]$ & $\dfrac{53}{200}$ & B \\[5pt]
L11 & $[\dfrac{162}{625},\dfrac{7}{27}]$ & $[\dfrac{2589}{7411},\dfrac{7}{20}]$ & $\dfrac{53}{200}$ & B \\[5pt]
L12 & $[\dfrac{7}{27},\dfrac{2593}{10000}]$ & $[\dfrac{2589}{7411},\dfrac{141}{400}]$ & $\dfrac{53}{200}$ & B \\[5pt]
L14 & $[\dfrac{2593}{10000},\dfrac{649}{2500}]$ & $[\dfrac{7}{20},\dfrac{141}{400}]$ & $\dfrac{531}{2000}$ & C \\[5pt]
L15 & $[\dfrac{649}{2500},\dfrac{1299}{5000}]$ & $[\dfrac{701}{2000},\dfrac{141}{400}]$ & $\dfrac{1329}{5000}$ & C \\[5pt]
L16 & $[\dfrac{1299}{5000},\dfrac{13}{50}]$ & $[\dfrac{7}{20},\dfrac{141}{400}]$ & $\dfrac{533}{2000}$ & C \\[5pt]
L17 & $[\dfrac{13}{50},\dfrac{2607}{10000}]$ & $[\dfrac{7}{20},\dfrac{89}{250}]$ & $\dfrac{533}{2000}$ & C \\[5pt]
L18 & $[\dfrac{2607}{10000},\dfrac{2611}{10000}]$ & $[\dfrac{141}{400},\dfrac{707}{2000}]$ & $\dfrac{67}{250}$ & C \\[5pt]
\hline
\end{longtable}
\begin{longtable}{r c c c c}
\caption{Second part of the active lower cover.}\label{S-left:table-late}\\
\hline
Input & Main bias band & Source bias domain & $c(b)$ & Type \\
\hline
\noalign{\vskip4pt}
\endfirsthead
\hline
Input & Main bias band & Source bias domain & $c(b)$ & Type \\
\hline
\noalign{\vskip4pt}
\endhead
L19 & $[\dfrac{2611}{10000},\dfrac{2617}{10000}]$ & $[\dfrac{141}{400},\dfrac{709}{2000}]$ & $\dfrac54b-\dfrac{1389}{8000}$ & C \\[5pt]
L20 & $[\dfrac{2617}{10000},\dfrac{21}{80}]$ & $[\dfrac{3541}{10000},\dfrac{9}{25}]$ & $\dfrac{27}{100}$ & D \\[5pt]
L21 & $[\dfrac{21}{80},\dfrac{33}{125}]$ & $[\dfrac{3541}{10000},\dfrac{9}{25}]$ & $\dfrac{27}{100}$ & D \\[5pt]
L22 & $[\dfrac{33}{125},\dfrac{9}{34}]$ & $[\dfrac{89}{250},\dfrac{9}{25}]$ & $\dfrac{137}{500}$ & D \\[5pt]
L23 & $[\dfrac{9}{34},\dfrac{27}{100}]$ & $[\dfrac{9}{25},\dfrac{37}{100}]$ & $\dfrac{137}{500}$ & D \\[5pt]
L24 & $[\dfrac{27}{100},\dfrac{137}{500}]$ & $[\dfrac{9}{25},\dfrac{19}{50}]$ & $\dfrac{137}{500}$ & D \\[5pt]
L25 & $[\dfrac{137}{500},\dfrac{7}{25}]$ & $[\dfrac{9}{25},\dfrac{39}{100}]$ & $\dfrac{141}{500}$ & D \\[5pt]
L26 & $[\dfrac{7}{25},\dfrac{57}{200}]$ & $[\dfrac{19}{50},\dfrac{2}{5}]$ & $\dfrac{29}{100}$ & D \\[5pt]
L27 & $[\dfrac{57}{200},\dfrac{29}{100}]$ & $[\dfrac{19}{50},\dfrac{41}{100}]$ & $\dfrac{3}{10}$ & D \\[5pt]
L28 & $[\dfrac{29}{100},\dfrac{59}{200}]$ & $[\dfrac{19}{50},\dfrac{21}{50}]$ & $\dfrac{3}{10}$ & D \\[5pt]
L29 & $[\dfrac{59}{200},\dfrac{3}{10}]$ & $[\dfrac{2}{5},\dfrac{43}{100}]$ & $\dfrac{31}{100}$ & D \\[5pt]
L30 & $[\dfrac{3}{10},\dfrac{61}{200}]$ & $[\dfrac{3}{7},\dfrac{61}{139}]$ & $\dfrac{3193}{10000}$ & D \\[5pt]
L31 & $[\dfrac{61}{200},\dfrac{31}{100}]$ & $[\dfrac{61}{139},\dfrac{31}{69}]$ & $\dfrac{33}{100}$ & D \\[5pt]
L32 & $[\dfrac{31}{100},\dfrac{63}{200}]$ & $[\dfrac{31}{69},\dfrac{63}{137}]$ & $\dfrac{69}{200}$ & D \\[5pt]
L33 & $[\dfrac{63}{200},\dfrac{8}{25}]$ & $[\dfrac{63}{137},\dfrac{8}{17}]$ & $\dfrac{9}{25}$ & D \\[5pt]
L34 & $[\dfrac{8}{25},\dfrac{13}{40}]$ & $[\dfrac{8}{17},\dfrac{13}{27}]$ & $b-\dfrac{213}{2000}$ & D \\[5pt]
\hline
\end{longtable}
}

\begin{proposition}[Finite lower-cover contract]
\label{S-left:finite-extension-details}
For every row in Tables~\ref{S-left:table-early}--\ref{S-left:table-late},
the rational inputs indexed in \path{data/left_paper_dependencies.json}
satisfy the following finite conditions.
\begin{enumerate}
\item The source cover excludes $J_b\le c(b)$ on its full stated domain.
A source induction fixes $b$ and decreases the number of original
positive coordinates.  Its subvector is nonempty and proper.
Only after this proof is complete is $b=p/(1-p)$ substituted in the
main cover.
\item The main entrance follows from centered deletion with its stated
rational parameter, or from the structural normal bound for the complete
original sum.  Every chain uses previously established bounds on the
same actual $v,\Delta,x,d$.  The moment, projection, integer-correction,
shift and shape lemmas are used only after all their hypotheses,
including the square-mass premise of every defect floor, hold.
\item Retained-head leaves use an all-axis majorant and an expectation
budget for the same complete remainder and its original bonus events,
with all joint-moment coefficient signs.  Normal leaves use the recorded
error from Section~\ref{S-left:BE-calls}.  Removing an actual head $h$
subtracts exactly $pqh^2$ from the variance and updates its thresholds,
label probabilities and bonuses.  An inductive bonus has a nonempty
proper-subvector premise at the same bias; empty and missing-head
cases are evaluated directly.
\item All denominator and radical signs are checked before division or
squaring.  Children cover the complete parent domains, including
closed boundaries, zero variance and unbounded parts.  Each terminal
inequality contradicts the hypothesis: a variance or defect bound,
the actual cubic inequality, a source comparison $M<c(b)L$, or the
strict retained-head payment.
\end{enumerate}
\end{proposition}
\begin{proof}
Apply the exact scalar and polynomial rules of
Section~\ref{S-sec:finite-verification} to the indexed formulas and
rational arrays.  A nonnegative Bernstein check is used with its
recorded strict residual.  Lemma~\ref{S-finite:tree-soundness}
propagates the implications along the same actual vector;
Lemma~\Mref{thm:certificate} integrates each terminal all-axis
majorant against its own remainder and justified bonuses.
Thus the exhaustive covers prove the two fixed-bias implications
in every finite dimension.  The induction rank is the number of
original positive coordinates, not the finite tree depth.
\end{proof}

\begin{remark}[Scope of the finite inputs]\label{S-left:obligations}
The analytic implications are the preceding lemmas and
Sections~\ref{S-sec:actual-block-shapes}, \ref{S-sec:main-defect-wide},
\ref{S-srcdef:section} and \ref{S-left:technical-appendix}.
Their remaining finite premises are exact parameter covers, signs,
elementary-function enclosures and terminal comparisons.
D1 and D2 are discharged by the explicit domain containments in
Proposition~\ref{S-prop:shape-inputs}; D3, D4 and both separate L12
square windows remain in use.
\end{remark}

\subsection{Source order and shared domains}
\label{S-left:row-routes}

Every source is proved at its own fixed $b$, before the main problem
uses $b=p/(1-p)$.  All proper-subvector calls preserve the bias.
L07--L08 share a source, as do L10--L11 and L16--L17.
L12 retains both source pieces meeting at $7/20$.
Above $141/400$, L17 uses the $267/1000$ source, which exceeds
its $533/2000$ target.  L19's source pieces meet at $3541/10000$
and its main pieces at $523/2000$; its affine target is evaluated at
the actual $b$ in both pieces.

The L25 source proves $J_v^>(b)>141/500$ independently on
$[9/25,37/100]$, $[37/100,19/50]$ and $[19/50,39/100]$.
Since the images of L23 and L24 are respectively
\[
 [9/25,27/73]\subset[9/25,37/100],\qquad
 [27/73,137/363]\subset[9/25,19/50],
\]
and $141/500-137/500=1/125$, this one source supplies both earlier
targets.  Their main moment and retained-head proofs remain separate.

L26--L34 retain their complete source and main covers.  In particular
the affine sources are
$c_{19}(b)=5b/4-1389/8000$ and $c_{34}(b)=b-213/2000$;
the transfer uses these actual functions.  The third-moment updates
are confined to their stated bias range; they are not extended to a
source near $1/2$.  All later retained-head leaves obey the same
variance subtraction, atom convention and proper-subvector guards
in Proposition~\ref{S-left:finite-extension-details}.

\section{Shift, moment and integer-correction rules}
\label{S-left:technical-appendix}

This section supplies analytic implications used by the finite chains in
Proposition~\ref{M-left:finite-extension}.  A coefficient array may certify the
premises of an implication, but does not replace its proof.  All updates
below refer to the same actual finite Bernoulli sum.

\subsection{The strict quarter source}

\begin{lemma}[A source bound on a half-open bias interval]
\label{S-left:C25}
For $1/3\le p<1/2$, every nonempty finite positive vector satisfies
$J_p>1/4$.
\end{lemma}
\begin{proof}
The function $H(p)$ of Lemma~\ref{S-left:central} is continuous and
nondecreasing: on its $k$th interval its derivative is
$kp^{k-1}[k-(k+1)p]\ge0$, and adjacent formulas agree.  Hence
$J_p\ge H(p)\ge1/4$ at every source bias $p\ge1/2$.

Fix instead $1/3\le p<1/2$ and assume $J_p\le1/4$.  Normalize the
largest weight to one.  The central bound first gives $R\le2q$; equality
is impossible.  If the conditional variance in the initial deletion step
is positive, choose a strictly safe coordinate.  Its decrement is less
than $q=R/2$, and every later deletion has conditional gap strictly larger
than the initial $R$.  Because the decrements sum to $R$, at least one
later decrement is positive.  The corresponding probability ratio is
strictly larger than $1-\Delta_j/R$, whereas all normalized decrements
are at most $1/2$.  The recovered product is then strictly larger than
$1/4$.  If the initial conditional variance is zero, every weight is at
least $q$ times the total weight.  Since $q>1/2$, there is only one
coordinate, which gives $R=q<2q$.  Thus in all cases $R<2q$ and
$0<L<1/2$.

Set $r=p/q\in[1/2,1)$ and
\[
 d_0=(3r-1)/4,\qquad u(L)=rL-d_0,\qquad
 \ell=1/4+p/2=\frac{1+3r}{4(1+r)}.
\]
The head identity gives $0<U\le u(L)$, and
$u(\ell)=(1-r)/[4(1+r)]$.  The exclusion coupling has nonconstant
eigenvalues $(-r)^j\in[-r,r^2]$ for every $r<1$; thus the proof of
\eqref{S-left:spectral} applies on this larger domain without a change.
Its conditional source bias is $r\ge1/2$, so the preceding $H(r)$ bound
gives $M\ge L/4$.

For $L\le\ell$, $u\le1/12$ and $u/L\le1/5$.  On the feasible set
$u>0$, define
\[
 F_r(L)=C_r u+d_r\sqrt{Q(L)},\qquad
 Q(L)=(1-L)u(1-u)/L.
\]
Increasing $U$ to $u$ in \eqref{S-left:spectral} gives $M/L\le F_r(L)$.
Furthermore
\[
 \frac{Q'}Q=-\frac1{1-L}+\frac{d_0}{Lu}-\frac r{1-u},
 \quad \sqrt Q<1/2,\quad d_r\le r,
\]
so $F'_r(L)>r-(r/4)(2+12/11)=5r/22>0$.
At $L=\ell$ the linear term is at most $3/32$, and the squared radical
term is
\[
 \frac{r^2(3+r)(1-r)(3+5r)}{64(1+3r)}
 \le\frac{11}{540}<\frac{25}{1024}.
\]
Here we used $r^2(1-r)\le4/27$, $3+r\le4$, and
$(3+5r)/(1+3r)\le11/5$.  Hence $M/L<3/32+5/32=1/4$,
a contradiction.  The boundary $u=0$ is already impossible because
then $M=0$.

For $\ell\le L<1/2$, let $x=\E(Z-p\mid Z>p)$ and
$x_0=(L-p)/u(L)$.  Then $x\ge x_0\ge1$, because $L\ge\ell$.
The same fixed-threshold deletion used for Lemma~\ref{S-left:staircase}
gives losses of total $1+p/x$ and individual size at most $q/x$.
For $1\le x\le2q$, their product is at least
$f_p(x)=(1-2p)(x-q)/x^2$, increasing on this interval.  The identity
\[
 (1-2p)(qL-1/4)-(L-p)^2
 =(1/2-L)[L-(1/2-p+2p^2)]>0
\]
holds since $\ell-(1/2-p+2p^2)=(p-1/4)(1-2p)>0$.
Thus $U\ge f_p(x_0)>u(L)$, a contradiction.
If $x\ge2q$, the losses are at most $1/2$ and their sum is at most
$1+r/2<3/2$.  Concentrating the product gives
\[
 U\ge(2-r)/8>(1-r)/4=u(1/2)>u(L),
\]
also impossible.  All cases have been covered.  The source endpoint
$p=1/2$ is excluded: two equal weights have strict success probability
exactly $1/4$ there.
\end{proof}

\subsection{Global high-mean barriers from the exact deletion product}

\begin{lemma}[Arbitrary staircase pieces, clipped pieces and variance caps]
\label{S-left:high-mean-caps}
Let $0<p<1/2$, let the actual weights of $Z$ be at most one, and
let $U=\Pp(Z>p)>0$, $x=\E(Z-p\mid Z>p)$.  Suppose $U\le u$.
Each of the following full-domain checks proves $x<X$:
\begin{enumerate}
\item $X>q$ and
$(kq-p)(X-q)^k/X^{k+1}>u$ for any integer $k\ge1$;
\item $X>0$ and $p^k(kqX-p)>uX$ for any integer $k\ge0$;
\item $L>p$, a previously proved $v\le S$, $X>0$, and
$(L-p)X>S-L+p^2$.
\end{enumerate}
The first two tests impose no natural-staircase interval condition on $X$.
\end{lemma}
\begin{proof}
For item~1 let $g_k(z)=(kq-p)(z-q)^k/z^{k+1}$.
The ratio $g_{k+1}(z)/g_k(z)$ is at least one exactly when
$z\ge(k+1)q-p$.  Consequently the full increasing staircase in
Lemma~\ref{S-left:staircase} is $\max_{k\ge1}g_k(z)$.
If $x\ge X$, it gives $U\ge B_p(x)\ge B_p(X)\ge g_k(X)>u$,
a contradiction.  If $x\le q$ the desired bound is immediate.

For item~2 retain the exact branch floors in the same deletion:
$U\ge\prod_j\max\{p,1-y_j\}$ with total loss $1+p/x$.
Truncate $y_j$ at $q$ and complete this numerical budget to its
original total.  Finite mass concentration gives the continuous convex
piecewise linear function
\[
 P_p(S)=p^m(1-S+mq),\qquad m=\lfloor S/q\rfloor.
\]
Every extended affine piece supports this function from below.
Thus $U\ge p^k(kq-p/x)$ for every $k$, with no condition $x>q$.
The proposed strict inequality makes this lower bound greater than $u$
whenever $x\ge X$, which is impossible.

For item~3 the exact variance decomposition from
Lemma~\ref{S-left:moment-updates} gives
$v\ge L-p^2+Ux^2$.  The mean identity gives $Ux\ge L-p$,
so $v\ge L-p^2+(L-p)x$.  This proves the last cap.
All three arguments concern the original complete tail and the strict
high event.  In particular no omitted high atom is introduced when a
cap lies below one.
\end{proof}

\subsection{Two fixed-shift consequences of exact deletion}

\begin{lemma}[A linear fixed-shift payment]
\label{S-left:linear-shift}
Let $0<p\le2/5$, $q=1-p$, and
$0\le\lambda\le\min\{1/2,p/q\}$.  For a nonempty finite vector
$0<w_i\le a$ and independent Bernoulli $p$ labels, if
$\eta\ge\lambda qa$, then
\[
 \Pp\left(\sum_iw_i(B_i-p)+\eta>0\right)\ge(1+\lambda)pq.
\]
An empty residual vector must be handled directly: its strict success
probability is one for $\eta>0$ and zero for $\eta=0$.
\end{lemma}
\begin{proof}
Write $J$ for this probability and $R$ for the conditional positive
mean.  Lemma~\ref{M-left:safe-deletion}, applied at the fixed threshold
$q\sum_iw_i+\eta$, gives nonnegative numbers $x_j$ with
\[
 \sum_jx_j=1-\eta/R,\qquad x_j\le qa/R,
 \qquad J\ge\prod_j\max\{p,1-x_j\}.
\]
If $R<a$, truncate the numerical $x_j$ at $q$ and complete their
total to $S_*=1-\lambda q$.  The assumptions give
$q\le S_*\le1<2q$.  Finite product concentration then gives
$J\ge p[1-S_*+q]=(1+\lambda)pq$.

If $R\ge a$, put $h=qa/R\le q$.  All factors are $1-x_j$;
concentration after completing their numerical total to $1-\lambda h$
gives
\[
 J\ge(k+\lambda)h(1-h)^k,
 \qquad k=\lfloor h^{-1}-\lambda\rfloor.
\]
On each fixed-$k$ interval its logarithm is concave.  The endpoint
$h=q$ is in the $k=1$ piece and has value $(1+\lambda)pq$.
All other allowed contact endpoints are
$P_n=((n+\lambda-1)/(n+\lambda))^n$, $n\ge2$.
For $t\ge2$ the logarithm $g(t)=t\log(1-1/(t+\lambda))$ satisfies
\[
 g''(t)=\frac{(2\lambda-1)(t+\lambda)-\lambda}
                 {(t+\lambda)^2(t+\lambda-1)^2}<0,
 \qquad \lim_{t\to\infty}g'(t)=0.
\]
Thus $P_n\ge P_2$.  Since $pq\le6/25$ and
$(1+\lambda)/(2+\lambda)^2\ge6/25$ for $0\le\lambda\le1/2$,
we have $P_2\ge(1+\lambda)pq$.  The limit $h\downarrow0$ obeys
the same bound.  This proves the claim with the original strict event.
Only numerical deletion budgets were completed; no coordinate was
added to the probability model.
\end{proof}

\begin{lemma}[A high-bias reserve for the same shifted target]
\label{S-left:shifted-source-reserve}
Let $1/2\le\rho<2/3$, let $Y$ be a nonempty finite positive weighted
Bernoulli $\rho$ sum, and let $h\le\E Y$.  Put
\[
 \eta=\E Y-h,\quad J=\Pp(Y>h),\quad
 R=\E(Y-h\mid Y>h),\quad V=\Var Y,
 \quad H_\rho=2(1-\rho)\rho^2.
\]
Then
\begin{equation}\label{S-left:reserve-pointwise}
 J\ge H_\rho+\rho^2\eta/R,
 \qquad
 R\le\eta+\sqrt{V(1-H_\rho)/H_\rho}.
\end{equation}
In the exclusion coupling at bias $p$, with
$\rho=p/(1-p)\in[1/2,2/3)$, let $L,d,t,A_2,M$ be the same actual
low event, low overshoot and low--high joint probability as above.
If $\E t^2\le T_2d+e_2$, put
\[
 \overline V=\rho(1-\rho)A_2,\qquad
 c_V=\sqrt{\overline V(1-H_\rho)/H_\rho}.
\]
For $d>0$,
\begin{equation}\label{S-left:reserve-coupled}
 M\ge H_\rho L+
       \frac{\rho^3d^2}{(c_V+\rho T_2)d+\rho e_2}.
\end{equation}
For $d=0$ retain $M\ge H_\rho L$.
\end{lemma}
\begin{proof}
Exact deletion at the fixed complementary threshold
$\sum_iw_i-h>0$ gives a numerical product with total loss
$S=1-\eta/R\in[0,1]$.  After truncation at $1-\rho$,
Lemma~\ref{S-left:product} bounds it below by
\[
 P_\rho(S)=\rho^k[1-S+k(1-\rho)],
 \qquad k=\lfloor S/(1-\rho)\rfloor.
\]
This continuous piecewise linear function is convex.  Its slopes on
$[0,1]$ are $-1,-\rho,-\rho^2$ (with a zero-length last segment
allowed at $\rho=1/2$), and its supporting line at one is
$H_\rho+\rho^2(1-S)$.  This proves the first inequality.
For $J<1$, the variance decomposition into the original success and
failure events gives
\[
 V\ge\frac{J}{1-J}(R-\eta)^2.
\]
Here $R\ge\eta$, as also follows from the nonnegative deletion
loss.  Since $J\ge H_\rho$, the second inequality follows.
When $J=1$, $R=\eta$ and it is immediate.

For each actual low configuration in Lemma~\ref{M-lem:transference},
the remaining vector is nonempty, its conditional bias is $\rho$,
its mean exceeds the original target by $\eta=\rho t$, and its
variance is at most $\overline V$.  Apply
\eqref{S-left:reserve-pointwise} before averaging that configuration:
\[
 M\ge H_\rho L+\rho^3\E\frac{t}{c_V+\rho t}.
\]
The low boundary $t=0$ retains its $H_\rho$ payment.
Cauchy's inequality gives
\[
 d^2\le\left(\E\frac{t}{c_V+\rho t}\right)
          (c_Vd+\rho\E t^2),
\]
proving \eqref{S-left:reserve-coupled}.  No conditional target was
replaced by the mean, and the same overshoot occurs on both sides.
\end{proof}

For use on a whole rectangle $p\in[p_-,p_+]$, $L\le L_+$, suppose
$v\le S$, $d\ge d_*>0$, and the preceding moment budget has been
proved with $T_2,e_2\ge0$ throughout that rectangle. Set $\rho_\pm=p_\pm/(1-p_\pm)$,
$H_-=2(1-\rho_-)\rho_-^2$ and
\[
 V_*=\frac{\rho_-(1-\rho_-)S}{p_-(1-p_-)},\qquad
 c_*\ge\sqrt{V_*(1-H_-)/H_-}.
\]
Both square-root sides are nonnegative and the displayed inequality can
be certified by squaring.  Since $\rho(1-\rho)$ decreases and $H_\rho$
increases on this domain, the source interface is
\begin{equation}\label{S-left:reserve-uniform}
 \frac ML\ge H_\rho+
 \frac{\rho_-^3d_*^2}
 {L_+[(c_*+\rho_+T_2)d_*+\rho_+e_2]}.
\end{equation}
The substitution of $d_*$ is justified by monotonicity of
$d^2/(Ad+B)$ for $A,B\ge0$.  This is the source bonus used by
Corollary~\ref{S-left:shared-high-angle}; ordinary main branches use only
their independently established source constant.

\subsection{Small-defect rounding inputs}

\begin{proposition}[Explicit small-defect shape inputs]
\label{S-left:rounding-shapes}
With actual maximal head one, actual tail squared mass $A_2$, and
$\Delta=\sum_i u_i^2(1-u_i)$, the following implications hold.
\begin{enumerate}
\item If $2573/7427\le p\le7/20$, $7/4\le A_2\le9/4$, and
$\Delta\le3/25$, then $J_p>4/15$.
\item If $2573/10000\le p\le13/50$, $5/2\le A_2\le13/4$, and
$\Delta\le3/25$, then $J_p>267/1000>p$.
\item On the bias interval in item~2, either of the two shape conditions
\[
 147/50\le A_2\le301/100,\quad\Delta\le111/500,
 \qquad\hbox{or}\qquad
 147/50\le A_2\le31/10,\quad\Delta\le19/100
\]
implies $J_p>13/50\ge p$.
\item If $1289/3711\le p\le697/2000$, either of the two conditions
\[
 19/10\le A_2\le43/20,\quad\Delta\le17/100,
 \qquad\hbox{or}\qquad
 19/10\le A_2\le53/25,\quad\Delta\le9/50
\]
implies $J_p>133/500$.
\end{enumerate}
\end{proposition}
\begin{proof}
Use the original labels in the rounding of
Lemma~\ref{S-left:tails-rounding}.  If $m$ weights round to one,
\[
 A_2-2\Delta\le m\le A_2+6\Delta,\quad
 X=K-(m+1)p+R,\quad K\sim\operatorname{Bin}(m+1,p),
 \quad \Var R\le2pq\Delta .
\]
The probability payment is always the union bound
$J\ge\Pp(K\ge2)-\Pp(R\le-t)$.

For items 1 and 2, $\Delta\le3/25<1/8$ excludes
$u\in[1/2,4/5]$, because $u^2(1-u)\ge1/8$ there.
Every rounded-one weight has $1-u<25\Delta/16\le3/16$;
thus each summand of $-R$ is at most $\max\{p/2,3q/16\}$.
The count bounds force $m=2$ and $m=3$, respectively.

Here is one calculation for both finer inputs.  In item 3 take
$n=3,\alpha=21/25$; in item 4 take $n=2,\alpha=43/50$.
For each pair $(A_{\max},d_0)$ in the statement the count is $m=n$ or
$n+1$.  If $m=n+1$, transfer small square mass into the large
coordinates and use concave packing to obtain
\[
 \Delta\ge1/8+\phi(A_{\max}-n+3/4)>d_0,\qquad
 \phi(z)=z-z^{3/2}.
\]
On these four intervals the residual square exceeds $4/9$, where
$\phi$ decreases.  Transferring small mass decreases the defect lower
bound because $\phi(z)-z/2$ decreases on $[1/4,1]$.
The displayed strict comparisons follow from
$1/8+z-d_0>0$ and $(1/8+z-d_0)^2>z^3$.
Thus $m=n$.

If one large weight were at most $\alpha$, the other $n-1$ large
squares would be at most $n-1$, giving
\[
 \Delta\ge(A_{\min}-n+1)/2+\alpha^2/2-\alpha^3>d_0.
\]
The last lower values are $.230096$ in item 3 and $.183744$ in
item 4.  Hence every large weight exceeds $\alpha$.
Put $\eta=A_2-n$, $R_1=\sum_{\rm large}(1-u_i)$ and
$\kappa=\alpha^2+\alpha/2+1/2$.
The exact error-square identity and defect comparison are
\[
 e_2:=\sum_i(u_i-\mathbf1_{u_i\ge1/2})^2=\eta+2R_1,\qquad
 \Delta-\eta/2\ge\kappa R_1.
\]
Since $\kappa>1$,
\[
 e_2\le\frac{2d_0+(\kappa-1)(A_{\max}-n)}{\kappa}
 <\begin{cases}277/1000&\text{in item 3},\\33/125&\text{in item 4}.
 \end{cases}
\]
This gives the variance and increment bounds in the following common
Bennett payment.  Set
$V_3=(13/50)(37/50)(277/1000)$ and
$V_4=(697/2000)(1303/2000)(33/125)$.
\[
\begin{array}{c|c|c|c|c|c|c}
 \text{item}&m&c_R&V&\theta&t&\epsilon\\\hline
 1&2&7/40&273/5000&8&19/20&1/100\\
 2&3&7/50&2886/62500&10&24/25&1/250\\
 3&3&13/100&V_3&10&24/25&1/150\\
 4&2&697/4000&V_4&15/2&1909/2000&121/10000
\end{array}
\]
Every increment of $-R$ is at most $c_R$ and $\Var R\le V$.
For the four rows, respectively, use
\[
 e^{\theta c_R}<203/50,\quad203/50,\quad367/100,\quad739/200.
\]
If this upper bound is $E$, the rate
$a=\theta t-(V/c_R^2)(E-1-\theta c_R)$ satisfies
$\sum_{j=0}^{40}a^j/j!>1/\epsilon$.
All these rational comparisons, and the displayed exponential upper
bounds, follow from \eqref{S-finite:exp}.
Lemma~\ref{S-left:bennett} therefore gives $\Pp(R\le-t)<\epsilon$.
The increasing binomial tails at the respective lower bias endpoints
give
\[
\begin{array}{c|c}
 \text{item}&\Pp(K\ge2)-\epsilon\ \text{exceeds}\\\hline
 1&4/15\\
 2&267/1000\\
 3&13/50\\
 4&133/500
\end{array}
\]
directly from $3p^2-2p^3$ for $m=2$ and
$6p^2-8p^3+3p^4$ for $m=3$.
The listed $t$ is at most $2-(m+1)p$ on each complete band.
No independence of $K$ and $R$ has been used.
\end{proof}

\subsection{Three narrow one-third defect comparisons}

These three inputs retain their separate square windows.
Use $\phi(z)=z-z^{3/2}$ and the kernels $G_V,H_V$ of
Lemma~\ref{S-lem:actual-block-payment}; at zero variance and positive
margin their value is one.

\begin{proposition}[Narrow one-third actual-block inputs]
\label{S-left:one-third-shapes}
In each row of the following table, an actual maximal head one,
$p\in[p_-,p_+]$, $A_2\in[A_-,A_+]$, and $\Delta\le1/3$ imply $J_p>p$.
All terminating decimals in this table denote exact rational numbers.
\[
\begin{array}{c|cc|cc|cc|ccc}
 &p_-&p_+&A_-&A_+&s_3&s_4&z_3&M_2&M_3\\ \hline
 1&2581/10000&7/27&2.925&3.18&.453&.203&.6870&1.1870&2.1870\\
 2&7/27&2593/10000&2.92&3.18&.453&.203&.6833&1.1833&2.1833\\
 3&7/27&2593/10000&2.925&3.19&.457&.2063&.6841&1.1846&2.1846
\end{array}
\]
For rows $1,2,3$, respectively, the additional constants
$(\gamma,H_2)$ are $(.7576,1.6498)$, $(.7565,1.6483)$,
and $(.7569,1.6488)$.
\end{proposition}
\begin{proof}
The common geometry gives $m\in\{3,4,5\}$ and $S\le2/3$.
Packing excludes $m=5$: for $T\le11/4$ its large defect is at least
$3/8$; otherwise it is at least
$1/4+\phi(T-5/2)>1/4+1/10>1/3$.
The latter strict bound follows from the two endpoints
$T-5/2=1/4,A_+-5/2$.

For $m=3$, $T\le9/4$ would give
$\Delta\ge(3-T)/6+(A_--T)/2>1/3$.
For $T>9/4$, packing yields
\[
 \Delta\ge\min\{S/2+1/8,\
 A_+-2-S/2-(A_+-2-S)^{3/2}\}.
\]
Both functions increase on $s_3\le S\le2/3$ and exceed $1/3$
at $s_3$; for the second derivative sign it suffices that
$A_+-2-2/3>1/9$.  Hence $S<s_3$ and $T>T_3=A_--s_3$.
For $m=4$, the count bound gives $S\le s_0=(A_+-2)/4$.
If $S\ge s_4$, then
\[
 A_--s_0\le T\le A_+-s_4,\qquad
 \Delta\ge s_4/2+1/8+\phi(T-9/4)>1/3 .
\]
The last bound is the two endpoint comparisons on this interval,
which lies in $(5/2,13/4)$.
Thus $S<s_4$ and $T>T_4=A_--s_4$.

For each parameter row the exact selected-square conditions are
\[
 2+z_3^2<T_3,\qquad
 \max\{\,2+1/4+(M_2-1/2)^2,\
 1+5/4+(M_3-3/2)^2,\ 1+3\gamma^2,\ H_2^2\,\}<T_4 .
\]
Lemma~\ref{S-lem:actual-block-geometry} gives pair/triple masses
$1+z_3,2+z_3$ for $m=3$, and $M_2,M_3$ together with the
second-rank and top-pair bounds $\gamma,H_2$ for $m=4$.
Put $V_j=p_+(1-p_+)s_j$.  The common disjoint-mask payments are
\begin{equation}\label{S-left:one-third-pay3}
 6p_-^2(1-p_-)^2G_{V_3}((1-p_+)(1+z_3)-2p_+)
 +[4p_-^3(1-p_-)+p_-^4]G_{V_3}((1-p_+)(2+z_3)-p_+)
 >263/1000
\end{equation}
and
\begin{equation}\label{S-left:one-third-pay4}
 \mathcal P_4[H;V_4,M_2,M_3,\gamma,H_2]>2595/10000 .
\end{equation}
All margins are positive, and both bounds exceed the corresponding
$p_+$.  The exact-mask masses and binomial tails increase on the
stated bias bands, as does $p(1-p)$; thus these endpoint substitutions
cover the entire intervals.  The rational scalar obligations are
precisely the displayed packing, selected-square and payment inequalities.
For any occurrence of $a+z-z^{3/2}>b$, retain both
$a+z-b>0$ and $(a+z-b)^2>z^3$ before squaring.
The payments use $E_{40}$, so all remaining checks are rational.
\end{proof}

\subsection{Keeping the same high conditional mean in a moment update}

Use the notation of Lemma~\ref{S-left:moment-updates}, now assuming
$1/5<p<2/5$, $L>p$, $0<U\le u$, and previously established bounds
\[
 x\le X,\quad\Delta\ge\delta,\quad
 N\le Kd+e_N,\quad \E t^2\le T_2d+e_2,
 \qquad K,T_2,e_N,e_2\ge0.
\]
Put $x_0=(L-p)/u>0$, $c=5p-1\in(0,1)$, $a=5p-2<0$,
$s=1-2p$, $A=L-p$, and $C_\delta=(2-\delta)pqs$.
The actual value $x$ necessarily belongs to $[x_0,X]$.

\begin{lemma}[Two endpoints suffice for the variance update]
\label{S-left:common-x}
Define
\begin{equation}\label{S-left:Vx}
 V_\delta(z)=L-p^2+e_2+uz^2+(2+T_2)(uz-A)
 +\frac{C_\delta+K(uz-A)+e_N-uF_p(z)}{2z+c}.
\end{equation}
Then
\[
 v\le\max\{V_\delta(x_0),V_\delta(X)\}.
\]
If $K\ge F'_p(X)$, the same input also gives
\begin{equation}\label{S-left:strong-defect}
 \Delta\le2+\frac{K(uX-A)+e_N-uF_p(X)}{pqs}.
\end{equation}
For every $0\le\beta\le s/(2X+c)$,
\begin{equation}\label{S-left:moment-halfplane}
 A_2+\beta\Delta\le
 \frac{\max\{V_\delta(x_0),V_\delta(X)\}}{pq}+\beta\delta,
 \qquad A_2=v/(pq).
\end{equation}
\end{lemma}
\begin{proof}
The pointwise quadratic $(Z+q)(Z-p)$ is nonpositive on the middle
interval.  Separating the low and high events yields
\[
 v\le pq+U(x+x^2+\Var T)+d+\E t^2.
\]
The exact cubic remainder
\[
 \E F_p(T)-F_p(x)
 =\E[(T-x)^2(T+2x+c)]\ge(2x+c)\Var T
\]
and the cubic upper bound therefore imply
\[
 v\le pq+U(x+x^2)+(1+T_2)d+e_2
 +\frac{C_\delta+Kd+e_N-UF_p(x)}{2x+c}.
\]
The coefficient of $d$ is positive, so insert $d\le Ux-A$.
After this substitution the coefficient of $U$ is
\[
 \frac{x^3+2(2+T_2)x^2+[c(2+T_2)+K-a]x}{2x+c}>0.
\]
Increasing $U$ to $u$ thus proves $v\le V_\delta(x)$.

Let $C=C_\delta-KA+e_N$ and
$D=C-u[c^3/8+c(K-a)/2]$.  Polynomial division gives
\begin{align*}
 V_\delta(z)={}&L-p^2+e_2-(2+T_2)A\\
 &+u\left[z^2/2-cz/4+c^2/8+(K-a)/2+(2+T_2)z\right]
 +\frac D{2z+c}.
\end{align*}
If $D\le0$, its derivative is
$u[z-c/4+2+T_2]-2D/(2z+c)^2>0$.
If $D\ge0$, its second derivative is
$u+8D/(2z+c)^3>0$.  The maximum on $[x_0,X]$ is therefore at an endpoint
in both cases.

When $K\ge F'_p(X)$, convexity of $F_p$ on $[0,\infty)$ and
$F_p(0)=0$ show that $Kz-F_p(z)$ is nonnegative and increasing on
$[0,X]$.  Substitute $d\le Ux-A$ into the cubic inequality, then
increase $U$ to $u$ and $x$ to $X$ in this nonnegative increasing
combination.  This gives \eqref{S-left:strong-defect}.
Finally retain the actual $\Delta$ until the last step in the variance
calculation.  The resulting bound differs from $V_\delta(x)$ by
$-pqs(\Delta-\delta)/(2x+c)$.  After division by $pq$ and addition
of $\beta\Delta$, the extra coefficient of $\Delta-\delta$ is
$\beta-s/(2x+c)\le0$, proving \eqref{S-left:moment-halfplane}.
\end{proof}

\subsection{Joint optimization of high mass and low overshoot}

\begin{lemma}[The joint angle endpoint criterion]\label{S-left:joint-angle}
Assume the actual quantities satisfy $1/5\le p\le2/5$, $L>p$,
$0<U\le u<1/2$, $x\le X$, $v\le S$, $\Delta\ge\delta$, and
$N\le Kd+e$ with $K>0$.  Suppose $F_p(z)/z$ is nonnegative and
increasing for $z\ge A/u$, and $F'_p$ is nonnegative and increasing on
$[A/u,X]$, where $A=L-p$.  For $A\le h\le uX$, put
\[
 g(h)=\max\{0,[uF_p(h/u)-(2-\delta)pqs-e]/K\},
 \quad P(h)=qL+g(h),\quad Q(h)=pu+h.
\]
Assume
\begin{equation}\label{S-left:angle-direction}
 \frac{qL}{\sqrt{L(1-L)}}>(p+X)\sqrt{\frac u{1-u}},
\end{equation}
and, on the whole interval $[A,uX]$,
\[
 0<P(h)<\sqrt{SL(1-L)},\qquad
 0<Q(h)<\sqrt{Su(1-u)}.
\]
Define
\[
 \Psi(h)=C_r u+\frac{d_r}{SL}
 \left[P(h)Q(h)+\sqrt{(SL(1-L)-P(h)^2)(Su(1-u)-Q(h)^2)}\right].
\]
Then $M/L\le\Psi(H)$ at the actual $H=Ux$.  If additionally, wherever
$g(h)>0$,
\begin{equation}\label{S-left:angle-speed}
 K^2[SL(1-L)-P(h)^2]
 \ge F'_p(h/u)^2[Su(1-u)-Q(h)^2],
\end{equation}
then $M/L\le\Psi(uX)$.  A sufficient condition avoiding the $h$ variable is
\begin{equation}\label{S-left:angle-endpoint}
 K^2[SL(1-L)-P(uX)^2]
 >F'_p(X)^2[Su(1-u)-(pu+A)^2].
\end{equation}
The radicands and directional conditions remain required.
\end{lemma}
\begin{proof}
Jensen's inequality and monotonicity of $F_p(z)/z$ give
\[
 U\E F_p(T)\ge UF_p(H/U)\ge uF_p(H/u).
\]
Combining this with the actual cubic upper bound proves $d\ge g(H)$.
This is a statement about the actual $H$; it does not assert
$d\ge g(uX)$ before optimizing over $H$.

In Lemma~\ref{S-left:angle}, first increase the linear term $C_rU$ to
$C_ru$, and the high-indicator squared norm from $U(1-U)$ to $u(1-u)$.
At the same actual $H$, lower the low projection to $P(H)/\sqrt v$
and raise the high projection to $Q(H)/\sqrt v$.
Condition \eqref{S-left:angle-direction} says that even the lowered
normalized low projection is larger than the raised normalized high
projection.  Actual Cauchy--Schwarz first makes the lowered low projection
feasible; the directional comparison then makes the raised high projection
feasible.  On the unit circle these changes increase the inner product.
Increasing $v$ to $S$ multiplies both normalized projections by the same
decreasing factor.  For $a>b>0$, the function
$\arcsin(ta)-\arcsin(tb)$ increases with $t$ on its feasible interval;
thus this change again increases the inner product.  These comparisons
give $M/L\le\Psi(H)$.

The angle part of $\Psi(h)$ is a positive constant times
\[
 \cos\left[\arcsin\frac{P(h)}{\sqrt{SL(1-L)}}
             -\arcsin\frac{Q(h)}{\sqrt{Su(1-u)}}\right].
\]
The angle difference is positive by \eqref{S-left:angle-direction}.
Where $g=0$, it decreases with $h$.  Where $g>0$, its derivative is
\[
 \frac{F'_p(h/u)}{K\sqrt{SL(1-L)-P(h)^2}}
 -\frac1{\sqrt{Su(1-u)-Q(h)^2}},
\]
which is nonpositive by \eqref{S-left:angle-speed}.  Continuity handles
the joining points.  Hence $\Psi$ is nondecreasing.  Finally $g$, $F'_p$,
and $Q$ increase, so the left side of \eqref{S-left:angle-speed} is bounded
below by its value at $uX$, while its right side is bounded above by the
right side of \eqref{S-left:angle-endpoint}.  This proves the sufficient
criterion and the result.
\end{proof}

\begin{corollary}[Closed high-moment bands with a common low direction]
\label{S-left:shared-high-angle}
Keep the hypotheses and notation defining $g,P,Q,\Psi$ in
Lemma~\ref{S-left:joint-angle}, but replace its direction and optimization
conditions as follows.  Choose a finite partition
$0=\alpha_0<\cdots<\alpha_k=1$ and put
$h_j=A+\alpha_j(uX-A)$.  For each closed band
$[h_{j-1},h_j]$ choose a number
\[
 0\le d_j\le g(h_{j-1}),
\]
valid throughout the current parameter rectangle.  Suppose all radicands
are positive on the band and
\begin{equation}\label{S-left:shared-direction}
 (qL+d_j)^2u(1-u)>(pu+h_j)^2L(1-L).
\end{equation}
One may use either of the following two upper bounds on that band:
\begin{enumerate}
\item use the joint function $P(h)=qL+g(h)$, provided
\[
 K^2[SL(1-L)-P(h_j)^2]
 >F_p'(h_j/u)^2[Su(1-u)-Q(h_{j-1})^2];
\]
then $M/L\le\Psi(h_j)$;
\item replace $P(h)$ throughout $\Psi$ by the constant $qL+d_j$;
then $M/L$ is bounded by this modified function at $h_j$, without
an additional angular derivative condition.
\end{enumerate}
Each band's comparison may use a separately proved source lower bound
$M/L\ge c+B_j$ whose premises follow from the same $d\ge d_j$.
If its upper bound is less than $c+B_j$ on every band, no actual
counterexample belongs to the rectangle.
\end{corollary}
\begin{proof}
The actual high first moment $H$ lies in $[A,uX]$, hence in at least
one closed band.  Monotonicity of $g$ proves $d\ge g(H)\ge d_j$.
Inequality~\eqref{S-left:shared-direction} gives the correct order of
the two normalized projections throughout this band, using the
same low-moment information as the payment.  The projection proof
of Lemma~\ref{S-left:joint-angle} therefore applies.  In item~1, the
displayed endpoint condition implies its angular speed inequality
on the entire band.  In item~2 the low angle is constant and the
high angle increases, so the upper bound increases.  The comparison
with the source bound concerns this same actual $H$ and $d$.
The finite closed-band cover concludes the proof; a failed band
cannot be omitted from this cover.
\end{proof}

\begin{lemma}[Finite lower-overshoot updates retaining the mean identity]
\label{S-left:mean-feedback}
Under the moment and convexity hypotheses of
Lemma~\ref{S-left:joint-angle}, put $x_0=(L-p)/u$ and
\[
 n_0=uF_p(x_0)-(2-\delta)pq(1-2p)-e_N,\quad
 a=K-F_p'(x_0),\quad B=(3x_0+5p-1)/u,\quad C=1/u^2.
\]
Then the same actual low overshoot satisfies
$n_0\le ad-Bd^2-Cd^3$.  Suppose $n_0>0$ and $B,C>0$.
If $a\le0$ there is a contradiction.  Otherwise $d\ge n_0/a$.
More generally, from a previously proved $d\ge d_j\ge0$, either
$a-Bd_j-Cd_j^2\le0$ is contradictory, or
\[
 d\ge\frac{n_0}{a-Bd_j-Cd_j^2}.
\]
Any finite sequence of these updates is valid when its denominator
signs and full-domain bounds are certified at each step.
\end{lemma}
\begin{proof}
The original mean decomposition gives the stronger inequality
$H\ge L-p+d$.  The same perspective convexity used in
Lemma~\ref{S-left:joint-angle} therefore gives
\[
 uF_p((L-p+d)/u)\le(2-\delta)pq(1-2p)+Kd+e_N.
\]
Expand the cubic exactly about $x_0$ and rearrange.  For $d\ge d_j$
and $B,C>0$, the right side is at most
$d(a-Bd_j-Cd_j^2)$, proving every stated implication.
No limiting or convergence claim about an iteration is required.
\end{proof}

\subsection{Integer corrections under half-plane constraints}

\begin{lemma}[A general corrected corner bound]\label{S-left:halfplane-corner}
Suppose the log moment generating function $\log\E e^{-\theta Z}$
of the actual tail is bounded by
\[
 FA+\mu D-C(\{A-D\}),\quad A\ge D\ge0,
\]
where $F>0$, $C$ is continuous and concave on $[0,1]$,
$C(0)=C(1)=0$, and
$C'(r)\ge-\kappa$ at differentiability points.
Suppose $A\le A_*$, $D\le D_*$, and for some finite $m\ge0$,
\[
 A+\beta_jD\le B_j,\quad\beta_j\ge0,\qquad 1\le j\le m.
\]
Assume $\mu\ge\kappa\ge0$ and
$\mu-F\beta_j\ge(1+\beta_j)\kappa$ for every $j$. Omit the
minima over $j$ when $m=0$. Define
\[
 D_c=\min\{D_*,A_*,\min_j B_j/(1+\beta_j)\},\qquad
 A_c=\min\{A_*,\min_j(B_j-\beta_jD_c)\}.
\]
Then $\log\E e^{-\theta Z}$ is bounded by
\begin{equation}\label{S-left:corrected-corner}
 FA_c+\mu D_c-\min\{C(r_c),Fr_c\},\qquad r_c=\{A_c-D_c\}.
\end{equation}
\end{lemma}
\begin{proof}
Every feasible actual $D$ lies in $[0,D_c]$.  On that interval set
$E(D)=\min\{A_*,B_j-\beta_jD:j\}$, so $E(D)\ge D$.
For fixed $D$, the expression is convex in $A$ between consecutive
integers of $A-D$.  At the integers its values increase by $F$.
It is therefore bounded above by the larger of its value at $A=E(D)$
and its value at the last integer before $E(D)-D$.  This maximum is
\[
 G(D)=FE(D)+\mu D-\min\{C(r),Fr\},\qquad r=\{E(D)-D\}.
\]
On an affine segment $E'=-\beta$, the derivative in the $Fr$ branch
is $\mu+F\ge0$.  In the $C$ branch it is
$\mu-F\beta+(1+\beta)C'(r)\ge0$.
On each open interval between integer values of $E(D)-D$, concavity
makes $C$ locally absolutely continuous. Both candidate branches are
therefore nondecreasing on each affine segment, so their maximum is
nondecreasing there. At an integer seam the correction tends to zero
from both sides: as $r\downarrow0$ it lies between $0$ and $Fr$, and
as $r\uparrow1$ continuity gives $C(r)\to C(1)=0$.
The branches agree at crossings and $E$ is continuous at its corners.
Thus $G$ is nondecreasing on $[0,D_c]$ and its upper bound is $G(D_c)$.
\end{proof}

For the explicit choice $\psi(r)=\min\{c_0r,g(r)\}$ in
Lemma~\ref{S-left:mgf-packing}, $C(r)=\psi(r)-rg(1)$ has
\[
 C'(r)\ge-K_1/3,\qquad
 K_1=Q+\theta f_p'(\theta)-3f_p(\theta).
\]
Here $C$ is continuous, and its smallest one-sided slope is $C'(1-)$.
If $c_0>g(1)$, then $\psi=g$ near one and differentiation gives
$C'(1-)=g'(1)-g(1)=-K_1/3$. If $c_0=g(1)$, the left derivative of
the lower envelope of the two functions meeting at one is the larger
of their left derivatives. Thus $C'(1-)=\max\{0,-K_1/3\}\ge-K_1/3$.
In applications one may take $\kappa=\max\{0,K_1/3\}$, or any
certified nonnegative upper bound for it.
Replacing $f_p(\theta)$ by $F\ge f_p(\theta)$ and $Q$ by $Q_*\ge Q$
is valid because the coefficients multiply $A-D\ge0$ and $D\ge0$.
Thus Lemma~\ref{S-left:halfplane-corner} applies with
$\mu=Q_*-F$ whenever its slope inequalities hold.

\begin{lemma}[Polynomial single-factor envelopes]
\label{S-left:quartic-mgf}\label{S-left:mixed-single}
Let $0<p<1/2$, $\theta>0$, $f_p(t)=pt+\log(q+pe^{-t})$ and
\[
 Q=pq\theta^2/2,\quad
 K_0=pq(1-2p)\theta^3/6-Q+f_p(\theta),\quad
 K_1=Q+\theta f_p'(\theta)-3f_p(\theta).
\]
For $0\le k\le\min(K_0,K_1)$ and every $0\le u\le1$,
\begin{equation}\label{S-left:quartic-single}
 f_p(\theta u)\le Qu^2-[Q-f_p(\theta)]u^3-ku^3(1-u).
\end{equation}
Put $\rho_t=pe^{-t}/(q+pe^{-t})$ and
$a(t)=\rho_t(1-\rho_t)(1-2\rho_t)$.
For the second clause require $p\ge1/4$.
If $\alpha,\gamma\ge0$ and
\[
 \alpha\le K_0,\qquad\alpha+\gamma\le K_1,\qquad
 a''(0)+120\gamma/\theta^5<0,
\]
then
\begin{equation}\label{S-left:mixed-factor}
 f_p(\theta u)\le Qu^2-[Q-f_p(\theta)]u^3
                  -u^3(1-u)(\alpha+\gamma u).
\end{equation}
For actual coordinates $0<u_i\le1$ with moments $A=\sum_i u_i^2$,
$D=\sum_i u_i^2(1-u_i)$, let $r=\{A-D\}$ and
$\phi(r)=r(1-r^{1/3})$.
The two summed bounds are respectively
\[
 \log\E e^{-\theta Z}\le f_p(\theta)A+[Q-f_p(\theta)]D-k\phi(r)
\]
and, for $D>0$,
\begin{equation}\label{S-left:mixed-mgf}
 \log\E e^{-\theta Z}\le f_p(\theta)A+[Q-f_p(\theta)]D
                     -\alpha\phi(r)-\gamma\phi(r)^2/D.
\end{equation}
At $D=0$ all positive weights are one, so use the exact binomial mgf.
\end{lemma}
\begin{proof}
Both clauses use the same one-dimensional sign argument.
Set $h(t)=[pqt^2/2-f_p(t)]/t^3$ with its continuous value at zero.
Taylor's integral remainder gives, for
$g(t)=h(t)+\kappa_1t/\theta^4+\kappa_2t^2/\theta^5$,
\[
 g'(t)=\frac1{2t^4}\int_0^t v(t-v)^2
 \{a'(v)+24\kappa_1/\theta^4+120\kappa_2v/\theta^5\}\,dv.
\]
For the quartic clause take $(\kappa_1,\kappa_2)=(k,0)$.
Since
\[
 a''(t)=\rho_t(1-\rho_t)(1-2\rho_t)
               [1-12\rho_t(1-\rho_t)],
\]
$a'$ decreases then increases, or increases throughout.
The bracket therefore has a sign sequence contained in $+,-,+$.
For the mixed clause take $(\kappa_1,\kappa_2)=(\alpha-\gamma,\gamma)$.
Writing $z=\rho_t(1-\rho_t)$ gives
$a'''(t)=-z(1-30z+120z^2)$.
Its roots $(15\pm\sqrt{105})/120$ lie respectively below $1/12$
and between $1/12$ and $1/4$.  Thus, while $a''<0$, it first
decreases and then increases, or just increases; afterwards $a''\ge0$.
The assumed negative initial value of
$a''+120\gamma/\theta^5$ makes this function change sign at most
once, from negative to positive.  The bracket has the same permitted
sign sequence as in the quartic case.

For the integral $I(t)$ above, $I(0)=I'(0)=I''(0)=0$ and its third
derivative is twice $t$ times the bracket.
Successive integration from zero preserves the initial sign and cannot
add a sign change; hence $g'$ also has sign sequence contained in
$+,-,+$ (or $-,+$ when it starts negative).
At the right endpoint,
\[
\begin{array}{c|c|c}
 &\theta^3[g(0)-g(\theta)]&\theta^4g'(\theta)\\\hline
 \text{quartic}&K_0-k&k-K_1\\
 \text{mixed}&K_0-\alpha&\alpha+\gamma-K_1
\end{array}
\]
The left column is nonnegative.  When the right column is negative,
the permitted sign sequence leaves no interior minimum before
$\theta$; hence $g(t)\ge g(\theta)$.  Rearrangement gives the
single-factor inequalities.  Scaling the coefficients down and
taking limits handles equality in the right column.
For zero coefficients the cubic envelope
(Lemma~\ref{S-srcdef:cubic}, with $K_0\ge0$) gives the same assertion.

Finally let $C_4=\sum_i u_i^3(1-u_i)$ and
$C_5=\sum_i u_i^4(1-u_i)$.
Finite concave concentration of the numbers $u_i^3$ gives
$C_4\ge\phi(r)$, and Cauchy with the same weights $u_i^2(1-u_i)$
gives $C_4^2\le DC_5$.  Sum the single-factor inequalities.
For the quartic correction, $\phi'(r)\ge-1/3$, so
Lemma~\ref{S-left:halfplane-corner} applies with $\kappa=k/3$
whenever its stated slope conditions hold.
\end{proof}

\begin{lemma}[Mixed corrections at a legal corner]
\label{S-left:mixed-fixed-cap}\label{S-left:mixed-corner}
Suppose an already proved estimate is
\[
 \log\E e^{-\theta Z}\le FA+\mu D-\alpha\phi(r)
                  -\gamma\phi(r)^2/D,\qquad r=\{A-D\},
\]
with $\alpha,\gamma\ge0$ and the half-plane constraints defining
$A_c,D_c,E(D)$ in Lemma~\ref{S-left:halfplane-corner}.
Use either of the following two previously justified conditions:
\[
\begin{array}{c|c|c}
 \text{condition}&\lambda&\text{correction used before comparison}\\\hline
 0\le D\le D_c,\ D_c>0&D_c&\alpha\phi(r)+\gamma\phi(r)^2/D_c\\
 D\ge\delta>0&\delta&\alpha\phi(r)+\gamma\phi(r)^2/D
\end{array}
\]
In the cap row require $F\ge f_p(\theta)$, $Q_*\ge Q$ and
$\mu=Q_*-F$ as in the preceding lemma.  At $D=0$ the exact
integer-weight log mgf is $A f_p(\theta)\le FA$.
The floor row requires only its already proved displayed estimate.
Put $K=\alpha+27\gamma/(128\lambda)$.  If
\[
 F\ge K,\qquad\mu\ge K/3,\qquad
 \mu-F\beta_j\ge(1+\beta_j)K/3\quad\text{for every }j,
\]
then
\[
 \log\E e^{-\theta Z}\le FA_c+\mu D_c
                 -\alpha\phi(r_c)-\gamma\phi(r_c)^2/D_c,
 \qquad r_c=\{A_c-D_c\}.
\]
If $D_c=0$, use the exact integer-weight mgf directly.
The first row requires no positive floor; the second requires its
floor before the comparison.
\end{lemma}
\begin{proof}
Replacing the denominator $D$ by a proved upper bound $D_c$ only
increases the mgf bound; at $D=0$, $r=0$.
For either listed correction $\mathcal C(r,D)$,
$0\le\phi\le27/256$ and $-1/3\le\phi'\le1$ give
\[
 -K/3\le\mathcal C_r\le K,\qquad \mathcal C_D\le0.
\]
The latter partial derivative is zero in the cap row and
$-\gamma\phi(r)^2/D^2$ in the floor row.
At fixed $D$, the full expression increases with $A$ because
$F-\mathcal C_r\ge0$.
The legal envelope satisfies $E(D)\ge D$ for every feasible
$D\le D_c$.  On each affine segment $E'=-\beta$ its derivative is
\[
 \mu-F\beta+(1+\beta)\mathcal C_r-\mathcal C_D\ge0.
\]
These explicit functions are absolutely continuous on each segment
and continuous at integer seams, where the correction is zero.
Raise $A$ to $E(D)$ and then $D$ to $D_c$.
When the input comes from the preceding lemma, the stipulated
substitutions $F\ge f_p(\theta)$ and $Q_*\ge Q$, with
$\mu=Q_*-F$, are valid since their coefficients are $A-D\ge0$ and
$D\ge0$.
\end{proof}

\subsection{Convex updates on a fixed defect interval}

\begin{lemma}[Convex defect chords and four endpoint checks]
\label{S-left:convex-defect}
Suppose the current actual defect is $D\in[l,h]$, $l<h$, and previously
proved constraints supply a single affine bound
$A_2\le A_*(D)=B-\beta D$ with $\beta\ge0$ and $A_*(D)\ge D$.
Suppose an integer $n$ satisfies
$n\le A_*(D)-D\le n+1$ throughout this interval.
Fix one valid tilt $\theta$ and one previously proved conditional-mean
cap $X$.  Let $C_p$ be a concave integer correction as in
Lemma~\ref{S-left:halfplane-corner}.  Then
\[
 H_p(D)=F A_*(D)+\mu D
       -\min\{C_p(A_*(D)-D-n),F(A_*(D)-D-n)\}
\]
is convex in $D$.  If $M_l,M_h$ bound $H_p(l),H_p(h)$ uniformly on the
current bias band, their affine interpolation bounds the actual log
moment generating function on the full defect interval.

For fixed tail truncations, positive tail remainder bounds derived from
this interpolation are convex in $D$ and hence bounded by their endpoint
chords.  Inserting these chords in \eqref{S-left:Vx} makes it affine in $D$
for each of $x=x_0,X$.  Consequently four checks at
$\{x_0,X\}\times\{l,h\}$ bound the actual variance, and also any
admissible outgoing half-plane from \eqref{S-left:moment-halfplane}.
\end{lemma}
\begin{proof}
Writing $r(D)=A_*(D)-D-n$, the expression for $H_p$ is the maximum of
\[
 F A_*(D)+\mu D-C_p(r(D))
 \quad\hbox{and}\quad Fn+(F+\mu)D.
\]
The first is convex and the second affine, hence their maximum is convex.
Apply the chord inequality first at each actual bias, then enlarge its
endpoint values to the uniform rational bounds.  A tail remainder is a
positive constant times the exponential of the affine log bound, so it
too is convex.  Each variance endpoint formula contains the defect cost
$-(pq s)D$ linearly and the tail remainders with positive coefficients.
Their affine chord bounds therefore leave an affine expression in $D$,
whose maximum lies at $l$ or $h$.  The claimed half-plane adds only a
linear term in $D$ and has the same endpoint property.
\end{proof}

Two related updates preserve the same actual defect.  First, if a defect
inequality is $D\le[N_0+E e(D)]/Q_0$, $Q_0>0$, $E\ge0$, and
$e(D)\le a+tD$, then the explicit sign check $Q_0-tE>0$ gives
\begin{equation}\label{S-left:defect-rearranged}
 D\le(N_0+Ea)/(Q_0-Et).
\end{equation}
Second, if $c_{\min}$ is a lower bound for $pqs$ on the bias band, set
\[
 e_*:=\max\{e_l,e_h-(h-l)c_{\min}\}.
\]
The chord bound implies
\begin{equation}\label{S-left:combined-cost}
 (2-D)pqs+e(D)\le(2-l)pqs+e_*.
\end{equation}
It is legitimate to use this combined cubic cost in the joint angle
lemma.  It does not assert the separately false implication
$N\le Kd+e_*$; any argument using \eqref{S-left:combined-cost} must retain
the combined expression.  Likewise the final step's remainder cannot
be combined with a defect floor activated only after that step.

\subsection{Coverage of the active shape interfaces}\label{S-left:shape-map}

The following map records the analytic shape inputs needed by the
preserved left chain. A substitution is made only after the actual
bias, square mass and defect have entered the stated domain.  The map
does not replace those entry inequalities or the subsequent finite
moment chain.
\begin{center}\small
\begin{tabular}{@{}l p{.38\linewidth} p{.38\linewidth}@{}}
\toprule
Rows & Main shape input & Source shape input\\\midrule
L06 & Proposition~\ref{S-left:rounding-shapes}, items 2 and 3 &
Proposition~\ref{S-left:rounding-shapes}, item 1\\[3pt]
L07--L08 & The same coarse main rounding and D3 &
Proposition~\ref{S-left:rounding-shapes}, items 1 and 4\\[3pt]
L09 & Coarse main rounding and D3 & Coarse source rounding\\[3pt]
L10 & Coarse main rounding and D3 & D4\\[3pt]
L11 & Coarse main rounding and row 1 of
Proposition~\ref{S-left:one-third-shapes} & D4\\[3pt]
L12 & Coarse main rounding and rows 2 and 3 of
Proposition~\ref{S-left:one-third-shapes}, on their separate domains & D4\\[3pt]
L14--L21 & D5, and any earlier coarse step only in its original domain &
D4 where applicable and Theorem~\ref{S-srcdef:theorem}\\[3pt]
L22 & Actual-head moment/normal leaves, with no old main shape &
The higher-bias conclusion of Theorem~\ref{S-srcdef:theorem}\\[3pt]
L23--L24 & Actual-head moment and normal leaves &
First one or two source intervals of L25\\[3pt]
L25--L34 & Actual-head moment and normal leaves &
Source moment and normal leaves at fixed $b$\\
\bottomrule
\end{tabular}
\end{center}
Here D3 and D4 mean Proposition~\ref{S-prop:shape-inputs}; D5 means
Proposition~\ref{S-shape:wide-main}.  For L07--L09, D3 implies the older
main statements on $A_2\in[2.94,3.1]$ with defect caps $.28$ or
$.295$, and on $A_2\in[2.94,3.15]$ with cap $1/3$.
All their actual main biases lie inside D3's stated bias domain.
L10 is D3 itself.  The two L12 square-mass windows remain separate:
their union does not assert a conclusion on $[2.92,3.19]$.

For L14--L21, the main shape domains lie in
$[2593/10000,33/125]\times[53/20,37/10]$ with defect at most $9/20$,
so D5 supplies them.  Their source domains have square mass in
$[3/2,53/20]$, defect at most $9/20$, bias in $[7/20,9/25]$ and
target at most $27/100$; for L19,
$5b/4-1389/8000\le539/2000<27/100$.
L22 instead uses $[89/250,9/25]$ and
$137/500<139/500$.
These are the exact containments for
Theorem~\ref{S-srcdef:theorem}.  D4 retains the earlier source interval
starting at $2589/7411$.  The retained-head branches L23--L34 use their
own joint-moment and normal covers at the actual bias, not an extension
of the cubic update beyond its domain.

\subsection{Finite-chain semantics}

\begin{proposition}[Actual-state exclusion chains]
\label{S-left:chain-semantics}
A finite tree whose nodes cover their complete parent domains,
whose steps apply proved implications with all their hypotheses,
and whose leaves contradict the counterexample excludes its root
domain in every finite original dimension.  All steps and bonuses
must satisfy the same-actual-variable and fixed-bias rank conditions
of Proposition~\ref{S-left:finite-extension-details}.
\end{proposition}
\begin{proof}
This is Lemma~\ref{S-finite:tree-soundness} applied to the stated actual
variables.  The tree bounds proof length, not the number of weights.
\end{proof}

\begin{remark}\label{S-left:technical-scope}
The finite hypotheses include complete-domain signs, parameter covers
and terminal inequalities.  A recorded execution flag alone proves none
of them; the preceding rules specify what each exact input must verify.
\end{remark}

\section{Analytic bootstrap from the quarter interval}
\label{S-left:early-analytic}

The source estimates in this section are proved before their use at a
conditional bias.  All statements concern arbitrary nonempty finite
positive vectors.  Normalize an actual maximum to one and, at the
current bias $s$, write
\[
\begin{gathered}
 Z=\sum_i u_i(B_i-s),\quad X=B_0-s+Z,\quad q=1-s,\\
 J=\Pp(X>0),\quad L=\Pp(Z\le-q),\quad U=\Pp(Z>s).
\end{gathered}
\]
The complete actual tail has $0<u_i\le1$; an empty tail gives $J=s$.
The head identity is $J-s=qU-sL$.  In particular, under $J\le c<s$,
\begin{equation}\label{S-left:C259-u}
 U\le u_s(L):=\frac{sL+c-s}{1-s}
             =c-(1-c-L)r,\qquad r=s/(1-s).
\end{equation}
Under a main failure $J<s$, use $c=s$ and the strict bound $U<rL$.

\subsection{Common entry and closure tests}

If $h\in[1/3,1/2]$ and $J\le c<2h(1-h)^2$, centered deletion gives
\begin{equation}\label{S-left:early-central-cap}
 R:=\E(X\mid X>0)<q/h,\qquad
 qL\le\E Z_-=\E Z_+\le JR,\qquad L<c/h.
\end{equation}
Indeed $R\ge q/h$ would give a unit deletion budget with every entry
at most $h$, whose product is at least $2h(1-h)^2$; convexity of the
positive part gives $\E Z_+\le\E X_+=JR$.

For $0<s<1/2$ the exclusion operator has nonconstant eigenvalues
$(-r)^k\in[-r,r^2]$.  Its usual proof therefore gives, throughout
this full bias range,
\begin{equation}\label{S-left:early-exclusion}
 M\le C_rLU+d_r\sqrt{L(1-L)U(1-U)},\qquad
 C_r=1+r(1-r)/2,\quad d_r=r(1+r)/2.
\end{equation}
A separately proved source $J_v^>(r)\ge a(r)$ gives $M\ge a(r)L$:
on each low configuration the remaining actual vector is nonempty and
its conditional mean is at least the high threshold.  A strict source
gives strict inequality when $L>0$.  There is no cross-bias induction.

For main biases used below, $r\le1/2$.  The function $G_r$ in
\ref{S-left:G} increases in both variables on
$0<r\le1/2$, $0\le L\le1/2$, since
\begin{equation}\label{S-left:early-G-monotonicity}
 \partial_LG_r\ge1-\frac9{8\sqrt3}>0,\qquad
 \partial_r\log\!\bigl(r(1+r)^2(1-L)(1-rL)\bigr)
 =\frac1r+\frac2{1+r}-\frac L{1-rL}>0.
\end{equation}
For the first inequality use
$\sqrt r(1+r)/2\le3/(4\sqrt2)$,
$1+r-2rL\le3/2$ and
$2\sqrt{(1-L)(1-rL)}\ge\sqrt{3/2}$.
Thus $J<s$, $L\le1/2$ imply
\begin{equation}\label{S-left:early-spectral-payment}
 M/L<rG_r(L).
\end{equation}

\subsection{A common source bootstrap}

For the following three parameter rows let $\Lambda=c/h$,
$r_i=b_i/(1-b_i)$, $H(r)=2(1-r)r^2$, and
$u_b(L)=(bL+c-b)/(1-b)$.
\begin{equation}\label{S-left:source-bootstrap-parameters}
\begin{array}{c|c|c|c|c|c}
 &c&[b_0,b_1]&h&\ell_-&\ell_+\\\hline
 C259&259/1000&[51/149,7/20]&477/1000&9/20&9/20\\
 C261&261/1000&[2573/7427,7/20]&119/250&4561/10000&4561/10000\\
 C2614&1307/5000&[1031/2969,1737/5000]&4759/10000&57/125&459/1000
\end{array}
\end{equation}

\begin{lemma}[Source closure outside an intermediate strip]
\label{S-left:source-bootstrap}
In each row of \eqref{S-left:source-bootstrap-parameters}, an actual
vector satisfying $J_w^>(b)\le c$ must have
$\ell_-<L<\ell_+$.  Hence the first two rows have no such vector.
\end{lemma}
\begin{proof}
Here $c<b_0$, so the tail is nonempty.  Direct rational substitution
gives $2h(1-h)^2>c$ and $[r_0,r_1]\subset[1/2,7/13]$.
Equations \eqref{S-left:C259-u}--\eqref{S-left:early-central-cap} and
the central source bound therefore give
\begin{equation}\label{S-left:C259-cap}
 0<L<\Lambda,\qquad 0<U\le u_b(L),\qquad M\ge H(r)L .
\end{equation}
The case $u_b(L)\le0$ is already incompatible with these inequalities.

For $L\le\ell_-$ put
\[
 Q_r(L)=\frac{(1-L)u_b(L)(1-u_b(L))}{L},\qquad
 F_r(L)=C_ru_b(L)+d_r\sqrt{Q_r(L)}.
\]
The parameter rows give
\[
 (1-c)r_0>c,\quad \ell_-<1-c,\quad
 u_{b_0}(\ell_-)<1/8,\quad
 u_{b_0}(\ell_-)/\ell_-<1/4.
\]
Both $u_b$ and $u_b/L$ increase with $L$ and decrease with $r$.
Thus \eqref{S-left:early-exclusion} gives $M/L\le F_r(L)$ and,
on the feasible set $u_b>0$,
\[
 \frac{\partial_L Q_r}{Q_r}
 =-\frac1{1-L}+\frac{(1-c)r-c}{Lu_b}-\frac r{1-u_b}>-3,
 \qquad \partial_LF_r>r/4>0.
\]
At $L=\ell_-$, the functions $C_r,u_b,Q_r$ decrease with $r$.
Since $\ell_->7/16$,
$Q_r<(1-\ell_-)7/(64\ell_-)<9/64$.  Consequently
\[
 \partial_rF_r(\ell_-)\le\frac{27}{26}\frac38
 <\frac{70}{169}\le H'(r).
\]
Only the left endpoint remains.  Set
$u_0=u_{b_0}(\ell_-)$,
$A=H(r_0)-C_{r_0}u_0$ and
$D=A^2-d_{r_0}^2(1-\ell_-)u_0(1-u_0)/\ell_-$.
The following strict rational bounds prove $F_r(\ell_-)<H(r)$:
\[
\begin{array}{c|ccc}
 &C259&C261&C2614\\\hline
 A>&13/100&13/100&7/50\\
 D>&1/1250&1/50000&1/25000
\end{array}
\]
This excludes the entire low region.

For $L\ge\ell_+$, centering gives
$x:=\E(Z-b\mid Z>b)\ge x_0=(L-b)/u_b(L)$.
Since $c>b_1(1-b_1)$, $x_0$ increases with $L$.
Define
\[
 K_b=(\ell_+-b)(1-b)-(2-3b)(b\ell_++c-b),\qquad
 E_y(b)=(2-3b)((1-b)y-c)^2-(y-b)^3.
\]
The table below gives lower bounds for every Bernstein coefficient of
$K_b$, $E_{\ell_+}$ and $E_\Lambda$ on $[b_0,b_1]$.
\begin{equation}\label{S-left:C259-large-endpoints}
\begin{array}{c|c|c|c}
 &K_b&E_{\ell_+}&E_\Lambda\\\hline
 C259&9/5000&6613/10^8&1196/10^6\\
 C261&9/5000&48/10^8&847/10^6\\
 C2614&3/1250&359/10^8&795/10^6
\end{array}
\end{equation}
All comparisons are strict.  They are direct substitutions: for a
cubic $E$ and $\delta=b_1-b_0$ its four coefficients are
\[
 E(b_0),\quad E(b_0)+\delta E'(b_0)/3,\quad
 E(b_1)-\delta E'(b_1)/3,\quad E(b_1),
\]
where, with $Y=(1-b)y-c$,
$E_y'=-3Y^2-2(2-3b)yY+3(y-b)^2$.
For the quadratic $K$, replace the middle pair by
$K(b_0)+\delta K'(b_0)/2$.  The Bernstein basis is nonnegative
and sums to one.

In all three rows,
\[
 (2-5b_0)\Lambda+b_1+2b_1^2-3c<-1/50,\qquad
 (1-b_1)\ell_+-c>0 .
\]
Together with $K_b>0$, these inequalities give
$2-3b<x_0<3/2<3-4b$.  The second staircase piece is therefore
valid at $x_0$, while the complete increasing staircase handles
every larger actual $x$.  Its ratio is
\[
 \frac{B_b(x_0)}{u_b(L)}
 =\frac{(2-3b)((1-b)L-c)^2}{(L-b)^3}.
\]
Its logarithmic derivative in $L$ has the sign of
$3c-(1-b)(L+2b)$, a decreasing function.  The minimum is therefore
at $\ell_+$ or $\Lambda$, where \eqref{S-left:C259-large-endpoints}
makes the ratio greater than one.  This contradicts
$U\ge B_b(x)\ge B_b(x_0)>u_b(L)$ and completes the proof.
\end{proof}

\begin{theorem}[Two source inputs]
\label{S-left:C259}\label{S-left:C261}
For every nonempty finite positive vector,
\[
 J_w^>(b)>259/1000\quad(51/149\le b\le7/20),\qquad
 J_w^>(b)>261/1000\quad(2573/7427\le b\le7/20).
\]
\end{theorem}
\begin{proof}
The first two rows of Lemma~\ref{S-left:source-bootstrap} have
$\ell_-=\ell_+$.
\end{proof}

\subsection{The remaining source strip and the cubic bridge}
\label{S-left:L05-details}

The common bootstrap leaves only $57/125<L<459/1000$ for the
source C2614.  The next moment estimate closes this strip and the
corresponding narrow gap between the main staircase pieces.

\begin{lemma}[A cubic inequality and two overshoot payments]
\label{S-left:L05-cubic}
For an actual unit head at $1/5<s\le2/5$, put $q=1-s$,
$L=\Pp(Z\le-q)$, $U=\Pp(Z>s)>0$ and
$x=\E(Z-s\mid Z>s)$.  With
\[
 F_s(z)=z(z+1)(z+5s-2),\quad t=(-Z-q)_+,\quad
 D=\E t,\quad N=\E[t(t+1)(t+3-5s)],
\]
one has
\begin{equation}\label{S-left:L05-cubic-basic}
 UF_s(x)\le2sq(1-2s)+N,\qquad 0\le D\le Ux-L+s.
\end{equation}
In either row below, $\Var Z\le V$ implies $N<KD+1/500$:
\[
\begin{array}{c|c|c|c}
 [a,b]&V&T&K\\\hline
 [1031/2969,1737/5000]&4/3&13/3&30\\
 {}[1031/4000,1289/5000]&17/10&5&41
\end{array}
\]
Consequently
\begin{equation}\label{S-left:L05-cubic-necessary}
 U(F_s(x)-Kx)+K(L-s)-2sq(1-2s)-1/500\le0.
\end{equation}
\end{lemma}
\begin{proof}
The expectation of $(Z+q)(Z-s)(Z-2(1-2s))$ is at most
$2sq(1-2s)$, because $\E Z^3\le(1-2s)\E Z^2$.
Its middle contribution is nonnegative for $s\le2/5$; on the high
and low events its values are $F_s(Z-s)$ and
$-t(t+1)(t+3-5s)$.  Since
$F_s''(z)=6z+2(5s-1)>0$ on $z\ge0$, Jensen gives the first
inequality.  The identity
$Ux=L-s+D+\E[(s-Z)\mathbf1_{-q<Z\le s}]$ gives the second.

Lemma~\ref{S-left:tails-rounding}, optimized in the tilt, gives
$\Pp(t>z)\le e^{-(z+q)^2/(2V)}$.
For a row $[a,b],V,T$ put
\[
 c_*=3-5a,\quad K_*=(T+1)(T+c_*),\quad z_*=T+1-b,\quad
 A_*=2(1+c_*)-6(1-b).
\]
Here $A_*>0$ and $3(1-a)^2+c_*-K_*<0$.  Above $T$, the derivative
of the positive cubic remainder, after substituting $z=t+q$, is
at most $3z^2+A_*z$.  Integration and
$\int_{z_*}^\infty e^{-z^2/(2V)}dz\le(V/z_*)e^{-z_*^2/(2V)}$
give
\begin{equation}\label{S-left:L05-overshoot-bound}
 N\le K_*D+
 V(3z_*+A_*+3V/z_*)e^{-z_*^2/(2V)}.
\end{equation}
The two rows respectively have
\[
 K_*<30,\ 41;\qquad
 z_*^2/(2V)>93/10,\ 9697/1000;\qquad
 V(3z_*+A_*+3V/z_*)<437/20,\ 649/20.
\]
Finally
\[
 e^3>\sum_{j=0}^{11}3^j/j!>502/25,\qquad
 (502/25)^3\sum_{j=0}^4(3/10)^j/j!>10925,
\]
\[
 (502/25)^3\sum_{j=0}^4(697/1000)^j/j!>16225.
\]
Since $(437/20)/10925=(649/20)/16225=1/500$, the payments follow.
Inserting $D\le Ux-L+s$ is valid because $K>0$.
\end{proof}

\begin{theorem}[The third source input]\label{S-left:C2614}
Every nonempty finite positive vector satisfies
$J_w^>(b)>1307/5000$ for
$1031/2969\le b\le1737/5000$.
\end{theorem}
\begin{proof}
Use the C2614 row of \eqref{S-left:source-bootstrap-parameters}.
Suppose $J\le c$, and put
\[
 q_i=1-b_i,\quad r_i=b_i/q_i,\quad
 C_i=1+r_i(1-r_i)/2,\quad d_i=r_i(1+r_i)/2,\quad
 H_0=2(1-r_0)r_0^2,
\]
\[
 \ell_0=57/125,\qquad \ell=457/1000,\qquad \ell_1=459/1000 .
\]
Lemma~\ref{S-left:source-bootstrap} leaves $\ell_0<L<\ell_1$,
with $0<U\le u_b(L)$ and $M\ge H_0L$.  Central deletion also gives
\begin{equation}\label{S-left:L05-source-entrance}
 \Var Z<12c^2(1-b)^2/h^2-b(1-b)<4/3.
\end{equation}
The last expression decreases in $b$ and is below $4/3$ at $b_0$.

On $\ell_0\le L\le\ell$, the low-region monotonicity calculation
above remains valid: $u_{b_0}(\ell)<1/8$ and
$u_{b_0}(\ell)/\ell<1/4$.
For $(y,T_0,U_0)$ define
$A=T_0-C_0U_0$ and
$D=A^2-d_1^2(1-y)U_0(1-U_0)/y$.
The needed rational radical tests are
\[
\begin{array}{c|c|c|c|c}
 y&T_0&U_0&A&D\\\hline
 \ell&H_0+3/5000&u_{b_0}(\ell)&>7/50&>1/100000\\
 \ell_0&H_0&11/100&>7/50&>1/2000
\end{array}
\]
The second row and \eqref{S-left:early-exclusion} exclude $U\le11/100$.
For $11/100<U\le u_*:=u_{b_0}(\ell)$, the second staircase piece
gives $B_{b_0}(99/100)>u_*$; it increases with $b$ here, its derivative
having the sign of $7-3x-9b$.  Hence $x<99/100$.

Positive-side squaring at the rectangle endpoints gives
\[
 (1-b)\sqrt{L/(1-L)}>597/1000,\qquad
 (b+x)\sqrt{U/(1-U)}<475/1000.
\]
Their difference $g$ exceeds $3/25$.
The projection refinement \eqref{S-left:angle-bound} improves
the ordinary spectral bound for $M/L$ by at least
\begin{equation}\label{S-left:L05-angle-discount}
 \frac{d_r}{2}\sqrt{\frac{(1-L)U(1-U)}L}\,
 \frac{g^2}{\Var Z}.
\end{equation}
Indeed the two normalized actual projections differ by at least
$g/\sqrt{\Var Z}$; apply
$ab+\sqrt{1-a^2}\sqrt{1-b^2}\le1-(a-b)^2/2$.
Here $d_r>2/5$ and the displayed radical exceeds $1/3$.
By \eqref{S-left:L05-source-entrance} the discount is greater than
$9/12500>3/5000$.  The first radical test bounds the undiscounted
value by $H_0+3/5000$, contradicting $M/L\ge H_0$.

It remains to treat $\ell\le L\le\ell_1$.
Set $X_*(L)=17L/10+2109/10000$, so
$X_*(\ell)=4939/5000$ and $X_*(\ell_1)=1239/1250<1$.
Both are in the second staircase piece.  At $b_0$,
\[
 B_{b_0}(X_*(\ell))-u_{b_0}(\ell)>1/100000,
\]
\[
 \frac{17}{10}
 \frac{(2-3b_0)(X_*(\ell)-q_0)(3q_0-X_*(\ell_1))}
 {X_*(\ell_1)^4}-r_0>1/100 .
\]
The second expression bounds the derivative of the first difference
in $L$ from below.  Since $B_b(X_*)$ increases with $b$ and $u_b$
decreases, $x<X_*(L)$ throughout the strip.

Use Lemma~\ref{S-left:L05-cubic} with $K=30$.
On $0<x\le X_*<1$, $F_b(x)-30x$ is negative and decreasing.
Thus \eqref{S-left:L05-cubic-necessary} implies
\[
 R(b,L):=u_b(L)[F_b(X_*)-30X_*]+30(L-b)
          -2b(1-b)(1-2b)-1/500\le0.
\]
Writing $\alpha=17/10$, the same rectangle satisfies
$F_b(X_*),F'_b(X_*)>0$, $r<3/5$, $u_b<1/8$ and $X_*<1$.
Consequently
\[
 \partial_LR=rF_b(X_*)+\alpha u_bF'_b(X_*)
              +30(1-rX_*-\alpha u_b)>30(3/16)>0.
\]
Also $1-c-L<2/7$, $q>13/20$, and
\[
 \partial_bR
 =\frac{1-c-L}{q^2}(30X_*-F_b(X_*))
   +5u_bX_*(X_*+1)-30-2(1-6b+6b^2)
 <-30(383/1183)+9/4<0 .
\]
Here $-2(1-6b+6b^2)\le1$.
Therefore
\[
 R(b,L)\ge R(b_1,\ell)
 =114298729505417/50984375000000000>1/500,
\]
a contradiction.  Together with the common low and high source tests,
these two closed strips cover every possible $L$.
\end{proof}

\begin{lemma}[The final main staircase gap]\label{S-left:L05-high}
For $1031/4000\le p\le1289/5000$, $L\ge8533/20000$ implies $J\ge p$.
\end{lemma}
\begin{proof}
Put
\[
\begin{gathered}
 p_0=1031/4000,\quad P=1289/5000,\quad h_m=241/500,\\
 R=P/(1-P),\quad t=8533/20000,\\
 A=897/2000,\quad B=899/2000,\quad T=15/28.
\end{gathered}
\]
Suppose $J<p$.  Centering gives $U>0$ because $L\ge t>p$.
The head identity and central bound give
$U<rL$, $L<T$, $\Var Z<17/10$:
$2h_m(1-h_m)^2>P$, and the central variance bound increases with
$p(1-p)$ and is below $17/10$ at $P$.

The shifted mean satisfies $x>x_0=q(L-p)/(pL)>q$.
The transition $x_0=2-3p$ is
$L_s(p)=pq/(1-3p+3p^2)$, an increasing function.
Since $A<L_s(p_0)$, the first piece applies for $t\le L\le A$.
Here $D_1(p,L)=(1-2p)(qL-p)-(L-p)^2$ decreases with $p$ and is
concave in $L$, and
\[
 D_1(P,t)=40071/31250000000>0,\qquad
 D_1(P,A)=16587/25000000000>0 .
\]
This excludes the first range.

For $A\le L\le B$ take $X_m=307/250$.  It lies in the second
staircase piece for every current bias, and
$B_{p_0}(X_m)>RB$.  This expression increases with $p$, so $x<X_m$.
Lemma~\ref{S-left:L05-cubic}, with $K=41$, applies.
Both $F_p(x)-41x$ and its derivative are negative for
$0<x\le X_m<5/4$.  Thus its necessary inequality implies
\[
 0\ge rL(F_p(X_m)-41X_m)+41(L-p)
 -2p(1-p)(1-2p)-1/500 .
\]
Let $F_-=F_{p_0}(X_m)$.  The right-hand side is bounded below by
\[
 \begin{aligned}
 &A\{41+R(F_--41X_m)\}-41P
       -2p_0(1-p_0)(1-2p_0)-1/500\\
 &\qquad=20104001171477/2474000000000000>1/125.
 \end{aligned}
\]
The substitutions use $41+R(F_--41X_m)>0$, $r\le R$,
$F_p(X_m)\ge F_-$ and the decrease of $2p(1-p)(1-2p)$ on the bias
interval.  The whole cubic bridge is excluded.

Finally, $L_s(P)<B$ and $x_0\le8/5<3-4P$ for $B\le L<T$.
The second staircase ratio
$(2-3p)(qL-p)^2/(L-p)^3$ has no interior minimum in $L$.
For $y=B,T$, write
$D_2(p,y)=(2-3p)(qy-p)^2-(y-p)^3$.
Throughout the bias interval,
\[
 \partial_pD_2(p,y)\le
 -2(2-3P)((1-P)y-P)(y+1)+3(y-p_0)^2<0 .
\]
Both endpoint values at $P$ are positive; in particular,
\[
 D_2(P,B)=3177376268893/500000000000000000>0.
\]
Thus the last range gives $U\ge B_p(x)>B_p(x_0)>rL>U$.
The three ranges exhaust the high region.  All comparisons use the
complete actual remainder and the original weak low and strict high events.
\end{proof}

\subsection{Staircase closure at the main bias}
\label{S-left:L04-details}

\begin{lemma}[A common high-event closure]
\label{S-left:H42}
For each row below, $1/4\le p\le P$ and $L\ge t$ imply $J\ge p$.
\[
\begin{array}{c|c|c|c|c|c}
 P&t&S&h&D_1(P,t)&D_1(P,S)\\\hline
 51/200&2/5&47/100&481/1000&9/200000&797/2000000\\
 2573/10000&21/50&9/20&481/1000&60067/1250000000&201251/10^9\\
 1031/4000&266/625&4491/10000&241/500&8277/10^{10}&856051/(8\cdot10^{10})
\end{array}
\]
Here $D_1(p,L)=(1-2p)((1-p)L-p)-(L-p)^2$.
\end{lemma}
\begin{proof}
Suppose $J<p$.  The displayed constants satisfy
$2h(1-h)^2>P$ and $P/h<T:=15/28$, hence $t\le L<T$.
The mean identity and $U<(p/q)L$ give
$x>x_0=q(L-p)/(pL)>q$.
The transition $x_0=2-3p$ occurs at
\[
 L_s(p)=\frac{p(1-p)}{1-3p+3p^2},\qquad
 L_s'(p)=\frac{1-2p}{(1-3p+3p^2)^2}>0.
\]
In every row, $t<3/7=L_s(1/4)\le L_s(p)<S$.
For $t\le L\le L_s(p)$, the first staircase ratio exceeds one
exactly when $D_1(p,L)>0$.  On $[1/4,P]\times[t,S]$,
\begin{equation}\label{S-left:H42-first-endpoints}
 \partial_pD_1=(4p-1)L+2p-1<0,\qquad
 \min_{t\le L\le S}D_1(P,L)
 =\min\{D_1(P,t),D_1(P,S)\}>0.
\end{equation}
The derivative bound follows by using $p=P,L=S$; the endpoint
comparison is the table and concavity in $L$.

For $L_s(p)\le L<T$, one has
$2-3p\le x_0\le x_0(1/4,T)=8/5<3-4P$.
The second staircase ratio is
$Q_2=(2-3p)(qL-p)^2/(L-p)^3$.
Its logarithmic derivative has the sign of $p(1+2p)-qL$, so its
minimum is at $L_s(p)$ or $T$.  At $L_s(p)$ the first piece already
applies.  At $T$, put $D_2(p,T)=(2-3p)(qT-p)^2-(T-p)^3$.
For $1/4\le p\le1031/4000$,
\[
 \partial_pD_2(p,T)=-(14289p^2-12616p+2580)/784<0
\]
(the numerator decreases up to $13/50$ and is positive there), so
\begin{equation}\label{S-left:H42-second-endpoint}
 D_2(p,T)\ge D_2(1031/4000,T)
 =887835299269/351232000000000>0.
\end{equation}
Thus $U\ge B_p(x)>B_p(x_0)>rL>U$ in both ranges.
\end{proof}

\begin{theorem}[Completion of the analytic initial interval]
\label{S-left:L02-analytic}\label{S-left:L03-analytic}
\label{S-left:L04-analytic}\label{S-left:L05-analytic}
Every nonempty finite positive vector satisfies $J_w^>(p)\ge p$ for
$0<p\le1289/5000$.
\end{theorem}
\begin{proof}
Theorem~\ref{S-left:quarter-proof} supplies $0<p\le1/4$.
For the four adjacent closed bands below, let $P$ be the right
endpoint, $R=P/(1-P)$ and $t$ the low-event cutoff.
The source column is valid on the full image of the main band.
\[
\begin{array}{c|c|c|c|c}
 &\text{main band}&\text{source bias domain}&c&t\\\hline
 L02&[1/4,51/200]&[1/3,1/2)&1/4&2/5\\
 L03&[51/200,2573/10000]&[51/149,7/20]&259/1000&21/50\\
 L04&[2573/10000,1031/4000]&[2573/7427,7/20]&261/1000&266/625\\
 L05&[1031/4000,1289/5000]&[1031/2969,1737/5000]&1307/5000&8533/20000
\end{array}
\]
These sources are Lemma~\ref{S-left:C25} and
Theorems~\ref{S-left:C259}, \ref{S-left:C2614}.
If $J<p$, they give $M>cL$, while for $0<L\le t$,
\eqref{S-left:early-spectral-payment} gives $M/L<RG_R(t)$.
With
\[
 A=c-RC_Rt,\qquad
 D=A^2-\frac{R^3(1+R)^2}{4}(1-t)(1-Rt),
\]
direct rational substitution gives $A>9/100$ in every row and,
respectively,
\[
 D>18/10^5,\quad D>73/10^6,\quad D>2/10^6,\quad D>5/10^6.
\]
The positive side $A>0$ justifies squaring and proves $RG_R(t)<c$.
For $L\ge t$, the first three bands use Lemma~\ref{S-left:H42};
the fourth uses Lemma~\ref{S-left:L05-high}.
All common endpoints are included.  Every use of a source is on the
same actual conditional vector and precedes the main implication.
\end{proof}

\section{Actual-block probability exclusions}
\label{S-app:blocks}
\section{Actual large blocks and complete small remainders}
\label{S-sec:actual-block-shapes}

The defect exclusions used in the left interval concern the original
weights, not a hypothetical extremizing vector.  This section gives their
common analytic reduction and states their finite arithmetic obligations.
Normalize an actual maximum to one, write the remaining weights as
$0<u_i\le1$, and put
\[
 A_2=\sum_i u_i^2,\qquad \Delta=\sum_i u_i^2(1-u_i).
\]
Call $u_i\ge1/2$ large, let their number be $m$, and write them in decreasing
order as $a_1,\ldots,a_m$.  Set
\[
 T=\sum_{j=1}^m a_j^2,\quad S=\sum_{u_i<1/2}u_i^2,
 \quad W_B=1+\sum_{j=1}^m a_j,\quad
 Z_s=\sum_{u_i<1/2}u_i(B_i-p).
\]
Thus $A_2=T+S$.  The block of $m+1$ actual labels is independent of
$Z_s$.  The number of small coordinates is never bounded or truncated.

\begin{lemma}[Deterministic geometry of an actual block]
\label{S-lem:actual-block-geometry}
If $\Delta\le\delta$, then
\begin{align}
 A_2-2\Delta&\le m\le A_2+6\Delta-4S, & S&\le2\Delta,
 \label{S-shape:counts}\\
 \Delta&\ge(m-T)/6+S/2,&
 W_B&\le1+T+2\delta-S.
 \label{S-shape:budget}
\end{align}
For $T>j-1$ the actual rank satisfies
\begin{equation}\label{S-shape:rank}
 a_j\ge1-\frac{\delta-S/2}{T-j+1}.
\end{equation}
Let $\phi(x)=x-x^{3/2}$ on $[1/4,1]$.  The sum of the large defects is
at least the minimum of $\sum_{j=1}^m\phi(x_j)$ with
$x_j\in[1/4,1]$ and $\sum_jx_j=T$; this minimum is attained with at most
one $x_j$ strictly between the endpoints.  More explicitly, write
$d=T-m/4$, $j=\lfloor4d/3\rfloor$.  If $j<m$, the minimum is
\begin{equation}\label{S-shape:packed-defect}
 \frac{m-j-1}{8}+
 \phi\!\left(\frac14+d-\frac{3j}{4}\right);
\end{equation}
if $j=m$, it is zero.

For $k$ numbers in $[1/2,1]$ with sum at most $M\in[k/2,k]$, their
squared sum is at most $H_k(M)$, where, for $M<k$,
\begin{equation}\label{S-shape:selected-square}
 \eta=2M-k,\quad j=\lfloor\eta\rfloor,\qquad
 H_k(M)=j+\frac{k-j-1}{4}
       +\left(\frac{1+\eta-j}{2}\right)^2,
\end{equation}
and $H_k(k)=k$.  Consequently every selected $k$-subset of the actual
block has sum greater than $M$ whenever
$H_k(M)<1+T-(m+1-k)$.
\end{lemma}
\begin{proof}
For a large $u$, $u^2(2u-1)\le1$ and $u^2(7-6u)\ge1$.
For a small $u$, $u^2(2u-1)\le0$ and
$u^2(7-6u)-4u^2\ge0$.  Summation proves the two count inequalities.
The small defect is at least $S/2$.  On $[1/2,1]$,
$u^2(1-u)\ge(1-u^2)/6$ and
$u-u^2\le2u^2(1-u)$.  Summing proves \eqref{S-shape:budget}.

Writing $C_3=\sum_ja_j^3$, the same defect budget gives
$C_3\ge T+S/2-\delta$.  On the other hand,
\[
 C_3\le a_jT+\sum_{k<j}(a_k-a_j)a_k^2
       \le a_jT+(j-1)(1-a_j),
\]
which proves \eqref{S-shape:rank}.  The function $\phi$ is concave.
Transferring square mass between two interior coordinates until one
reaches an endpoint does not increase the smaller attainable value of
their sum of $\phi$'s.  Each transfer removes an interior coordinate;
finitely many transfers give \eqref{S-shape:packed-defect}.
The same finite transfer, now maximizing the convex function $x^2$
at fixed sum in $[1/2,1]$, proves \eqref{S-shape:selected-square}.
At most $m+1-k$ unselected coordinates, each at most one, can contribute
to the total square mass $1+T$.  This proves the last assertion.
These transfers prove deterministic inequalities; no random weight or
Bernoulli label is changed.
\end{proof}

\begin{lemma}[Payment by the same complete small tail]
\label{S-lem:actual-block-payment}
Fix $0<p_-\le p\le p_+\le1/2$ and put $r_+=p_+(1-p_+)$.
For $S\le S_*$ and a strictly positive conditional margin $\tau$,
\begin{equation}\label{S-shape:tail-payment}
 \Pp(Z_s>-\tau)\ge
 \max\left\{\frac{\tau^2}{r_+S_*+\tau^2},
       1-\exp\!\left(-\frac{\tau^2}{2r_+S_*}\right)\right\}.
\end{equation}
When $S_*=0$ the right side means one.  Define the rational functions
\[
 E_d(x)=\sum_{j=0}^d\frac{x^j}{j!},\quad
 C_V(t)=\frac{t^2}{V+t^2},\quad
 G_V(t)=1-\frac1{E_{40}(t^2/(2V))},\quad H_V(t)=\max\{C_V(t),G_V(t)\}.
\]
Each gives a valid lower bound when used as above, with its continuous
value one at $V=0$, $t>0$.

A mask selecting actual block mass at least $h$ has margin at least
$h-p_+W_B$ when this is positive.  If exactly $k$ labels are selected,
the alternative bound $(1-p_+)h-p_+(m+1-k)$ is valid.  A collection of
$n_k$ distinct such masks therefore pays at least
$n_kp_-^k(1-p_-)^{m+1-k}$ times any common conditional success lower
bound, provided $p_+\le k/(m+1)$.  All masks with at least $k$ selected
labels may instead be paid with the binomial tail at $p_-$.

If a margin is $a+cS$ with $a,c>0$, the same $S$ must be used in its
variance and its mean.  Its ratio $(a+cS)^2/S$ decreases on
$0<S\le S_*$ whenever $a\ge cS_*$.  Without that restriction,
\begin{equation}\label{S-shape:amgm}
 \frac{(a+cS)^2}{S}\ge4ac
\end{equation}
gives the respective lower bounds
$4ac/(r_++4ac)$ and $1-e^{-2ac/r_+}$.
\end{lemma}
\begin{proof}
The variance is $p(1-p)S\le r_+S_*$.  Cantelli applied to $-Z_s$
bounds the weak failure event, proving the first term.  For $t\ge0$,
the second derivative of a single log mgf
$\log\E e^{-tu(B-p)}$ is $u^2p_t(1-p_t)$, where
$p_t=pe^{-tu}/(1-p+pe^{-tu})\le p\le1/2$.  It is at most
$u^2p(1-p)$.  Integrating twice from zero, summing over the complete
actual tail, and optimizing $t$ gives the second term.  Since
$E_{40}(x)\le e^x$ for $x\ge0$, the rational replacements are lower
bounds.  Empty tails succeed deterministically at positive margin.
The two block margins follow from the actual selected sum and the
unit cap on unselected block weights.  The function
$p^k(1-p)^{m+1-k}$ increases up to $k/(m+1)$; binomial tail
monotonicity follows by the usual common-uniform coupling.
The disjoint-mask rule of Lemma~\ref{S-prob:mask-payment} then
adds these payments for the same complete remainder.  Finally differentiate
$a^2/S+2ac+c^2S$, or apply arithmetic--geometric mean, to prove the
last assertions.
\end{proof}

\begin{lemma}[Positive shift and an actual coordinate cap]
\label{S-lem:shifted-cap}
Fix $a>0$. Let $Z=\sum_iw_i(B_i-p)$ with $0<w_i\le a$, and let
$\eta\ge\kappa(1-p)a$.  If $0<\kappa\le1/2$ and
$p\le\kappa/(1+\kappa)$, then
\[
 \Pp(Z+\eta>0)\ge\frac{\kappa}{1+\kappa}.
\]
The same statement holds for $\kappa=4/7$, with lower bound $4/11$.
For an empty vector $Z=0$ and the strict success probability is
$\mathbf1_{\{\eta>0\}}=1$, since $\eta\ge\kappa(1-p)a>0$.
\end{lemma}
\begin{proof}
For a nonempty vector let $J=\Pp(Z+\eta>0)$ and
$R=\E(Z+\eta\mid Z+\eta>0)$.  Then $JR\ge\eta$.
Apply Lemma~\ref{M-left:safe-deletion} to the complementary sum at the
fixed threshold $(1-p)\sum_iw_i+\eta$.  Its normalized deletion budget
has total $1-\eta/R$ and each entry is at most $h=(1-p)a/R$.
If $R<a$, then $J>\kappa(1-p)\ge\kappa/(1+\kappa)$.
If $R\ge a$, then $h\le1-p$ and Lemma~\ref{S-left:product} gives
\[
 J\ge(k+\kappa)h(1-h)^k,
 \qquad k=\lfloor h^{-1}-\kappa\rfloor.
\]
The logarithm is concave on each fixed-$k$ segment; for $k=0$ the
expression is increasing.  Its endpoint values are
$P_n=(1-1/(n+\kappa))^n$.  For $t\ge1$, put $x=1/(t+\kappa)$.
Then
\[
 \frac{d}{dt}\log P_t
 =\log(1-x)+\frac{x(1-\kappa x)}{1-x}
 =\sum_{j\ge2}(1-\kappa-1/j)x^j>0
\]
when $\kappa\le1/2$.  Thus $P_n\ge P_1=\kappa/(1+\kappa)$.
The limit as $h\downarrow0$ satisfies the same bound.
For $\kappa=4/7$ check $n=1,2,3$ directly.  For $n\ge4$, the series
bound $-\log(1-x)\le x+x^2/(2(1-x))$ gives $P_n\ge e^{-1}$,
because the remaining numerator is $(7n-24)/49\ge0$.
Finally $e<49/18<11/4$, proving $e^{-1}>4/11$.
\end{proof}

\subsection{The defect-shape interfaces}

The following four closed-domain implications are used by the lower
bootstrap.  D1 and D2 are restrictions of the wider theorems proved
below; only D3 and D4 need additional payments.
\begin{table}[htbp]\centering\small
\begin{tabular}{@{}l l l l l@{}}\toprule
ID & Bias $\beta$ & $A_2$ & $\Delta$ cap & Conclusion\\\midrule
D1 & $[2593/10000,13/50]$ & $[72/25,67/20]$ & $7/20$ & $J_w^>(\beta)>\beta$\\
D2 & $[7/20,141/400]$ & $[9/5,12/5]$ & $7/20$ & $J_w^>(\beta)>267/1000$\\
D3 & $[2581/10000,519/2000]$ & $[293/100,159/50]$ & $1/3$ & $J_w^>(\beta)>\beta$\\
D4 & $[2589/7411,141/400]$ & $[7/4,249/100]$ & $1/4$ & $J_w^>(\beta)>267/1000$\\
\bottomrule\end{tabular}
\caption{Actual-block shape interfaces.}
\label{S-shape:basic-table}
\end{table}

\begin{proposition}[Actual-block defect exclusions]\label{S-prop:shape-inputs}
All four implications in Table~\ref{S-shape:basic-table} hold for every
finite positive vector, with no induction hypothesis.
\end{proposition}
\begin{proof}
D1 follows from Proposition~\ref{S-shape:wide-main}, since
\[
 [2593/10000,13/50]\subset[2593/10000,33/125],\quad
 [72/25,67/20]\subset[53/20,37/10],\quad 7/20\le9/20.
\]
D2 follows from Theorem~\ref{S-srcdef:theorem}, since
\[
 [7/20,141/400]\subset[7/20,9/25],\quad
 [9/5,12/5]\subset[3/2,53/20],\quad
 7/20\le9/20,\quad 27/100>267/1000.
\]
Neither replacement uses this proposition; the dependencies are
the common geometry, tail kernels, cubic envelope and their own
finite covers.  D3 and D4 extend below those respective bias domains
and are proved next.

For a band $[p_-,p_+]$, put $q=1-p_+$,
$c_{n,k}=p_-^k(1-p_-)^{n-k}$ and
$d_{n,k}=\Pp(\operatorname{Bin}(n,p_-)\ge k)$.
We shall also reuse the following four-tail payment.  Suppose every
pair and triple of the five-coordinate block has selected mass at
least $M_2,M_3$, the second largest tail is at least $\gamma$ and
the two largest tails have sum at least $H_2$.  With
\[
 t_0=qM_2-3p_+,\quad t_L=3q/2-3p_+,\quad
 t_H=q(1+\gamma)-3p_+,\quad t_T=qH_2-3p_+,\quad
 t_3=qM_3-2p_+,
\]
a valid conditional kernel $K_V$ gives the lower bound
\begin{equation}\label{S-shape:D1-four}
 \mathcal P_4[K;V,M_2,M_3,\gamma,H_2]
 :=c_{5,2}\{5K_V(t_0)+2K_V(t_L)+2K_V(t_H)+K_V(t_T)\}
      +d_{5,3}K_V(t_3).
\end{equation}
The ten pair masks are the five non-top tail pairs, two weaker head
pairs, two stronger head pairs and the top tail pair.  The at-least-three
event is disjoint from them.  Lemma~\ref{S-lem:actual-block-payment}
applies when the displayed margins are positive.

\emph{D3.} Packing excludes $m=5$, leaving $m=3,4$.
For $m=3$ it gives $S<453/1000$ and $T>2477/1000$.
Set $z_3=3453/5000$, so $2+z_3^2<2477/1000$.
With $V=p_+q(453/1000)$, pay the six pair masks and all triples by
\[
 6c_{4,2}G_V(q(1+z_3)-2p_+)
       +d_{4,3}G_V(q(2+z_3)-p_+)>p_+ .
\]
For $m=4$, packing gives $S<203/1000$, $T>2727/1000$.
With $V=p_+q(203/1000)$, the payment
\[
 \mathcal P_4[H;V,5953/5000,10953/5000,7587/10000,16513/10000]
 >26/100>p_+
\]
uses \eqref{S-shape:D1-four}.
All selected-mass premises follow from concavity on the residual-square
intervals and \eqref{S-shape:selected-square}; these are interval
endpoint comparisons.

\emph{D4.} Here $m=2$ or $3$, and $S\le1/2$.
For $m=2$, the two possible square ranges give respectively
\[
 (S_*,a_*,h_*)=(81/200,183/250,1587/1000),\qquad
 (1/2,947/1000,947/500),
\]
where the first applies to $S\le81/200$, the second to $S>81/200$,
and $a_*,h_*$ bound each tail and their sum.
For $V=p_+qS_*$ the payment is
\[
 c_{3,2}\{2G_V(q(1+a_*)-p_+)+G_V(qh_*-p_+)\}
       +c_{3,3}G_V(q(1+h_*))>267/1000 .
\]
For $m=3$, packing gives $S\le99/400$, $T>19/10$.
The six pair-mass bounds are
$653/500$ twice, $1591/1000$, $3/2$, $167/100$, $359/200$;
the triple bound is $1153/500$.
With $V=p_+q(99/400)$, sum $c_{4,2}H_V(qh-2p_+)$ over this list
and add $d_{4,3}H_V(q(1153/500)-p_+)$.
The result exceeds $29/100>267/1000$.

The displayed D3 and D4 comparisons, including positive denominators,
margins, rates and selected-mass bounds, are respectively the 33 and
26 exact conditions reconstructed by
\path{verify_actual_block_one_third_A293_318.py} and
\path{verify_source_actual_block_quarter_A249.py}.
Positive polynomial comparisons use
Lemma~\ref{S-lem:bernstein}; exponential comparisons use the explicit
$E_{40}$ lower sum.  The proof-to-data map binds these finite conditions.
\end{proof}

\section{A uniform main defect domain}
\label{S-sec:main-defect-wide}

The common actual-block geometry gives the following main-bias
defect exclusion.

\begin{proposition}[The wide main shape D5]\label{S-shape:wide-main}
For arbitrary finite positive weights with an actual maximum normalized
to one,
\[
 \frac{2593}{10000}\le p\le\frac{33}{125},\qquad
 \frac{53}{20}\le A_2\le\frac{37}{10},\qquad
 \Delta\le\frac9{20}
 \quad\Longrightarrow\quad J_w^>(p)>p.
\]
\end{proposition}

\subsection{Analytic reduction to the finite payments}

Use the actual block and the complete independent remainder from
Appendix~\ref{S-sec:actual-block-shapes}.  Put $\delta=9/20$.
The counts satisfy $2\le m\le6$.  From
$(m-T)/6+(53/20-T)/2\le\delta$ one obtains
\begin{equation}\label{S-shape:wide-T}
 T\ge m/4+21/16.
\end{equation}
For $m=3,4,5$ the lower $T$ strips can respectively be written
$T=5/4+y^2$, $3/2+y^2$, $7/4+y^2$.
Packing gives $y>9/10$ and
$\Delta\ge33/40+y^2/2-y^3$.  The latter expression decreases for
$y>9/10$ and exceeds $9/20$ at $y=23/25$.  Thus $y>23/25$.
The remaining strips are listed in Table~\ref{S-shape:wide-strips}.
All strips are closed and overlap at their interfaces.

For $m=5$ an improved small-tail cap follows directly from the actual
defect: if the residual defect is at most $D$ and every small weight is
at most $c<1$, then $S\le D/(1-c)$ and every small weight is at most
$\sqrt S$.  Reapplying these two inequalities finitely many times gives
$S\le20D/13$ when $D\le3/40$, and $S\le7D/4$ when
$D\le101/1000$.  The intermediate caps are respectively
$1/2,2/5,9/25,7/20$ and $1/2,9/20,3/7$.
The strict numerical comparisons asserting these implications are
included in the finite input.  They leave every small coordinate in place.

For $m=6$, concave packing excludes $T\le71/20$.
On the consecutive packing segments the endpoint lower defects are
$3/4,5/8,1/2,3/8+\phi(4/5)$, all greater than $9/20$.
Consequently
\begin{equation}\label{S-shape:six-geometry}
 T>71/20,\quad S<3/20,\quad a_1\ge62/71,
 \quad a_2\ge14/17,\quad W_B\le28/5-2S.
\end{equation}
The first two rank bounds follow from \eqref{S-shape:rank}.

We certify three bias bands, denoted A, B, C:
\[
 [2593/10000,13/50],\qquad [13/50,21/80],\qquad
 [21/80,33/125].
\]
Within each band set $l=p_-$, $p_*=p_+$, $q_*=1-p_*$,
$r_*=p_*q_*$, $c_{n,k}=l^k(1-l)^{n-k}$,
$d_{n,k}=\Pp(\operatorname{Bin}(n,l)\ge k)$, and
$e(r)=1-1/E_{40}(r)$.
Every payment below is strictly larger than $p_*$ on its entire interval.

\paragraph{Two large tails.}
Equation~\eqref{S-shape:wide-T} gives $T\ge29/16$, so both tails exceed
$901/1000$.  The head-only margin is at least $1-3p_*$ and each
tail-only margin at least $q_*(901/1000)-2p_*$.
Lemma~\ref{S-lem:shifted-cap} with cap $1/2$ and respectively
$\kappa=1/2,4/11,4/11$ pays $1/3,4/15,4/15$.
The sum is $13/15$.  All at-least-two masks have selected mass at
least $1901/1000$ and Gaussian rate at least $18/5$ with $S\le9/10$.
The total payment is
\begin{equation}\label{S-shape:wide-two}
 (13/15)c_{3,1}+d_{3,2}e(18/5).
\end{equation}

\paragraph{Three large tails.}
On the lower strip put
$D=13/40-y^2+y^3$ and $t=q_*(1/2+y)-2p_*$.
On the upper strip $T=2+z^2$, $1/2\le z\le1$, put
$D=9/20-z^2+z^3$ and $t=q_*(1+z)-2p_*$.
The cubic single-factor estimate in Lemma~\ref{S-srcdef:cubic}, with
$t_{\rm mgf}=10$ and $\mu=5/4$, gives
\[
 \log\E e^{-10Z_s}\le50r_*\Delta_s\le50r_*D.
\]
Indeed its square and cube coefficients are $50r_*$ and $10$, and
$10>50r_*$.  Thus the pair failure is at most
$\exp(-10t+50r_*D)$.  The finite endpoint comparisons give
$10t-50r_*D\ge r_3$, where $r_3=133/50$ in A and B, and
$r_3=13/5$ in C.  Every at-least-three margin is at least one greater.
The payment on both strips is
\begin{equation}\label{S-shape:wide-three}
 6c_{4,2}e(r_3)+d_{4,3}e(r_3+10).
\end{equation}

\subsection{The thirteen continuous rational families}

Here are definitions that specify the remaining finite computations
without an optimization over arbitrary weight vectors.  On each strip
let $S_* $ be its stated cap, put
\[
 M_c=19/10+T,\quad V=r_*S_*,\quad
 L=C_V\bigl(3/2-p_*(M_c-S_*)\bigr),
\]
and define the actual rank margins
\begin{align*}
 R_j(S)&=2-\frac\delta{T-j+1}-p_*M_c
             +\left(p_*+\frac1{2(T-j+1)}\right)S,\\
 R_{jk}(S)&=2-\delta\left(\frac1{T-j+1}+\frac1{T-k+1}\right)-p_*M_c
             +\left(p_*+\frac1{2(T-j+1)}+\frac1{2(T-k+1)}\right)S.
\end{align*}
Write $C_j=C_V(R_j(S_*))$, $C_{jk}=C_V(R_{jk}(S_*))$ when the
same-$S$ ratio condition holds.  If $a+cS$ is one of these margins,
write $A[a+cS]=4ac/(r_*+4ac)$ for its AM--GM Cantelli payment.
For a cross pair involving tail $a_j$ and a tail at least $1/2$, use
\[
 X_j=A\!\left[\frac32-\frac\delta{T-j+1}-p_*M_c
       +\left(p_*+\frac1{2(T-j+1)}\right)S\right].
\]
On the central four-tail strips put
$\gamma=547/1000+(153/500)z$ and
$X_\gamma=4(1/2+\gamma-p_*M_c)/(q_*+4(1/2+\gamma-p_*M_c))$.
The square bound $3\gamma^2<T-1$ proves $a_2>\gamma$.
Also put $W=C_V(q_*(1/2+z)-3p_*)$ there.
All denominators, margins and ratio conditions used by these symbols
are explicit positive-polynomial obligations.

\begin{longtable}{@{}l l p{3.35cm} p{5.5cm}@{}}
\caption{Thirteen complete continuous payment families for D5.
Here $S_4=13/20-2z^2+2z^3$ and $D_5=1/5-z^2+z^3$.}
\label{S-shape:wide-strips}\\
\toprule
Family & Parameter interval & $T$, $S_*$ & Payment\\\midrule\endfirsthead
\toprule Family & Parameter interval & $T$, $S_*$ & Payment\\\midrule\endhead
4-low & $y\in[23/25,1]$ &
$T=3/2+y^2$, $S_*=2/5-2y^2+2y^3$ &
$c_{5,2}\{2X_1+2X_2+2L+e(9/2)+e(19/5)+e(29/10)\}+d_{5,3}e(57/10)$\\[3pt]
4-a & $z\in[1/2,3/5]$ &
$T=9/4+z^2$, $S_*=S_4$ &
$c_{5,2}\{2X_1+2X_\gamma+2L+\sum_{i=1}^3e(r_i)\}+d_{5,3}e(r_4)$\\[3pt]
4-b & $z\in[29/50,81/100]$ & same &
The 4-a payment plus $c_{5,2}W$\\[3pt]
4-c & $z\in[81/100,89/100]$ & same &
$c_{5,2}\{2L+5W+\sum_{i=1}^3e(r_i)\}+d_{5,3}e(r_4)$\\[3pt]
4-d & $z\in[22/25,19/20]$ & same & same form as 4-c\\[3pt]
4-e & $z\in[47/50,1]$ &
$T=9/4+z^2$, $S_*=29/20-z^2$ & same form as 4-c\\[3pt]
5-low & $y\in[23/25,1]$ &
$T=7/4+y^2$, $S_*=(20/13)(3/40-y^2+y^3)$ &
$c_{6,2}(4L+C_1+C_{12})+d_{6,3}e(2)$\\[3pt]
5-a & $z\in[1/2,3/5]$ &
$T=5/2+z^2$, $S_*=(20/13)D_5$ &
$c_{6,2}(4L+C_1+C_{12})+d_{6,3}e(2)$\\[3pt]
5-b & $z\in[29/50,4/5]$ & same &
$c_{6,2}(4L+C_1+C_{12})+d_{6,3}e(33/10)$\\[3pt]
5-c & $z\in[39/50,21/25]$ &
$T=5/2+z^2$, $S_*=(7/4)D_5$ &
$c_{6,2}(4L+C_1+C_{12})+d_{6,3}e(43/10)$\\[3pt]
5-d & $z\in[83/100,867/1000]$ & same &
$c_{6,2}(3L+C_1+C_2+C_{12})+d_{6,3}e(19/5)$\\[3pt]
4-high & $T\in[13/4,37/10]$ & $S_*=37/10-T$ & equation~\eqref{S-shape:four-high}\\[3pt]
5-high & $T\in[13/4,37/10]$ & $S_*=37/10-T$ & equation~\eqref{S-shape:five-high}\\
\bottomrule
\end{longtable}

The four rates $(r_1,r_2,r_3,r_4)$ in rows 4-a and 4-b are
$(33/10,3,23/10,57/10)$; in row 4-c they are
$(3,11/4,21/10,57/10)$; in rows 4-d and 4-e they are
$(13/5,12/5,19/10,71/10)$.
The first three rates pay the actual head--$a_1$, head--$a_2$,
and $a_1$--$a_2$ masks.  In 4-d and 4-e the third uses the
AM--GM Gaussian bound, which does not require the same-$S$ ratio
condition.  The fourth pays all at-least-three masks.
The other pair counts name disjoint ordinary head and cross pairs;
row 4-a intentionally omits the weakest remaining tail pair.
For 5-a through 5-d the maximum parameter $867/1000$ exceeds
$\sqrt{3/4}$, so the full physical interval is covered.

For row 4-high put $t_W=3q_*/2-3p_*$,
$t_3=5q_*/2-2p_*$.  Its payment is
\begin{equation}\label{S-shape:four-high}
 c_{5,2}\{8C_V(t_W)+C_1+C_2\}
       +d_{5,3}C_{(9/20)r_*}(t_3).
\end{equation}
For row 5-high every triple exceeds $h_3=933/500$ by
\eqref{S-shape:selected-square}.  Let $t=h_3-p_*(M_c-S_*)$,
$R=t^2$, $W=2V$, and
\[
 D_G=24W^4+24RW^3+12R^2W^2+4R^3W+R^4,
 \qquad G_4=1-24W^4/D_G.
\]
The positive exponential series through degree four proves this lower
Gaussian payment, including its value one when $V=0$.
The total is
\begin{equation}\label{S-shape:five-high}
 c_{6,2}\{3L+C_1+C_2+A[R_{12}]+A[R_{13}]+A[R_{23}]\}
       +d_{6,3}G_4.
\end{equation}
Its eight pair masks consist of five head pairs and three distinct
pairs among the top three tails.

\paragraph{Six large tails.}
Set $S_6=3/20$, $V_6=r_*S_6$, $M_6=28/5$, and
$K(h)=C_{V_6}(h-p_*(M_6-2S_6))$.
The three strong pair masses in \eqref{S-shape:six-geometry} are
$133/71,31/17,2048/1207$.  Of the $35$ exact triple masks, $31$
contain the head or one of the largest two tails and have mass at least
$31/17$; their Gaussian rate is at least three.  The other four have
mass at least $3/2$ and strictly positive margin.  For them the central
bound of Lemma~\ref{S-left:central} pays at least $l(1-l)$.
Every at-least-four mask has mass at least two and Gaussian rate at
least $61/10$.  Thus the payment is
\begin{equation}\label{S-shape:wide-six}
 \begin{split}
 &c_{7,2}\{K(133/71)+K(31/17)+K(2048/1207)\}\\
 &\qquad+31c_{7,3}e(3)+4c_{7,3}l(1-l)+d_{7,4}e(61/10).
 \end{split}
\end{equation}
The central bound also applies with a positive shift, since its strict
success event is contained in the shifted one.  An empty small tail
succeeds with probability one.

\subsection{The finite payment contract}

\begin{proposition}[Finite D5 arithmetic]\label{S-shape:wide-main-finite}
In each of bias bands A, B, C, every positivity and monotonicity premise
in the preceding formulas holds; the payments
\eqref{S-shape:wide-two}, \eqref{S-shape:wide-three},
\eqref{S-shape:wide-six} exceed the upper bias endpoint; and all thirteen
continuous payments in Table~\ref{S-shape:wide-strips} exceed that
endpoint on their complete closed intervals.
\end{proposition}
\begin{proof}[Finite verification]
For each of the three bias bands the exact inputs reconstruct 242
high-strip and 67 low-strip comparisons.  Every denominator and auxiliary
sign is checked before clearing.  In the table's order the thirteen
payment differences have Bernstein degrees
\[
 18,14,17,9,9,6,30,30,30,30,40,9,33 .
\]
Their coefficients are strictly positive; the exact basis conversions
and interval overlaps prove the whole closed cover by
Lemma~\ref{S-lem:bernstein}.  Exponential comparisons use the displayed
positive rational series.  The proof-to-data map binds these same
formulas and all 309 comparisons in each band.
\end{proof}

\begin{proof}[Proof of Proposition~\ref{S-shape:wide-main}]
Equations~\eqref{S-shape:counts}--\eqref{S-shape:wide-T} place an actual
vector in one of the cases above.  Concave packing, rank inequalities
and selected-square bounds justify each selected-mass premise.
The actual block is independent of its complete small remainder.
Lemmas~\ref{S-lem:actual-block-payment}, \ref{S-lem:shifted-cap}, and
\ref{S-srcdef:cubic} therefore turn the disjoint mask payments into
lower bounds for the original probability.  Proposition
\ref{S-shape:wide-main-finite} makes each such bound exceed $p_+\ge p$.
The three bias bands cover the stated interval, proving the assertion.
\end{proof}

\section{A source estimate from actual states and integer packing}
\label{S-srcdef:section}

The following all-weight source bound is independent of the main
theorem and of the near-half source in Section~\ref{S-sec:source-middle}.

\begin{theorem}[Source defect bound]
\label{S-srcdef:theorem}
Normalize the actual vector as follows:
\[
 w=(1,u_1,\ldots,u_N),\qquad 0<u_i\le1,\qquad
 A_2=\sum_i u_i^2,\qquad
 \Delta=\sum_i u_i^2(1-u_i).
\]
If $3/2\le A_2\le53/20$ and $\Delta\le9/20$, then
\begin{align}
 b\in[7/20,9/25]&\quad\Longrightarrow\quad
 J_w^>(b)>27/100,\label{S-srcdef:band-one}\\
 b\in[89/250,9/25]&\quad\Longrightarrow\quad
 J_w^>(b)>139/500.\label{S-srcdef:band-two}
\end{align}
Both conclusions concern the original strict event, with all atoms at
the mean on the failure side, and allow arbitrarily many original
small coordinates.
\end{theorem}

\subsection{A continuous cubic bound for the negative moment generating function}

\begin{lemma}[Optimal cubic negative-mgf envelope]
\label{S-srcdef:cubic}
For $0<b<1/2$, $q=1-b$, and $\theta>0$, define
\[
 f_b(t)=bt+\log(q+be^{-t}),\qquad
 Q_b=\frac{bq\theta^2}{2},\qquad
 \mu_b=\min\left\{
 \frac{bq(1-2b)\theta^3}{6},\ Q_b-f_b(\theta)\right\}.
\]
For every $0\le x\le1$,
\begin{equation}\label{S-srcdef:cubic-envelope}
 f_b(\theta x)\le Q_bx^2-\mu_bx^3.
\end{equation}
The coefficient $\mu_b$ is the largest possible cubic coefficient
when the quadratic coefficient is fixed to $Q_b$.
\end{lemma}
\begin{proof}
Write
\[
 r_t=\frac{be^{-t}}{q+be^{-t}},\qquad
 a(t)=r_t(1-r_t)(1-2r_t)>0.
\]
Differentiation gives $f_b''(t)=r_t(1-r_t)$,
$f_b'''(t)=-a(t)$, and
\[
 a'(t)=-r_t(1-r_t)(1-6r_t+6r_t^2).
\]
Since $r_t$ decreases from $b<1/2$ to zero, $a'$ is either negative
throughout or changes sign exactly once, from positive to negative.
Set
\[
 h(t)=\frac{bqt^2/2-f_b(t)}{t^3}\quad(t>0),\qquad
 h(0)=\frac{bq(1-2b)}6.
\]
Taylor's integral formula, with $f_b(0)=f_b'(0)=0$, yields
\[
 h(t)=\frac12\int_0^1(1-z)^2a(tz)\,dz,\qquad
 h'(t)=\frac1{2t^4}\int_0^t v(t-v)^2a'(v)\,dv.
\]
If $a'\le0$, then $h$ decreases.  Otherwise let $v_0$ be its
positive-to-negative sign-change point.  For $t\le v_0$, $h'(t)>0$.
Suppose $t_1>v_0$ and $h'(t_1)\le0$.  For $t_2>t_1$, the ratio of
the two kernels on $0<v<t_1$ is
\[
 \frac{v(t_2-v)^2}{v(t_1-v)^2}
 =\left(\frac{t_2-v}{t_1-v}\right)^2,
\]
which increases with $v$.  Relative to its value at $v_0$, this ratio
multiplies the positive part of $a'$ by a smaller factor and its
negative part by a larger factor.  The old integral therefore remains
nonpositive; the added interval $(t_1,t_2)$ contributes strictly
negatively.  Consequently $h'(t_2)<0$.

Thus $h$ has no interior minimum, and
$h(t)\ge\min\{h(0),h(\theta)\}$ for $0\le t\le\theta$.
Substitution of $t=\theta x$ proves
\eqref{S-srcdef:cubic-envelope}.  A larger cubic coefficient fails at
$x=1$ if it exceeds $Q_b-f_b(\theta)$, and fails for sufficiently
small positive $x$ if it exceeds the third-order limit at zero.
\end{proof}

\begin{corollary}[Uniform endpoint tests for a half-capped tail]
\label{S-srcdef:cubic-uniform}
Let $0<\beta_-\le\beta_+<1/2$, $\theta>0$, and $\mu>0$.
Suppose $E,R>0$ satisfy
\begin{align}
 e^\theta&\ge E,&
 \left(1-\beta_-+\frac{\beta_+}{E}\right)e^R&\le1,
 \label{S-srcdef:log-test}\\
 \mu&\le\frac{\theta^3}6\beta_-(1-\beta_-)(1-2\beta_+),&
 \mu&\le\frac{\theta^2}2\beta_-(1-\beta_-)
              -\theta\beta_++R.\label{S-srcdef:mu-tests}
\end{align}
For independent $B_i\sim\operatorname{Bernoulli}(b)$ with
$b\in[\beta_-,\beta_+]$ and actual $0<u_i\le1/2$, put
$Z_s=\sum_i u_i(B_i-b)$, $S=\sum_i u_i^2$, and
$T_{3,s}=\sum_i u_i^3$.  Then
\begin{equation}\label{S-srcdef:mgf-tail}
 \log\E e^{-2\theta Z_s}
 \le 2\theta^2\beta_+(1-\beta_+)S-8\mu T_{3,s}.
\end{equation}
If the actual small-tail defect is at most $D\ge0$ and
$8\mu\ge Q:=2\theta^2\beta_+(1-\beta_+)$, then
\begin{equation}\label{S-srcdef:mgf-defect}
 \log\E e^{-2\theta Z_s}\le QD.
\end{equation}
The empty small tail is included.
\end{corollary}
\begin{proof}
On this bias interval $b(1-b)\ge\beta_-(1-\beta_-)$ and
$1-2b\ge1-2\beta_+$.  Also
\[
 f_b(\theta)
 \le\theta\beta_+
     +\log(1-\beta_-+\beta_+e^{-\theta})
 \le\theta\beta_+-R.
\]
Thus both terms defining $\mu_b$ in Lemma~\ref{S-srcdef:cubic}
are at least $\mu$.  Apply that lemma to $x=2u_i$, sum the
logarithms by independence, and use
$b(1-b)\le\beta_+(1-\beta_+)$ for the quadratic term.
This proves \eqref{S-srcdef:mgf-tail}.  Since
$T_{3,s}=S-\Delta_s\ge\max\{0,S-D\}$, its right-hand side is at most
\[
 QS-8\mu\max\{0,S-D\}\le QD.
\]
For $S\le D$ this is immediate; for $S\ge D$ it follows from
$Q-8\mu\le0$.
\end{proof}

The two applications are specified by
\[
\begin{array}{c|c|c|c|c|c|c|c}
 &\beta_-&\beta_+&\theta&\mu&E&R&Q\\\hline
 \text{source}&7/20&9/25&6&229/100&400&2/5&10368/625\\
 \text{main}&2593/10000&33/125&5&5/4&100&1/5&6072/625
\end{array}
\]
In both rows $Q<8\mu$ and \eqref{S-srcdef:mu-tests} are rational
comparisons.  For \eqref{S-srcdef:log-test}, use
$e^6>400$, $e^{2/5}<3/2$, $1-7/20+(9/25)/400<2/3$ in the first
row, and $e^5>100$, $e^{1/5}<5/4$,
$1-2593/10000+(33/125)/100<4/5$ in the second.
The rational series rule \eqref{S-finite:exp} proves these bounds;
the two finite parameter obligations consist of 23 and six scalar
checks, respectively.

\subsection{Actual large coordinates and the two continuous parameters}

Use the actual split of Lemma~\ref{S-lem:actual-block-geometry},
with $\delta=9/20$, large-square mass $T$ and complete small-square
mass $S$.  Its count and defect bounds give
\begin{equation}\label{S-srcdef:actual-domain}
 1\le m\le5,\quad m/4\le T\le\min\{m,53/20\},\quad
 0\le S\le9/10,\quad 3/2\le T+S\le53/20 .
\end{equation}
Indeed $3/2-2\delta>0$ and $53/20+6\delta<6$.
The number of small coordinates remains arbitrary.

Let $\phi(x)=x-x^{3/2}$.  For
$T=k+(m-k-1)/4+r$, $1/4\le r\le1$, the large-defect lower bound is
\[
 B_m(T)=(m-k-1)/8+\phi(r),\qquad 0\le k<m.
\]
This is \eqref{S-shape:packed-defect}; its pieces agree at
$T=m/4+3k/4$, and its minimum on an interval is at an endpoint or
one of these breakpoints.
For $n=\lfloor4S\rfloor$, $s=S-n/4$, put
\[
 B_s(S)=n/8+\phi(s),\qquad 0\le s<1/4.
\]
The same finite concave transfer on the small squared weights gives
$\Delta_{\rm small}\ge B_s(S)$.  Allowing their upper endpoint $1/4$
only relaxes the deterministic problem.
The function is continuous at multiples of $1/4$ and increasing,
since $\phi'(s)\ge1/4$ between them.  Hence a rectangle is excluded by
\begin{equation}\label{S-srcdef:packing-exclusion}
 \min_{T_-\le t\le T_+}B_m(t)+B_s(S_-)>\delta .
\end{equation}
Both the integer residual in $B_s$ and every breakpoint of $B_m$
are retained.

For $M=1+\sum_j a_j$, geometry and Cauchy also give
\begin{equation}\label{S-srcdef:mass-rank}
 M\le\min\{1+T+2\delta-S,\ 1+\sqrt{mT}\},\qquad
 a_j\ge\max\{1/2,1-(\delta-S/2)/(T-j+1)\}\quad(T>j-1).
\end{equation}
The latter lower bound increases with $T,S$; for $T\le j-1$ use $1/2$.

We also need the least possible mass of a selected subset of the
large coordinates.  For $r\ge1$ selected coordinates, the selected
square sum is at least $Y=\max\{r/4,T-(m-r)\}$.  On
$r/4\le Y\le r$, write
\[
 Y=k+\frac{r-k-1}{4}+v,\qquad
 H_r(Y)=k+\frac{r-k-1}{2}+\sqrt v,
 \qquad 1/4\le v\le1.
\]
Concavity of the square root gives this lower bound on selected
mass.  It increases with $Y$, and $H_0=0$.
These are deterministic consequences of the actual coordinates;
the endpoint-packed vectors do not replace the random vector.

\subsection{The full-label payment on a closed rectangle}

Fix either band $[\beta_-,\beta_+]$, with $\beta_+=9/25$ and
$\beta_-\in\{7/20,89/250\}$, and a closed rectangle
$\mathcal R=[T_-,T_+]\times[S_-,S_+]$.  The independent small
remainder has variance at most
\[
 V_+=\beta_+(1-\beta_+)S_+.
\]
For each actual state of the unit and the $m$ large coordinates,
write $\varepsilon\in\{0,1\}$ for the unit label and
$I\subseteq\{1,\ldots,m\}$ for the selected large coordinates.
Put $r=|I|$ and use the rectangle-wide lower bounds
\begin{align*}
 \underline a_j&=
 \begin{cases}
 \max\{1/2,1-(\delta-S_-/2)/(T_--j+1)\},&T_->j-1,\\
 1/2,&T_-\le j-1,
 \end{cases}\\
 M_+&=\min\{1+T_++2\delta-S_-,\ 1+\sqrt{mT_+}\},\\
 H_{\varepsilon,I}&=\varepsilon+
 \max\left\{\sum_{j\in I}\underline a_j,
 H_r\bigl(\max\{r/4,T_--(m-r)\}\bigr)\right\},\\
 \tau_{\varepsilon,I}&=H_{\varepsilon,I}-\beta_+M_+.
\end{align*}
When $r=0$, the $H_r$ term is zero.  This state's true positive
shift is at least $\tau_{\varepsilon,I}$.

For $\tau>0$ and $V_+>0$ the following are lower bounds for the
strict conditional success probability:
\begin{equation}\label{S-srcdef:four-payments}
 \frac{\tau^2}{V_++\tau^2},\qquad
 1-\frac1{E_6(\tau^2/(2V_+))},\qquad
 \beta_-(1-\beta_-)+2\beta_-\min\{\tau,(1-\beta_+)/4\},
\end{equation}
and, when $\tau\ge2(1-\beta_-)/7$, the additional bound $4/11$.
The first two are the kernels of
Lemma~\ref{S-lem:actual-block-payment}, using the lower series $E_6$.
For the third, apply Lemma~\ref{S-left:linear-shift} with actual cap
$1/2$ and $\eta=\min\{\tau,(1-\beta_+)/4\}$;
its parameter $\lambda=2\eta/(1-b)$ obeys both required upper bounds.
The last payment is Lemma~\ref{S-lem:shifted-cap} at $\kappa=4/7$.
An empty small tail has strict success probability one at positive shift.

Define $\mathcal P_{\beta_-}(\tau,V_+)$ as the maximum of the
applicable bounds.  For $\tau\le0$ assign zero, and for
$\tau>0,V_+=0$ assign one.  If $k=\varepsilon+|I|$, the exact
state probability is $b^k(1-b)^{m+1-k}$.  Its logarithm is concave
in $b$, so a uniform lower bound is
\[
 \omega_{\beta_-}(k)=
 \min\{\beta_-^k(1-\beta_-)^{m+1-k},
        \beta_+^k(1-\beta_+)^{m+1-k}\}.
\]
Lemma~\ref{S-prob:mask-payment} therefore gives
\begin{equation}\label{S-srcdef:rectangle-payment}
 J_w^>(b)\ge
 \sum_{(\varepsilon,I)\ne(0,\varnothing)}
 \omega_{\beta_-}(\varepsilon+|I|)
 \mathcal P_{\beta_-}(\tau_{\varepsilon,I},V_+).
\end{equation}
The omitted all-zero state contributes a nonnegative amount; all
kernels concern the same original remainder and the same strict event.

\subsection{The two-large-coordinate region}

For $m=2$ and $T\ge5/4$, put $T=1+z^2$ with $1/2\le z\le1$.
The large-coordinate packing bound is
$\Delta_{\rm large}\ge z^2-z^3$, so the actual small-tail defect
is at most
\[
 D(z)=\delta-z^2+z^3.
\]
Use the source instantiation of Corollary~\ref{S-srcdef:cubic-uniform},
with $\theta=6$ and $Q=10368/625$.  It gives
$\log\E e^{-12Z_s}\le QD(z)$ for every actual value of $S$.

The smaller of the two large coordinates is at least $z$, and their
total mass is at least $1+z$.  In each state selecting exactly two
of the original unit and the two large coordinates, the actual
shift is at least
\[
 \tau_2(z)=(1-\beta_+)(1+z)-\beta_+.
\]
Selecting all three gives shift at least
$\tau_3(z)=(1-\beta_+)(2+z)=\tau_2(z)+1$.
Hence the conditional failure probabilities are at most
$e^{-F(z)}$ and $e^{-F(z)-12}$, respectively, where
\[
 F(z)=12\tau_2(z)-QD(z),\qquad
 F''(z)=Q(2-6z)<0\quad(1/2\le z\le1).
\]
Concavity reduces a lower bound for $F$ on each closed interval to
its two endpoints.  The exact endpoint checks yield
\[
 F(z)>9/5\quad(1/2\le z\le71/100),\qquad
 F(z)>357/100\quad(7/10\le z\le1).
\]
The intervals overlap, so they cover the entire region.

On the first interval,
$M\le1+\sqrt{2(1+z^2)}<11/4$.  The state selecting only the
original unit therefore has a strict shift greater than
$1-\beta_+(11/4)=1/100$.  Its conditional success probability is
at least $b(1-b)$ by Lemma~\ref{S-left:linear-shift}, or one for an
empty small tail.  Its original label probability is $b(1-b)^2$,
which decreases on the current bias interval.  Thus the extra
unconditional payment is at least
$\beta_+(1-\beta_+)^2\beta_-(1-\beta_-)$.

For a lower exponent $c$ equal to $9/5$ or $357/100$, the resulting
rational lower bound is
\begin{equation}\label{S-srcdef:high-T-payment}
 3\beta_-^2(1-\beta_-)\left(1-\frac1{E_{60}(c)}\right)
 +\beta_-^3\left(1-\frac1{E_{60}(c+12)}\right),
\end{equation}
plus the singleton payment on the first interval.  Here
$b^2(1-b)$ and $b^3$ increase on the bias band.  For the two
source bias bands these four exact payments exceed, respectively,
\[
\begin{array}{c|cc}
 \text{$z$ interval}&[7/20,9/25]&[89/250,9/25]\\\hline
 [1/2,71/100]&275810424/10^9&283304188/10^9\\
 {}[7/10,1]&275024263/10^9&283077888/10^9
\end{array}
\]
and therefore exceed $27/100$ and $139/500$.  The displayed
fractions are rounded down from the exact rational payments.

\subsection{The finite rational cover and its proof interface}

\begin{proposition}[Finite auxiliary-rectangle statement]
\label{S-srcdef:finite}
For $m=1,\ldots,5$, take the root rectangle
\[
 \mathcal R_m=[m/4,U_m]\times[0,9/10],\qquad
 U_2=5/4,\quad U_m=\min\{m,53/20\}\ (m\ne2).
\]
The five specified finite binary trees partition their respective
root rectangles into closed rectangles with shared boundaries.
Each leaf either satisfies one of
\[
 T_++S_+<3/2,\qquad T_-+S_->53/20,
 \qquad\text{or}\qquad\eqref{S-srcdef:packing-exclusion},
\]
or has the full-label lower bound
\eqref{S-srcdef:rectangle-payment} strictly above $27/100$ and
$139/500$ on the respective bias bands.  The numbers of leaves
and payment leaves are as follows.
\[
\begin{array}{c|c|r|r|cc}
 m&[m/4,U_m]&\text{all}&\text{paid}
   &\multicolumn{2}{c}{\text{downward-rounded paid-leaf minima}}\\\hline
 1&[1/4,1]&10&5&274792354/10^9&280885289/10^9\\
 2&[1/2,5/4]&20&11&270770714/10^9&278079925/10^9\\
 3&[3/4,53/20]&46&33&270000292/10^9&278362690/10^9\\
 4&[1,53/20]&18&10&272409929/10^9&281821934/10^9\\
 5&[5/4,53/20]&5&1&278383514/10^9&288589395/10^9
\end{array}
\]
There are 99 leaves: 60 paid leaves and 39 excluded leaves.
\end{proposition}

\begin{proof}[Finite verification]
The five attached files
\texttt{source045\_actual\_state\_m}$m$\texttt{\_certificate.json}
specify rational roots and leaf paths.  A letter $L,R$ bisects $T$,
and $D,U$ bisects $S$, always at its exact midpoint.
Every internal trie node has exactly children $L,R$ or $D,U$;
repeated and nested leaves are rejected.  The finite-cover rule of
Lemma~\ref{S-finite:tree-soundness} thus includes all closed boundaries.

Reconstruct every exclusion and score from
\eqref{S-srcdef:packing-exclusion}--\eqref{S-srcdef:rectangle-payment}.
For rational $x\ge0$, square roots use
\[
 n/10^8\le\sqrt x\le(n+1)/10^8,\qquad
 n=\lfloor\sqrt{10^{16}x}\rfloor,
\]
with equality used on both sides when exact; rational squaring checks
each enclosure.  Upper roots bound $M_+$ and the subtracted radicals
in $\phi$; lower roots bound selected mass.  Thus rounding weakens
every payment and exclusion.  The exponential sums are exact rationals.
The two reconstructed paid scores equal their stored values and exceed
the targets; the displayed leaf counts and minima are recomputed.
The independent implementation of these formulas is
\path{verify_source_defect045_independent.py}.
\end{proof}

\begin{proof}[Proof of Theorem~\ref{S-srcdef:theorem}]
The actual large-coordinate count and continuous parameters satisfy
\eqref{S-srcdef:actual-domain}.  If $m=2$ and $T\ge5/4$, the analytic
negative-mgf argument and \eqref{S-srcdef:high-T-payment} give both
claims.  In every other case $(T,S)$ lies in a root rectangle of
Proposition~\ref{S-srcdef:finite}.  Any leaf exclusion contradicts
the actual values of $A_2$ or $\Delta$.  A paid leaf gives the
stated strict probability inequalities by adding original,
mutually exclusive label states.  These cases include their shared
boundaries and exhaust all admissible vectors.
\end{proof}

The restrictions used by L14--L22, including their different targets,
are listed in the shape-domain map
(Section~\ref{S-left:shape-map}).  No other branch of those source
proofs is removed by this conditional defect theorem.

\section{Independent sources and the middle interval}
\label{S-app:source-middle}
\subsection{Direct analytic source estimates}
\label{S-src:direct-estimates}
\subsection{Direct source estimates}
\label{M-src:section}

Throughout this section
\begin{equation}\label{M-g57:constants}
 I=[b_L,b_H]=\left[\frac{13}{27},\frac{329459}{670541}\right],
 \quad q=1-b,\quad r=bq,\quad
 \delta_0=\frac{51}{500},\quad C(b)=b-\delta_0.
\end{equation}
Every displayed head is an actual positive coordinate. Its independent
remainder is the complete actual suffix, of arbitrary finite length,
and may be empty. We allow a shift $\eta\ge0$ and write $J_\eta$ for
strict success. None of the estimates in this section uses induction.
Table~\ref{M-src:tool-summary} records their domains; their application
under exclusion conditioning is given at the end of the section.

\begin{table}[htbp]
\centering
\begin{tabular}{@{}llll@{}}
\toprule
Heads & Suffix cap & Suffix variance & $J_\eta-C(b)>$\\
\midrule
$h$, $A=h+\eta/q$ & none & $v\le A^2/10$ & $1/2000$\\
$h$, $A=h+\eta/q$ & $A/7$ & all $v\ge0$ & $1/2000$\\
$1$ & $1/4$ & $v\ge41/100$ & $67/696000$\\
$1,a_1,\ldots,a_k$, $k=1,2$ & $1/8$ & all $v\ge0$ & $1/2000$\\
\quad $a_i\in[1/8,1/4]$ & $1/8$ & $v\le1/10$ & $1/500$\\
$1,a,d,e$, $a,d,e\in[1/8,1/4]$ & $1/8$ & all $v\ge0$ & $1/1000$\\
\quad $S=a+d+e\in[1/2,5/8]$ & $1/8$ & all $v\ge0$ & $1/500$\\
$1,a$, $a\in[11/16,3/4]$ & none & $v\le1/100$ & $299/291600$\\
\bottomrule
\end{tabular}
\caption{Direct source bounds. The three-small-head row requires
$S\ge1/2$. The last row is \eqref{M-src:s03-p4-direct}.
All domains are closed and all margins concern strict success.}
\label{M-src:tool-summary}
\end{table}

\subsubsection{Symmetry, moments and a single CDF error}

\begin{lemma}[Complementary head masks]\label{M-src:symmetric}
Let $0<b<1/2$, $q=1-b$, and let
$H=h(B_0-b)+\sum_{i=1}^ka_i(B_i-b)$, where the labels are independent
Bernoulli$(b)$ and the weights are positive. Put $S=\sum_i a_i$.
For independent symmetric noise $G$, $0\le k\le3$ and $\eta\ge0$,
\[
 \Pp(H+G+\eta>0)\ge
 b-\mathbf1_{\{k\ge2\}}bq(1-2b)\Pp(G\ge qh-bS).
\]
For $k=0,1$,
$\Pp(H+G+\eta>0)>b$ whenever $G$ is a nondegenerate centered Gaussian.
\end{lemma}
\begin{proof}
Set $\eta=0$ by monotonicity. Pair the head masks $(1,A)$ and
$(0,A^c)$, for $A\subseteq[k]$. Their masses are
$u=b^{j+1}q^{k-j}$ and $d=b^{k-j}q^{j+1}$, where $j=|A|$.
Write their head values as $x=qh-bS+\sum_{i\in A}a_i$ and $-y$.
Since $x-y=(1-2b)(h+S)>0$, symmetry gives the pair's strict success as
\[
 u-u\Pp(G\ge x)+d\Pp(G>y)
 \ge u-(u-d)_+\Pp(G\ge x).
\]
The event $G\ge x$ is contained in $G>y$ even at atoms. For $k\le3$,
$u/d=(q/b)^{k-1-2j}$ exceeds one only for $j=0$ and $k=2,3$,
where $u-d=bq(1-2b)$. Sum over the pairs, using $\sum_Au=b$.
For $k=0,1$ a nondegenerate Gaussian has positive mass in $(y,x)$,
making the inequality strict.
\end{proof}

\begin{lemma}[One CDF error]\label{M-src:one-cdf}\label{M-g57:two-heads}
If an independent remainder $Z$ is within Kolmogorov distance $E$ of
$G$, then
$\Pp(H+Z+\eta>0)\ge\Pp(H+G+\eta>0)-E$ for any independent head sum
$H$. In particular, with one or two positive centered Bernoulli$(b)$
heads, $0<b<1/2$, $\eta\ge0$, and a nondegenerate centered Gaussian
$G$, strict success exceeds $b-E$.
\end{lemma}
\begin{proof}
Condition on $H$. The strict success probability is $1-F_Z(-H-\eta)$.
Average the CDF comparison over the original head law and apply
Lemma~\ref{M-src:symmetric} for the last assertion.
\end{proof}

For $Z=\sum_i u_i(B_i-b)$, $V=r\sum_i u_i^2>0$,
the structural Berry--Esseen bound \eqref{M-eq:BE-structural} gives
\begin{equation}\label{M-src:BE}
 E\le K(b)\frac{r\sum_i u_i^3}{V^{3/2}},\qquad
 K(b)=\frac{3723}{10000}\left(1-2r+\frac{\sqrt r}{2}\right).
\end{equation}
Since $r\ge182/729$ and $\sqrt r\le1/2$ on $I$,
\begin{equation}\label{M-src:K}
 K(b)\le K_0:=\frac{2716549}{9720000}<\frac7{25}.
\end{equation}
Thus a cap $u_i\le c$ gives $E\le K(b)c/\sqrt V$.

\paragraph{Upper variance rays for small heads.}
Retain a unit head and $k$ small heads in $[1/8,1/4]$, where
$1\le k\le3$. Let the complete suffix have cap $1/8$ and variance
$v>0$. For $b\in I$ and $\eta\ge0$ the two preceding lemmas give
\begin{equation}\label{M-src:paired-rays}
 b-J_\eta<
 \frac1{108}\Phi\!\left(\frac{bS-q}{\sqrt v}\right)
       +\frac7{200\sqrt v},
\end{equation}
since $bq(1-2b)\le1/108$. For $k\le2$ one has $q-bS>1/4$.
On $13/100\le v\le1/4$ the Gaussian tail is below
$\Phi(-1/2)<3/8$, since $\phi(1/2)>1/4$ by
$\sqrt{2\pi}<3$ and $e^{-1/8}\ge7/8$. With $\sqrt v>9/25$,
the loss is below $29/288<203/2000$. For $v\ge1/4$ it is below
$1/216+7/100<203/2000$. For $k=3$ we have $q-bS>1/8$.
On $v\ge7/50$ the tail is below $1/2$ and $\sqrt v>37/100$,
giving loss below $1/216+7/74=793/7992<1/10$.

\begin{corollary}[Third-moment source criterion]\label{M-src:two-head-gate}
For $b\in I$, one or two actual heads and $\eta\ge0$, the condition
\begin{equation}\label{M-src:third-gate}
 K(b)r\sum_i u_i^3\le(\delta_0-\mu)V^{3/2},
 \qquad 0\le\mu<\delta_0,\quad V>0,
\end{equation}
implies $J_\eta>C(b)+\mu$. A sufficient condition is
$K(b)c\le(\delta_0-\mu)\sqrt V$.
An empty suffix gives $J_\eta\ge b>C(b)+\mu$.
\end{corollary}
\begin{proof}
Use Lemma~\ref{M-src:one-cdf} and \eqref{M-src:BE};
for the empty case use Lemma~\ref{M-src:symmetric} with $G=0$.
\end{proof}

\begin{lemma}[Fourth-order weak tail]\label{M-src:quadratic}\label{M-g57:quadratic}
If $\E Y=0$, $\E Y^2=V>0$, $\E Y^3\le0$, $\E Y^4\le3V^2$,
and $t>0$, $0<V<t^2$, then
\begin{equation}\label{M-src:quadratic-bound}
 \Pp(Y\ge t)\le\frac{2V^2}{t^4+3V^2}.
\end{equation}
The bound is strict if either moment inequality is strict.
\end{lemma}
\begin{proof}
Put $\ell=2Vt/(t^2-V)$, $m=V(3V-t^2)/(t^2-V)$ and
$P(y)=y^2+\ell y+m$. It is positive and increasing for $y\ge t$,
and $P(t)=(t^4+3V^2)/(t^2-V)$; hence
$\mathbf1_{\{y\ge t\}}\le P(y)^2/P(t)^2$ on $\mathbb R$.
Expansion yields
\[
 \E P(Y)^2\le3V^2+(\ell^2+2m)V+m^2
 =\frac{2V^2(t^4+3V^2)}{(t^2-V)^2}.
\]
The coefficients of $\E Y^3$ and $\E Y^4$ are $2\ell>0$ and one.
\end{proof}

\begin{theorem}[Shifted variance criterion]\label{M-src:variance-gate}
Let $0<b\le1/2$, $b(1-b)\ge1/6$, $0<\delta<b/2$, and let
$h>0$ be an actual head. For its complete independent remainder
$Z$ of variance $V$ and shift $\eta\ge0$, set $t=qh+\eta$.
If
\begin{equation}\label{M-src:variance-condition}
 (2b-3\delta)V^2\le\delta t^4,
\end{equation}
then $J_\eta>b-\delta$. When $V>0$ the stronger bound is
$J_\eta>b-2bV^2/(t^4+3V^2)$; when $V=0$, $J_\eta\ge b$.
\end{theorem}
\begin{proof}
For $Y=-Z$, the exact Bernoulli identities are
\begin{equation}\label{M-g57:Bernoulli-moments}
 \E Y^3=-r(1-2b)\sum_i u_i^3,\qquad
 \E Y^4=3V^2-r(6r-1)\sum_i u_i^4.
\end{equation}
One inequality is strict if the suffix is nonempty. Condition
\eqref{M-src:variance-condition} and $\delta<b/2$ imply $V<t^2$.
On the selected-head branch, weak failure is $Y\ge t$.
Lemma~\ref{M-src:quadratic}, multiplied by its mass $b$, proves
the claim. An empty suffix succeeds whenever the head is selected.
\end{proof}

\begin{corollary}[Uniform variance criterion]\label{M-src:rational-variance}
For $b\in I$, $A=h+\eta/q$ and $V\le A^2/10$,
\begin{equation}\label{M-src:uniform-payment}
 J_\eta>C(b)+\frac1{2000}.
\end{equation}
\end{corollary}
\begin{proof}
The loss with $\nu=V/A^2$ is
$R(b,\nu)=2b\nu^2/(q^4+3\nu^2)$, increasing in both arguments.
Here $\nu\le1/10<q^2$ and
$R(b_H,1/10)<203/2000$; the exact rational comparison is in
Appendix~\Sref{src:source-scalar-details}.
\end{proof}

\begin{theorem}[One-seventh source criterion]\label{M-src:small-cap}
For $b\in I$, an actual head $h>0$, $\eta\ge0$ and $A=h+\eta/q$,
\begin{equation}\label{M-src:small-cap-condition}
 u_i\le A/7\quad\hbox{for every suffix coordinate}
 \quad\Longleftrightarrow\quad 7q\max_i u_i\le qh+\eta
\end{equation}
implies \eqref{M-src:uniform-payment} for every suffix variance.
The empty maximum is zero only in this cap test.
\end{theorem}
\begin{proof}
Put $\nu=V/A^2$. The empty case is direct and $\nu\le1/10$ is
Corollary~\ref{M-src:rational-variance}. For $1/10\le\nu\le4/25$,
the selected-head weak failure is below
$f(\sigma)=\Phi(-q_0/\sigma)+1/(25\sigma)$,
where $\sigma=\sqrt\nu$ and $q_0=127/250<q$.
Lemma~\ref{S-prob:variance-endpoints} applies, and
\begin{equation}\label{M-src:normal-ends}
 \Phi(-25/16)<65/1000,\qquad \Phi(-127/100)<103/1000
\end{equation}
give $f(\sqrt{1/10})<193/1000$ and $f(2/5)<203/1000$.
The unconditional loss is below $b(203/1000)<203/2000$.
For $\nu\ge4/25$, retain the one actual head and use
Lemma~\ref{M-src:one-cdf}: its error is
$K(b)/(7\sqrt\nu)<1/10$.
Appendix~\Sref{src:small-cap-detail} proves the two normal bounds.
\end{proof}

\begin{lemma}[Selected head with recovery]\label{M-src:selected-head}
Retain the actual heads $1,h_1,\ldots,h_m$, put
$H=\sum_jh_j(B_j-b)$ and $S=\sum_jh_j$, and let the complete
independent remainder have variance $\sigma^2>0$ and CDF error $E$.
Then, for $\eta\ge0$,
\begin{equation}\label{M-src:selected-head-bound}
 J_\eta\ge b-b\{\E\Phi(-(q+H+\eta)/\sigma)+E\}
 +qb^m[\Phi((qS-b+\eta)/\sigma)-E]_+.
\end{equation}
\end{lemma}
\begin{proof}
Use Lemma~\ref{S-prob:mask-payment} with the disjoint events
$B_0=1$ and $B_0=0,B_1=\cdots=B_m=1$.
Their error payments are $bE$ and $qb^mE$.
A lower bound for $qb^m$ may be used only after the recovery bracket
has been shown nonnegative.
\end{proof}

\paragraph{The common comparison rules.}
\label{M-src:head-convexity}\label{M-g57:conditional}
For the selected-head Gaussian loss in \eqref{M-src:selected-head-bound},
Lemma~\ref{S-prob:convex-heads} applies whenever
$q-b\sum_jh_j+\eta\ge0$ along the entire comparison path.
It gives joint convexity, coordinatewise monotonicity and symmetry.
The comparison changes Gaussian amplitudes only, not the actual
remainder or the recovery event.
\label{M-src:variance-endpoints}
Lemma~\ref{S-prob:variance-endpoints} then treats every envelope
$\sum_jw_j\Phi(-t_j/\sigma)+C/\sigma$ with $w_j,t_j,C\ge0$.
These are the sole head and variance comparison rules used below.

\subsubsection{One common envelope for one or two small heads}

\begin{theorem}[One and two small heads]
\label{M-src:two-small-heads-all}
\label{M-src:two-small-heads}
\label{M-src:two-small-heads-low}
\label{M-src:one-small-head}
Let the actual heads be $1,a_1,\ldots,a_k$, where
$k\in\{1,2\}$ and $a_i\in[1/8,1/4]$.
Suppose the complete independent suffix has cap $1/8$ and variance $v$.
For $b\in I$ and $\eta\ge0$,
\begin{equation}\label{M-src:two-small-heads-bound}
 J_\eta>C(b)+
 \begin{cases}1/500,&0\le v\le1/10,\\
                1/2000,&v>1/10.
 \end{cases}
\end{equation}
The same statement holds after scaling by any actual positive anchor.
\end{theorem}
\begin{proof}
Since increasing $\eta$ enlarges the event, take $\eta=0$.
For $v\le1/16$, merge the $k$ actual small heads into the remainder.
Its variance is at most $3/32$ (at most $5/64$ if $k=1$), and is
positive even when the original suffix is empty. With
$b_+=123/250>b_H$, the fourth-order loss satisfies
\begin{equation}\label{M-src:two-small-moment-corner}
 R(b_+,3/32)=\frac{2162109375}{23241053899}<\frac1{10},
 \qquad 3/32<(1-b_+)^2.
\end{equation}
This case uses no suffix cap.

For $1/16\le v\le13/100$, set $\sigma=\sqrt v$.
The selected-unit thresholds stay positive while increasing each
small head to $1/4$, since $q-b/2=1-3b/2>0$.
For $k=1$, Jensen's inequality inserts one additional centered
Bernoulli amplitude $1/4$ in this Gaussian comparison only; this
does not add an actual coordinate. Both cases therefore have the
same envelope
\begin{equation}\label{M-src:two-small-envelope}
\begin{split}
 F(\sigma)&=\sum_{j=0}^2w_j\Phi(-t_j/\sigma)+\frac7{200\sigma},\\
 (w_0,w_1,w_2)&=\left((14/27)^2,\frac12,(123/250)^2\right),\\
 (t_0,t_1,t_2)&=\left(\frac{131}{500},\frac{64}{125},
                                      \frac{381}{500}\right).
\end{split}
\end{equation}
Here the actual conditional CDF error is paid once before enlarging
the three Gaussian mask weights. Lemma~\ref{S-prob:mask-payment}
gives $J_\eta>b-b_+F(\sigma)$. The rational endpoint bounds are
\begin{align}
 b_+F(1/4)&<
 \frac{443662009543}{4556250000000}<\frac1{10},
 \label{M-src:two-small-left-end}\\
 b_+F(\sqrt{1/10})&<
 \frac{1469987936587}{14997656250000}<\frac1{10},
 \label{M-src:two-small-right-end}\\
 b_+F(\sqrt{13/100})&<
 \frac{384828122939}{3796875000000}<\frac{203}{2000}.
 \nonumber
\end{align}
Lemma~\ref{S-prob:variance-endpoints} applies separately on
$[1/4,\sqrt{1/10}]$ and $[\sqrt{1/10},\sqrt{13/100}]$.
All scalar comparisons are proved in
Appendix~\Sref{src:G23-arithmetic}.

For $v\ge13/100$, the $k\le2$ estimate following
\eqref{M-src:paired-rays} gives $J_\eta>b-203/2000$.

\end{proof}

\subsubsection{Three small heads: one loss envelope and one recovery}
\label{M-src:three-head-section}

\begin{theorem}[Three small heads]
\label{M-g57:three-small-heads}\label{M-src:three-head-budget}
Let $b\in I$, $\eta\ge0$, and retain the actual heads $1,a,d,e$ with
\begin{equation}\label{M-g57:head-domain}
 a,d,e\in[1/8,1/4],\qquad S=a+d+e\ge1/2.
\end{equation}
Let the complete independent suffix have cap $1/8$ and variance $v$.
Then
\begin{equation}\label{M-g57:main-bound}
 J_\eta>b-\frac{101}{1000}=C(b)+\frac1{1000},
\end{equation}
and, if $S\le5/8$,
\begin{equation}\label{M-g57:small-sum-bound}
 J_\eta>b-\frac1{10}=C(b)+\frac1{500}.
\end{equation}
For $v\le1/20$, the stronger bound \eqref{M-g57:small-sum-bound}
holds for every $S\in[3/8,3/4]$ without a suffix cap.
\end{theorem}
\begin{proof}
It suffices to take $\eta=0$. Write
\begin{equation}\label{M-g57:rational-endpoints}
 b_-=\frac{13}{27},\quad b_+=\frac{123}{250},\quad
 q_+=\frac{14}{27},\quad q_-=\frac{127}{250}.
\end{equation}
For positive $v=\sigma^2$, the actual capped CDF error satisfies
\begin{equation}\label{M-g57:capped-error}
 E_Z\le \frac{K_0}{8\sigma}<\frac7{200\sigma}.
\end{equation}

\emph{The two variance ends.}\phantomsection\label{M-g57:low-variance}
If $v\le1/20$, merge the three actual heads into the remainder.
Its variance is at most $V=1/20+3/64=31/320<q^2$, and it is
nonzero even for an empty original suffix. The strict moment loss is
\begin{equation}\label{M-g57:small-variance-payment}
 R(b_+,31/320)=\frac{9234609375}{94751324971}
 =\frac1{10}-\frac{2405231221}{947513249710}<\frac1{10}.
\end{equation}
Only the actual merged second, third and fourth moments are used.

If $v\ge7/50$,\phantomsection\label{M-g57:unbounded} the $k=3$ estimate following
\eqref{M-src:paired-rays} gives $J_\eta>b-1/10$.

\emph{The common Gaussian loss.}
For $1/20\le v\le7/50$ put
\begin{equation}\label{M-g57:gaussian-loss}
 L_b(a,d,e;\sigma)=
 \E\Phi\!\left(-\frac{q+a(B_1-b)+d(B_2-b)+e(B_3-b)}{\sigma}\right).
\end{equation}
All comparison thresholds are positive, since
$q-3b/4>139/1000$.
For $S\le5/8$, Lemma~\ref{S-prob:convex-heads} packs the amplitudes
into $(1/4,1/4,1/8)$:
\begin{equation}\label{M-g57:G5-head-reduction}
 L_b(a,d,e;\sigma)\le L_b(1/4,1/4,1/8;\sigma).
\end{equation}
Equivalently, on the sum face $S=5/8$ the three permutations have
coefficients $2-8a,2-8d,2-8e$, which are nonnegative and sum to one.
For $S\ge5/8$, increase all three comparison amplitudes to $1/4$:
\begin{equation}\label{M-g57:G7-head-reduction}
 L_b(a,d,e;\sigma)\le L_b(1/4,1/4,1/4;\sigma).
\end{equation}
The following rational thresholds and weights bound the two mixtures:
\begin{align}
 t_{5,j}&=(401+250j)/2000\quad(0\le j\le5),\label{M-g57:G5-thresholds}\\
 (w_{5,j})_{j=0}^5
  &=(q_+^3,b_-q_+^2,2b_-q_+^2,2b_+^2q_-,b_+^2q_-,b_+^3),
       \label{M-g57:G5-weights}\\
 t_{7,j}&=139/1000+j/4\quad(0\le j\le3),\label{M-g57:G7-thresholds}\\
 (w_{7,j})_{j=0}^3
  &=(q_+^3,3b_-q_+^2,3b_+^2q_-,b_+^3).\label{M-g57:G7-weights}
\end{align}
The rank-one mass $bq^2$ decreases on $I$, the rank-two mass
$b^2q$ increases, and the endpoint choices above bound them accordingly.
Define
\begin{equation}\label{M-g57:F-envelope}
 F_g(\sigma)=\sum_jw_{g,j}\Phi(-t_{g,j}/\sigma)+\frac7{200\sigma},
 \qquad g\in\{5,7\}.
\end{equation}
The CDF error in \eqref{M-g57:capped-error} is paid under the actual
mask probabilities before this deterministic enlargement of weights.

\emph{The same actual recovery event.}
Independently of the Gaussian amplitude comparison, use the disjoint mask
\begin{equation}\label{M-g57:recovery-configuration}
 B_0=0,\qquad B_1=B_2=B_3=1,\qquad
 \Pp(\text{this mask})=qb^3.
\end{equation}
Its success contribution is at least
\begin{equation}\label{M-g57:recovery-payment}
 qb^3\{\Phi(-T_*/\sigma)-E_Z\},
 \qquad
 \begin{cases}
 T_5=119/500,&S\ge1/2,\\
 T_7=349/2000,&S\ge5/8,
 \end{cases}
\end{equation}
whenever the bracket is nonnegative: indeed $b-qS\le T_*$.
The actual $S$ and suffix law have not been changed.
The bracket $\Phi(-T_*/\sigma)-7/(200\sigma)$ increases with $\sigma$,
its derivative being $(T_*\phi(T_*/\sigma)+7/200)/\sigma^2>0$.
Lemma~\ref{S-prob:mask-payment} combines this gain with the selected-unit
loss; the total CDF charge, when recovery is used, is $(b+qb^3)E_Z$.

Tables~\Sref{g57:table-G5-tails} and~\Sref{g57:table-payments} in
Appendix~\Sref{src:g57-details} use the normal enclosure of
Appendix~\Sref{src:normal-rational} to give the six rational bounds
\begin{equation}\label{M-g57:endpoint-budgets}
\begin{array}{c|ccc}
 v&1/20&1/10&7/50\\ \hline
 b_+F_5(\sqrt v)&<1/10&<1/10&<21/200\\
 b_+F_7(\sqrt v)&<417/4000&<417/4000&<27/250 .
\end{array}
\end{equation}
Lemma~\ref{S-prob:variance-endpoints} extends each row over the two
closed variance intervals, so only the recovery payments remain.

For $1/2\le S\le5/8$,\phantomsection\label{M-g57:small-sum}
the loss is below $1/10$ for $v\le1/10$.
For $v\ge1/10$, $T_5/\sigma<4/5$, $E_Z<14/125$,
$\Phi(-4/5)>21/100$, and $q>1/2$. The recovery exceeds
\begin{equation}\label{M-g57:G5-recovery}
 \frac12\left(\frac{13}{27}\right)^3
       \left(\frac{21}{100}-\frac{14}{125}\right)
 =\frac{107653}{19683000}>\frac1{200}.
\end{equation}
Subtracting it from the loss $21/200$ proves \eqref{M-g57:small-sum-bound}.

For $5/8\le S\le3/4$,\phantomsection\label{M-g57:large-sum}
use $G(\sigma)=q_-b_-^3\{\Phi(-T_7/\sigma)-7/(200\sigma)\}$.
The lower-tail bounds $\Phi(-781/1000)>27/125$ and
$\Phi(-69/125)>289/1000$ give
\begin{align}
 G(\sqrt{1/20})&>
 \frac{368584099}{109350000000}>\frac1{300},
       \label{M-g57:G7-recovery-low}\\
 G(\sqrt{1/10})&>
 \frac{9949538521}{984150000000}>\frac1{100}.
       \label{M-g57:G7-recovery-high}
\end{align}
These brackets are positive. Their monotonicity and
\eqref{M-g57:endpoint-budgets} bound the net loss by
$417/4000-1/300=1211/12000<101/1000$ on the first interval,
and $27/250-1/100=49/500<101/1000$ on the second.
All joins and the empty-suffix case have already been included.
\end{proof}

\begin{theorem}[A quarter-cap variance ray]\label{M-src:quarter-cap-ray}
For an actual unit head, a complete suffix of cap $1/4$ and variance
$V\ge41/100$, $b\in I$ and $\eta\ge0$,
$J_\eta>C(b)+67/696000$.
\end{theorem}
\begin{proof}
Put $x=1/\sqrt V\le25/16$ and
$g(x)=q\Phi(-bx)-b\Phi(-qx)$. The exact one-head Gaussian probability
is $b+g(x)$ and its CDF error is below $7x/100\le7/64$.
Moreover $g(0)=(1-2b)/2$ and
\[
 -g'(x)=bq\int_{bx}^{qx}t\phi(t)\,dt
 \le\frac12bq\phi(0)(1-2b)x^2.
\]
Since $bq\le1/4$, $\phi(0)<2/5$, $x^3<4$ and $1-2b_H>1/58$,
$g(x)\ge(1-2b)(1/2-x^3/60)>13/1740$.
Finally $\delta_0-7/64+13/1740=67/696000$.
\end{proof}

\subsubsection{Application to the actual conditional source law}
\label{M-src:conditional}
In the exclusion coupling, let the original anchor be $a_0$,
let $A_0$ be the total remaining weight, and put
$H=p(A_0+a_0)$, $\delta=H-a_0$, $b=p/(1-p)$.
Condition on a complete low mask of weight $y\le\delta$.
The remaining labels are independent Bernoulli$(b)$ and their mean is
$b(A_0-y)=H+\eta$, with $\eta=b(\delta-y)\ge0$.
Thus the preceding estimates concern exactly the conditional strict
event above $H$. For an actual remaining anchor $h$ and suffix cap $c$,
the one-seventh condition is
\begin{equation}\label{M-src:conditional-small-cap}
 7(1-b)c\le(1-b)h+b(\delta-y).
\end{equation}
The variance alternative is
$10(1-b)^2V\le((1-b)h+b(\delta-y))^2$. If
$V_p=p(1-p)\sum_i u_i^2$ is the original tail variance, the actual
conditional suffix variance is
\begin{equation}\label{M-src:variance-inheritance}
 V=\frac{1-2p}{(1-p)^3}V_p
   -b(1-b)\left(\sum_{\rm selected}u_i^2+h^2\right).
\end{equation}
No selected coordinate or retained head remains in this variance.
An empty suffix is evaluated directly. Each strict margin is multiplied
by the actual outer conditioning mass, as in
Appendix~\Sref{src:averaged-transference}; it supplies no unweighted
improvement to an outer budget.

\section{Exact source domains and scalar bounds}
\label{S-src:details}

The notation $I,q,r,C(b)$ is that of \eqref{M-g57:constants}.
All heads below are actual ordered coordinates, all suffixes are
complete, and $v$ is measured after the displayed heads.
A nonnegative shift is allowed throughout.

\subsection{One rational normal rule}
\label{S-src:normal-rational}\label{S-g57:scalar-arithmetic}
For $x>0$ define
\begin{equation}\label{S-g57:Taylor-integral}
 I_n(x)=\sum_{k=0}^n
       \frac{(-1)^kx^{2k+1}}{2^k k!(2k+1)}.
\end{equation}
Taylor's theorem gives
$I_{2j+1}(x)\le\int_0^xe^{-t^2/2}\,dt\le I_{2j}(x)$.
Machin's identity $\pi=16\arctan(1/5)-4\arctan(1/239)$, using the
alternating series through powers $3$ and $5$, gives $25/8<\pi<22/7$.
Consequently
\begin{equation}\label{S-g57:density-bounds}
 \frac{997}{2500}<\phi(0)<\frac25,\qquad
 \frac{100}{251}<\frac{997}{2500}.
\end{equation}
For odd $n$ with $I_n(x)>0$ and $0<c\le997/2500$,
\begin{equation}\label{S-g57:rational-upper-tail}
 \Phi(-x)<\frac12-cI_n(x);
\end{equation}
for even $n$,
\begin{equation}\label{S-g57:rational-lower-tail}
 \Phi(-x)>\frac12-\frac25I_n(x).
\end{equation}
These finite rational expressions certify every normal value used
below. Threshold comparisons use squared nonnegative quantities;
no decimal evaluation of $\Phi$ is required.

\subsection{Variance and normal endpoints}
\label{S-src:source-scalar-details}
For $R(b,\nu)=2b\nu^2/((1-b)^4+3\nu^2)$, the uniform corner is
\[
 R\left(\frac{329459}{670541},\frac1{10}\right)
 =\frac{198658606567414061104478}{1959916694618407687760883}
 <\frac{203}{2000}.
\]
The same monotonicity in $b,\nu$ proves all lower-variance payments.

\paragraph{The one-seventh endpoints.}\label{S-src:small-cap-detail}
Use \eqref{S-g57:rational-upper-tail} with $c=100/251$ and
$(x,n)=(25/16,3),(127/100,5)$:
\begin{equation}\label{S-src:normal-ends-detail}
 \Phi(-25/16)<65/1000,\qquad\Phi(-127/100)<103/1000.
\end{equation}
Also $1-b_H-127/250=111793/167635250>0$,
$\sqrt{1/10}>5/16$, and $(127/250)/\sqrt{1/10}>25/16$.
Thus the two values of the envelope in
Theorem~\Mref{src:small-cap} are below
$65/1000+16/125=193/1000$ and $103/1000+1/10=203/1000$.

\paragraph{The common one/two-small-head envelope.}
\label{S-src:G23-arithmetic}\label{S-src:P34-arithmetic}
The following rational data use $c=100/251$ in
\eqref{S-g57:rational-upper-tail}. Each entry satisfies $I_n(x)>0$
and $1/2-cI_n(x)<U$.
\begin{center}
\begin{tabular}{@{}ccl@{}}
\toprule
Variance endpoint & $(x_0,x_1,x_2)$ & $(n_0,n_1,n_2);\ (U_0,U_1,U_2)$\\
\midrule
$1/16$ & $(1,2,3)$ & $(3,7,15);\ (1/6,1/40,1/400)$\\
$1/10$ & $(4/5,8/5,12/5)$ & $(3,5,9);\ (107/500,57/1000,1/100)$\\
$13/100$ & $(29/40,7/5,21/10)$ & $(3,5,9);\ (47/200,41/500,19/1000)$\\
\bottomrule
\end{tabular}
\end{center}
For the thresholds $t_j$ in \eqref{M-src:two-small-envelope},
$t_j/\sqrt v>x_j$ in all rows. The needed root enclosures are
\[
 \frac{79}{250}<\sqrt{1/10}<\frac{317}{1000},
 \qquad \frac9{25}<\sqrt{13/100}<\frac{361}{1000}.
\]
Use $d=4,250/79,25/9$, respectively, as upper bounds for $1/\sqrt v$.
Direct rational substitution of $b_+(\sum_jw_jU_j+7d/200)$ gives
\[
 \frac{443662009543}{4556250000000},\qquad
 \frac{1469987936587}{14997656250000},\qquad
 \frac{384828122939}{3796875000000}.
\]
These are below $1/10,1/10,203/2000$, respectively, proving every
endpoint in the common-envelope proof. Before enlarging the weights,
the actual selected-unit error is $b(q^2+2bq+b^2)E=bE$; for one
small head it is $b(q+b)E=bE$. The inserted Gaussian comparison
amplitude changes neither error payment.

The low-variance corner is admissible because
$(1-123/250)^2-3/32=82157/500000>0$.
All comparisons retain the original weak failure CDF.

\subsection{Complete source domains}
\label{S-src:polynomial-regions}
Moving actual displayed heads into the suffix always means
\begin{equation}\label{S-src:variance-join}
 V=v+r\sum_jh_j^2.
\end{equation}

\begin{proposition}[S01.P6 and S01.P10]\label{S-src:P6P10}
For $b\in I$, $1/8\le e\le d\le a\le1/4$, $0\le v\le1/20$,
and either $a+d+e\in[1/2,5/8]$ or $a+d+e\in[5/8,3/4]$,
$J_\eta>C(b)+1/500$.
No cap or proper-subvector premise is required.
\end{proposition}
\begin{proof}
These are subdomains of the cap-free low-variance case of
Theorem~\Mref{g57:three-small-heads}: the actual merged variance in
\eqref{S-src:variance-join} is at most $31/320$.
\end{proof}

\begin{proposition}[S01.P3 and S01.P4]\label{S-src:P34-replacement}
Let $b\in I$, $1/8\le d\le a\le1/4$, $\eta\ge0$.
If the complete actual suffix has cap $1/8$ and $0\le v\le1/10$,
then $J_\eta>C(b)+1/500$ on each closed sum slab
$1/4\le a+d\le3/8$ and $3/8\le a+d\le1/2$.
No proper-subvector premise is needed.
\end{proposition}
\begin{proof}
Both domains lie in the full square and low-variance range of
Theorem~\Mref{src:two-small-heads-all}, with the same bias,
actual suffix and nonnegative shift.
\end{proof}
The two regions are polynomial entries 3 and 4 and physical leaves 3 and 4
of \path{source_small_a_exact.json}.
All bias/variance anchors are replaced by this aggregate strict bound.
The shared sum face $3/8$, $v=0$, the join $1/16$ and endpoint $1/10$
are included. The adjacent Gaussian domains G2/G3 are covered by the
same theorem at $v\ge1/10$, so no old polynomial or mask estimate is
needed at either join.

\subsection{The remaining analytic variance rays}
\label{S-src:gaussian-regions}
If the old suffix has cap $c$, merging actual heads $w_j$ gives
\begin{equation}\label{S-src:merge-moments}
 V=v+r\sum_jw_j^2,\qquad
 r\sum_{\rm merged}u_i^3\le cv+r\sum_jw_j^3.
\end{equation}

\begin{proposition}[S01.G0 and S01.G1]\label{S-src:G01}
For actual heads $1,a$ with
$a\in[1/8,3/16]\cup[3/16,1/4]$, a complete suffix of cap $1/8$,
$v\ge3/20$, $b\in I$ and $\eta\ge0$,
$J_\eta>C(b)+1/2000$.
\end{proposition}
\begin{proof}
Both closed domains, including the whole variance ray, lie in
Theorem~\Mref{src:one-small-head}.
\end{proof}

\begin{proposition}[S01.G4 and S01.G6]\label{S-src:G4}\label{S-src:G6}
Each of the following domains has $J_\eta>C(b)+1/500$:
\begin{enumerate}
\item $1/8\le e\le d\le a\le1/4$, $a+d+e\in[3/8,1/2]$,
      suffix cap $1/6$, $v\ge1/4$;
\item $3/16\le f\le e\le d\le a\le1/4$, $a+d+e\in[1/2,5/8]$,
      suffix cap $5/24$, $v\ge7/20$.
\end{enumerate}
Here $b\in I$, $\eta\ge0$, and $v$ is after all listed heads.
\end{proposition}
\begin{proof}
In the first domain retain $1,a,d,e$. The tail in
Lemma~\Mref{src:symmetric} has positive threshold
$q-b(a+d+e)>0$. By \eqref{M-src:BE} and \eqref{M-src:K},
the total loss is below
$1/216+(7/25)(1/6)/(1/2)=1/10-11/5400$.
In the second domain retain $1,a$ and merge $d,e,f$ with the
complete suffix. Here $2d+e\le5/8$ gives $d\le7/32$.
All merged weights are at most $7/32$, and
\[
 V\ge\frac7{20}+3\frac{182}{729}(3/16)^2
 =\frac{6503}{17280}=(49/80)^2+\frac{203}{172800}.
\]
Its CDF error is below $(7/25)(7/32)/(49/80)=1/10$.
Both arguments cover their entire unbounded variance ray.
\end{proof}

\subsection{The finite replacement interface}
\label{S-src:replacement-map}
Indices S01.P$j$ and S01.G$g$ refer to
\path{source_small_a_exact.json}. A replacement proves the
aggregate strict source conclusion on the whole original domain;
it does not assert a coefficientwise improvement of the old
polynomial or every finer mask bound.

For P0, $a\in[0,1/8]$, cap $1/8$ and $v\in[0,13/100]$.
After keeping only the unit, all actual weights are at most $1/8<1/7$,
so Theorem~\Mref{src:small-cap} applies, including the face where
$a$ is absent. It also covers exit 1, cap $1/8$ and $V\ge13/100$.
Exit 0, cap $1/4$ and $V\ge41/100$, is
Theorem~\Mref{src:quarter-cap-ray}.
P1 and P2 have respectively $a\in[1/8,3/16]$ and $a\in[3/16,1/4]$,
cap $1/8$, and $v\in[0,3/20]$; both use
Theorem~\Mref{src:one-small-head}. Together with P3, P4, P6 and P10,
these are seven whole polynomial replacements: 28 bias/variance
anchors, eight moment boxes and 3,360 residual coefficients.

All eight original Gaussian groups are included below; every cell
$0\le k<n_g$ is replaced, with its complete closed head domain.
\begin{center}
\begin{tabular}{@{}cccccc@{}}
\toprule
Group & $v$ lower & $v$ upper & $n_g$ & Masks & Adjacent P\\
\midrule
G0 & $3/20$ & $242669/583200$ & 11 & 44 & 1\\
G1 & $3/20$ & $106589/259200$ & 9 & 36 & 2\\
G2 & $1/10$ & $120197/291600$ & 41 & 328 & 3\\
G3 & $1/10$ & $52157/129600$ & 34 & 272 & 4\\
G4 & $1/4$ & $79373/194400$ & 40 & 640 & 5\\
G5 & $1/20$ & $21826/54675$ & 64 & 1024 & 6\\
G6 & $7/20$ & $2732303/6998400$ & 8 & 256 & 9\\
G7 & $1/20$ & $677957/1749600$ & 44 & 704 & 10\\
\midrule
Total &&&251&3304&\\
\bottomrule
\end{tabular}
\end{center}
G0/G1 use Proposition~\ref{S-src:G01}.
G2/G3 have $1/8\le d\le a\le1/4$, cap $1/8$ and sum respectively
$[1/4,3/8]$ and $[3/8,1/2]$; the unified one/two-small-head theorem
covers both. The preceding proposition covers G4/G6.
The three-small-head theorem covers G5/G7 on the domains identified
in Appendix~\Sref{g57:replacement-map}.

The active S01 polynomial objects are P5, P7, P8, P9, P11 and P12,
on their complete original domains. Outside S01,
\Meqref{src:s03-p4-direct} replaces S03.P4, including $v=1/100$.
Thus S02--S13 retain 1,136 polynomial objects and the source proof
retains 1,142 polynomial objects and, after the five S07 domains in
Proposition~\ref{S-src:complementary-domains}, 3,373 Gaussian cells.
Partial analytic overlaps do not reduce these counts or their domains.
The physical cover, actual proper-subvector premises and all remaining
finite implications are those in Appendix~\Sref{src:components}.

\section{Three-head scalar and domain interface}
\label{S-src:g57-details}

Apply the single rational normal rule of
Appendix~\Sref{src:normal-rational} to the explicit vectors below.
Their first inequalities lower the arguments of $\Phi(-t/\sqrt v)$;
their second inequalities bound the normal tails by rational $U_j$.
The endpoint payments then give \eqref{M-g57:endpoint-budgets}
by substitution. All tests are finite rational inequalities with
their exact expressions printed here.

\begin{longtable}{@{}ccp{11.4cm}@{}}
\caption{Rational tail inputs for $F_5,F_7$.
For each vector entry, $vx_j^2\le t_{g,j}^2$,
$I_{n_j}(x_j)>0$ and
$\frac12-\frac{997}{2500}I_{n_j}(x_j)<U_j$.}
\label{S-g57:table-G5-tails}\label{S-g57:table-G7-tails}\\
\toprule
$g$&$v$&Rational vectors, in increasing $j$\\
\midrule\endfirsthead
\toprule $g$&$v$&Rational vectors, in increasing $j$\\\midrule\endhead
5&$1/20$&$x=(89/100,29/20,2,5/2,3,3)$\\*
&&$n=(3,5,9,11,15,15)$\\*
&&$U=(187/1000,37/500,23/1000,7/1000,1/500,1/500)$\\[3pt]
5&$1/10$&$x=(63/100,1,7/5,9/5,11/5,13/5)$\\*
&&$n=(3,3,5,7,9,11)$\\*
&&$U=(53/200,159/1000,81/1000,37/1000,3/200,1/200)$\\[3pt]
5&$7/50$&$x=(53/100,43/50,6/5,153/100,187/100,11/5)$\\*
&&$n=(1,3,3,5,7,9)$\\*
&&$U=(299/1000,49/250,29/250,8/125,31/1000,3/200)$\\[3pt]
7&$1/20$&$x=(31/50,1739/1000,57/20,397/100)$\\*
&&$n=(1,7,13,23),\quad U=(269/1000,21/500,3/1000,1/1000)$\\[3pt]
7&$1/10$&$x=(439/1000,123/100,101/50,281/100)$\\*
&&$n=(1,5,7,13),\quad U=(331/1000,11/100,23/1000,1/250)$\\[3pt]
7&$7/50$&$x=(371/1000,1039/1000,1707/1000,19/8)$\\*
&&$n=(1,5,7,9),\quad U=(89/250,3/20,9/200,1/100)$\\
\bottomrule
\end{longtable}

\begin{table}[htbp]
\centering
\begin{tabular}{@{}cccc@{}}
\toprule
$g$&$v$&$d$&$B$\\
\midrule
5&$1/20$&$9/2$&$1/10$\\
5&$1/10$&$317/100$&$1/10$\\
5&$7/50$&$67/25$&$21/200$\\
7&$1/20$&$4473/1000$&$417/4000$\\
7&$1/10$&$3163/1000$&$417/4000$\\
7&$7/50$&$2673/1000$&$27/250$\\
\bottomrule
\end{tabular}
\caption{Endpoint payments: every row satisfies $vd^2>1$ and
$b_+(\sum_jw_{g,j}U_j+7d/200)<B$.
The weights and thresholds are printed in
\eqref{M-g57:G5-thresholds}--\eqref{M-g57:G7-weights}.}
\label{S-g57:table-payments}
\end{table}

\begin{equation}\label{S-g57:table-lower-tails}
\begin{array}{c|ccc}
 x&4/5&781/1000&69/125\\ \hline
 \ell_x&21/100&27/125&289/1000
\end{array}
\qquad
 \frac12-\frac25I_2(x)>\ell_x.
\end{equation}

For the recovery terms, $T_5/\sqrt{1/10}<4/5$,
$T_7/\sqrt{1/20}<781/1000$ and
$T_7/\sqrt{1/10}<69/125$.
Use \eqref{S-g57:table-lower-tails}, and the upper reciprocal roots
$4473/1000$ and $3163/1000$ from Table~\ref{S-g57:table-payments},
in $q_-b_-^3\{\Phi(-T_7/\sqrt v)-7/(200\sqrt v)\}$.
This gives exactly the positive fractions in
\eqref{M-g57:G7-recovery-low}--\eqref{M-g57:G7-recovery-high}.
For the smaller-sum recovery, $1/\sqrt{1/10}<16/5$ gives
$E_Z<14/125$; substituting $\Phi(-4/5)>21/100$ yields
\eqref{M-g57:G5-recovery}.

\begin{proposition}[The complete G5/G7 domains]
\label{S-g57:replacement}\label{S-g57:replacement-map}
Both following domains have $J_\eta>C(b)+1/1000$:
\[
\begin{array}{c|cc}
 &a+d+e&v\\ \hline
 \mathrm{S01.G5}&[1/2,5/8]&[1/20,21826/54675]\\
 \mathrm{S01.G7}&[5/8,3/4]&[1/20,677957/1749600]
\end{array}
\]
In both, $b\in I$, $1/8\le e\le d\le a\le1/4$,
the complete actual suffix has cap $1/8$, and $\eta\ge0$.
\end{proposition}
\begin{proof}
The domains lie in Theorem~\Mref{g57:three-small-heads}.
In \path{source_small_a_exact.json}, G5 consists of
cells $0,\ldots,63$ and 1,024 head-mask bounds;
G7 consists of cells $0,\ldots,43$ and 704 head-mask bounds.
The aggregate probability conclusion replaces every such cell.
The adjacent P6/P10 domains have $v\le1/20$ and are covered by the
cap-free low-variance case, counted once in the replacement map.
\end{proof}

\paragraph{Conditional use.}\label{S-g57:conditional-source}
After scaling by an actual positive anchor, the same theorem applies
whenever all three displayed small heads and the complete remaining
suffix obey its stated ratios and cap, at the actual conditional bias
and nonnegative shift. Its margin is multiplied by the mass of that
conditioning event, as prescribed in
Appendix~\Sref{src:averaged-transference}.

\section{The auxiliary source and the middle interval}
\label{S-sec:source-middle}

The source is proved first by minimality at each fixed auxiliary bias.
Only after its proof is complete do we set $b=p/(1-p)$.
Every local decomposition keeps the entire actual remainder; neither
the number nor the ratios of the original positive weights are restricted.

\begin{theorem}[The affine source]\label{S-src:theorem}
Every nonempty finite positive vector satisfies
$J_w^>(b)>C(b)=b-51/500$ for $b\in[b_L,b_H]$.
\end{theorem}

\subsection{The common finite source obligation}\label{S-src:setup}
Fix $b$ and a least-positive-coordinate counterexample, as in
Lemma~\ref{M-lem:minimal-counterexample}. Normalize the largest
coordinate to one and order its actual tails $a,d,e,f,\ldots$.
Every nonempty proper subvector has strict success greater than $C(b)$
at the same bias. Missing heads are zero only for choosing geometry.
Set
\[
 r=b(1-b),\quad V_a=r\sum_{\text{after }a}t_i^2,\quad
 T_2=a+d,\quad T_3=a+d+e.
\]
If $a$ is absent, the single-coordinate success probability is $b$.

Retain actual positive heads $h=(1,h_1,\ldots,h_m)$, and put
$H_b=\sum_{j=0}^mh_j(B_j-b)$,
$Y=-\sum_{\rm unretained}t_i(B_i-b)$ and $v=\Var(Y)$.
For the weak head CDF $F_{b,h}(y)=\Pp(H_b\le y)$,
\begin{equation}\label{S-src:bad-expectation}
 1-J_w^>(b)=\E F_{b,h}(Y).
\end{equation}
A selected-head bonus is
$g_{b,h_j}(y)=(1-b)\mathbf1_{\{y<-bh_j\}}
+b\mathbf1_{\{y<(1-b)h_j\}}$.
Its expectation is strict success for that actual head with the same
remainder. A nonunit bonus deletes the original unit; a unit bonus
must delete another positive retained head. This establishes actual
nonempty properness whenever its multiplier is nonzero.
The weak-left bonus $g_{\rm w}(y)=\mathbf1_{\{y\le0\}}$ has expectation
greater than $C(b)$ when $v>0$ by the proper-remainder premise,
and expectation one when $v=0$. No empty-vector induction is used.

The single polynomial obligation is
\begin{align}
 Q_{b,v}(y)&\ge F_{b,h}(y)+\sum_j\mu_j(b,v)g_j(y)
       &&(y\in\mathbb R),\label{S-src:pointwise}\\
 1-C(b)+C(b)\sum_j\mu_j(b,v)
       &-\sum_{k=0}^8c_k(b,v)M_k(b,v,u)>0
       &&(0\le u\le c),\label{S-src:residual}
\end{align}
where $Q=\sum_kc_ky^k$, $\mu_j\ge0$, $c$ caps the actual remainder,
and the joint-moment coefficient signs hold.
For the source, the $D<0$ case of Theorem~\ref{M-thm:joint-moment}
applies: $r\ge182/729>1/6$,
$D'(r)=1316-7896r<0$ and $D(182/729)=-1510145/177147$.
The common certificate theorem, the properness just stated and
\eqref{S-src:bad-expectation} give the contradiction.
At $v=0$ evaluate $Y=0$ directly. Bonuses share this same $Y$
and combine by linearity, without any independence assertion.

\subsection{Interpolation against the same actual law}\label{S-src:interpolation}
\begin{lemma}[Four anchors]\label{S-src:four-anchor-lemma}
Let $0<b_0<b_1<1$, $0\le v_0<v_1$ and let $\mathcal H$ be a compact
rational polytope containing the complete allowed ordered head domain,
with $h_0=1$ and $1\ge h_1\ge\cdots\ge h_{n-1}\ge0$.
Retained actual heads are positive; zeros only enlarge the geometry.
Assume $H_-\le\sum_jh_j\le H_+$ and set
\[
 \tau_m(b_i)=\min_{h\in\mathcal H}\sum_j(m_j-b_i)h_j,\qquad
 \overline F_i(x)=\sum_{m\in\{0,1\}^n}
 b_i^{|m|}(1-b_i)^{n-|m|}\mathbf1_{\{\tau_m(b_i)\le x\}}.
\]
Each mask minimum is taken over all vertices, with no common
minimizing vertex required. For actual $b\in[b_0,b_1]$ define
\[
 \theta=\frac{b-b_0}{b_1-b_0},\quad
 (\theta_0,\theta_1)=(1-\theta,\theta),\quad
 d_0=H_+(b-b_0),\quad d_1=H_-(b-b_1).
\]
Suppose $R_n(b)\ge0$ satisfies
\begin{equation}\label{S-src:rank-chord-premise}
 B_{n,k}(b)\le\sum_i\theta_iB_{n,k}(b_i)+R_n(b)
 \qquad(-1\le k\le n),
\end{equation}
where $B_{n,k}$ is the binomial rank CDF, $B_{n,-1}=0$, $B_{n,n}=1$.

For bonus $j$ choose bounds $0\le l_j\le h_j\le u_j\le1$,
$H_-\ge u_j$, and put $s_{j,0}=(H_+-l_j)(b_1-b_0)$, $s_{j,1}=0$,
\[
 \overline g_{i,j}(x)=
 (1-b_i)\mathbf1_{\{x\le-b_i l_j+s_{j,i}\}}
 +b_i\mathbf1_{\{x\le(1-b_i)u_j+s_{j,i}\}}.
\]
For the weak-left bonus take $l_j=u_j=0$, $H_-\ge0$.
Let $\mu_{j,0},\mu_{j,1}\ge0$ be common to the two bias anchors.
At $v\in[v_0,v_1]$ set
$\eta=(v-v_0)/(v_1-v_0)$, $(\eta_0,\eta_1)=(1-\eta,\eta)$ and
$\mu_j(v)=\sum_k\eta_k\mu_{j,k}$.
If the four polynomials obey
\begin{equation}\label{S-src:anchor-majorant-premise}
 P_{ik}(x)\ge\overline F_i(x)+\sum_j\mu_{j,k}\overline g_{i,j}(x)
 \qquad(x\in\mathbb R;\ i,k\in\{0,1\}),
\end{equation}
then
\begin{equation}\label{S-src:four-anchor}
 Q_{b,v}(y)=\sum_{i,k}\theta_i\eta_kP_{ik}(y+d_i)+R_n(b)
\end{equation}
satisfies \eqref{S-src:pointwise} for every actual $h\in\mathcal H$,
including the closed parameter faces and every staircase jump.
\end{lemma}
\begin{proof}
Fix actual $h,b,y$ and the downset
$A=\{m:\sum_j(m_j-b)h_j\le y\}$. With $H=\sum_jh_j$, each $m\in A$
satisfies $\sum_j(m_j-b_i)h_j\le y+(b-b_i)H\le y+d_i$:
use $H\le H_+$ for $i=0$ and $H\ge H_-$ for $i=1$.
Let $\alpha_k$ be the density of $A$ on rank $k$.
Counting adjacent pairs gives
$(k+1)|A_{k+1}|\le(n-k)|A_k|$, hence $\alpha_k\ge\alpha_{k+1}$.
Thus
\[
 \Pr_b(A)=\alpha_n+
 \sum_{k=0}^{n-1}(\alpha_k-\alpha_{k+1})B_{n,k}(b).
\]
Adding the zero function with weight $1-\alpha_0$ makes a convex
combination. Apply \eqref{S-src:rank-chord-premise} and the two
translated inclusions to obtain
\begin{equation}\label{S-src:translated-chord}
 F_{b,h}(y)\le\sum_i\theta_i\overline F_i(y+d_i)+R_n(b).
\end{equation}
Affine minima over the complete compact polytope are attained at
vertices, separately for each mask.

For the bonus cuts, the sufficient translation margins are
\[
 s_{j,0}-d_0+(b-b_0)l_j=(H_+-l_j)(b_1-b)\ge0,\qquad
 s_{j,1}-d_1+(b-b_1)u_j=(H_--u_j)(b_1-b)\ge0.
\]
The other cut in each anchor has a larger margin, since $u_j\ge l_j$.
Both closed anchor cuts therefore contain the corresponding actual
strict event. Averaging their coefficients uses
$\sum_i\theta_ib_i=b$ and gives
$\sum_i\theta_i\overline g_{i,j}(y+d_i)\ge g_{b,h_j}(y)$.
For the weak-left bonus, $y\le0$ implies $y+d_i\le s_{j,i}$,
so its atom at zero is included. Multiply
\eqref{S-src:anchor-majorant-premise} by $\theta_i\eta_k$ and sum.
The common bias-anchor controls give exactly $\mu_j(v)$.
This is pointwise in $y$; no endpoint-variance distribution has been
introduced. It is integrated only afterwards against the one actual
law of $Y$, including $Y=v=0$. Actual properness is still required
for every positive induction multiplier.
\end{proof}

The universal choice is
$R_n(b)=\frac12n(n-1)(b-b_0)(b_1-b)$:
the two-coordinate mixed difference of a downset indicator is at least
$-1$. The source uses the sharper values
\[
 R_3=(b+b_0+b_1)(b-b_0)(b_1-b),\qquad
 R_4=2(b-b_0)(b_1-b).
\]
For $n=3$, $B_{3,2}=1-b^3$ has the least second derivative on the
source band; for $n=4$, every $B_{4,k}''\ge-4$ on $[1/4,1/2]$,
including $B_{4,2}''+4=4(3b-1)^2$. Differentiation proves the
other rank comparisons. Larger source head counts use the universal
choice. Middle templates with $n=3,4,5$ use the exact chord errors of
$B_{3,1},B_{4,2},B_{5,2}$, respectively, checked by
$B_{n,k}''-B_{n,k_*}''\ge0$ throughout $[p_L,p_H]$.
For $n=6$ they use the universal value.

A static middle template may add $\lambda L$, $\lambda\ge0$.
The original-tail low event is the bad event with the unit label fixed
to one, so it is a downset in $n-1$ labels with the same threshold
translation. Add the error $\lambda R_{n-1}$; the residual target is
$1-p+\lambda(37/100)$. A middle unit induction bonus, if present,
instead has target $1-p+\mu p$. No source target $C(b)$ is used there.

\subsection{Variance entrances and Gaussian leaves}\label{S-src:gaussian}
The exact Bernoulli coefficient is $K(b)$ in \eqref{M-src:BE}.
Since $1-2r+\sqrt r/2$ decreases for $r>1/64$ and
$\sqrt{182/729}<9993139/20000000$, on the source band
\[
 K(b)<\overline K:=\frac{27159282928771}{97200000000000}.
\]
If retained heads, including the unit, have powers $H_2,H_3$ and
the actual remainder has cap $c$ and variance $v$, source failure
$J\le C(b)<39/100$ implies
\begin{equation}\label{S-src:BE-failure}
 \frac{11}{100}\le
 \overline K\frac{rH_3+cv}{(rH_2+v)^{3/2}}.
\end{equation}
A tangent entrance supplies rational $B,z>0$ for which, throughout
its whole head domain,
\[
 \frac{33z}{200}-\overline Kc>0,\qquad
 \frac{11}{200}\{3z(rH_2+B)-z^3\}
                    -\overline K(rH_3+cB)>0.
\]
The inequality $t^{3/2}\ge(3zt-z^3)/2$ then excludes every $v\ge B$.
The expression is affine in $r$ and separable cubic in the heads.
For $g(x)=x^3-Ax^2$,
\[
 g(x)+g(T-x)=T^3-AT^2+(2A-3T)x(T-x).
\]
Pair smoothing shows that a maximum over a box and sum slab occurs
at a corner or on a sum face with all free coordinates equal:
unequal interior pairs can be smoothed or moved to a boundary,
and a one-coordinate interior stationary point is a minimum.
This justifies the complete finite entrance candidate lists.

Direct-ratio entrances use a different finite reduction.
For fixed cap and variance write the positive ratio as $N/D^{3/2}$.
The derivative in a free head $h$ has sign $h(hD_0-N_0)$, excluding
an unconstrained interior maximum. On an active sum face,
$h_i(h_i-N/D)=\lambda$; hence there are at most two free values.
The larger occurs at most once, because varying two equal larger
values by $\pm\epsilon$ has positive second variation.
The complete families therefore have fixed boundary heads, $j$
equal smaller heads $\alpha$, and at most one larger
$\beta=S-j\alpha$, with the full feasible $\alpha$ interval.
If the cap is the last actual head, keep it as a parameter and split
at every affine feasibility change. Closed rational boxes cover
these families, and the squared finite obligation is
\[
 \delta^2(rH_2+B)^3-\overline K^2(rH_3+cB)^2>0.
\]
Both sides before squaring are positive. No unequal free family is
omitted. With at most four retained tails,
$x^3-3x^2/4+1/16=(x-1/2)^2(x+1/4)\ge0$ gives
$H_3\ge3H_2/4$; the unit contributes the needed $1/4$.
For $c\le1$ this makes the ratio decrease in $v$, justifying the
complete upper-variance ray.

A Gaussian leaf consists of a closed
$[b_0,b_1]\times[v_0,v_1]$, $v_0>0$, a complete head polytope and cap $c$.
For every mask set $t_m=\min_h\sum_j(m_j-b_1)h_j$.
Take rational $0<s_-\le\sqrt{v_0}$ and $s_+\ge\sqrt{v_1}$.
An admissible weak failure bound is the minimum of one,
\[
 \Phi\!\left(-t_m/(s_-\text{ if }t_m<0,\text{ else }s_+)\right)
       +\overline Kc/s_-,
\]
and, for $t_m>0$, Cantelli and the fourth-moment bounds below, with
variance $v_1$. Couple the actual retained labels above
Bernoulli$(b_0)$ labels after centering their thresholds at $b_1$.
Their mask masses are $b_0^{|m|}(1-b_0)^{n-|m|}$; the actual suffix
law is held fixed. Summation gives a rational $U_{\rm cell}$ and the
finite condition
\begin{equation}\label{S-src:Gaussian-test}
 U_{\rm cell}<551/500-b_1.
\end{equation}
Exact normal enclosures and complete closed-rectangle coverage prove
the continuous estimate. A zero suffix variance is evaluated directly
or by a polynomial leaf.

\paragraph{Four fourth-moment bounds.}\label{S-src:fourth-selector}
For $t,v>0$, put $w=t^2/v$. Markov's inequality applied to
$(Y+kv/t)^4$ and the signs in \eqref{M-g57:Bernoulli-moments} gives
the valid weak-tail bound
\[
 \Pp(Y\ge t)\le
 \min_{k\in\{0,1,3/2,2\}}Q_k(w),\qquad
 Q_k(w)=\frac{3w^2+6k^2w+k^4}{(w+k)^4}.
\]
The proof uses this printed minimum. An implementation may evaluate it
through its rational selector only after checking equality with all
four values. The independent identity check in
\path{verification/release/portable/source_checks/source_fourth_selector_verify.py}
does so on all 16 relevant closed rectangles, 216 mask instances and
97 positive-threshold instances. It leaves every bound and rectangle
unchanged; it is an evaluation optimization, not an additional
probability premise.

\subsection{The thirteen source components}\label{S-src:components}
The implicit conditions in both tables are actual order
$1\ge a\ge d\ge e\ge\cdots\ge0$, $V_a\ge0$ and the fixed-$b$
proper-subvector premises of Section~\ref{S-src:setup}.
Every interval is closed. The counts are the active polynomial objects
and Gaussian cells after the direct analytic replacements of
Appendix~\Sref{src:replacement-map}.
\begin{longtable}{@{}l p{10.2cm}rr@{}}
\toprule ID&Actual input domain&$P$&$G$\\\midrule\endfirsthead
\toprule ID&Actual input domain&$P$&$G$\\\midrule\endhead
S01&$a\le1/4$, all variances&6&0\\
S02&$a\in[1/4,1/2]$, all variances&51&133\\
S03&$a\in[1/2,3/4]$, all variances&142&1371\\
S04&$a\in[3/4,1]$, $d\le1/4$, all variances&71&364\\
S05&$a\in[3/4,1]$, $d\in[1/4,3/4]$, all variances&170&554\\
S06&$3/4\le d\le a\le1$, $V_a\le1/2$&95&300\\
S07&The fourteen interfaces in Table~\ref{S-src:residual-domains}&49&34\\
S08&$a\in[7/8,1]$, $d\in[3/4,7/8]$, $e\in[3/16,1/2]$,
 $V_a\in[1/2,1]$&18&14\\
S09&$3/4\le d\le a\le13/16$, $T_2\in[25/16,13/8]$, $V_a\ge1/2$&14&16\\
S10&$a\in[13/16,1]$, $3/4\le e\le d\le7/8$,
 $T_3\in[37/16,11/4]$, $V_a\ge1/2$&55&58\\
S11&$7/8\le d\le a\le1$, $e\in[3/4,1]$,
 $T_3\in[5/2,3]$, $V_a\ge1$&234&94\\
S12&The head domain of S11, $V_a\in[1/2,1]$&195&338\\
S13&$7/8\le d\le a\le1$, $e\in[3/16,3/4]$, $V_a\in[1/2,1]$&42&97\\
\midrule Total&&1142&3373\\\bottomrule
\end{longtable}

S03.P4 has heads $1,a$, $a\in[11/16,3/4]$, next cap $1/16$ and
parent variance $V_a\in[0,1/25]$.
The direct bound \Meqref{src:s03-p4-direct} covers $[0,1/100]$,
replacing four anchors and one 420-coefficient moment box.
The adjoining Gaussian leaf covers $[1/100,1/25]$ with the same
actual suffix. S01 keeps its six remaining polynomial objects on
their full domains; its two unbounded exits are analytic.

\begin{table}[htbp]\centering
\begin{tabular}{@{}lllll@{}}
\toprule S07 interface&$a$&$d$&$e$ or sum&$V_a$\\\midrule
P26&$[3/4,13/16]$&$[3/4,13/16]$&$T_2\in[3/2,25/16]$&$[1/2,\infty)$\\
G7&$[13/16,7/8]$&$[3/4,7/8]$&$[0,3/16]$&$[1/2,\infty)$\\
P29&$[13/16,7/8]$&$[3/4,7/8]$&$[3/16,1/2]$&$[1/2,\infty)$\\
P30&$[13/16,7/8]$&$[3/4,7/8]$&$[1/2,3/4]$&$[1/2,\infty)$\\
G17&$[7/8,1]$&$[3/4,7/8]$&$[0,3/16]$&$[1,\infty)$\\
P33&$[7/8,1]$&$[3/4,7/8]$&$[3/16,1/2]$&$[1,\infty)$\\
P34&$[7/8,1]$&$[3/4,7/8]$&$[1/2,3/4]$&$[1,\infty)$\\
G15&$[7/8,1]$&$[3/4,7/8]$&$[0,3/16]$&$[1/2,1]$\\
P47&$[7/8,1]$&$[3/4,7/8]$&$[1/2,3/4]$&$[1/2,3/4]$\\
P49&$[7/8,1]$&$[3/4,7/8]$&$[1/2,3/4]$&$[3/4,1]$\\
G8&$[7/8,1]$&$[7/8,1]$&$[0,1/4]$&$[1,\infty)$\\
P35&$[7/8,1]$&$[7/8,1]$&$[1/4,1/2]$&$[1,\infty)$\\
P36&$[7/8,1]$&$[7/8,1]$&$[1/2,3/4]$&$[1,\infty)$\\
G16&$[7/8,1]$&$[7/8,1]$&$[0,3/16]$&$[1/2,1]$\\
\bottomrule
\end{tabular}
\caption{The fourteen S07 domains. The five G rows use
Proposition~\ref{S-src:complementary-domains}. The nine P rows retain
49 polynomial objects and 34 Gaussian cells.}
\label{S-src:residual-domains}
\end{table}

\begin{proposition}[Direct comparison for three retained heads]
\label{S-src:complementary-domains}
Fix $b\in I$ and retain the three actual heads $1,a,d$ with
$1\ge a\ge d>0$. Let $c$ cap the complete suffix. Write $V_a$ for the variance after $1,a$ and
$v=V_a-bq d^2$. For every $\eta\ge0$ one has $J_\eta>C(b)$ if
\[
 \begin{array}{ll}
 \text{(i)}&a+d\ge25/16,\quad c\le3/16,\quad V_a\ge1/2,\\
 \text{(ii)}&c\le1/4,\quad V_a\ge1 .
 \end{array}
\]
\end{proposition}
\begin{proof}
Set $\eta=0$, $S=a+d$ and $\sigma=\sqrt v$. By
Lemma~\Mref{src:symmetric} the loss for a Gaussian suffix is at
most $\Phi((bS-q)/\sigma)/108$. The full suffix costs an additional
$E<7c/(25\sigma)$ by \eqref{M-src:BE}--\eqref{M-src:K} and
Lemma~\Mref{src:one-cdf}. In (ii), $v\ge3/4$ and $\sigma>4/5$,
so the total loss is below $1/108+7/80<51/500$.

In (i), $v\ge1/4$. For $\sigma\ge4/7$ the loss is below
$1/108+147/1600<51/500$. On $1/2\le\sigma\le4/7$ one has
$q-bS\ge-1/2$. Hence the Gaussian loss is at most
$\Phi(1)/108<17/2160$, by $\phi(0)<2/5$ and
$\int_0^1e^{-t^2/2}\,dt\le1-1/6+1/40$.

On the all-zero head mask, of mass $m=q^3>(127/250)^3>13/100$,
the Gaussian success probability is $T=\Phi(-b(1+S)/\sigma)$.
The actual success probability is nonnegative on this mask. The
unconditional comparison error is therefore at most $mT+(1-m)E$.
Now $b(1+S)/\sigma\ge(13/27)(41/16)(7/4)>43/20$ and $T<1/50$:
use $\Phi(-x)\le\phi(0)e^{-x^2/2}/x$ for $x>0$ and
$e^{(43/20)^2/2}>\sum_{j=0}^5(23/10)^j/j!>19/2$.
Since $E<21/200$, the overall loss is less than
\[
 \frac{17}{2160}+\frac{87}{100}\frac{21}{200}
       +\frac{13}{100}\frac1{50}
 =\frac{51}{500}-\frac{97}{540000}.
\]
\end{proof}

In Table~\ref{S-src:residual-domains} the next weight $e$ caps the
whole ordered suffix. Thus G7, G15, G16 and G17 satisfy (i), and G8
satisfies (ii), on every closed face and throughout their stated
variance ranges. These five domains account for $11,21,18,1,2$
Gaussian cells, respectively. The remaining nine domains use the
finite conditions below.

\begin{proposition}[Finite source implication]\label{S-src:finite-components}
On each residual S01--S13 domain, the exact data certify:
the complete ordered head geometry and all parent--child splits;
the strict variance entrances above; the pointwise and moment
conditions \eqref{S-src:pointwise}--\eqref{S-src:residual},
interpolated by \eqref{S-src:four-anchor}; and
\eqref{S-src:Gaussian-test} on every Gaussian cell.
Together with the direct replacements, these conditions exclude
source failure on each component.
\end{proposition}
\begin{proof}
The component readers in \path{data/source_middle_dependencies.json}
reconstruct rational vertices, moment polynomials, Bernstein
coefficients, normal bounds and physical coverage from the exact inputs.
All independent active halfspace systems are enumerated.
Lower square-mass bounds use convex minimization, not vertex maximization.
Retaining additional actual tails changes the variance by
$v=V_a-r\sum_{j=2}^mh_j^2$, for both its lower and upper bounds.
A missing next head belongs to the nonretained cap branch; every
retained-head branch has a positive actual lower bound.
All split faces are closed. The finite verification theorem and the
four-anchor lemma now give \eqref{S-src:bad-expectation}'s contradiction.
The register fields \texttt{paper\_id}, \texttt{canonical} and
\texttt{independent\_entries} bind each mathematical component to its
exact input and reconstruction; a stored success flag is not a premise.
\end{proof}

\begin{lemma}[Source coverage]\label{S-src:cover}
The thirteen input domains cover every normalized actual vector and
every $V_a\ge0$.
\end{lemma}
\begin{proof}
For $a\le3/4$ split at $1/4,1/2$ (S01--S03). For $a\ge3/4$,
split $d$ at $1/4,3/4$ (S04,S05), leaving $a,d\ge3/4$.
Use S06 if $V_a\le1/2$. Otherwise, if $a\le13/16$, split
$T_2\in[3/2,13/8]$ at $25/16$ (S07.P26,S09).

Now $a\ge13/16$. If $d\le7/8$ and $e\ge3/4$, ordering gives
S10's full sum range $[37/16,11/4]$.
If $d\le7/8$, $e\le3/4$, split $a$ at $7/8$.
Below this cut, split $e$ at $3/16,1/2$ (G7,P29,P30 of S07).
Above it, for $V_a\ge1$ use the same cuts (G17,P33,P34);
for $V_a\le1$ use G15, S08, and P47/P49, the last split at $V_a=3/4$.

Finally $d\ge7/8$. If $e\ge3/4$, the sum is in $[5/2,3]$,
giving S11/S12 according to $V_a\ge1$ or $V_a\le1$.
For $e\le3/4$, $V_a\ge1$, split $e$ at $1/4,1/2$
(G8,P35,P36). For $V_a\in[1/2,1]$, split at $e=3/16$
(G16,S13). Every cut face, including an absent $d$ or $e$, is included.
\end{proof}

\begin{proof}[Proof of Theorem~\ref{S-src:theorem}]
By Lemma~\ref{S-src:cover}, the counterexample lies in a source component.
Proposition~\ref{S-src:finite-components} excludes it using only its
proper subvectors at the fixed bias $b$. This proves the source theorem
without main-bias induction or transference.
\end{proof}

\subsection{The middle counterexample entrances}\label{S-mid:entrance}
\begin{theorem}[The middle interval]\label{S-mid:theorem}
Every nonempty finite positive vector satisfies
$J_w^>(p)\ge p$ for $p\in[p_L,p_H]=[13/40,329459/10^6]$.
\end{theorem}
Fix a least-positive-coordinate counterexample at one such $p$ and
normalize its maximum to one. For its entire original centered tail $Z$,
put
\[
 L=\Pp(Z\le-q),\quad U=\Pp(Z>p),\quad V=\Var(Z),\quad
 \Delta=\sum_{\rm original\ tails}t_i^2(1-t_i),\qquad q=1-p.
\]
Failure means $qU<pL$. The case $L=0$ is impossible by the exact
unit decomposition. Otherwise the already proved source, exclusion
coupling and Lemma~\ref{M-lem:affine-source-separation} give
\begin{equation}\label{S-mid:L-floor}
 L>\ell:=37/100.
\end{equation}
Indeed the actual $b=p/q$ lies in
$[13/27,329459/670541]\subset[12/25,99/200]$, where
$C(b)/b-G_b(x)>1/2500$ for $0\le x\le\ell$.
This contradicts \eqref{M-eq:source-to-low} if $L\le\ell$.

The upper entrances are
\begin{equation}\label{S-mid:global-entrance}
 V<V_*:=1389/500,\qquad \Delta<D_*:=2011/1000.
\end{equation}
To prove them set $r=pq$, $\delta=1/2-p$, and $t=V+r$.
The unit gives $r\sum_iw_i^3=t-r\Delta$, so the structural
Berry--Esseen inequality yields
$r\Delta<t-(\delta/K)t^{3/2}$. Consequently
\[
 V<(K/\delta)^2-r,\qquad
 \Delta<\frac4{27r}(K/\delta)^2,
\]
using $\max_{z\ge0}z^2(1-z)=4/27$.
Both envelopes increase for $3/10\le p\le1/3$.
For completeness, set $s=1-2p$,
$A(s)=1/s+s+\sqrt{1-s^2}/(2s)$; then
$K/\delta=(3723/10000)A(s)$, $A'<0$ and
\[
 (A/\sqrt{1-s^2})'
 =\frac{3s^2-1}{s^2(1-s^2)^{3/2}}-\frac1{2s^2}<0.
\]
The first envelope decreases with $s$, using $A\ge1/s$ and
$4(3723/10000)^2(1-(2/5)^2)-(2/5)^4>0$.
At $p_H$, $\sqrt r<23500839/50000000$ gives
$K<K_H:=1476498716256363/5000000000000000$.
The exact rational comparisons
$(K_H/(1/2-p_H))^2-r_H<1389/500$ and
$4(K_H/(1/2-p_H))^2/(27r_H)<2011/1000$
prove \eqref{S-mid:global-entrance}, where $r_H=p_H(1-p_H)$.

For any fixed retained $H_2,H_3$ including the unit, remainder variance
$v\ge0$ and cap $c\ge0$, the full-sum entrance ratio
$R(p)=K(p)(rH_3+cv)/(\delta(rH_2+v)^{3/2})$ increases with $p$.
Indeed, writing $s=1-2p$,
\begin{equation}\label{S-mid:BE-bias-derivative}
 \frac{R'}R=\frac1\delta+
 \frac{s(-2+1/(4\sqrt r))}{1-2r+\sqrt r/2}
 +\frac{sH_3}{rH_3+cv}-\frac{3sH_2}{2(rH_2+v)}.
\end{equation}
On $[3/10,1/2)$ its four terms are at least $5,-8/7,0,-20/7$,
respectively, so $R'/R\ge1$. Thus a fixed-head comparison at $p_H$
covers the full middle bias interval. The unit makes both full-sum
denominators positive even when $v=0$; a conditional suffix normal
bound still requires $v>0$.

For the lower variance entrance let $W=Z-p$.
The low event gives $W_-\ge1$, while $\{W_+>0\}=\{Z>p\}$.
Hence $\E W_+\ge L-p>0$, $\E W_-^2\ge L$, and
$\E W_+^2\ge(L-p)^2/U$. Using $qU<pL$,
\[
 V\ge L-p^2+(L-p)^2/U
 >F(L,p):=L-p^2+\frac{q(L-p)^2}{pL}.
\]
On $L\ge p$, $F_L\ge1$ and
$F_p=-2p-(L-p)(L+p(1-2p))/(p^2L)<0$. Therefore
\begin{equation}\label{S-mid:variance-floor}
 V>V_F:=F(37/100,p_H)
       =\frac{3297361835762607677}{12189983000000000000}.
\end{equation}
The low threshold atom contributes to $W_-$; the atom $Z=p$ contributes
to neither positive-part event. Thus both boundary conventions agree
with the strict target.

\subsection{Analytic exclusions for six middle domains}
\label{S-mid:multihead-analytic}\label{S-mid:small-entrances}

Here $p\in[p_L,p_H]=[13/40,329459/10^6]$, $q=1-p$,
$r=pq$, $\ell=37/100$, and $D_*=2011/1000$.
The normalized actual tails are $1\ge a\ge d\ge e\ge f\ge\cdots$,
$T=a+d+e$, and
\[
 L=\Pp\left(\sum_{\rm tails}t_i(B_i-p)\le-q\right),\qquad
 \Delta=\sum_{\rm tails}t_i^2(1-t_i)\le D_*.
\]
Absent heads are zero only in geometric comparisons.
Every suffix below is the complete actual suffix. Main minimality,
when invoked, means strict mean-success at least $p$ for every
nonempty proper subvector at this same bias.

For a suffix $R$ of cap $c<1$ and variance $v$,
\begin{equation}\label{S-mid:multihead-variance}
 v\le\frac{2D_*}{9(1-c)},
\end{equation}
because $t_i^2\le t_i^2(1-t_i)/(1-c)$ and $r\le2/9$.
For $v>0$, \eqref{M-src:BE} gives
\begin{equation}\label{S-mid:multihead-BE}
 \sup_x|\Pp(R\le x)-\Phi(x/\sqrt v)|
 \le K(p)c/\sqrt v<\frac{3c}{10\sqrt v}.
\end{equation}
Indeed $r\ge351/1600$, $\sqrt r<19/40$, and
$K(p)<2378997/8000000<3/10$. Conditional mask probabilities sum
to one, so this error is paid once.

Write $H_v(t)=2v^2/(t^4+3v^2)$. The exact moments
$\E(-R)^3=-r(1-2p)\sum_i t_i^3\le0$ and
$\E R^4=3v^2-r(6r-1)\sum_i t_i^4\le3v^2$ give
\begin{equation}\label{S-mid:multihead-fourth}
 \Pp(R\le-t)\le H_v(t)\qquad(t>0,\ 0<v<t^2).
\end{equation}
Under main minimality, every nonempty suffix used here is proper, so
\begin{equation}\label{S-mid:multihead-induction}
 \Pp(R\le-t)\le\Pp(R<0)\le1-\Pp(R>0)\le q
 \qquad(t>0).
\end{equation}
No atom at zero is discarded. If the suffix is empty and $t>0$,
its weak failure probability is zero.

\begin{lemma}[A chord bound]\label{S-mid:multihead-convex}
For $h_j\ge0$, $\sum_jh_j\le A_*$, and $g$ convex throughout
$[q-pA_*,q+qA_*]$,
\begin{equation}\label{S-mid:multihead-chord}
 \E g\left(q+\sum_jh_j(B_j-p)\right)
 \le qg(q-pA_*)+pg(q+qA_*).
\end{equation}
\end{lemma}
\begin{proof}
At total $A=\sum h_j$, the random variable $\sum h_jB_j$ lies in
$[0,A]$ and has mean $pA$. Average the chord of $g$ on that interval.
The resulting $qg(q-pA)+pg(q+qA)$ increases with $A$:
its derivative is $pq\{g'(q+qA)-g'(q-pA)\}\ge0$.
One-sided derivatives give the same conclusion for nonsmooth $g$.
\end{proof}
Capped packing and normal variance endpoints are supplied once and
for all by Lemmas~\ref{S-prob:convex-heads} and
\ref{S-prob:variance-endpoints}; their threshold domains are checked below.

\begin{proposition}[Small retained sums]\label{S-mid:multihead-small-sum}
Each of $T\le9/10$, $(T\le6/5,\ e\le1/5)$, and
$(T\le3/2,\ e\le1/10)$ implies $L<\ell$ without main minimality.
\end{proposition}
\begin{proof}
Retain $a,d,e$. The three cases use the following chord and cap data:
\[
\begin{array}{c|ccccc}
 &A_*&c&v_0&(t_-,t_+)&[\sigma_-,\sigma_+]\\ \hline
0&9/10&3/10&1/9&(11/30,19/15)&[1/3,4/5]\\
1&6/5&1/5&1/16&(4/15,22/15)&[1/4,3/4]\\
2&3/2&1/10&1/36&(1/6,5/3)&[1/6,3/4]
\end{array}
\]
Here $t_-=1-(1+A_*)/3>0$, $t_+=(2/3)(1+A_*)$ lower
the chord thresholds, and $q\le27/40$, $p\le1/3$.
For $v\le v_0$, Cantelli's function $g(t)=v/(v+t^2)$ is convex
on the whole threshold interval since $t_-^2\ge v_0/3$.
The chord bound gives
\[
 L\le\frac{27}{40}\frac{v_0}{v_0+t_-^2}
       +\frac13\frac{v_0}{v_0+t_+^2}
 \in\left\{\frac{41845}{127959},
           \frac{766995}{2358824},\frac{8261}{24240}\right\}<\ell.
\]
For $v\ge v_0$, \eqref{S-mid:multihead-variance} gives
$\sigma=\sqrt v\in[\sigma_-,\sigma_+]$:
the three variance bounds are $2011/3150<16/25$,
$2011/3600<9/16$, and $2011/4050<9/16$.
The Gaussian tail is convex at every positive threshold, so
\[
 L\le F_i(\sigma):=\frac{27}{40}\Phi(-t_-/\sigma)
                +\frac13\Phi(-t_+/\sigma)+\frac{3c}{10\sigma}.
\]
The rational normal rules below give
\[
\begin{array}{c|cc}
i&F_i(\sigma_-)\text{ at most}&F_i(\sigma_+)\text{ at most}\\ \hline
0&4940323240543/13440000000000&901697/2457600\\
1&262711/750000&2289637/6750000\\
2&7163/24000&877/2700
\end{array}
\qquad <\ell.
\]
The variance endpoint lemma completes all three cases. At $v=0$
every threshold is positive, so $L=0$.
\end{proof}

\begin{proposition}[Small fourth weight]\label{S-mid:multihead-small-fourth}
Under main minimality, $3/2\le T\le9/5$ and $f\le7/40$ imply $L<\ell$.
\end{proposition}
\begin{proof}
Retain $a,d,e$. All thresholds are at least $q-pT\ge1/15$.
For $0<v\le4/49$, split the head masks into three disjoint classes.
When $a,d$ are unselected, \eqref{S-mid:multihead-induction}
bounds their total contribution by $q^3$.
When only $d$ is selected, $d\ge(T-1)/2$ gives threshold
$q-pT+d\ge(1/2-p)(1+T)\ge17/40$ and mass $pq^2\le4/27$.
The remaining masks select $a$ or select both $d,e$; their thresholds
are at least $q\ge67/100$, using $a\ge T/3$ and $d+e\ge T-1$,
and their total mass is $p+qp^2\le11/27$. Hence
\[
\begin{aligned}
 L&\le(27/40)^3+\frac4{27}H_v(17/40)
                   +\frac{11}{27}H_v(67/100)\\
 &\le(27/40)^3+\frac4{27}H_{4/49}(17/40)
                   +\frac{11}{27}H_{4/49}(67/100)<\ell.
\end{aligned}
\]
Both fourth-moment applications are valid since
$4/49<(17/40)^2<(67/100)^2$.

For $v\ge4/49$, \eqref{S-mid:multihead-variance} gives
$2/7\le\sigma<3/4$ because $v\le4022/7425<9/16$.
Capped convex packing enlarges the Gaussian amplitudes to $(1,4/5,0)$;
every intermediate threshold stays positive.
The resulting bound is
\[
\begin{split}
 F_{45}(\sigma)={}&(27/40)^2\Phi(-1/(15\sigma))
 +\frac29\Phi(-13/(15\sigma))+\frac29\Phi(-16/(15\sigma))\\
 &+\frac19\Phi(-28/(15\sigma))+\frac{21}{400\sigma}.
\end{split}
\]
Its endpoint bounds are
$F_{45}(2/7)\le8879271031/24000000000<\ell$ and
$F_{45}(3/4)\le31523/86400<\ell$.
The common endpoint lemma applies. The empty suffix gives $L=0$.
\end{proof}

\begin{proposition}[Two large heads]\label{S-mid:multihead-two-large}
Under main minimality, $a+d\ge8/5$ and $e\le1/5$ imply $L<\ell$.
\end{proposition}
\begin{proof}
Retain $a,d$ and include $e$ in the complete remainder, of cap $1/5$.
Put $A=a+d\in[8/5,2]$. Every threshold is positive since
$q-pA\ge1-3p>0$. For $0<v\le81/400$, the no-head contribution
is at most $q^3$ by \eqref{S-mid:multihead-induction}.
Both single-head thresholds are at least $11/15$. On this range,
\[
 H_v''(t)=\frac{8v^2t^2(5t^4-9v^2)}{(t^4+3v^2)^3}\ge0.
\]
Thus at fixed $A$ their sum of losses is maximized at $(a,d)=(1,A-1)$.
The function
$H_v(qA-p)+H_v(2-p-pA)$ decreases with $A\le2$: its derivative
$qH_v'(qA-p)-pH_v'(2-p-pA)\le0$, because the first argument is
smaller and $H_v$ is decreasing and convex.
Both arguments decrease with $p$. The double-head threshold is at
least $26/15$. Therefore
\[
 L\le(27/40)^3+\frac29\{H_{81/400}(11/15)+H_{81/400}(17/15)\}
                    +\frac19H_{81/400}(26/15)<\ell.
\]
All thresholds have square greater than $81/400$.

For $v\ge81/400$, $9/20\le\sigma<3/4$ by
\eqref{S-mid:multihead-variance}. Increasing the two Gaussian amplitudes
to one is valid along a positive-threshold path. Dropping the positive
offset $1-3p$ gives
\[
 L\le F_{8,12}(\sigma):=
 \tfrac12(27/40)^2+\tfrac49\Phi(-1/\sigma)
                    +\tfrac19\Phi(-2/\sigma)+\frac3{50\sigma}.
\]
The endpoint bounds are
$F_{8,12}(9/20)\le1325729/3600000<\ell$ and
$F_{8,12}(3/4)\le10481/28800<\ell$.
The empty case is direct and the common endpoint lemma covers the rest.
\end{proof}

\begin{corollary}[Small-third entrances]
\label{S-mid:multihead-small-third}\label{S-mid:multihead-bridge}
Under main minimality, $e\le1/10$ implies $L<\ell$.
Without minimality, if $v_2$ is the variance of the complete suffix
after $a,d$, then
\begin{equation}\label{S-mid:small-third-bridge}
 e\le1/5,\quad L\ge\ell,\quad\Delta\le D_*
 \quad\Longrightarrow\quad v_2<1/4.
\end{equation}
\end{corollary}
\begin{proof}
For the first assertion use the preceding three propositions on
$T\le3/2$, $3/2\le T\le9/5$, and $T\ge9/5$.
In the last case $a+d\ge17/10>8/5$.
For the second, if $v_2\ge1/4$, its cap is $1/5$ and
$1/2\le\sigma<3/4$. The Gaussian comparison with amplitudes $(1,1)$
does not require $a+d\ge8/5$, so $L\le F_{8,12}(\sigma)$.
The extra endpoint satisfies
$F_{8,12}(1/2)\le260033/720000<\ell$, a contradiction.
\end{proof}

\paragraph{Rational endpoint verification.}
Use $I_1(x)=x-x^3/6$, $I_3(x)=x-x^3/6+x^5/40-x^7/336$
and the common normal rule \eqref{S-g57:rational-upper-tail}.
The first-tail inputs $(c,n,x)$ for $F_0$ are
$(39/100,3,11/10)$ and $(39/100,1,11/24)$; for $F_1$ they are
$(39/100,1,16/15)$ and $(39/100,1,16/45)$; for $F_2$ they are
$(39/100,1,1)$ and $(39/100,1,2/9)$.
The second-tail bounds are respectively
$(1/1000,1/10)$, $(1/1000,1/25)$ and $(1/1000,2/125)$.
For $F_{45}(2/7)$ use $(199/500,1,7/30)$ on its first term and
$7/5000,11/100000,10^{-9}$ on the other three.
For $F_{45}(3/4)$ use $1/2,1/6,1/8,1/50$;
the $1/6$ bound at $52/45$ follows from $(39/100,1,52/45)$.
For $F_{8,12}$ the two tail bounds are
$(2/125,1/100000)$ at $9/20$, $(1/8,1/200)$ at $3/4$,
and $(3/100,1/10000)$ at $1/2$.

The remaining tails follow from Mills' inequality and the positive
Taylor sum for the exponential:
\begin{equation}\label{S-mid:multihead-Mills}
 \Phi(-x)\le\frac{\phi(x)}x
 <\frac{2}{5x}\left(\sum_{j=0}^{m}\frac{(x^2/2)^j}{j!}\right)^{-1}.
\end{equation}
The exact rational inputs are
\[
\begin{array}{c|c|c@{\qquad}c|c|c}
x&m&\text{upper bound}&x&m&\text{upper bound}\\\hline
19/5&4&1/1000&19/12&3&1/10\\
88/15&4&1/1000&88/45&4&1/25\\
91/30&8&7/5000&56/15&11&11/100000\\
98/15&13&10^{-9}&64/45&2&1/8\\
112/45&3&1/50&20/9&8&2/125\\
40/9&10&1/100000&4/3&4&1/8\\
8/3&8&1/200&10&2&1/1000\\
2&4&3/100&4&7&1/10000
\end{array}
\]
Substitution gives every displayed endpoint bound.

These propositions exclude the entire closed domains of middle blocks
$0,1,4,5,8,12$: the first two use small sums; $4,5$ have
$3/2\le T\le9/5$, $f\le7/40$; and $8,12$ have $T\ge9/5$,
$e\le1/5$, whence $a+d\ge8/5$.
The exclusions include all shared faces and $v=0$.

\subsection{The sixteen remaining geometric leaves}\label{S-mid:cover}
The analytic exclusions give $T=a+d+e>9/10$, $e>1/10$ and remove
blocks $0,1,4,5,8,12$ completely. The active closed domains are below.
Here $m$ counts nonunit retained heads and $c$ caps the entire suffix;
the common implicit constraints are actual order and $e\ge1/10$.
The last column is the physical variance upper endpoint before
terminal splitting.
\begin{longtable}{@{}cllccc@{}}
\toprule
Block&$T$&Additional condition&$m$&$c$&$v$ upper\\\midrule\endfirsthead
\toprule Block&$T$&Additional condition&$m$&$c$&$v$ upper\\\midrule\endhead
2&$[9/10,6/5]$&$e\ge1/5$&3&$2/5$&$2859/5000$\\
3&$[6/5,3/2]$&none&3&$1/2$&$6991/10000$\\
6&$[3/2,9/5]$&$f\in[7/40,2/5]$&4&$2/5$&$6263/10000$\\
7&$[3/2,9/5]$&$f\in[2/5,3/5]$&4&$3/5$&$79239/100000$\\
9&$[9/5,21/10]$&$e\ge1/5,\ f\le1/4$&3&$1/4$&$13459/25000$\\
10&$[9/5,21/10]$&$f\in[1/4,3/5]$&4&$3/5$&$20497/25000$\\
11&$[9/5,21/10]$&$f\in[3/5,7/10]$&4&$7/10$&$3092/3125$\\
13&$[21/10,12/5]$&$e\ge1/5,\ f\le1/4$&3&$1/4$&$5769/10000$\\
14&$[21/10,12/5]$&$f\in[1/4,3/5]$&4&$3/5$&$85339/100000$\\
15&$[21/10,12/5]$&$f\in[3/5,4/5]$&4&$4/5$&$123857/100000$\\
16&$[12/5,13/5]$&none&3&$13/15$&$79993/50000$\\
17&$[13/5,14/5]$&$f\le1/2$&3&$1/2$&$323/400$\\
18&$[13/5,14/5]$&$f\in[1/2,14/15]$&4&$14/15$&$33049/20000$\\
19&$[14/5,3]$&$f\le1/5$&3&$1/5$&$27637/50000$\\
20&$[14/5,3]$&$f\in[1/5,3/4]$&4&$3/4$&$116651/100000$\\
21/22&$[14/5,3]$&$f\in[3/4,1]$&4&$1$&$47343/25000$\\
\bottomrule
\end{longtable}
These leaves cover all remaining actual vectors: ordering gives
$0\le f\le e\le T/3$, so the listed consecutive $T$ bands and
$e,f$ cuts are exhaustive. The omitted pieces are $T\le9/10$; $T\le6/5$, $e\le1/5$;
$T\in[3/2,9/5]$, $f\le7/40$; and
$T\in[9/5,12/5]$, $e\le1/5$. These are precisely the six
analytic exclusions.
Every shared face is closed. A missing $f$ enters a nonretained cap
row; at a shared face use one complete row with its own suffix.

If the retained tails have square mass in $[Q_-,Q_+]$ and defect at
least $d_-$, their remaining variance obeys
\begin{equation}\label{S-mid:variance-interface}
 \max(0,V_F-r_HQ_+)\le v\le
 \min\left(V_*-r_LQ_-,\,B,\,
                 \frac{r_H(D_*-d_-)}{1-c}\right),
 \qquad r_L=351/1600.
\end{equation}
Omit the last term at $c=1$; it follows from
$(1-c)v/r\le\Delta_{\rm remainder}$.
Here $B$ is the proved entrance cap for this exact head domain.
If $e\le1/5$, the small-third bridge adds
$1/4-r_L\sum_jh_{j,\min}^2$, with the sum over retained tails after
$a,d$. All subtractions use the actual $r$ before bounding endpoints.
Block 2 has $Q_+=18/25$ and the positive lower endpoint
\[
 V_F-r_H(18/25)=\frac{33960775829155011539}{304749575000000000000}.
\]
Block 3's lower endpoints are given below; all later physical
intervals may start at zero. Block 19 joins $[0,1/4]$ to its Gaussian
completion $[1/4,27637/50000]$ with the same suffix after $e$.
Blocks 21/22 split the same $v_f$ interval at $1/2$, with both
terminal ranges including that face.

\subsection{The terminal refinements}\label{S-mid:finite-terminal}
Block 3 is split at $T=27/20$, with the following exact data:
\[
\begin{array}{c|ccccc}
T&c&Q_-&Q_+&d_-&\lambda\\\hline
{}[6/5,27/20]&9/20&12/25&429/400&9/500&81/250\\
{}[27/20,3/2]&1/2&243/400&117/100&1617/32000&157/500
\end{array}
\]
The variance intervals are
\[
 \left[\frac{163665131091350438267}{4875993200000000000000},
       \frac{15759}{25000}\right],\qquad
 \left[\frac{14659928154344595191}{1218998300000000000000},
       \frac{6991}{10000}\right].
\]
Their complete ordered polytopes have seven and eight vertices.
Each static polynomial proves
$\Pp(S_{w,p}\le0)+\lambda L\le\E Q(Y)<1-p+\lambda\ell$,
contradicting $L\ge\ell$ and failure. These two templates have no
proper-subvector bonus.

Block 21 proves the stronger local $J_w^>(p)>p$ from
$T\in[14/5,3]$, $f\in[3/4,1]$, $v_f\in[0,1/2]$
and $p\in[p_L,p_H]$ alone.\label{S-mid:Cantelli-neighborhood}
All its bonus controls are zero, so this local implication has no
source, low-event, defect or induction premise.
Split $T$ at $29/10$ and $f$ at $7/8$; only the upper--upper
rectangle splits further by the actual fifth tail $g$:
\[
\begin{array}{c|c|c|ccc}
T&f&g&m&c&v\text{ upper}\\\hline
{}[14/5,29/10]&[3/4,7/8]&\text{all}&4&7/8&1/2\\
{}[14/5,29/10]&[7/8,1]&\text{all}&4&29/30&1/2\\
{}[29/10,3]&[3/4,7/8]&\text{all}&4&7/8&1/2\\
{}[29/10,3]&[7/8,1]&[0,1/2]&4&1/2&1/2\\
{}[29/10,3]&[7/8,1]&[1/2,3/4]&5&3/4&2849/6400\\
{}[29/10,3]&[7/8,1]&[3/4,1]&5&1&9641/25600
\end{array}
\]
The last two variance bounds are $1/2-r_Lg_l^2$.
Missing $g$ belongs to the fourth row; the last two retain actual
positive $g$. Every sum slab still constrains only $a+d+e$.
The six polynomials give $1-p-\E Q(Y)>0$ on these complete domains.
Their union covers the full block-21 interval, not just a neighborhood
of zero variance.

\begin{proposition}[Finite middle implication]\label{S-mid:finite-proposition}
There is no least-positive-coordinate counterexample with
$p\in[p_L,p_H]$, $L\ge37/100$, $V\le1389/500$ and
$\Delta\le2011/1000$.
\end{proposition}
\begin{proof}
The analytic exclusions leave the sixteen geometric leaves above;
\eqref{S-mid:variance-interface} bounds the same actual remainder
on each. Their polynomial obligations comprise fifteen templates
outside blocks 3 and 21, two for block 3 and six for block 21:
\[
 23\text{ templates},\quad58\text{ anchors},\quad67\text{ moment boxes},
 \quad21650\text{ strict residual coefficients}.
\]
The common finite verification theorem, the joint-moment comparison
and the four-anchor lemma check each on the whole real axis,
including every staircase jump and both unbounded rays.

No surviving middle polynomial has a positive unit induction bonus.
Static templates use the same original low event $L\ge\ell$;
block 21 has zero controls. Main minimality is used instead in the
analytic small-fourth and two-large-head arguments on their actual
nonempty proper suffixes at bias $p$. Empty suffixes are direct.
Block 19's Gaussian completion bounds its weak bad probability by
$669785376/10^9<1-p_H$ on the whole remaining closed variance range.
The joins at $1/4$ and $1/2$ preserve the same suffix.
Every case therefore contradicts failure.
\end{proof}

The exact terminal inputs are
\path{remaining_static_domains_exact.json},
\path{selected_domains_exact.json},
\path{remaining_terminal_candidates.json},
\path{main3_complete_exact.json} and
\path{main21_complete_exact.json}, registered in
\path{middle_inputs.json}.
The active proof map selects precisely the obligations just counted.
The source-to-middle interface is the analytic separation lemma;
its nine rational endpoint comparisons are reconstructed by
\path{common/verify_analytic_source_interface.py} in the release.
The reproducibility register binds these mathematical statements to
the exact readers and inputs.

\begin{proof}[Proof of Theorem~\ref{S-mid:theorem}]
A fixed-$p$ least-coordinate counterexample receives
\eqref{S-mid:L-floor} from the completed source proof and transference,
and \eqref{S-mid:global-entrance}--\eqref{S-mid:variance-floor} from
the actual-law entrances. Proposition~\ref{S-mid:finite-proposition}
excludes that vector. The source induction at $b$ and main induction
at $p$ are never premises of one another.
\end{proof}

\section{Four-color, spectral and conditional probability bounds}
\label{S-app:right}
\section{The two-coordinate contraction}
\label{S-right:contraction}

Write $q=1-p$ and $s=1-2p$. We prove the contraction identity
of Lemma~\Mref{right:two-head} at the weak threshold.

\begin{lemma}[A strict half-mass estimate]\label{S-right:half-mass}
Let $T=\sum_i v_iD_i$, where the $v_i$ are positive, the $D_i$ are independent
Bernoulli variables of parameter $0<\theta\le1/2$, and $c=\max_i v_i$.
Then $\Pp(T>\E T-(1-\theta)c)\ge1/2$.
\end{lemma}
\begin{proof}
For $X=v(D-\theta)$ define
$D_X(z)=\E(X-z)_+^2-\E(-X-z)_+^2$. Equality of the first two moments gives
$D_X(-z)=D_X(z)$. For $z\ge0$, putting $r=1-\theta$, direct substitution gives
\[
D_X(z)=\begin{cases}
(r-\theta)(\theta r v^2-z^2),&0\le z\le\theta v,\\
\theta(rv-z)^2,&\theta v\le z\le rv,\\
0,&z\ge rv.
\end{cases}
\]
These expressions are nonnegative. Conditioning on an independent summand
only translates $z$, so successive reflections of the summands of
$Z=T-\E T$ give $\E Z_+^2\ge\Var(Z)/2$.
Choose $I$ independently with probabilities $v_i^2/\sum_kv_k^2$.
Conditional on $I=i$, take $V$ uniform on $[0,1]$, set
$D_i=\mathbf1_{\{V>1-\theta\}}$, leave the other labels unchanged, and put
\[
 Z^*=\sum_{k\ne I}v_k(D_k-\theta)+v_I(V-\theta).
\]
Integration in $V$ proves
$\E[Z f(Z)]=\Var(Z)\E f'(Z^*)$. For $f(z)=z_+$ this gives
$\Pp(Z^*>0)=\E Z_+^2/\Var(Z)\ge1/2$. The law of $Z^*$ has no atom at zero,
and the same coupling satisfies $Z^*-Z\le(1-\theta)c$. Hence
$\{Z^*>0\}\subset\{Z>-(1-\theta)c\}$, including the required strict endpoint.
\end{proof}

\begin{lemma}[Two-head contraction]\label{S-right:two-head}
Under the hypotheses of Lemma~\Mref{right:two-head}, the weak success
probabilities before and after merging satisfy
\begin{equation}\label{S-right:merge-identity}
 J_{(a,b,u)}^\ge-p
 =p(J_{(a+b,u)}^\ge-p)+q(1-3p)H+pqR
 \quad\text{with } H,R\ge0 .
\end{equation}
\end{lemma}
\begin{proof}
Put $B=\sum_i u_i$, $\alpha=t-a$, $\beta=t-b$ and $\vartheta=p/q\le1/2$.
Independently at each tail coordinate couple two labels by assigning
$(1,0),(0,1),(0,0)$ probabilities $p,p,s$. Write the two tail sums as
$X,Y$. Conditional on a complete configuration of either label vector,
the other labels on its unselected coordinates are independent
Bernoulli$(\vartheta)$. The two threshold margins are exactly
\[
 \vartheta(B-\alpha)-(1-\vartheta)c-\beta=\frac{s(b-c)}{q}\ge0,
 \qquad
 \vartheta(B-t)-(1-\vartheta)c-\alpha=\frac{s(a-c)-pb}{q}\ge0.
\]
Here $0\le\alpha\le\beta<t$ and
$B=t/p-a-b\ge(1/p-2)t\ge t$. Equality would force $p=1/3$,
$a=b=t$, and then $c=0$ by the contraction hypothesis. Hence $t<B$.
Conditional on $X<\alpha$, the unselected weight total is $B-X$.
Lemma~\ref{S-right:half-mass} and the first margin give conditional
probability at least $1/2$ for $Y>\beta$. Similarly, when
$\beta\le Y<t$, the second margin gives conditional probability at
least $1/2$ for $X>\alpha$. In both applications the unselected
tail is nonempty since $t<B$; its maximum weight is at most $c$.
Consequently
\[
 \tfrac12\Pp(X<\alpha)\le\Pp(X<\alpha,Y\ge\beta)
 \le\tfrac12\Pp(\beta\le Y<t)+\Pp(Y\ge t).
\]
With $U$ having the original tail law, put $L=\Pp(U<t-a)$,
$A=\Pp(U\ge t-b)$, $H=\Pp(U\ge t)$ and $L_0=\Pp(U<t-a-b)$.
The displayed inequality gives $R=A+H-L\ge0$. Conditioning on the
two heads and on the merged head, respectively, gives
\[
 J_{(a,b,u)}^\ge=p^2(1-L_0)+pq(1-L+A)+q^2H,
 \qquad J_{(a+b,u)}^\ge=p(1-L_0)+qH .
\]
Subtracting $p$ gives \eqref{S-right:merge-identity}.
\end{proof}

\section{Spectral closure for the weighted threshold}
\label{S-right:spectral}\label{S-right:spectral-rows}
Use the $p$-biased orthonormal basis and the probability influences
of Theorem~\Mref{right:spectral-rows}. Write $d(t,L)$ for distance
to a lattice $L$. All terminating decimals below are exact.

\begin{lemma}[A two-frequency influence bound]\label{S-right:force-small-influence}
Let $329/1000\le p\le1/3$, $q=1-p$, $\tau=1247/20000$ and
let $f$ be increasing and Boolean with mean $\mu=p-\Delta<p$.
If $\mathcal E+2\Delta<\tau$, then $\max_i I_i>.51$.
\end{lemma}
\begin{proof}
Put $a=pq$ and $g=\mu+\sum_i I_i(B_i-p)$.
Suppose that $\max I_i\le.51$. We first verify the two block estimates
needed below. On a set $A$ of $m$ coordinates write $K=\sum_{i\in A}B_i$.
For any integer $r\ge mp$, covariance gives
\begin{equation}\label{S-right:block-sum}
 a\sum_{i\in A}I_i=\mathbb E[f(K-mp)]
 \le\mathbb E(K-r)_++(r-mp)\mu .
\end{equation}
For $m=2,r=1$ the right side is strictly smaller than
$p^2+(1-2p)p=a$, so at most one influence exceeds $1/2$. For
$m=2,\ldots,7$ choose $r=1,1,2,2,2,3$, respectively. Then
$\sum_{i\in A}I_i-m/4\le7/12$. Indeed the six polynomials
\[
 a(m/4+7/12)-\sum_{k=r+1}^m(k-r)\binom{m}{k}p^kq^{m-k}
 -(r-mp)p
\]
have nonnegative Bernstein coefficients of degree $m$ on
$[.329,1/3]$; their minima, in order, are
\[
 \frac{220759}{12000000},\quad 0,\quad
 \frac{8229233243}{1500000000000},\quad \frac1{27},\quad
 \frac{35}{1458},\quad
 \frac{20842983696609316627}{300000000000000000000}.
\]
For $m=1$ the same bound follows from $I_i\le.51$; for $m=0$ it is
immediate. Round every $I_i$ to a nearest $n_i/2$, $n_i\in\{0,1\}$,
and put $A=\{i:n_i=1\}$,
$V_r=a\sum_i(I_i-n_i/2)^2$.
If $V_r\le.02958$, the triangle inequality on the coefficient vectors
gives $\sqrt{a|A|}/2\le\sqrt{\operatorname{Var}g}+\sqrt{V_r}
\le\sqrt{2/9}+\sqrt{.02958}<\sqrt{2a}$, hence $|A|\le7$.
But $\operatorname{Var}g=\mu(1-\mu)-\mathcal E>a-\tau$,
since $\Delta=p-\mu$ and $\Delta\le p$. The identity
$\operatorname{Var}g=a(\sum_{i\in A}I_i-|A|/4)+V_r$
therefore yields $V_r>5a/12-\tau>.02958$, a contradiction.

We use the elementary estimate
\[
 |q+pe^{2\pi i t}|\le \exp(-16a t^2)\qquad (|t|\le1/2).
\]
Indeed put $u=4t^2$. On $[0,\pi/4]$ concavity of sine gives
$\sin(\pi|t|/2)\ge\sqrt2|t|$. Hence
$0\le\cos(\pi t)\le1-u$ and the squared modulus is at most
$1-8au+4au^2$. The sign of the derivative of
$-\log(1-8au+4au^2)-8au$ on $[0,1]$ is the sign of
$u(8a-1-4au)$. Its minimum therefore occurs at an endpoint.
At zero its value is zero, and at one we have
$1-4a\le.12< 1/8<e^{-2}\le e^{-8a}$ because
$.22\le a\le 2/9$ and $e^2<8$.

At the first frequency, replacing the possible $I_i>1/2$ by $1-I_i$
decreases $a\sum I_i^2$ by at most $(2/9)(2\cdot .51-1)$.
At the second frequency, $d(2I_i,\mathbb Z)=
2d(I_i,\tfrac12\mathbb Z)$. Independence and the modulus bound give,
with $b=.329$,
\[
 |\mathbb E e^{2\pi i g}|
 \le e^{-16[b(1-b)-\tau-(2/9)\cdot .02]}<.086,
 \qquad
 |\mathbb E e^{4\pi i g}|<e^{-64\cdot .02958}<.151.
\]
For either displayed exponent $-x$, the decimal upper bound $c$ follows
from $c\sum_{j=0}^{10}x^j/j!>1$.

To convert these two estimates to lattice distance let
$h(z)=(\arcsin\sqrt z)^2$. Its power series has positive
coefficients in every positive degree, so $h'''\ge0$ on
$(0,1)$. The quadratic Hermite interpolant at $0,3/4,3/4$ gives a
lower bound on $[0,1]$ because its remainder has the sign of
$z(z-3/4)^2$. It equals $Az+Bz^2$ with
\[
 A=8\pi^2/27-4\pi/(3\sqrt3)>1/2,\qquad
 B=(16/9)(\pi/\sqrt3-\pi^2/9)>5/4.
\]
The endpoints follow by continuity. Substituting $z=\sin^2(\pi t)$ gives
\[
 \pi^2 d(t,\mathbb Z)^2
 \ge 23/32-(7/8)\cos(2\pi t)+(5/32)\cos(4\pi t).
\]
Since $f$ is integer-valued, $\mathcal E=\mathbb E(f-g)^2\ge
\mathbb E d(g,\mathbb Z)^2$. Using $\pi<355/113$ therefore gives $\mathcal E-\tau$ at least
\[
 \frac{23/32-(7/8)(.086)-(5/32)(.151)}{(355/113)^2}-\tau
 =\frac{1853573}{4032800000}>0.
\]
The coefficient comparisons for $A,B$ use
$314159/100000<\pi<355/113$ and
$173205/100000<\sqrt3<173206/100000$. This contradicts
$\mathcal E+2\Delta<\tau$.
\end{proof}

\begin{lemma}[The nine three-bit cuts]\label{S-right:three-head-vertices}
For $329/1000\le p\le1/3$, the lower bound in
\Meqref{right:conditional-energy} is strictly greater than $1247/20000$
on the whole polytope \Meqref{right:type-polytope}.
\end{lemma}
\begin{proof}
Use the order of masks in Theorem~\Mref{right:spectral-rows}. Write $f_k$ for
the indicator of its final segment of size $k$. Then $m_k$ is the sum of
$p^{|z|}q^{3-|z|}$ over its successful masks $z$. For each $i=1,2,3$,
$u_{ik}$ is the sum of $p^{|z|}q^{2-|z|}$ over two-bit assignments for
which changing bit $i$ from zero to one changes $f_k$.
For support size $j$ choose the normalization row and $j-1$ independent
active inequalities. The numbers of candidate bases for $j=1,2,3$ are
$9,3\binom92=108,2\binom93=168$, respectively.

Let $D$ denote the
basis determinant and $N_k$ the Cramer numerator for weight $k$ in a
chosen support $K$. Set $M=\sum_{k\in K}N_km_k$,
$U_i=\sum_{k\in K}N_ku_{ik}$, and
$V=\sum_{k\in K}N_km_k(1-m_k)$. Feasibility requires each of
\[
 DN_k,\quad D(pD-M),\quad D(100U_1-51D),\quad D(qD-U_1)
\]
to be nonnegative. The desired scalar inequality at a feasible,
nonsingular basis is
\[
 P=20000DV+40000D(pD-M)-20000pq\sum_{i=1}^3U_i^2-1247D^2>0.
\]
Use the active equations $M=pD$, $100U_1=51D$ or $U_1=qD$ as appropriate
when setting up the basis. Substitute $p=329/1000+(1/3-329/1000)t$.
For a polynomial $A(t)=\sum_{j=0}^d a_jt^j$, its Bernstein coefficient
of index $i$ is $\sum_{j=0}^i\binom ij a_j/\binom dj$.
There are 20 identically singular bases. On the open interval, 205 other
bases have a feasibility polynomial with all Bernstein coefficients
nonpositive and at least one negative. In the remaining 60 bases $P$ has
all coefficients nonnegative with at least one positive. The two exact
endpoints are checked separately, skipping singular bases and testing
$P>0$ at every feasible basis. Singular bases add no vertex because
each vertex has an independent defining basis. This proves the bound
on the whole closed interval with no restriction on the original number
of coordinates. The companion reader computes these signs from the eight masks.

\end{proof}

\section{Fourier concentration and reward bounds}
\label{S-right:rewards}

For the actual tail in \eqref{M-right:slack}, the analytic tools used by the
finite certificates are pointwise cap supports, one-sided moment bounds,
and triangular concentration, followed by a variance-matched Poisson
comparison. We state the probability interfaces explicitly.
The integral-envelope certificates also use a variance-inflated
Poisson comparison. Each record retains the version and parameter
domain used in its inequality.

\begin{lemma}[The Fourier interface for actual three-color weights]
\label{S-right:triangle-interface}
Let independent uniform three-color labels be assigned to an arbitrary
finite collection $0<v_i\le h$, put $V=\sum_i v_i^2>0$, and let
$X_1,X_2,X_3$ be its three totals. For thresholds $t_1,t_2,t_3$, set
$D=\sum_c t_c-\sum_i v_i$ and $C=137/50$. The scalar Fourier
certificates specified below apply to both triangle probabilities
\[
 P_{\le}=\Pp(X_c\le t_c\text{ for all }c),\qquad
 P_{<}=\Pp(X_c<t_c\text{ for all }c).
\]
For every such collection,
\begin{align}
 P_{\le}&\le C h^2/V
       &&(0\le D\le h),\label{S-right:triangle-basic}\\
 P_{<}&\le
 \frac{C}{2V}\{D_+^2+\max(h^2,D_+^2)\}.
       \label{S-right:triangle-radius}
\end{align}
More generally, the polynomial-kernel test in the proof certifies the
radius profiles used in the reward tables on complete slack intervals,
including their final unbounded intervals. No restriction is imposed on
the dimension, the arithmetic of the weights, or their relative sizes.
\end{lemma}
\begin{proof}
Use the actual two-dimensional random vector and target center
\[
 Y=(X_1-X_3,(X_1+X_3-2X_2)/\sqrt3),\qquad
 c=(t_1-t_3,(t_1+t_3-2t_2)/\sqrt3).
\]
For $D\ge0$ the closed target is a triangle of circumradius
$2D/\sqrt3$ (a point at $D=0$). Write $P=P_{\le}$ in the Fourier
estimates below. Since $\sum_cX_c=\sum_i v_i$, both events are empty
for $D<0$, and $P_{<}=0$ also at $D=0$. The closed target can have positive mass at $D=0$.
For a Fourier variable $\xi$, the two relative phases of the factor
corresponding to $v_i$ can be taken as
$a=2v_i\xi_1$ and $b=v_i(\xi_1-\sqrt3\xi_2)$. Thus
$a^2+b^2-ab=3v_i^2|\xi|^2$. A scalar bound
\[
 \left|\frac{1+e^{ia}+e^{ib}}{3}\right|\le e^{-Q/k},
 \qquad Q=a^2+b^2-ab\le q,
\]
therefore gives a bound on the product for every actual weight vector:
if $Q=3h^2|\xi|^2\le q$ and $x=V/h^2$, then
$|\E e^{i\xi\cdot Y}|\le e^{-xQ/k}$. For each weight, its phase
quadratic is $Q_i=3v_i^2|\xi|^2\le Q=3h^2|\xi|^2$; also
$\sum_iQ_i=xQ$. This proves the implication uniformly in $N$.

For the basic estimate take
\[
 L(Q)=1-Q/36+Q^2/5184-Q^3/1679616,\quad
 g(u)=\mathbf1_{\{|u|\le1\}}L(29|u|^2),\quad
 \lambda^2=\frac{29}{12h^2},
\]
and write
\[
 A=\int_0^1L(29t)^2\,dt
   =\frac{44974446492281}{98738846760960},\qquad
 K(y)=\int_{\mathbb R^2}g(u)e^{i\lambda u\cdot(y-c)}\,du.
\]
The angular cosine lower polynomial through degree six and positivity
of $L$ give $\operatorname{Re}K(y)\ge\pi A$ throughout the target when
$D\le h$. Consequently its indicator is at most
$|K(y)|^2/(\pi^2A^2)$. Let
$H(z)=\int g(u)g(u-z)\,du$. It is nonnegative and supported on
$|z|\le2$, so expansion of the square and independence give
\[
 \Pp(\text{target})\le\frac{1}{\pi^2A^2}
 \int H(z)|\E e^{i\lambda z\cdot Y}|\,dz
 \le \frac{4}{29A^2}\int_0^{29}w(Q)\Phi_x(Q)\,dQ.
\]
Here $Q=29|z|^2/4$, $\Phi_x$ is the preceding product bound, and the
normalized autocorrelation has the explicit upper bound
\begin{gather*}
 w(Q)=\min\{A-L(29)^2[1-F_+(\sqrt{Q/29})],
                  L(Q)^2F_+(\sqrt{Q/29})\},\\
 F_+(s)=\min\{1-s,\,1-14s/11+7s^3/33+7s^5/55\}.
\end{gather*}
Indeed $2ab\le a^2+b^2$ bounds $H$ by the squared-kernel mass in the
two-disk intersection; the omitted area loses at least $L(29)^2$ per
unit area. The second bound follows from log-concavity of $L$ and the
same intersection area. The displayed $F_+$ bounds that area divided
by $\pi$. To see the area bound directly, the exact normalized area is
$F(s)=2(\arccos s-s\sqrt{1-s^2})/\pi$. It is convex, hence at most
the chord $1-s$. Also $F'(s)=-4\sqrt{1-s^2}/\pi$,
$\pi<22/7$, and $\sqrt{1-s^2}\ge1-s^2/2-s^4/2$ on $[0,1]$;
integration proves the second polynomial upper bound. The square-root
comparison follows by squaring its nonnegative right side.
Positivity, decrease and log-concavity of $L$ on $[0,30]$ are scalar
polynomial inequalities.
Both entries in the minimum defining $w$ are nonnegative and decreasing.

For completeness, the finite modulus tests use
$0\le a^2b^2(a-b)^2\le8Q^3/27$, the degree-$24$ cosine upper
polynomial, and Bernstein positivity on the whole rectangle
$[0,29]\times[0,8/27]$. They imply the central bound $e^{-Q/9}$
through $Q=493/50$, and the registered bounds $e^{-Q/k}$ on every
remaining frequency annulus through $29$. A frequency cell $[a,b]$
and a whole variance interval $[u,v]$ contribute at most
\[
 (b-a)w(a)\max_{u\le x\le v}xe^{-ax/k}.
\]
The maximum occurs at $\min(v,\max(u,k/a))$ when $a>0$, and equals
$v$ when $a=0$. Thus the $66$ closed variance intervals covering
$[137/50,10]$ give continuous bounds, whose largest rational upper
bound is $2.739927370614<137/50$. On the complete half-line $x\ge10$,
the central square-root lens loss exceeds $2/(5\sqrt x)$, while the
remaining annuli contribute less than $7/(20\sqrt x)$ to $xP$.
These comparisons follow by integrating $\sqrt Qe^{-xQ/9}$ and using
the maximum of $x^{3/2}e^{-ax/k}$ at $\max(10,3k/(2a))$.
The finite scalar endpoint payments consequently give
\[
 xP<\frac{36}{29A}-\frac{1}{20\sqrt x}<\frac{137}{50}.
\]
For $x\le137/50$, the probability bound $1$ completes
\eqref{S-right:triangle-basic}.

To retain the actual radius when $0<D\le h$, put $z=(D/h)^2$ and
replace the target lower bound $\pi A$ by $\pi A(z)$, where
\[
 A(z)=\int_0^1L(29t)L(29zt)\,dt.
\]
The autocorrelation and characteristic-function integrals are unchanged.
Six further whole variance intervals cover $[137/100,137/50]$ and
bound the same raw Fourier expression by $C/x$; this appendix is
needed because the probability bound $1$ cannot be multiplied by a
radius improvement. Exact Bernstein coefficients prove
$A(z)>0$ and $[A(1)/A(z)]^2\le(1+z)/2$ on $[0,1]$.
For $x\ge C/2$ these facts give $P\le C(1+z)/(2x)$.
For $x\le C/2$ that right side is at least $1$. When $D\ge h$,
apply \eqref{S-right:triangle-basic} with the larger cap $D$.
This proves \eqref{S-right:triangle-radius} on its entire domain.

Here is also an explicit interface for the signed kernels in the later
profiles. Let $g_0(t)$ be any real polynomial on $[0,1]$, choose
$g_{\min}\le\min(0,g_0(t))$ throughout that interval, and set
$\mu_k=\int_0^1g_0(t)t^k\,dt$ and $A_0=\int_0^1g_0(t)^2\,dt$.
Write $J_0(z)=(2\pi)^{-1}\int_0^{2\pi}\cos(z\cos\theta)\,d\theta$.
The degree-six and degree-eight angular cosine bounds give
\[
 \int_0^1g_0(t)J_0(\sqrt{zt})\,dt\ge M(z),\qquad
 M(z)=\sum_{k=0}^3\frac{(-1)^k\mu_k z^k}{4^k(k!)^2}
                   +\frac{g_{\min}z^4}{5\cdot147456}.
\]
The last term pays the possible negative part of $g_0$; no positivity
assumption on that kernel has been made. Suppose $M\ge m>0$ on
$[0,B/9]$. If $D/h\ge r>0$ and $B/r^2\le493/50$, use the radial
kernel $g_0(|u|^2)\mathbf1_{|u|\le1}$ with
$\lambda^2=B/(12D^2)$. Its real part on the target is at least
$\pi m$. Its autocorrelation, now possibly signed, has absolute value
at most $\pi A_0$ by Cauchy--Schwarz. The whole Fourier support lies
in the central modulus domain, and extension of the resulting positive
Gaussian integral to the plane yields
\begin{equation}\label{S-right:polynomial-kernel}
 P\le \frac{\pi A_0}{\pi^2m^2}
       \int_{\mathbb R^2}e^{-V\lambda^2|z|^2/3}\,dz
   =\frac{36A_0}{Bm^2}\frac{D^2}{V}.
\end{equation}
Polynomial lower bounds for $M$ and comparisons on adjoining slack
intervals are therefore sufficient to prove a global radius profile.
For example, the three recorded final kernels use
\[
 \begin{array}{c|c|c}
 B&g_0(t)&r\\\hline
 70&1-193t/100+39t^2/50&8/3\\
 80&1-111t/50+51t^2/50&57/20\\
 88&817/1000-2t+t^2&3
 \end{array}
\]
and the last exact coefficient is smaller than
$(137/50)(217/250)$. Together with the preceding low-radius and
intermediate-radius polynomial comparisons, they bound $P_{\le}$ for
$D>0$. On that range $P_{<}\le P_{\le}$, and at $D\le0$ we have
$P_{<}=0$ by the sum constraint. Thus the strict probability satisfies
\[
 P_{<}\le \frac{C}{x}
       \{(217/250)(D/h)_+^2+\tfrac12\mathbf1_{\{D>0\}}\}
 \qquad (D/h\in\mathbb R).
\]
This is the event used in \Meqref{right:quadratic-profile}. The final ray $D/h\ge3$ is paid by the single
coefficient comparison in \eqref{S-right:polynomial-kernel}, so it
requires neither a slack cutoff nor a dimensional cutoff.
All the finite polynomial and integral inputs in this proof, including
the necessary low-variance supplement, have separate formula, domain,
data, and auditor entries in the dependency manifest.
\end{proof}

For $\Lambda=\epsilon x/\rho$ let
$\mathcal F(\Lambda,u)=\E(N_\Lambda-\Lambda+u)_+^2$, with
$\mathcal F(0,u)=u_+^2$. Then for every real $u$,
\begin{equation}\label{S-right:poisson-comparison}
 \E(Z+u)_+^2\le\rho^2\mathcal F(\Lambda,u/\rho),\qquad
 \E[U(Z+u)_+^2]
 \le\epsilon x\rho^2\mathcal F(\Lambda,u/\rho+1).
\end{equation}
To prove the first inequality, if $W\ge0$ has
$\E W=\E W^2=\epsilon$, then
$\E(B-s)_+^2\le\E(W-s)_+^2$ for every $s$, because on $0\le s\le1$
\[
 (w-s)_+^2\ge(1-s^2)w^2-2s(1-s)w.
\]
The difference on $w\ge s$ is $s^2(w-1)^2$, and on $w\le s$ the right
side is nonpositive. Take $W=\rho\operatorname{Pois}(\epsilon/\rho)$,
condition on the other coordinates, and replace them successively. For
smooth convex $f$ with nondecreasing second derivative and $0\le a\le1$,
\[
 f(z+a)-f(z)-af'(z)
 =a^2\int_0^1(1-t)f''(z+at)\,dt
 \le a^2[f(z+1)-f(z)-f'(z)].
\]
For the interpolation, write $a_i=w_i/w_j$ for the actual suffix
$i>j$, so $0<a_i\le1$, $x=\sum_{i>j}a_i^2$, and put
$\lambda_0=\epsilon/\rho$. Let $N$ and the $N_i$ be independent
unit-rate Poisson processes. For $0\le t\le1$, define
\[
 Q_t=\sum_{i>j}a_i\{N_i((1-t)\lambda_0)-(1-t)\lambda_0\}
       +N(t\lambda_0x)-t\lambda_0x.
\]
With $D_af(z)=f(z+a)-f(z)-af'(z)$, the Poisson parameter derivative
formula and the preceding inequality give
\[
 \frac{d}{dt}\E f(Q_t)
 =\lambda_0\E\left[xD_1f(Q_t)-\sum_{i>j}D_{a_i}f(Q_t)\right]
 \ge0\qquad(0<t<1)
\]
for the stated class of smooth functions of at most quadratic growth.
Thus $\E f(Q_0)\le\E f(Q_1)$. The first endpoint is the centered
weighted Poisson sum obtained by successive replacement, divided by
$\rho$; the second is $N(\Lambda)-\Lambda$. Smooth convolution
approximations to $f(z)=(z+u/\rho)_+^2$ preserve convexity and the
nondecreasing second derivative. Their uniform quadratic bound permits
dominated convergence, proving the first inequality, also when $x=0$.
To obtain the second inequality in
\eqref{S-right:poisson-comparison}, condition separately on each $C_i=1$;
its added shift is $\rho a_i\le\rho$, and the remaining Poisson parameter
is at most $\Lambda$. Convexity permits enlargement to $\Lambda$, after
which summing the exact coefficients $\epsilon a_i^2$ proves the claim.
This argument preserves $\Var Z=\rho^2\Lambda$ and does not assert
independence of $U$ and $Z$ or full convex order.

A positive cap support has the form
$\mathcal G_j(z)\le M_j$ for $z\le0$ and
$\mathcal G_j(z)\le M_j(l+\ell z+bz^2)$ for $z>0$, with
$l\ge1$, $\ell,b\ge0$. For $t=\epsilon y$, $P=\Pp(Z>t)$ and
$M_2=\E(Z-t)_+^2$, it gives
\begin{equation}\label{S-right:positive-reward}
 F_j\le M_j\{1+(l-1)P+\ell\sqrt{PM_2}+bM_2\}.
\end{equation}
All its cap levels, the saturation half-line, and coefficient signs are
finite exact obligations. Square and tilted cap supports similarly give
$F_j\le M_j[f(t)+b\epsilon\rho x]$, where $f$ is a registered
nonincreasing function assembled from positive-part squares. Probability
upper bounds used here include $1$, the nonempty-tail bound $H$, Cantelli's
bound $V/(V+\theta^2)$ for $\theta>0$, shifted-square Markov bounds, and
the finite clipped-variance induction. The bound $H$ follows from
Lemma~\ref{S-left:central} at complementary bias $1-\epsilon$, with its
exact integer-power endpoint comparison. Empty tails are checked directly;
no nonempty-tail theorem is applied to them.

For the latter induction, if a proved lower bound is
$\Pp(Z<\theta)\ge\ell$, $\theta>0$, the fixed-threshold deletion product
and conditional Jensen give, for any integer $h\ge0$ and witness
$C^2\ell\ge V(1-\ell)$,
\[
 \Pp(Z<\theta)\ge(1-e_1)^h
       \left(\frac{\theta}{\theta+C}+he_0\right)
 \quad(e_0\le\epsilon\le e_1).
\]
Each of the six registered improvements uses only its preceding proved
lower bound, with downward rational rounding. Thus $1-\ell$ bounds
$\Pp(Z\ge\theta)$ and hence the required strict tail; no fixed-point
assumption is made. This application uses
Lemma~\ref{M-left:safe-deletion}. To spell out the reduction, put
$P=\Pp(Z<\theta)$ and $R=\E(\theta-Z\mid Z<\theta)$.
The positive fixed threshold in the uncentered sum is
$\lambda=\epsilon\sum_iw_i+\theta$. The deletion decrements divided by
$R$ have total $1-\theta/R$, so Lemma~\ref{S-left:product}, with clipping
at $\epsilon$ and completion of the numerical budget, gives
\[
 P\ge P_\rho(1-\theta/R),\qquad
 P_\rho(S)=\rho^k(1-S+k\epsilon),\quad k=\lfloor S/\epsilon\rfloor.
\]
This continuous convex staircase has every affine segment as a global
lower bound; hence $P\ge\rho^h(\theta/R+h\epsilon)$ for each integer
$h\ge0$. Conditional Jensen on the two parts of the same centered law
gives $R\le\theta+\sqrt{V(1-P)/P}$. Using $P\ge\ell$ and the directed
witness $C$ proves the displayed whole-band update. No new conditional
distribution is substituted for the original probability.

For large $x$, a certified triangular radius profile
$q_0(y-v_0)_+^2+c_*$ and constant pools $a_0,a_1$ yield
\begin{align}
 \frac{F_j}{\epsilon}\le{}&Cq_0\rho\left[
 \frac{\mathcal F(\Lambda,u/\rho)}{\Lambda}
 +\epsilon\frac{\mathcal F(\Lambda,u/\rho+1)}{\Lambda}\right]
 +\frac{Cc_*[a_0+\epsilon a_1]}{\rho\Lambda}
 +\epsilon+\frac{\epsilon}{\Lambda},
 \quad u=1-t-v_0.\label{S-right:tail-reward}
\end{align}
The underlying deterministic inequality is
$\min(1,a/(1-z))\le a(1+z)+z^2$ for $a\ge0$, $0\le z<1$,
applied to the removed squared-mass fraction $z=U/x$. It holds even when
$a$ and $z$ are dependent. At $z=1$, the probability bound is one and
$1\le a(1+z)+z^2=2a+1$, so this case is included as well. The two moments in
\eqref{S-right:poisson-comparison} and
$\E U^2\le\epsilon^2x^2+\epsilon\rho x$ pay every term.
The following lemma supplies the complete half-line comparison used here;
its correction for a nonzero inner offset is essential.

\begin{lemma}[A Poisson ratio on a whole half-line]
\label{S-right:poisson-ratio}
If $u(\lambda)$ is differentiable and
$u(\lambda)-2\lambda u'(\lambda)\ge0$, then
$\mathcal F(\lambda,u(\lambda))/\lambda$ is nonincreasing. In particular,
for every real $\alpha$, $\beta,\delta\ge0$ and $\lambda\ge L>0$,
\begin{equation}\label{S-right:corrected-curve}
 \frac{\mathcal F(\lambda,\alpha-\beta\sqrt{\lambda+\delta})}{\lambda}
 \le \frac{\mathcal F(L,z_L)}{L},\qquad
 z_L=\max\left\{\alpha-\beta\sqrt{L+\delta},
              -\frac{\beta L}{\sqrt{L+\delta}}\right\}.
\end{equation}
\end{lemma}

\begin{proof}
Let $N\sim\operatorname{Pois}(\lambda)$. Write
$k=\lfloor\lambda-u\rfloor$, $r=\lambda-u-k$, and, when $k\ge0$,
$Q=\Pp(N\ge k+1)$, $d=\Pp(N=k)$. Writing $d_-=\Pp(N=k-1)$ (zero when $k=0$), the factorial moments give
\[
 \E[N\mathbf1_{\{N\ge k+1\}}]=\lambda(Q+d),\qquad
 \E[N(N-1)\mathbf1_{\{N\ge k+1\}}]=\lambda^2(Q+d+d_-).
\]
Expanding the square and using $\lambda d_-=kd$ yields
$\mathcal F=(\lambda+u^2)Q+\lambda(1+k-\lambda+2u)d$.
On a cell with $k$ fixed, $Q'=d$ and $d'=(k/\lambda-1)d$, so
\[
 \frac{d}{d\lambda}\frac{\mathcal F(\lambda,u(\lambda))}{\lambda}
 =-\frac{(u-2\lambda u')(uQ+\lambda d)}{\lambda^2}
  -\frac{r(1-r)d}{\lambda}.
\]
Here $uQ+\lambda d=\E(N-\lambda+u)_+\ge0$. At an integer crossing
the entering atom's squared positive part and its first derivative
both vanish. For $k<0$ one has $u>\lambda$ and
$\mathcal F=\lambda+u^2$, which gives the same derivative sign.
For the curved shift increase $\alpha$ to
$\widehat\alpha=\max\{\alpha,\beta\delta/\sqrt{L+\delta}\}$. This can only increase
$\mathcal F$ and makes $u-2\lambda u'=\widehat\alpha-
\beta\delta/\sqrt{\lambda+\delta}\ge0$ throughout $[L,\infty)$.
Evaluation at $L$ gives \eqref{S-right:corrected-curve}.
\end{proof}

In the actual state application, throughout $a\ge a_i$,
$e_0\le\epsilon\le e_1<1/3$ and with the same $\Lambda=\epsilon x/(1-\epsilon)$,
\[
 \epsilon y\ge e_0+a_i\sqrt{e_0^2+e_0(1-e_0)\Lambda}.
\]
Thus the normalized shift in \eqref{S-right:tail-reward} has the form of
\eqref{S-right:corrected-curve}, with
$\alpha=(1-e_0-v_0)/(1-e_0)$,
$\beta^2=a_i^2e_0/(1-e_0)$ and $\delta=e_0/(1-e_0)$.
More explicitly, all the used offsets have $v_0\ge0$, and
\[
 \frac{u}{\rho}
 =1-\frac{v_0}{\rho}
   -a\sqrt{(\epsilon/\rho)\Lambda+(\epsilon/\rho)^2}
 \le1-\frac{v_0}{1-e_0}
   -a_i\sqrt{\frac{e_0}{1-e_0}\Lambda+
                 \left(\frac{e_0}{1-e_0}\right)^2}.
\]
The correlated term uses $\alpha+1$ and the same $\beta,\delta,\Lambda$.
Rational lower bounds for the two square roots in $z_L$ give upper shift
witnesses by squaring. The ordinary pool and the correlated $U$ pool also
use the same actual $\Lambda$, conditioning each coordinate of the latter
separately. The final parent domain is $0<\epsilon\le3/200$, with
$H=127/200$; narrower old constants are never extrapolated to it.

Here is the complete uniform flat terminal used to initialize that parent.
For $0<\epsilon\le E$, choose either
\[
 (E,H,T_1,T_2,T_3)=
 (.011,.6342,1.26,1.40,1.503)
 \quad\hbox{or}\quad(.015,.635,1.28,1.42,1.52).
\]
For $Q_1=577/500$, $Q_2=31/30$, $Q_3=1$, the quantitative statement is
\begin{equation}\label{S-right:flat-bound}
 \epsilon j\ge T_l
 \quad\Longrightarrow\quad
 F_j\le\epsilon\{(137/50)Q_l(1-\epsilon^2)/2+\epsilon\}
 \quad\text{for every }x\in[0,\infty).
\end{equation}
It follows by splitting the same actual $\Lambda$ at a fixed $L$.
The three parameter lists $(Q,v_0,c_*,L,z_0)$ are
\[
 \begin{gathered}
 (577/500,154/577,308/577,81/25,5/9),\\
 (31/30,4/31,16/31,7/2,15/28),\\
 (1,0,1/2,2401/625,25/49).
 \end{gathered}
\]
Put $C=137/50$, $a=7321/10000$, $c=139/1000$, $b=97/250$,
$d=T_l-1+v_0$, and $w=1-d$. On $\Lambda\ge L$ the certified global
positive-second-moment and first-moment bounds reduce the excess over
\eqref{S-right:flat-bound}, divided by $\epsilon$, to at most
$CQ\rho(A_\epsilon z+B_\epsilon z^2+D_\epsilon z^3)$,
$z=\Lambda^{-1/2}$, where
\[
 A_\epsilon=c(1+\epsilon)-2bd+(41/50)\epsilon w,
 \quad
 B_\epsilon=\frac{c_*(H+\epsilon)}{Q(1-\epsilon)^2}
       +\frac{d^2+\epsilon w^2}{2}+\frac{\epsilon}{CQ(1-\epsilon)},
 \quad D_\epsilon=c(d^2+\epsilon w^2).
\]
All three coefficients increase with $\epsilon$. At the upper endpoint
$E$, $B_E,D_E\ge0$, so this cubic is convex on $[0,z_0]$. It vanishes
at zero and its exact rational value at $z_0$ is negative in every listed
case, proving the whole large-variance half-line.
For $0\le\Lambda\le L$, including the empty tail, the square prefix gives
\[
 F_j/\epsilon\le\frac{8323}{10000T_l}
       \{[1+a(1-T_l)]_+^2+a^2L\}<CQ/2.
\]
The required coefficient bound $M_j\le(8323/10000)/j$ holds for every
$j\ge52$: put $A_m=(3m+1)(3m)!/((m!)^3 3^{3m})$. In the three residue
classes the balanced trinomial factorial formula reduces the assertion
to the exact $j=52$ comparison $A_{17}<8323/10000$ and the recurrence
$A_{m+1}/A_m=1-1/[9(m+1)^2]<1$. All $T_l/E\ge52$.
Finally $CQ/2<CQ(1-\epsilon^2)/2+\epsilon$ and the latter target is
increasing up to $E$, by the checked condition $1-CQE>0$.
This proves \eqref{S-right:flat-bound} on the full index and variance domains,
conditional only on the listed scalar moment inequalities and rational
endpoints. Those moment bounds include their own infinite Poisson-parameter
tail, recorded in the dependency manifest, rather than a Gaussian
asymptotic substitution.

\subsection{The actual probability interface for the nine integral bands}
\label{S-right:integral-interface}

The first nine records use $\lambda=\epsilon x$ in their Poisson
comparisons.  The following consequence of the same generator argument
specifies that normalization explicitly.  It also records the mixed
moment needed before integrating the conditional first-unused bounds.

\begin{lemma}[The Poisson comparison used by the integral records]
\label{S-right:inflated-poisson}
Let $C_i$ be independent Bernoulli variables of parameter
$0<\epsilon<1$, let $0\le a_i\le1$, and put
\[
 Z=\sum_i a_i(C_i-\epsilon),\qquad
 U=\sum_i a_i^2C_i,\qquad x=\sum_i a_i^2.
\]
Write $\mathcal F(\lambda,u)=\E(N_\lambda-\lambda+u)_+^2$ for
$N_\lambda\sim\operatorname{Pois}(\lambda)$, with
$\mathcal F(0,u)=u_+^2$.  For every real $u$,
\begin{equation}\label{S-right:integral-poisson}
 \E(Z+u)_+^2\le\mathcal F(\epsilon x,u),\qquad
 \E[U(Z+u)_+^2]\le\epsilon x\mathcal F(\epsilon x,u+1).
\end{equation}
Both inequalities refer to the same original suffix.
\end{lemma}
\begin{proof}
There is a direct argument from the variance-matched comparison already
proved above.  Set $\rho=1-\epsilon$.  After its single-coordinate
comparison, the centered compound Poisson sum has jumps $\rho a_i$,
each of rate $\epsilon/\rho$.  For a convex function with nondecreasing
second derivative the unit-jump generator comparison replaces these
jumps by centered unit jumps of total rate
\[
 \sum_i(\epsilon/\rho)(\rho a_i)^2
 =\epsilon\rho x.
\]
It follows that $\E(Z+u)_+^2\le\mathcal F(\epsilon\rho x,u)$.
Adding an independent centered Poisson increment and applying Jensen
shows that $\mathcal F(\lambda,u)$ is nondecreasing in $\lambda$.
Increasing the parameter to $\epsilon x$ proves the first inequality.

For the second, condition separately on each $C_i=1$:
\[
 \E[U(Z+u)_+^2]
 =\epsilon\sum_i a_i^2
    \E[Z_{-i}+u+\rho a_i]_+^2.
\]
Apply the first inequality to the remaining coordinates.  The shift
$\rho a_i$ is at most one, the remaining squared mass is at most $x$,
and $\mathcal F$ is nondecreasing in both its shift and its centered
Poisson parameter.  Summation proves the claim.  If $x=0$, both sides
of the mixed inequality vanish and the first is equality.
\end{proof}

Here is the complete passage from these conditional bounds to the
integral certificates.  For sorted positive weights, conditional on
the first unused index $J=j$, put $v=w_j$ and use the actual normalized
suffix $a_i=w_i/v$, $i>j$.  Its total strict slack satisfies
\[
 D/v\le1-t+Z,\qquad t=\epsilon j,
 \qquad \Var Z=\epsilon(1-\epsilon)x.
\]
For a nondecreasing truncated radius profile
$q(y-v_0)_+^2+c_*$, Lemma~\ref{S-right:inflated-poisson} and the
capped-reciprocal inequality give
\begin{align}
 F_j\le \frac{C}{x}\{&c_*[a_0(t)+\epsilon a_1(t)]
       +q\mathcal F(\epsilon x,1-t-v_0)\notag\\
       &+\epsilon q\mathcal F(\epsilon x,2-t-v_0)\}
       +\epsilon^2+\frac{\epsilon(1-\epsilon)}{x}.
 \label{S-right:integral-correlated-tail}
\end{align}
The constants are required to satisfy
\[
 \Pp(1-t+Z>0)\le a_0(t),\qquad
 \E[U\mathbf1_{\{1-t+Z>0\}}]\le\epsilon x a_1(t).
\]
They are one before the corresponding zero-slack improvement is
available. For a nonempty suffix the complementary central bound gives
$\Pp(Z\ge0)\le h_*$. The registered constants are $h_*=19/30$
in bands 1--2, $1267/2000$ in bands 3--4, and $317/500$ in bands 5--9.
They follow from Lemma~\ref{S-left:central} at bias $1-\epsilon$,
whose bound is $k\epsilon(1-\epsilon)^k$, together with the stated
integer-endpoint comparisons.
For the Poisson segments, bands 5--6 use $a_0=a_1=1$; bands 7--9 use
the continuous upper bounds
\[
 a_0(t)=1-(1-h_*)[20(t-1)]_0^1,\qquad
 a_1(t)=1-(1-h_*)[20(t-2)]_0^1,
\]
where $[z]_0^1=\min(1,\max(0,z))$. The sharper constants are valid
already at $t\ge1$ and $t\ge2$, respectively; the ramps only enlarge
them. Empty remaining sums are checked directly with their strict
thresholds. Equation~\eqref{S-right:integral-correlated-tail} is used only
when $x>0$.  When $x=0$ the direct prefix bound supplies the conclusion.
In particular, no denominator is assigned a value at zero and no
independence between $Z$ and $U$ is assumed.

Let $M_j$ denote the exact balanced ternary atom.  Each registered
prefix support gives $F_j\le M_j[f(t)+b\epsilon(1-\epsilon)x]$.
The six original roots intersect a prefix and its correlated quadratic
tail at this same $x$.  Fix the upper endpoint $E$ of an epsilon band,
put $\kappa=8/9$, $k_0=1+2h_*$, and $A_0=\kappa k_0$.
In the first two bands this gives $A_0=272/135$.
After the valid coefficient bounds at $E$, their normalized minimum
is $H(t)$ and we write $R(t)=H(t)-A_0/t$.

On a root segment a rational affine function $P$ is accepted only when,
with $S=A_0+tP(t)$, every coefficient in the Bernstein representations
of
\[
 S-\kappa f,\qquad S-t\bar B,\qquad
 (S-\kappa f)(S-t\bar B)-\kappa b\bar A(t)t
\]
is nonnegative.  The constant-prefix branch has an exact factor $t$
in the last polynomial, divided out before checking its limiting
endpoint.  Every formula hinge is included and its domain checked.
Consequently $P\ge R$ on the entire segment.

The Poisson segments instead specify a positive affine cutoff $L(t)$.
The prefix handles $\lambda=\epsilon x\le L(t)$, while
\eqref{S-right:integral-correlated-tail} handles the complementary
half-line $\lambda\ge L(t)$.  The exact identity
\[
 \frac{\mathcal F(\lambda,0)}{\lambda}
 =\Pp(N_\lambda\ge\lfloor\lambda\rfloor)
   -\{\lambda\}\Pp(N_\lambda=\lfloor\lambda\rfloor)
\]
has derivative
$-\{\lambda\}(1-\{\lambda\})
 \Pp(N_\lambda=\lfloor\lambda\rfloor)/\lambda$.
Its pieces join at integers, so a rational upper value at $L$ controls
the entire larger-parameter half-line.  The negative-shift, positive
first-moment and retained-quadratic estimates then produce the two
polynomials checked on each whole segment.  All coefficient signs,
rate domains and shift domains are retained.  In particular the second
Poisson prefix in the ninth record is confined to
$1/2\le t\le3/2$, where its required shift lies in $(0,2)$.
The flat branches use their separately certified full variance split.

These checks give, for every actual $j\ge2$, before refunds,
\begin{equation}\label{S-right:integral-majorant-interface}
 F_j\le \frac{A_0}{j}+\epsilon P(\epsilon j).
\end{equation}
The root or flat argument extends $P$ beyond $t=10$ by its proved
constant tail.  Thus \eqref{S-right:integral-majorant-interface} has no
upper-index cutoff.

Let $Z_0$ have the exponential distribution of mean one and set
$\alpha=1-E/[2(1-E)]$.  The exact coupling
$J=\lceil Z_0/[-\log(1-\epsilon)]\rceil$ gives
\[
 \alpha Z_0\le\epsilon J\le Z_0+E.
\]
The rational affine function $Q$ is checked above every candidate for
the supremum of $P$ on this moving interval: its two endpoints and
every interior knot.  Refinement by all knot preimages makes each
candidate affine or constant; two endpoint comparisons prove its
domination throughout each resulting cell.  No global shape condition
on $P$ is required.  The final upward jump affects only finitely many
values of $Z_0$, a null set.  It does not discard any Bernoulli atom
or any positive-mass value of the geometric index.

The antiderivative of $(az+b)e^{-z}$ is
$-[a(z+1)+b]e^{-z}$.  Directed rational exponential enclosures therefore
bound all finite pieces and the entire constant-tail remainder after
$10/\alpha$, giving
\begin{equation}\label{S-right:integral-Q-payment}
 \E P(\epsilon J)\le\int_0^\infty Q(z)e^{-z}\,dz<K.
\end{equation}
This holds for every $0<\epsilon\le E$.

The exact trinomial correction is a subtraction from the original six
roots.  Its derivative lower bound is common to all six branches.
The checker recomputes each factorial atom and each derivative box,
and retains a correction only while the whole interval
$t=\epsilon j\le Ej$ lies below the Poisson activation point.
Consequently no correction proved for an old root is attached to a
new Poisson branch.  Each local improvement separately proves a new
upper root on the entire epsilon band and checks every old root above
that line plus the already paid correction and its additional refund.
Terms beyond the finitely many refunded indices are discarded
nonnegative benefits; their probability contributions remain included
in \eqref{S-right:integral-Q-payment}.

For absent indices the actual conditional failure is zero.  The
corrected envelope remains nonnegative: the trinomial correction
leaves an upper bound on a positive root, and a local refund leaves
an upper bound on its verified new root.  Infinite extension of the
finite vector is therefore only a numerical majorant construction.

The sum being estimated is $\mathcal T_2=\sum_{j\ge2}\epsilon\rho^{j-1}F_j$
from \Meqref{right:second-index-sum}. The first-unused identity gives
$\Gamma=\mathcal T_2+\epsilon(F_1-1)\le\mathcal T_2$.
The virtual first root has $R(t)\ge r_*$ on $0<t\le E$, so removing
its artificially included contribution deducts
$A_0\epsilon+r_*\epsilon^2$.
In the first record the genuine one-coordinate geometry at $j=2$
additionally gives $F_2\le5573/10000$, producing the compatible
deduction $(17843/90000)\epsilon\rho$.
Together with the exact logarithmic sum
\[
 \sum_{j\ge1}\frac{A_0\epsilon\rho^{j-1}}{j}
 =\frac{A_0\epsilon}{\rho}\log(1/\epsilon),
\]
we obtain, on each registered closed band,
\begin{equation}\label{S-right:integral-final-envelope}
 \mathcal T_2\le
 \epsilon\left[\frac{A_0}{1-\epsilon}\log\frac{1}{\epsilon}+\beta\right]
 -r_*\epsilon^2-d_2\epsilon(1-\epsilon).
\end{equation}
Here $\beta=K-A_0$ minus the registered trinomial and local refund
budgets, and $d_2=17843/90000$ only for the first record.
An explicit rational lower bound $L_0$ for $\log(1/E)$ and the checked
inequality
\[
 A_0(L_0-1)+\beta-2r_*E-d_2>0
\]
prove that the right side of \eqref{S-right:integral-final-envelope} is
strictly increasing on its whole positive epsilon domain.  A positive
Taylor series for the exponential bounds $\log(1/E)$ from above and
gives $\mathcal T_2\le G_r$ on the whole band. Only the terms with
$j\ge2$ enter this bound. For a minimum-dimension counterexample,
\Meqref{right:refund-bound} therefore permits the additional deduction
$\epsilon(1-\epsilon)^2/3$ when passing from $\mathcal T_2$ to $\Gamma$.
The nine adjacent bands cover $0<\epsilon\le811/100000$ exactly.
The limit region near zero is already included by the integral and
the logarithmic formula, with the unbounded geometric tail retained.
At $\epsilon=0$ the exact three-color argument separately proves the
weak endpoint result.

\paragraph{Finite premises.}
Each record supplies the rational drift and exponential-integral
segments, local refunds and endpoint inequalities used above. The common
Fourier, retained-radius and Poisson premises include the low-variance
intervals and complete unbounded tails. The reproducibility map binds
these tables to this reduction and to their exact checkers. The finite
checks establish these specified premises; the balanced-prefix,
Fourier, recoloring and spectral deductions remain the analytic arguments
in the paper.

\section{First-coordinate comparisons on the final bands}
\label{S-right:final-bands}
Four bands combine bounds for the conditional failure probabilities
$F_j$ at $j\ge2$ with an explicit partition for the first coordinate.
For each band the continuation row $V_2$ and the first probability bound
are evaluated on the same $x_1$ interval, using \Meqref{right:initial-join}.

\begin{center}
\begin{tabular}{@{}c l r l@{}}
\toprule
Band & $\epsilon$ interval & $x_1$ intervals & Maximum of the combined bounds\\
\midrule
20 & $[.0107,.011]$     & 801  & $20877970097/375000000000$\\
22 & $[.0112,.0115]$    & 1501 & $5554225939/100000000000$\\
23 & $[.0115,.011615]$  & 1501 & $55694566363/10^{12}$\\
24 & $[.011615,.011623]$ & 1501 & $1336696596991733/(24\cdot10^{15})$\\
\bottomrule
\end{tabular}
\end{center}

Band 20 uses its own continuation table. In band 22 the parent table
gives the conditional bounds at indices $j\ge3$ and their full
geometric tail; the child refines the bound at $j=2$. For bands 23
and 24, the first parent gives the variance bounds and the full
terminal row on $[23/2000,1/80]$. The second parent refines the
$j=2$ bound on that interval. Each child retains the terminal row,
uses the first parent's lower reward endpoint and its own upper
variance endpoint, and recomputes the geometric weights and continuation
values on its narrower interval. Thus the four maxima in the table
already include the first coordinate.

Parents supply probability continuations on their full domains; spectral
closure substitutes the child's displayed joined probability bound
in the energy inequality at the lower endpoint of its own bias
interval. Theorem~\Mref{right:spectral-rows} applies throughout, since
each lower bias is at least $.329$.
\label{S-right:spectral-reuse}
For bands 20--22 the lower biases and exact margins below the spectral threshold are
\[
\begin{array}{c|c|c}
20&989/3000&21773277401990944981/399123065250000000000000\\[3pt]
21&206/625&2182963155155562997/2840643437500000000000\\[3pt]
22&659/2000&65224224185041576379/357482985200000000000000
\end{array}
\]
These are obtained by subtracting the energy payments from
$1247/20000$ at the stated biases; coefficient monotonicity covers
all interior biases. In particular the final margin for band 22
belongs to the child join, not a standalone parent comparison.
For the last band the exact energy margin is
\[
 \frac{10305566601617240419527252031953271}{1787511706447220208000000000000000000000}>0.
\]

\section{Actual prefix caps and their square supports}
\label{S-right:analytic-details}

All colors in this section are assigned to actual members of the sorted
finite vector. The statements retain the strict convention at each
integer slack and the complete saturation half-line.

\subsection{Prefix caps}
\label{S-right:caps}

For $n,k\ge1$, let $G(n,k)$ be the probability that a uniform ternary
multinomial count of $n$ lies below a balanced triple of integer caps
whose sum is $n+k-1$. Thus
\[
 G(n,k)=\frac{n!}{3^n}[z^n]
 \prod_{\ell=1}^3\left(\sum_{r=0}^{a_\ell}\frac{z^r}{r!}\right),
 \quad |a_i-a_l|\le1,\quad \sum a_i=n+k-1.
\]
Write $M_j=G(j-1,1)$ for the balanced ternary atom.
If actual prefix weights are all at least $v$ and the sum of their three
strict upper-threshold slacks is $D\le kv$, their full-failure probability
is at most $G(n,k)$. Here is the argument for arbitrary unequal weights.
Generate uniform colors by a random permutation and independent
multinomial block lengths. If a strict threshold is nonpositive the
event is empty. Otherwise, for a fixed permutation let $A,B$ be the largest
initial and terminal block lengths satisfying the first two strict
thresholds. A successful cut with lengths $a,b,c$ satisfies
$D>[(A-a)+(B-b)]v$. Hence
$a\le A$, $b\le B$, $c\le n-A-B+k-1$. These integer caps have sum
$n+k-1$. A negative cap gives an empty event. Conditional on the third
count, let $m$ labels remain and suppose $A\ge B+2$.
If $A+B<m$, the events before and after balancing are both empty.
If $A+B\ge m$, balancing changes the binomial probability by
$2^{-m}\{\binom m{B+1}-\binom mA\}\ge0$, with binomial coefficients
outside $[0,m]$ read as zero. Repeated balancing proves the
claim. Maximal initial and terminal blocks may overlap; the actual cut is
already disjoint by its count identity.

Conditioning on the last uniform label proves the universal monotonicity
\begin{equation}\label{S-right:cap-monotonicity}
 G(n,k)\le G(n-1,k)\quad(n,k\ge1),\qquad G(0,k)=1.
\end{equation}
Indeed each nonempty child cap has sum $(n-1)+k-1$ and is bounded by the
balanced maximum for $n-1$; negative caps contribute zero. Consequently
\[
 \mathcal G_j(z):=G(j-1,\max\{1,\lceil1+z\rceil\})
 \le\mathcal G_N(z)\quad(j\ge N,\ z\in\mathbb R).
\]
The ceiling assigns every integer upper endpoint to the lower level, as
required by strict failure. At $D\le0$ the actual event is empty. For
$k\ge2n+1$ all balanced caps are at least $n$, so $G(n,k)=1$; a finite
check through saturation plus a monotone polynomial support proves a
support on the entire positive half-axis. Every infinite-index use of a
comparison support keeps its multiplier $M_N$, rather than replacing it
without proof by $M_j$.

At $j=2$ the exact prefix is one actual weight $w_1$. Since
$G(1,k)=\min(k/3,1)$, the same strict convention gives the stronger bound
\begin{equation}\label{S-right:second-prefix}
 F_2\le\frac{\Pp(D>0)+\Pp(D>w_1)+\Pp(D>2w_1)}{3}.
\end{equation}
At $D=0,w_1,2w_1$ the respective strict tail is absent. With
$r=w_1/w_2$, the three standardized thresholds are
$\epsilon(1+r)+kr-1$, $k=0,1,2$. This is the actual one-weight scale,
not a replacement of the prefix by independent artificial heads.

\begin{lemma}[Counting the prefix caps]\label{S-ana:prefix-counts}
For $j\ge2$ and $k\ge1$,
\[
 G(j-1,k)\le M_j\binom{k+1}{2},\qquad M_j\le\frac8{9j}.
\]
\end{lemma}
\begin{proof}
The three caps have sum $j+k-2$, whereas a count triple has sum
$j-1$. Its nonnegative deficits from the caps therefore sum to $k-1$,
giving at most $\binom{k+1}{2}$ possibilities. Every such count triple
has mass at most the balanced ternary atom $M_j$: transferring one
unit from a count at least two larger than another increases the atom.
For the remaining assertion put
\[
 A_m=\frac{(3m+1)(3m)!}{(m!)^3 3^{3m}}.
\]
Then $(3m+1)M_{3m+1}=A_m$, and in the other two residue classes
$jM_j=A_m(3m+2)/(3m+3)$. The cases $j=2,3$ give $jM_j=2/3$. For $m\ge1$,
$A_1=8/9$ and $A_{m+1}/A_m=1-1/[9(m+1)^2]<1$,
so $M_j\le8/(9j)$.
\end{proof}

\subsection{A square support for every cap level}

In the actual first-unused experiment at index $j\ge2$, put $v=w_j$,
$x=\sum_{i>j}w_i^2/v^2$, $y=\sum_{i\le j}w_i/v\ge j$, and
\[
 Z=\sum_{i>j}(w_i/v)(C_i-\epsilon),\quad
 U=\sum_{i>j}(w_i/v)^2C_i,\quad d=1-\epsilon y+Z.
\]
Then $\E Z=0$, $\operatorname{Var}(Z)=\epsilon\rho x$, and
$\E U=\epsilon x$. In particular, $Z,U$ are not treated as independent.

\begin{lemma}[All-level square prefix support]\label{S-right:square-prefix}
Let $\alpha=\sqrt3-1$. For every $j\ge2$,
\[
 M_j\le\frac8{9j},\qquad
 F_j\le\frac8{9j}
 \{[1+\alpha(1-\epsilon y)]_+^2+\alpha^2\epsilon\rho x\}.
\]
\end{lemma}
\begin{proof}
The baseline prefix comparison gives the upper bound
$M_j\binom{k+1}{2}$ for slack $0<d\le k$.
With $k=\lceil d\rceil$,
\[
 [1+\alpha(k-1)]^2-\frac{k(k+1)}2
 =(\alpha^2-\tfrac12)(k-1)(k-2)\ge0
\]
for every positive integer $k$, since $\alpha^2-1/2=7/2-2\sqrt3>0$.
It follows that the conditional probability is at most
$M_j(1+\alpha d)_+^2$. For $d\le0$ the event is empty.
At integer $d$, the cap uses $k=d$; no strict-boundary atom is removed.
Average the elementary pointwise inequality
$(u+t)_+^2\le u_+^2+2u_+t+t^2$ with centered $t=\alpha Z$.

The estimate for $M_j$ is Lemma~\ref{S-ana:prefix-counts}.
\end{proof}

\section{State and geometric-tail interfaces}
\label{S-right:state-details}
The following derivations supply the exact state, control, initial and
terminal interfaces used in Sections~\Mref{right:bellman}--\Mref{right:terminal}.
\subsection{The state recursion and its initial value}
\label{S-right:bellman}

Let $S_j=\sum_{i\ge j}w_i^2$, $P_{j-1}=\sum_{i<j}w_i$, and
$a_j=P_{j-1}/\sqrt{S_j}$. When the successor suffix is nonempty,
\begin{equation}\label{S-right:transition}
 \begin{aligned}
 y_j&=1+a_j\sqrt{1+x_j},&
 a_{j+1}&=\frac{y_j}{\sqrt{x_j}},\\
 Y_j(a,x)&=\max\{j,1+a\sqrt{1+x}\},&
 T_j(a,x)&=\frac{Y_j(a,x)}{\sqrt x}.
 \end{aligned}
\end{equation}
Sorting implies $y_j\ge j$, so $Y_j(a_j,x_j)=y_j$ on every actual vector.
The transition increases with $a$, decreases with $x$, and satisfies
$T_j(a,x)\ge a$. At $x=0$ the actual tail ends and its continuation is
zero. At $x\to\infty$ the limiting lower state is $a$, which pays the
last unbounded control interval without introducing an infinite vector.

A stored state threshold $a_i$ represents the whole ray $a\ge a_i$.
Every control cover consists of adjacent closed intervals from zero to
infinity. On a finite cell $L\le x\le U$, a next state $g$ is justified
by either $j^2\ge g^2U$, or, writing
$D_g=g^2U-1-a_i^2(1+U)$, by
$D_g\le0$ or $D_g^2\le4a_i^2(1+U)$. These are rational sufficient tests
of $T_j(a_i,U)\ge g$ obtained with the signs retained before squaring.
An unbounded cell uses $g=a_i$. For prefix rewards the constant-drift
piece and the convex function of $\sqrt{1+x}$ leave only the endpoints
and, for $a_i>0$, the explicit kink $x=((j-1)/a_i)^2-1$.
For $a_i=0$, $Y_j(0,x)=j$ and there is no finite kink.
A last-half-line tail reward is
proved uniformly by \Seqref{right:tail-reward}. Thus a cell reward is not a
value sampled at a mesh point.

For a band $0<e_0\le\epsilon\le e_1<1$, the geometric mass maximum is
exactly
\begin{equation}\label{S-right:weight-maximum}
 w_j^*=e_j(1-e_j)^{j-1},\qquad
 e_j=\min\{e_1,\max\{e_0,1/j\}\}.
\end{equation}
Indeed its derivative has the sign of $1-j\epsilon$. Suppose a finite
table has nonnegative rows $V_j(a_i)$, nonincreasing in the state index,
and on every cell checks
\begin{equation}\label{S-right:bellman-inequality}
 V_j(a_i)\ge w_j^*R_j(a_i,L,U)+V_{j+1}(g),\qquad F_j\le R_j.
\end{equation}
If its terminal row pays the entire later-index sum, backward induction
on the same actual state sequence proves the table's probability bound.
When the vector ends earlier, every later actual term vanishes and a
nonnegative continuation only increases the upper bound.

For the second-index and initial estimates below, all bias bands satisfy
$e_1<1/3$. In particular $\epsilon(1-\epsilon)\le e_1(1-e_1)$.
For $j=2$, $r=w_1/w_2=a_2\sqrt{1+x}$ in
\Seqref{right:second-prefix}. On a whole cell take
$r_{\rm lo}=\max\{1,a_i\sqrt{1+L}_{\rm lower}\}$ and
$\theta_k=e_0(1+r_{\rm lo})+kr_{\rm lo}-1$. Each of its three strict
tails is bounded at that threshold using the same variance upper bound
$e_1(1-e_1)U$. The bound $H_*$ is used only if $\theta_k\ge0$, and Cantelli or the
clipped induction only if $\theta_k>0$.

For the following join, assume a weak counterexample of minimum
dimension at the fixed bias. It has at least two coordinates, and
Lemma~\Mref{right:refund} gives $F_1\le1-3p^2$.
The initial state is tied to the first reward by
$a_2=1/\sqrt{x_1}$, where $x_1=\sum_{i>1}w_i^2/w_1^2>0$.
On an initial cell $L\le x_1\le U$, select a row satisfying
$a_i^2U\le1$, or $a_i=0$ for $U=\infty$. If $R_L$ bounds the first
conditional failure on the whole ray $x_1\ge L>0$, then
\begin{equation}\label{S-right:initial-join}
 \Gamma\le V_2(a_i)+
 \min\left\{-\frac{e_0(1-e_0)^2}{3},
       e_0(\min\{1,R_L\}-1)\right\}.
\end{equation}
For $L=0$ use only the first alternative. The refund is valid because
$\epsilon(1-\epsilon)^2/3$ increases for $\epsilon<1/3$; the other term
has nonpositive sign after clipping $R_L$ to one. The first reward and
$V_2$ use this same actual $x_1$ cell. Taking a complete cover with knots
$0$, the reciprocal squares of the state thresholds, and infinity proves
the full initial bound, including the unbounded initial ray.

\subsection{The infinite-index terminal}
\label{S-right:terminal}

Let $N_0<\cdots<N_m$ be comparison indices. At the common starting state
$a_{N_0}\ge a_i$, complete-control certificates and
\Seqref{right:cap-monotonicity} give fixed nonnegative bounds
$F_j\le B_{i,l}$ for all $j\ge N_l$. Taking successive minima makes
$B_{i,0}\ge\cdots\ge B_{i,m}\ge0$.
All layers can keep the same actual state: if $j=N_0+d$, then
\[
 S_{N_0}\ge(1+d+x_j)w_j^2,\qquad
 P_{j-1}\ge P_{N_0-1}+dw_j,
 \quad y_j\ge1+d+a_{N_0}\sqrt{1+d+x_j}.
\]
Summing every geometric block, including the final infinite block, gives
for the actual $\rho=1-\epsilon$ the upper bound
\begin{equation}\label{S-right:telescoping}
 B_{i,0}\rho^{N_0-1}
 -\sum_{l=1}^m(B_{i,l-1}-B_{i,l})\rho^{N_l-1}.
\end{equation}
A valid full-band payment uses $\rho_0=1-e_0$ in the positive
term and $\rho_1=1-e_1$ in every negative term. This is valid and pays
every index, but the following analytic improvement removes that
separation whenever the tail starts beyond the mass maximum.

\paragraph{A common worst bias.}
\label{S-right:common-worst-bias}
When $N_0e_0\ge1$, Lemma~\Mref{right:common-worst-bias} gives the
complete-tail payment
\begin{equation}\label{S-right:improved-terminal}
 V_{N_0}^{\rm new}(a_i)=
 B_{i,0}\rho_0^{N_0-1}
 -\sum_{l=1}^m(B_{i,l-1}-B_{i,l})\rho_0^{N_l-1}.
\end{equation}
It is nonnegative, is nonincreasing in state when the $B_{i,l}$ are,
and is no greater than the mixed-endpoint payment. The exact
decrease before rounding is
\[
 \sum_{l=1}^m(B_{i,l-1}-B_{i,l})
       (\rho_0^{N_l-1}-\rho_1^{N_l-1})\ge0.
\]
The final parent certificate has $e_0=23/2000$ and $N_0=133$,
so $N_0e_0=3059/2000>1$. Its larger mixed-endpoint payment remains
a valid terminal value. The common-bias formula gives an analytic
improvement without changing the rewards or the state transitions.

\section{Complete future payments and terminal comparison}
\label{S-app:terminals}
\section{The integral envelope and the complete right-hand cover}
\label{S-right:stored-cover}

The first integral estimate covers every $0<\epsilon\le61/10000$.
Together with the remaining domains below and the single spectral
threshold, it closes the full right-hand interval.

\subsection{The first integral envelope}
\label{S-right:zero-envelope}

For the first band, $0<\epsilon\le E_0=61/10000$, we bound the
whole geometric sum by an integral envelope. Here the prefix bounds take the form
$M_j[f(\epsilon j)+b\epsilon\rho x]$ for $j\ge2$, where
$M_j=G(j-1,1)\le(8/9)/j$,
and the full-tail bounds take the form $A_{r,j}/x+B_r$. Their six
intersection roots define an explicit envelope $\epsilon H(\epsilon j)$.
With $A_*=272/135$ write $R(t)=H(t)-A_*/t$; retaining the unshifted
prefix branch makes $R(0+)$ finite.

More explicitly the three prefix pairs $(f,b)$ are
\[
 \begin{gathered}
 ((1+a(1-t))_+^2,a^2),\qquad(34/15,3),\\
 (7891/3360-(5/4)u+(7/4)u^2,7/4),\\
 a=7321/10000,\qquad u=\min(t,5/14).
 \end{gathered}
\]
For $r\in\{0,1/2\}$ let $C_r=(14/5)/(1-r^2)$,
$m=(1-t)_+$, $g_r(m)=1+m^2-2rm$, and
\[
 \bar A_r(t)=C_r[(1+E_0)g_r(m)+E_0(1+2(m-r))]+E_0,
 \qquad \bar B_r=C_r+E_0.
\]
The six functions whose minimum is $H$ are
\[
 \frac{(8/9)f(t)/t+\bar B_r+
 \sqrt{((8/9)f(t)/t-\bar B_r)^2+(32/9)b\bar A_r(t)/t}}{2}.
\]
A rational piecewise-linear upper function $P\ge R$ is verified on every
closed auxiliary interval by the three root-comparison polynomials and
their Bernstein coefficients; all formula kinks are retained. Beyond
$t=10$ the square branch gives the constant upper bound $14/5+E_0$.

Let $Z_0$ have the exponential distribution of mean one and
$\lambda=-\log(1-\epsilon)$. The exact coupling
$J=\lceil Z_0/\lambda\rceil$ gives
\[
 \alpha Z_0\le\epsilon J\le Z_0+E_0,
 \qquad \alpha=1-\frac{E_0}{2(1-E_0)}.
\]
The supremum of $P$ on this interval is determined by its two endpoints
and every interior breakpoint. Exact outward exponential-integral
bounds prove $\E R(\epsilon J)<1761/1000$ on the whole band.
Replacing the rough atoms $(8/9)/j$ by the actual factorial atoms gives
a further uniformly certified nonnegative benefit; its first $599$
terms alone exceed $2239/2500$. Terms beyond that range are discarded
benefits, not an omitted probability tail. The exact $j=2$ one-coordinate
bound gives $F_2<5573/10000$ and the additional refund
$(17843/90000)\epsilon(1-\epsilon)$. The virtual first term supplies
$(49/10)\epsilon^2$.
The geometric logarithmic sum is exact, and the resulting single
continuous envelope is
\begin{align}
 \Gamma\le\mathcal T_2\le\chi(\epsilon):={}&
 \epsilon\left[\frac{272}{135(1-\epsilon)}\log\frac{1}{\epsilon}
             -\frac{155171}{135000}\right]
 -\frac{49}{10}\epsilon^2
 -\frac{17843}{90000}\epsilon(1-\epsilon).
 \label{S-right:chi}
\end{align}
Differentiation, with $\log(1/\epsilon)>5$ throughout this band, proves
$\chi$ increasing. A positive exponential series proves
$\log(10000/61)<509947/100000$, whence
\[
 \chi(E_0)\le\frac{14669058917797051}{268353000000000000}
 <\frac{5469}{100000}.
\]
Thus all $0<\epsilon\le E_0$ are covered at once. At $\epsilon=0$ the
separate three-color endpoint argument proves the weak result directly.

\subsection{The index-two sum on intervals 1--12}
\label{S-right:unrefunded-tails}

Write $\mathcal T_2=\sum_{j\ge2}\epsilon\rho^{j-1}F_j$, with absent
terms zero. On intervals 1--12 the certified values $G_r$ bound this index-two
sum before any first-coordinate saving. The identity
$\Gamma=\mathcal T_2+\epsilon(F_1-1)$ determines the correction.
The active map records the raw quantity and its correction separately.
The first nine budgets
$B_r$ come from the integral calculation in
Appendix~\ref{S-right:integral-interface}. The virtual first summand there
removes the extension of an index-two sum to $j=1$. Its
$F_2$ improvement, and every other improvement to the summands,
concerns $j\ge2$. Equation~\eqref{S-right:integral-final-envelope}
therefore gives $\mathcal T_2\le G_r<B_r$. In order of interval the
nine exact $B_r$ are
\[
 \begin{gathered}
 \frac{5469}{100000},\quad\frac{5467}{100000},\quad\frac{1391}{25000},
 \quad\frac{1111}{20000},\quad\frac{1117}{20000},\\
 \frac{1401}{25000},\quad\frac{1401}{25000},
 \quad\frac{2803}{50000},\quad\frac{28029}{500000}.
 \end{gathered}
\]

On interval 10 the record gives a nonincreasing sequence $u_j$ of
upper bounds on $F_j$ for $2\le j<185$, followed by one constant
$u_{185}$ valid for all $j\ge185$. Conditional on reaching index two,
the offset from index two has the geometric law
$\Pp(K=k)=\epsilon\rho^k$, $k\ge0$, in the infinite numerical sum.
A larger bias makes $K$ stochastically smaller. With
$\rho_i=1-e_i$ and $[e_0,e_1]$ the bias interval, it follows that
\[
 \mathcal T_2\le
 \rho_0\left(\sum_{j=2}^{184}e_1\rho_1^{j-2}u_j+
                    \rho_1^{183}u_{185}\right)
 =G_{10}<\frac{1121}{20000}.
\]
Here $\rho_0$ pays for reaching index two. The infinite last block
includes every later actual coordinate.

On interval 11 the anchor index is 12 and the last block starts at 183.
For each of the 28 finite boxes and both unbounded strips in the
anchor parameters, let $u_j$ be its certified bound for $F_j$ and put
$w_j^*=\max_{e_0\le e\le e_1}e(1-e)^{j-1}$. Its recorded payment
bounds $\sum_{j=2}^{182}w_j^*u_j$ plus the full remaining tail.
For vectors ending before the anchor, the bound is
$\sum_{j=2}^{11}w_j^*u_j^{\rm base}$ with absent contributions zero.
Taking the maximum of the recorded budgets on these domains gives
\[
 \mathcal T_2\le G_{11}=\frac{2798540625811}{50000000000000}.
\]
Thus $B_{10}=G_{10}$ and $B_{11}=G_{11}$ are both below
$B_8=2803/50000$.

On interval 12, $17/2000\le\epsilon\le87/10000$. The anchor is
again 12, and the final tail begins at 177. For each of the 106 bounded
boxes and the two unbounded strips the recorded upper bound pays
\[
 \sum_{j=2}^{11}w_j^*u_j^{\rm early}
 +w_{12}^*u_{12}^{\rm anchor}
 +\sum_{j=13}^{176}w_j^*u_j^{\rm future}
 +\sum_{j\ge177}\epsilon\rho^{j-1}F_j .
\]
For a vector of length less than 12 one uses only the baseline sum from
2 to 11, with missing terms zero. The larger of this baseline bound
and the 108 regional budgets is $G_{12}=2789712632927/(5\cdot10^{13})$.
Every payment concerns $j\ge2$, so Main Lemma~\Mref{right:refund}
bounds $\epsilon(F_1-1)$ separately. Substitution of
$H_{12}$ from \Meqref{right:band12-refund} and $p_r=9913/30000$
in \Meqref{right:band-budget} gives the exact energy margin
\[
 \frac{9412139987627762670938358899}{3012484300509000000000000000000}
 >\frac{31}{10000}.
\]

From the definitions $c'_p=-1/[2(1+3p)^2]$,
$d'_p=-1/(1+3p)^2$, and
$\kappa'_p=(1-2p-2p^2)/(1-p)^4>0$ for $0<p\le1/3$.
At $p=661/2000$ the coefficient ratios used in the main comparison
are exactly
\[
 \frac{c_p}{\kappa_p}=\frac{3987597944759}{3570026628000}<\frac{28}{25},
 \qquad
 \frac{d_p}{\kappa_p}=\frac{2400721219}{5355039942}<\frac12 .
\]
Each exact endpoint payment gives an upper bound on the spectral energy budget using these monotonicities
and \Meqref{right:band-budget}. For interval 12 the anchored payment and
its first-coordinate saving are distinct terms; for intervals 1--11 the
common conservative cap is $5469/100000$.

\subsection{The twenty-four domains}

The table covers $0<\epsilon\le11623/10^6$, retaining the overlap
of rows 18 and 19. Rows 1--9 use integrals, rows 10--12 direct or anchored
Poisson sums, and rows 13--24 state recursion. Each row uses the same threshold $1247/20000$.
The first row has an open left endpoint; $\epsilon=0$ is proved directly
by three colors, without evaluating a formula containing $1/\epsilon$.

\begin{table}[htbp]
\centering\small
\begin{tabular}{r|c|c@{\qquad}r|c|c}
 &\multicolumn{2}{c}{$\epsilon$ interval}&&\multicolumn{2}{c}{$\epsilon$ interval}\\
row&left&right&row&left&right\\\hline
1&$0$&$.0061$&13&$.0087$&$.0094$\\
2&$.0061$&$.00652$&14&$.0094$&$.0098$\\
3&$.00652$&$.00682$&15&$.0098$&$.0100$\\
4&$.00682$&$.00709$&16&$.0100$&$.0101$\\
5&$.00709$&$.0076$&17&$.0101$&$.0102$\\
6&$.0076$&$.0079$&18&$.0102$&$.0106$\\
7&$.0079$&$.0080$&19&$.0105$&$.0107$\\
8&$.0080$&$.00805$&20&$.0107$&$.0110$\\
9&$.00805$&$.00811$&21&$.0110$&$.0112$\\
10&$.00811$&$.0082$&22&$.0112$&$.0115$\\
11&$.0082$&$.0085$&23&$.0115$&$.011615$\\
12&$.0085$&$.0087$&24&$.011615$&$.011623$
\end{tabular}
\caption{Probability bands for the common energy bound.
Every terminating decimal is an exact
rational number. The first interval is $(0,.0061]$; its envelope and complete geometric
tail remain valid as $\epsilon\downarrow0$.}\label{S-right:bands}
\end{table}

\section{Visibility and positive-part moment bounds}
\label{S-right:moved-proofs}

This section supplies the detailed visibility, Poisson and terminal
estimates used in the main comparison. The probability laws remain
those of the actual finite vector throughout.

\subsection{The visibility error in the recoloring argument}
\label{S-right:visibility}

Use the notation of Section~\ref{M-right:recoloring}: $A$ is a fixed
largest actual weight, $D_0$ is the centered unused total, and
$\eta=\Pp(D_0\le-A)$.

For completeness the quantitative visibility input is \eqref{M-eq:BE-general}, the independent,
not necessarily identically distributed Berry--Esseen inequality with
constant $14/25$. Applied to the actual original sum at its mean, it gives
\[
 \mu\ge\tfrac12-K_p\beta,\quad
 K_p=\frac{14(p^2+q^2)}{25\sqrt{pq}},\quad
 \beta=\frac{\sum_iw_i^3}{(\sum_iw_i^2)^{3/2}}.
\]
Thus badness implies $\beta>\sqrt{C(p)}$, where
\[
 C(p)=\frac{625pq(q-p)^2}{784(p^2+q^2)^2}.
\]
The constant is used with the ordinary CDF inequality and a one-sided
limit at the mean; no atom is deleted. The external Berry--Esseen source
and its stated constant are recorded in the main bibliography.

Here is a dimension-free derivation of the recoloring error. Put
$r=A/(\sum_iw_i^2)^{1/2}$ and $c=\sqrt{C(p)}$, so $r\ge\beta>c$.
The function $h(z)=(e^{-z}-1+z)/z^2=\int_0^1(1-u)e^{-zu}\,du$ is convex.
Its chord on $[0,X]$, together with $\log(1+z)\le z$, gives, for $X>0$,
\[
 \log\Pp(D_0\le-A)
 \le-X+\frac{\epsilon X^2}{2r^2}(1-\beta/r)
       +\frac{\epsilon\beta}{r^3}(e^{-X}-1+X).
\]
First replace $\beta$ by its strict lower bound $c$, whose coefficient is
negative, and only then use $e^{-X}-1+X\le X$. Optimizing the resulting
quadratic and using
$4u^3-27u+27=(u-3/2)^2(4u+12)\ge0$ for $u=r/c>1$ yields
\begin{equation*}
 \eta<\eta_3(p):=
 \exp\left\{-\frac{27[C(p)-\epsilon]^2}{8\epsilon C(p)}\right\}
 \quad(\epsilon<C(p)).
\end{equation*}
The positive rate $-\log\eta_3(p)$ increases with $p$ on the domains
used here, so $\eta_3(p)$ decreases. Direct differentiation of $C$ in
$\epsilon$ gives
\[
 \frac{d}{d\epsilon}\log(C/\epsilon)<4-1/\epsilon<0
 \qquad(0<\epsilon<1/4).
\]
At $p=329/1000$ the rate exceeds $11$, and
$\sum_{k=0}^{14}11^k/k!>50000$. Hence $\eta<1/50000$
throughout $329/1000\le p<1/3$.

\subsection{Poisson positive parts and a sharp moment envelope}
\label{M-right:analytic-terminals}

For $\lambda\ge0$, let $P_\lambda\sim\operatorname{Pois}(\lambda)$ and
$\mathcal F(\lambda,u)=\E(P_\lambda-\lambda+u)_+^2$, with
$\mathcal F(0,u)=u_+^2$. The following estimates supply continuous
terminal bounds, conditional on the finite profile
\eqref{M-right:quadratic-profile}.

\begin{lemma}[Positive fourth moments]\label{M-right:positive-fourth}
For every $\lambda\ge0$,
\[
 \E(P_\lambda-\lambda-3)_+^4\le\tfrac32\lambda^2,
 \qquad \E(P_\lambda-\lambda-2)_+^4\le3\lambda^2.
\]
\end{lemma}
\begin{proof}
For $T=P_\lambda-\lambda-h$, the Poisson identity yields
\[
 \E T_+^4+h\E T_+^3
 =\lambda\E\{(T+1)_+^3-T_+^3\}
 \le3\lambda\E(T+1)_+^2.
\]
The last inequality follows by integrating $3t_+^2$ over an interval
of length one. For $h=3$, use Lemma~\Sref{right:half-variance}
at shift two; for $h=2$, use
$\E(P_\lambda-\lambda-1)_+^2\le\lambda$. Drop the nonnegative
cubic term. Both zero-parameter cases are direct.
\end{proof}

\begin{lemma}[A sharp two-moment envelope]\label{M-right:moment-envelope}
Let $X\ge0$, $\E X^2\le1/2$, $\E X^4\le c^2/2$, and $c>0$.
Define, on the entire nonnegative half-line,
\begin{equation}\label{M-right:psi}
 \Psi(r)=\begin{cases}(1-r)^2,&0\le r\le1/2,\\
                         1/(16r^2),&r\ge1/2.
          \end{cases}
\end{equation}
Then for every $\beta\ge0$,
\begin{equation}\label{M-right:moment-envelope-bound}
 \E(X-\beta)_+^2\le\tfrac12\Psi(\beta/c).
\end{equation}
The function $\Psi$ is continuous and strictly decreasing, and its
first derivative agrees at $1/2$. If $c\ge1/\sqrt2$, the bound is
best possible under the stated two moment constraints for every $\beta$.
\end{lemma}
\begin{proof}
For $r=\beta/c\le1/2$, put $A=(1-r)(1-2r)$ and
$B=r(1-r)/c^2$. The pointwise bound
$(t-\beta)_+^2\le At^2+Bt^4$ is immediate for $t\le\beta$.
For $t>\beta$, set $u=t/c$. The difference divided by $c^2$ is
\[
 r(u-1)^2\{(1-r)u^2+2(1-r)u-r\}\ge0:
\]
the bracket increases for $u\ge r$ and at $u=r$ is
$r(1-r-r^2)\ge0$. Taking expectations gives $(1-r)^2/2$.
For $\beta\ge c/2>0$, the inequality $(t-2\beta)^2\ge0$ gives
\[
 (t-\beta)_+^2\le t^4/(16\beta^2),
\]
and expectation gives $c^2/(32\beta^2)$. At $r=1/2$ both branches
equal $1/4$ and both derivatives equal $-1$; $r=0$ uses only the
first branch and involves no division by zero.

For sharpness in the first range, take $X=c$ with probability
$1/(2c^2)$ and zero otherwise. In the second range take $X=2\beta$
with probability $c^2/(32\beta^4)$ and zero otherwise.
The first probability is at most one because $c\ge1/\sqrt2$.
Since $\beta\ge c/2$, the second is at most $1/(2c^2)\le1$ as well.
In the second construction
$\E X^2=c^2/(8\beta^2)\le1/2$ and $\E X^4=c^2/2$.
Both constructions attain the asserted value. The proof includes atoms.
\end{proof}

The preceding two lemmas and Lemma~\Sref{right:half-variance}
give, for all $\lambda>0$ and $\beta\ge0$,
\begin{align}
 \mathcal F(\lambda,-3-\beta\sqrt\lambda)/\lambda
       &\le\tfrac12\Psi(\beta/\sqrt3),\label{M-right:poisson-psi3}\\
 \mathcal F(\lambda,-2-\beta\sqrt\lambda)/\lambda
       &\le\tfrac12\Psi(\beta/\sqrt6).\label{M-right:poisson-psi6}
\end{align}
The undivided inequalities include $\lambda=0$. The underlying
Bernoulli-to-Poisson comparison is restricted to translated positive
squares and their positive mixtures, as proved in
\eqref{M-right:poisson-comparison} and Appendix~\Sref{right:rewards}; no full convex-order
assertion or comparison of the original fourth moments is required.

The common terminal theorem in Section~\ref{S-right:terminal-details}
combines these Poisson payments with the joint exponential payments;
it proves the actual-prefix and complete-control reductions once.

\section{Joint payments and uniform terminal bounds}
\label{S-right:terminal-details}

The common input is the cap-one three-color profile
\Meqref{right:quadratic-profile}, with $C=137/50$, $q_*=217/250$ and
$c_*=1/2$. Its low-radius, low-variance, intermediate-radius and final-ray
finite premises remain required. All variables below are drawn from
the same actual sorted finite vector. At index $j$, write
\[
 b_i=w_i/w_j\le1\ (i>j),\quad x=\sum_{i>j}b_i^2,\quad y=P_j/w_j,
 \quad Z=\sum_{i>j}b_i(C_i-\epsilon),\quad U=\sum_{i>j}b_i^2C_i,
\]
where the $C_i$ are independent Bernoulli$(\epsilon)$ unused indicators,
$0<\epsilon<1$, and $\rho=1-\epsilon$. The actual strict slack is
$d=1-\epsilon y+Z$; failure is empty when $d\le0$. Prefix counting gives
\begin{equation}\label{S-right:prefix-payment}
 F_j\le M_j\E(2-\epsilon y+Z)_+^2,
 \qquad M_j\le8/(9j)\quad(j\ge2).
\end{equation}
Indeed $k=\lceil d\rceil$ is used only for $d>0$, and
$\binom{k+1}{2}\le(1+d)^2$. At integer $d$ the ceiling is that integer.
Absent indices contribute zero.

\subsection{The four joint payments}

\begin{lemma}[Shifted Poisson half-variance]\label{S-right:half-variance}
For $\lambda>0$ and $h\ge2$,
$\E(P_\lambda-\lambda-h)_+^2<\lambda/2$.
At $\lambda=0$ the corresponding non-strict inequality holds.
\end{lemma}
\begin{proof}
Put $m=\lfloor\lambda+h\rfloor$, $\delta=m-\lambda$ and
$p_m=\Pp(P_\lambda=m)$. Factorial moments give
\[
 \mathcal F(\lambda,-h)=\lambda\Pp(P_\lambda\ge m)
 +\lambda(\delta-2h)p_m+h^2\Pp(P_\lambda\ge m+1).
\]
Here $h-1<\delta\le h$ and
$\Pp(P_\lambda\ge m+1)\le\lambda p_m/(\delta+1)$, while
$(\delta+1)(\delta-2h)+h^2=(\delta-h)^2+\delta-2h<0$.
Thus $\mathcal F(\lambda,-h)/\lambda\le\Pp(P_\lambda\ge m)$.
This last probability is $\int_0^\lambda t^{m-1}e^{-t}\,dt/(m-1)!$.
For $c=m-1>\lambda$ and $f(t)=t^ce^{-t}/c!$,
\[
 \log\{f(c+t)/f(c-t)\}=c\log\{(c+t)/(c-t)\}-2t>0
 \quad(0<t<c).
\]
Pair $(0,c)$ with $(c,2c)$ and retain the positive remaining tail:
$\int_0^c f<1/2$. The case $\lambda=0$ is direct.
\end{proof}

\begin{lemma}[Joint exponential and Bennett payments]
\label{S-right:joint-bennett}\label{S-right:four-bennett}
For $x>0$, put $W=Z/\rho$, $\Lambda=\epsilon x/\rho$ and
$H(s)=e^s-1-s$. For $s\ge0$,
\begin{equation}\label{S-right:joint-mgf}
 \E e^{sW}\le e^{\Lambda H(s)},\qquad
 \E[Ue^{sW}]\le\epsilon x e^{s+\Lambda H(s)}.
\end{equation}
Suppose $\Lambda\ge L>1/4$, $\beta\ge0$ and
$\theta\le-h-\beta\sqrt\Lambda$, where $h\in\mathbb R$.
Set $T=W+\theta$ and
\[
 \begin{gathered}
 r_L=\frac2{3(1-1/(2\sqrt L))},\quad
 A_L(t)=e^{2(-t)_+/\sqrt L},\\
 H_L(t)=\max_{0\le z\le1/\sqrt L}z^2e^{-2tz}
 =\begin{cases}e^{-2}/t^2,&t\ge\sqrt L,\\
 L^{-1}e^{-2t/\sqrt L},&t\le\sqrt L.
 \end{cases}
 \end{gathered}
\]
Then the following four normalized quantities have the indicated bounds:
\begin{align}
 m_0:=\frac{\E T_+^2}{\Lambda}
 &\le e^{-2\beta}A_L(h-r_L),\notag\\
 m_1:=\frac{\E[UT_+^2]}{\epsilon x\Lambda}
 &\le e^{-2\beta}A_L(h-1-r_L),\label{S-right:ben-square}\\
 i_0:=\frac{\Pp(T>0)}{\Lambda}
 &\le\min\{L^{-1},e^{2-2\beta}H_L(h-r_L)\},\notag\\
 i_1:=\frac{\E[U\mathbf1_{\{T>0\}}]}{\epsilon x\Lambda}
 &\le\min\{L^{-1},e^{2-2\beta}H_L(h-1-r_L)\}.
 \label{S-right:ben-indicator}
\end{align}
If $h-r_L\ge H_0>0$ and $h-1-r_L\ge H_1>0$, these imply
$m_0,m_1\le e^{-2\beta}$ and $i_l\le e^{-2\beta}/H_l^2$.
\end{lemma}
\begin{proof}
For $v\le1$, $e^{sv}\le1+sv+H(s)v^2$, since
$(e^{sv}-1-sv)/v^2=s^2\int_0^1(1-t)e^{stv}\,dt$ increases in $v$.
Each $b_i(C_i-\epsilon)/\rho\le1$ is centered with variance
$\epsilon b_i^2/\rho$. Independence proves the first exponential bound.
Condition separately on $C_i=1$ for the second:
\[
 \E[Ue^{sW}]
 \le\epsilon\sum_i b_i^2e^{sb_i}
 e^{(\Lambda-\epsilon b_i^2/\rho)H(s)}
 \le\epsilon x e^{s+\Lambda H(s)}.
\]
Thus no independence of $U,W$ is assumed. With $s=2/\sqrt\Lambda<4$,
$k!\ge6\cdot4^{k-3}$ for $k\ge3$ gives
\[
 H(s)\le s^2/2+s^3/[6(1-s/4)],\qquad
 \Lambda H(s)\le2+r_Ls.
\]
Consequently the shifted exponential moments are at most
$e^{2-2\beta-s(h-r_L)}$ and
$\epsilon x e^{2-2\beta-s(h-1-r_L)}$.
The pointwise inequality $t_+^2\le4e^{st-2}/s^2=\Lambda e^{st-2}$
gives the square bounds. Maximizing $e^{-2t/\sqrt\Lambda}$ over
$\Lambda\ge L$ gives $A_L(t)$. For indicators use
$\mathbf1_{\{T>0\}}\le e^{sT}$ and maximize
$z^2e^{-2tz}$ on $[0,1/\sqrt L]$, obtaining $H_L$.
The direct bounds $\Pp(T>0)\le1$ and
$\E[U\mathbf1_{\{T>0\}}]\le\E U=\epsilon x$ give $L^{-1}$.
For positive $H_l$, the larger domain $z\ge0$ gives
$\sup z^2e^{-2H_lz}=e^{-2}/H_l^2$. All comparisons include the
complete variance half-line and all real shifts.
\end{proof}

\begin{proposition}[Poisson payments]\label{S-right:four-psi}
With the same actual $Z,U,T$, suppose $\Lambda\ge L>0$,
$\theta\le-h-\beta\sqrt\Lambda$, $h\ge3$, and $\beta\ge0$.
The envelope $\Psi$ in \eqref{M-right:psi} gives
\begin{align}
 m_0&\le\tfrac12\Psi(\beta/\sqrt3),
 &m_1&\le\tfrac12\Psi(\beta/\sqrt6),
 \label{S-right:psi-square0}\\
 i_0&\le[L+(h+\beta\sqrt L)^2]^{-1},
 &i_1&\le[L+(h-1+\beta\sqrt L)^2]^{-1}.
 \label{S-right:psi-prob0}
\end{align}
\end{proposition}
\begin{proof}
The positive-square comparison \Seqref{right:poisson-comparison},
Lemma~\ref{S-right:half-variance} and
\eqref{M-right:poisson-psi3}--\eqref{M-right:poisson-psi6}
prove the squares; conditioning increases the shift by at most one,
so $h\ge3$ leaves at least shift two in the mixed term.
Cantelli applied to the centered $W$, of variance $\Lambda$, gives
$i_0\le[\Lambda+(h+\beta\sqrt\Lambda)^2]^{-1}$.
Conditional on $C_i=1$, the remaining variance is
$\Lambda_i=\Lambda-\epsilon b_i^2/\rho\le\Lambda$, and the positive
threshold is at least $h-1+\beta\sqrt\Lambda$. Summing with coefficients
$\epsilon b_i^2$ gives the analogous mixed bound. If $\Lambda_i=0$
the strict event is empty. Both denominators increase with $\Lambda$,
so replacing it by $L$ proves the assertions, including all atoms.
\end{proof}

\begin{proposition}[One removal formula]\label{S-right:removal}
\label{S-right:bennett-reward}
Assume \Meqref{right:quadratic-profile} and $x>0$.
Take the actual shift $\theta=(1-\epsilon y)/\rho$, so $d=\rho T$.
For any upper bounds on the four normalized quantities above,
\begin{equation}\label{S-right:removal-bound}
 F_j\le\epsilon Cq_*\rho(m_0+\epsilon m_1)
 +\frac{\epsilon Cc_*}{\rho}(i_0+\epsilon i_1)
 +\epsilon^2(1+1/\Lambda).
\end{equation}
In the positive-threshold Bennett case this becomes
\begin{equation}\label{S-right:bennett-reward-bound}
 F_j\le\epsilon Cq_*\rho(1+\epsilon)e^{-2\beta}
 +\frac{\epsilon Cc_*}{\rho}e^{-2\beta}
 (H_0^{-2}+\epsilon H_1^{-2})+\epsilon^2(1+1/\Lambda).
\end{equation}
\end{proposition}
\begin{proof}
Condition on the actual unused indicators and prefix colors.
For $A=C[q_*d_+^2+c_*\mathbf1_{\{d>0\}}]/x$ and $z=U/x<1$,
\[
 \min\{1,A/(1-z)\}\le A(1+z)+z^2.
\]
For $A\le1-z$ the difference is $z^2[1-A/(1-z)]\ge0$; otherwise
the right side is at least one. At $z=1$ the used suffix is empty
and $1\le2A+1$ pays it directly. Average using
$\E U^2\le\epsilon^2x^2+\epsilon\rho x$, $d=\rho T$ and
$x=\rho\Lambda/\epsilon$. This proves the formula and pays complete
removal. All coefficients are nonnegative: two valid bounds for a
fixed normalized quantity may be minimized, but its law and actual
shift cannot be changed.
\end{proof}

\subsection{A terminal theorem with common parameters}

Fix $0<e_0\le e_1<1$, $\rho_l=1-e_l$, integers $1\le N<J$, and
$X,s,L>0$ with $L\le e_0X/\rho_0$. If $S_N=0$, all later actual
terms vanish. Otherwise keep $a_N\ge a\ge0$ fixed, put $m=J-N+1$,
$\kappa=\sqrt{e_0/\rho_0}$, and $h=(me_0-1)/\rho_0$.
Sortedness gives for every actual $j\ge J$
\begin{equation}\label{S-right:history}
 y_j\ge j,\qquad
 y_j\ge j-N+1+a\sqrt{j-N+1+x_j}\ge m+a\sqrt{m+x_j}.
\end{equation}

\begin{theorem}[Uniform terminal comparison]\label{M-right:uniform-terminal}
Assume the profile in \Meqref{right:quadratic-profile}.
Use either set of four payments with $\beta=\kappa a$, requiring
$L>1/4$ for Bennett and $h\ge3$ for Poisson. In the following formula
$m_0,m_1,i_0,i_1$ denote the corresponding explicit upper bounds,
evaluated at $(L,h,\kappa a)$, rather than the actual expectations. Put
\begin{equation}\label{M-right:uniform-large}
 \mathcal L(a)=e_1Cq_*\rho_0(m_0+e_1m_1)
 +\frac{e_1Cc_*}{\rho_1}(i_0+e_1i_1)+e_1^2(1+1/L).
\end{equation}
Define the history-based small-control payment
\begin{equation}\label{M-right:uniform-prefix}
 \mathcal S(a)=\frac{32\rho_0^2}{9Js^2}
 e^{-2+s(2-me_0)/\rho_0}
 \max\left\{e^{-se_0a\sqrt m/\rho_0},
 e^{e_1XH(s)/\rho_1-se_0a\sqrt{m+X}/\rho_0}\right\}.
\end{equation}
It may also be replaced by its minimum with the index-only bound
\begin{equation}\label{M-right:index-small}
 \mathcal S_0=\frac{32\rho_0^2}{9Js^2}
 \exp\{-2+e_1XH(s)/\rho_1+s(2-Je_0)/\rho_0\}.
\end{equation}
For every $\epsilon\in[e_0,e_1]$, every such actual vector and every
actual $j\ge J$,
\[
 F_j\le\min\{1,\max\{\mathcal S(a),\mathcal L(a)\}\}.
\]
The bound covers all $x_j\in[0,\infty)$ and all threshold atoms.
\end{theorem}
\begin{proof}
The history bound follows from
$S_N\ge(j-N+1+x_j)w_j^2$ and $P_j\ge P_{N-1}+(j-N+1)w_j$.
It implies $\theta\le-h-\kappa a\sqrt\Lambda$, since
$(m\epsilon-1)/\rho$ and $\epsilon/\rho$ increase with $\epsilon$.
For $x\ge X$, $\Lambda\ge L$, so the four payments apply. Bound
only their positive coefficients by the indicated endpoints in
\eqref{S-right:removal-bound}, giving $\mathcal L$.

For $0\le x\le X$, apply \eqref{S-right:prefix-payment} and
$t_+^2\le4e^{st-2}/s^2$ to $W+(2-\epsilon y)/\rho$.
Its exponent is at most
\[
 -2+s(2-me_0)/\rho_0+e_1xH(s)/\rho_1
 -se_0a\sqrt{m+x}/\rho_0.
\]
This is convex in $x$, so its maximum is at $0$ or $X$, giving
$\mathcal S$. The endpoint substitution uses $m\ge2$, for which
$(2-m\epsilon)/(1-\epsilon)$ is nonincreasing in $\epsilon$.
Using $y\ge j\ge J$ instead gives $\mathcal S_0$.
At $x=0$ this argument uses $W=0$ without dividing by $\Lambda$;
if the actual slack is nonpositive, strict failure is already empty.
Thus both branches and their common endpoint are covered.
\end{proof}

\subsection{Three exact specializations}

The following table uses $e_0=107/10000$, $e_1=11/1000$ and $N=141$.
The entry bound $a$ remains fixed throughout the future.
\begin{center}
\begin{tabular}{@{}lrrrrl@{}}
\toprule
Payments & $J$ & $X$ & $L$ & $s$ & $h$\\\midrule
Bennett &374&900&9&$1/2$&$15038/9893$\\
Bennett &561&200&$(147/100)^2$&1&$35047/9893$\\
Poisson &561&200&$(147/100)^2$&1&$35047/9893$\\\bottomrule
\end{tabular}
\end{center}
For the later rows set
\begin{equation}\label{S-right:psi-constants}
 \kappa=\sqrt{107/9893},\quad L_B=(147/100)^2,\quad h_B=35047/9893,
 \quad A_B=e_1Cq_*\rho_0/2,\quad R_B=e_1Cc_*/\rho_1.
\end{equation}
Define
\begin{equation}\label{S-right:bennett-function}
 B(a)=K_Be^{-2\kappa a}+D_B,\qquad
 K_B=\frac{31908752571324937}{1112625000000000000},\quad
 D_B=\frac{3824689}{21609000000},
\end{equation}
\begin{equation}\label{S-right:psi-function}
 \begin{aligned}
 B_\Psi(a)={}&A_B\{\Psi(\kappa a/\sqrt3)+e_1\Psi(\kappa a/\sqrt6)\}+D_B\\
 &+R_B\left\{\frac1{L_B+(h_B+\kappa a\sqrt{L_B})^2}
 +\frac{e_1}{L_B+(h_B-1+\kappa a\sqrt{L_B})^2}\right\}.
 \end{aligned}
\end{equation}
For the earlier row put
\[
\begin{aligned}
 K_E&=e_1Cq_*\rho_0(1+5e_1/4)=2623746362237/10^{14},\\
 I_E&=e_1Cc_*(1+e_1)/(9\rho_1)=507859/296700000,\\
 A_E&=e_1Cc_*(5+10e_1)/(9\rho_1)=770077/89010000,\\
 D_E&=10e_1^2/9=121/900000,\qquad P_E=128\rho_0^2/(9\cdot374),\\
 v_0&=22305/9893,\qquad v_X=7368540/9784177,\\
 b_0&=1605/19786,\qquad b_X=3531/19786.
\end{aligned}
\]
and
\begin{align}
 L_E(a)&=K_Ee^{-2\kappa a}+\min\{I_E,A_Ee^{-2\kappa a}\}+D_E,
 \label{S-right:earlier-large}\\
 S_E(a)&=P_E\max\{e^{-v_0-b_0a},e^{-v_X-b_Xa}\},
 \label{S-right:earlier-small}\\
 B_{374}(a)&=\max\{L_E(a),S_E(a)\}.
 \label{S-right:earlier-function}
\end{align}

\begin{theorem}[Continuous terminal families]
\label{S-right:terminal-family}\label{S-right:bennett-family}
\label{S-right:psi-family}\label{S-right:earlier-family}
For every actual sorted finite vector with $a_{141}\ge a\ge0$ and
every $\epsilon\in[107/10000,11/1000]$,
\begin{equation}\label{S-right:bennett-probability}
 F_j\le B_{374}(a)\ (j\ge374),\qquad
 F_j\le\min\{B(a),B_\Psi(a)\}\ (j\ge561).
\end{equation}
These bounds include all controls, empty suffixes and atoms.
If $S_{141}=0$, every later term is zero and no entry ratio is formed.
All three functions are positive, continuous and decreasing on $a\ge0$.
\end{theorem}
\begin{proof}
For the late Bennett row choose $H_0=5/2,H_1=3/2$. The exact gaps
\[
 \begin{gathered}
 200e_0/\rho_0-L_B=222163/98930000>0,\\
 h_B-98/97-5/2=h_B-1-98/97-3/2=61985/1919242>0
 \end{gathered}
\]
verify the general lemma ($r_{L_B}=98/97$). The large-control
coefficients are exactly
\[
 K_B=e_1Cq_*\rho_0(1+e_1)
 +(e_1Cc_*/\rho_1)(4/25+4e_1/9),\qquad D_B=e_1^2(1+1/L_B).
\]
The late Poisson row uses $h_B>3$ and the same $L_B$; its large-control
payment is precisely $B_\Psi$.
Both late rows use one small-control check: for $s=1$, $y\ge j\ge561$,
\[
 -2+\frac{200e_1}{\rho_1}\frac34+\frac{2-561e_0}{\rho_0}
 =-3294739/752629<-4.
\]
Here $e<49/18<11/4$, and
$e^4>\sum_{k=0}^7 4^k/k!=16319/315>51$. Formula
\eqref{M-right:index-small}, even dropping $\rho_0^2\le1$, gives
$F_j<32/257499<1/8000<D_B$.

For the early row, $\Lambda\ge900e_0/\rho_0>9$ and $r_9=4/5$.
The actual drift satisfies
\begin{equation}\label{S-right:earlier-drift}
 \theta\le-(15038/9893)-\kappa a\sqrt\Lambda,
 \quad h-r_9>7/10,\quad 1+r_9-h<3/10.
\end{equation}
The general lemma therefore gives
\begin{equation}\label{S-right:earlier-squares}
 m_0\le e^{-2\kappa a},\qquad m_1\le(5/4)e^{-2\kappa a},
\end{equation}
since $e^{1/5}\le5/4$. For the indicator pair it gives both
\begin{equation}\label{S-right:earlier-direct-ind}
 i_0,i_1\le1/9
\end{equation}
and
\begin{equation}\label{S-right:earlier-ind0}
 i_0<(5/9)e^{-2\kappa a},\qquad i_1<(10/9)e^{-2\kappa a}.
\end{equation}
Indeed $z^2e^{-7z/5}$ and $z^2e^{3z/5}$ increase on $0\le z\le1/3$;
the respective endpoint constants are $e^{23/15}/9$ and $e^{11/5}/9$.
The directed exponential bound
\begin{equation}\label{S-right:exp-bound}
 e^u\le Q(u):=1+u+u^2/[2(1-u/3)]\quad(0\le u<3)
\end{equation}
follows from $k!\ge2\cdot3^{k-2}$. Exact values
$Q(23/30)^2=75498721/16160400<5$ and
$Q(11/10)^2=1347921/144400<10$ prove the claims.
Substitution in the unique removal formula gives $L_E(a)$,
including the larger correlated-square coefficient $5/4$.
For the small-control branch, $H(1/2)\le3/20$,
$\sqrt{234}>15$ and $\sqrt{1134}>33$ in
\eqref{M-right:uniform-prefix} give $S_E(a)$: explicitly
$v_0=2+(234e_0-2)/(2\rho_0)$,
$v_X=v_0-900e_1(3/20)/\rho_1$,
$b_0=15e_0/(2\rho_0)$ and $b_X=33e_0/(2\rho_0)$.
This covers the entire closed branch $0\le x\le900$.
All actual zero-control slacks in these rows are negative.
The exponential and rational factors are positive and monotone in $a$;
finite minima and maxima preserve continuity and decrease.
\end{proof}

For the exact finite interface put
$k_0=10399/100000$, $c_3=57735/100000$, $c_6=40824/100000$, and
$T_{20}(t)=\sum_{k=0}^{20}t^k/k!$. The rational upper functions are
\begin{equation}\label{S-right:bennett-rational}
 \overline B(a)=K_B/T_{20}(2k_0a)+D_B,
\end{equation}
\begin{equation}\label{S-right:psi-rational}
 \begin{aligned}
 \overline B_\Psi(a)={}&A_B\{\Psi(k_0c_3a)+e_1\Psi(k_0c_6a)\}+D_B\\
 &+R_B\left\{\frac1{L_B+(h_B+k_0a\sqrt{L_B})^2}
 +\frac{e_1}{L_B+(h_B-1+k_0a\sqrt{L_B})^2}\right\},
 \end{aligned}
\end{equation}
\begin{equation}\label{S-right:earlier-rational}
 \begin{gathered}
 \overline B_{374}(a)=\max\left\{
 K_EE(a)+\min\{I_E,A_EE(a)\}+D_E,
 \frac{P_E}{T_{20}(v_0+b_0a)},\frac{P_E}{T_{20}(v_X+b_Xa)}\right\},\\
 E(a)=1/T_{20}(2k_0a).
 \end{gathered}
\end{equation}
The exact comparisons $k_0^2<107/9893$, $3c_3^2<1$ and $6c_6^2<1$,
monotonicity of $\Psi$, and $T_{20}(t)\le e^t$ for $t\ge0$ prove
these majorizations on the entire real state half-line. All denominators
are positive. The formulas retain the same rational budget values.

\subsection{Complete future payments and the finite budget map}
\label{S-right:terminal-map}

The fixed entry domain is
$\mathcal D_j(a)=\{x\ge0,\ y\ge j,\ y\ge j-N+1+a\sqrt{j-N+1+x}\}$.
For $r_w=w_{j+1}/w_j\in(0,1]$, the actual successor is
$x'=x/r_w^2-1$, $y'=1+y/r_w$. With $m_j=j-N+1$,
\[
 y'\ge1+m_j/r_w+a\sqrt{m_j/r_w^2+1+x'}
 \ge m_j+1+a\sqrt{m_j+1+x'},\qquad y'\ge j+1.
\]
Thus the domain persists until the actual vector ends. A constant valid
bound $B_*(a)$ at every $j\ge J$ pays the complete future by
$W_j(a)=B_*(a)\rho_0^{j-1}$: since $je_0>1$ here,
\[
 w_j^*F_j+W_{j+1}(a)\le B_*(a)(e_0\rho_0^{j-1}+\rho_0^j)=W_j(a).
\]
The last unbounded index block is included and $W_j\to0$.

The fixed band-20 table has comparison indices
$(N_0,\ldots,N_5)=(141,187,234,281,374,561)$ and states $a_i=i/40$,
$0\le i\le800$. Its rational layer bounds are
\[
 B^{\rm old}_{i,l}=10^{-12}
 \texttt{terminal\_layers[l].effective\_probability\_values[i]}.
\]
Each $i<800$ represents $[a_i,a_{i+1})$, and $i=800$ the whole ray
$a\ge20$; all analytic bounds hold on the larger closed ray
$a_{141}\ge a_i$. Set
\begin{equation}\label{S-right:effective-layers}
\begin{aligned}
 B^{\rm new}_{i,l}&=B^{\rm old}_{i,l}&&(0\le l\le3),\\
 B^{\rm new}_{i,4}&=\min\{B^{\rm old}_{i,4},\overline B_{374}(a_i)\},\\
 B^{\rm new}_{i,5}&=\min\{B^{\rm old}_{i,5},\overline B_{374}(a_i),
                   \overline B_\Psi(a_i),\overline B(a_i)\}.
\end{aligned}
\end{equation}
The minimum includes each earlier valid candidate at every later layer.

\begin{proposition}[Exact layer interface]\label{S-right:replacement-proposition}
For the fixed table and the displayed rational functions:
\begin{enumerate}
\item $\overline B_{374}(a_i)\le B^{\rm old}_{i,4}$ exactly for
$244\le i\le800$ (557 states, 3482 covered control records).
\item The final minimum fits the old layer on all 801 states and
replaces 5083 common-layer control records. It equals
$\min\{\overline B_\Psi(a_i),\overline B(a_i)\}$ on these states.
The Poisson branch alone fits precisely for $i\le797$; the 18 records
at $i=798,799,800$ are paid by Bennett.
\item The new bounds are nonnegative, nonincreasing in $i$, ordered
in $l$, and both complete terminal payments are at most
$10^{-12}\texttt{terminal\_values[i]}$.
\end{enumerate}
\end{proposition}
\begin{proof}
Each assertion is an exact rational comparison at the specified states.
The terminal expressions are
\[
 \begin{aligned}
 T_i^{\rm mix}&=B^{\rm new}_{i,0}\rho_0^{140}
 -\sum_{l=1}^5(B^{\rm new}_{i,l-1}-B^{\rm new}_{i,l})\rho_1^{N_l-1},\\
 T_i^{\rm common}&=B^{\rm new}_{i,0}\rho_0^{140}
 -\sum_{l=1}^5(B^{\rm new}_{i,l-1}-B^{\rm new}_{i,l})\rho_0^{N_l-1}.
 \end{aligned}
\]
The finite comparisons prove
$0\le T_i^{\rm common}\le T_i^{\rm mix}\le
10^{-12}\texttt{terminal\_values[i]}$, including upward rounding.
Since $141e_0>1$, the common-bias lemma and monotone terminal replacement
justify these whole-band payments. The unchanged predecessor rows and
same-$x_1$ initial join remain valid. No comparison with each individual
old reward is asserted: the replaced obligations are common-layer bounds.
The fixed inputs, rational formulas and all 801 comparisons are bound in
the reproducibility map. Continuous domains were proved above; these
finite comparisons concern their insertion into the existing table.
\end{proof}

\FloatBarrier
\section{Proof-to-data index}
\label{S-app:data}\label{S-release:map}
The finite inputs instantiate the following quantified assertions.
The exact formulas, domains and acceptance rules are printed in the
referenced sections; the companion files supply their rational
coefficients, head cells and state rows.
\begin{center}\small
\begin{tabular}{@{}p{1.5cm}p{5.1cm}p{7.2cm}@{}}
\toprule
Part & Domain & Data and mathematical interface\\\midrule
Lower & $p\in[1289/5000,13/40]$ &
28 closed rows L06--L34, excluding L13:
Proposition~\ref{S-left:finite-extension-details}.\\[3pt]
Source & $b\in[13/27,329459/670541]$ &
S01--S13; 1,142 residual polynomial objects, 3,373 residual Gaussian cells
and their actual-head cover:
Appendix~\ref{S-src:components}.\\[3pt]
Middle & $p\in[13/40,329459/10^6]$ &
23 templates, 58 anchors, 67 moment boxes, 21,650 residual coefficients
and 16 leaves: Appendix~\ref{S-mid:finite-terminal}.\\[3pt]
Right & $0<\epsilon\le11623/10^6$ &
24 bands; integral, Poisson and state bounds with complete future
payments: Appendices~\ref{S-right:integral-interface}
and~\ref{S-right:terminal-details}.\\[3pt]
Spectral & $p_H\le p<1/3$ &
Two-frequency forcing and three-head vertex tests:
Appendix~\ref{S-right:spectral}. The $\epsilon=0$ endpoint uses three colors.\\
\bottomrule
\end{tabular}
\end{center}

The source cover includes 26 interfaces, 828 feasible ordered-head cells
and eight variance cells. Its five arithmetic JSON files are generated
before the coverage check. A positive induction bonus always requires
a nonempty proper actual subvector at the same bias; a geometric zero
is not a coordinate. Partially covered polynomial objects remain in the
residual count until their entire remaining domain has been discharged.

All right-band comparisons use the energy threshold $1247/20000$.
The first integral band holds on its full interval
$0<\epsilon\le61/10000$, so it also closes the approach to $1/3$.
Raw index-two sums, first-coordinate corrections and final $\Gamma$
bounds are separate fields in the interpretation map. Band 20 joins
its initial and continuation terms at the same actual
$x_1$, with $a_2=1/\sqrt{x_1}$; band 22 uses its final joined bound.
The relevant proofs and exact margins are retained in the right-hand
sections. A parent probability estimate is not a completed spectral band.

\paragraph{Reproducing the finite comparisons.}\label{S-release:fresh-run}
The companion archive \path{T0_Verification.zip} supplies the exact inputs
and programs. Start with \path{CURRENT_VERIFICATION_GUIDE.md} in its
top-level directory. Its \path{CURRENT_OBLIGATIONS.json} maps each
active family to its checker. The five S07 Gaussian interfaces now proved by
Proposition~\ref{S-src:complementary-domains} remain part of the geometric
cover. Their 53 cells are excluded from the count of residual Gaussian
comparisons. The source checker identifies the actual templates and
their cells in the archived input. The spectral checkers construct the
six block inequalities and the 285 three-head bases directly from the
formulas in Appendix~\ref{S-right:spectral}, including the endpoint tests.
The guide describes the retained core replay and these local checks.
The input basenames in the S01 and middle-range sections refer to the
corresponding families in this register. The separate archive has
533,236,109 bytes, with SHA-256
\begin{center}\texttt{af38181ba36809a5115de56a15a4e8f3fd133674fb4573db572f9b779054d2fc}\end{center}

\end{document}